\documentclass[11pt]{article}

\usepackage[margin=1in]{geometry}
\usepackage{amsmath,amssymb,amsfonts,amsthm,mathtools,mathrsfs}
\usepackage{booktabs,enumitem}
\usepackage{graphicx}
\usepackage[round,authoryear]{natbib}
\usepackage[colorlinks=true,linkcolor=blue,citecolor=blue,urlcolor=blue]{hyperref}

\theoremstyle{plain}
\newtheorem{theorem}{Theorem}[section]
\newtheorem{lemma}[theorem]{Lemma}
\newtheorem{proposition}[theorem]{Proposition}
\newtheorem{corollary}[theorem]{Corollary}
\newtheorem{assumption}[theorem]{Assumption}
\theoremstyle{definition}
\newtheorem{remark}[theorem]{Remark}
\newtheorem{definition}[theorem]{Definition}
\newtheorem{example}[theorem]{Example}

\newcommand{\E}{\mathbb{E}}
\newcommand{\Var}{\operatorname{Var}}
\newcommand{\Cov}{\operatorname{Cov}}
\newcommand{\Pb}{\mathbb{P}}
\newcommand{\R}{\mathbb{R}}
\newcommand{\one}{\mathbf 1}
\newcommand{\mult}{\mathsf m}
\newcommand{\dd}{\mathsf d}
\providecommand{\avg}{\operatorname{avg}}
\providecommand{\dK}{d_{\mathrm K}}

\providecommand{\Yr}{\mathring Y}
\providecommand{\sh}{\hat\sigma}
\providecommand{\st}{\tilde\sigma}
\providecommand{\tr}{\mathrm{tr}}
\providecommand{\Ev}{\mathcal E}
\providecommand{\bt}{\sqrt{1-\tau}}
\providecommand{\ZN}{Z_N}
\providecommand{\avg}{\operatorname{avg}}
\providecommand{\sm}{\setminus}
\providecommand{\Hk}{\mathcal H_{-k}}\providecommand{\Gk}{G_{-k}}
\providecommand{\Pk}{P_{-k}}\providecommand{\Rk}{\bar R_{-k}}
\providecommand{\dt}{\tilde d}\providecommand{\ub}{\bar u}
\providecommand{\cg}{c_\gamma}\providecommand{\gp}{\bar\gamma_{+}}
\providecommand{\sK}{\mathsf K}\providecommand{\sR}{\mathsf R}
\providecommand{\sLm}{\mathsf L}
\providecommand{\cK}{c_{\mathsf K}}
\providecommand{\Yc}{\check Y}\providecommand{\Ys}{Y^{\sharp}_{-k}}
\providecommand{\PY}{P_{-k}Y^{\sharp}_{-k}}\providecommand{\Lg}{\bar L_\gamma}
\providecommand{\Ak}{A_k^{\top}}\providecommand{\cY}{\mathcal Y_k}
\providecommand{\sI}{\mathsf I}\providecommand{\sJ}{\mathsf J}
\providecommand{\mc}{\mathsf c}\providecommand{\sM}{\mathsf M}
\providecommand{\eN}{\mathsf e_N}\providecommand{\Tk}{\mathcal T}
\providecommand{\Bd}{\mathcal D}
\providecommand{\sm}{\setminus}
\providecommand{\Pk}{P_{-k}}\providecommand{\Rb}{\bar R_{-k}}
\providecommand{\Dk}{\mathsf S_k}\providecommand{\sK}{\mathsf K}
\providecommand{\sLm}{\mathsf L}\providecommand{\Yc}{\check Y}

\title{Sharp Rates for the Asymptotic Independence of Subsamples Under Network Dependence}
\author{Robert Lunde \\
Department of Statistics and Data Science \\
Washington University in Saint Louis}
\date{}

\begin{document}
\maketitle
\begin{abstract}
Network dependence is a fundamental obstacle to inference, and is
usually handled by methods that require the network to be observed and
the dependence to be modeled. We study what can be said without the
network. For outcomes generated on a sparse graphon model, we show that a
subsample of $n$ of the $N$ units behaves like an independent sample,
and we determine how fast, for the mean, the distribution function, and
the joint law. First, under a mild stability condition, we establish a Berry-Esseen Theorem for the
$t$-statistic of a subsample, in which
the network enters only through a variance factor, and show that the rate cannot be
improved under this condition.
We verify the condition for equilibria of contraction mappings of neighborhood averages and for
systems observed after finitely many rounds of interaction, with constants that do not depend on the
sparsity level. Second, when outcomes carry noise with a bounded
density, we show that the empirical distribution function obeys a
Dvoretzky--Kiefer--Wolfowitz inequality with an additional shift of
order $\sqrt{n/N}$, up to logarithmic factors. Third, under smoothness
conditions, we prove that the joint law of the subsample is within $Cn/N$ in total
variation of a product law, and this order cannot be improved. The
proofs rest on leave-one-node-out stability of outcomes and of
conditional densities, the latter obtained by clamping a nonlinear system of equations.
We derive consequences for surveys of networked populations,
inference from a full population, and sample splitting.
\end{abstract}
\section{Introduction}\label{sec:intro}

Dependence among units linked by a network is widely regarded as a fundamental
obstacle to inference. When outcomes propagate along ties, or when tied
units share latent traits, the observations are not independent, and
procedures that ignore this can yield invalid inference
\citep{Lee03072021,ogburn2024causal}. The usual response is to model the
dependence: to condition on the observed network, assume that dependence
decays with network distance, and estimate a variance that accounts for
it. This requires the network to be observed and the model for
propagation to be approximately right, and neither is common in practice.

In \citet{li2026central} we found that the obstacle can be smaller than
this suggests. For a heterogeneous spatial autoregression on a sparse
graphon, in which every response depends on every other through feedback
along the network, any two responses are correlated only at order $1/N$
once the network is averaged over rather than conditioned on. The
ordinary sample variance is then consistent for the marginal variance of
a response, and for a sample of $n$ of the $N$ units with $n/N\to0$ the
usual $t$-interval is valid with no knowledge of the network. 
This is in the spirit of the finite de Finetti theorem of
\citet{diaconis1980finite}, by which a short stretch of a long
exchangeable vector is nearly a mixture of i.i.d.\ sequences; we return to the comparison below.

This paper asks two questions that the earlier result leaves open. How
general is the phenomenon, and how fast does a subsample become
independent, for foundational statistics such as the mean and the empirical
distribution function? Our answer to the first is that, for the mean,
nothing specific to the autoregression is needed beyond a weak form of
stability. Suppose that the outcomes are exchangeable and are a function of
independent inputs, and that replacing the random variables associated
with a single node changes the outcomes of all units by a total amount
that is suitably small, uniformly in $N$. Then the mean of
a subsample obeys a Berry--Esseen bound in which the network enters
through the sampling fraction alone. Throughout we stay in the subsample
regime: we do not characterize the law of the full population mean, as
\citet{li2026central} does for the spatial autoregression. This choice
is also what allows weaker conditions: inference from a subsample
requires less of the network than inference from the full population.
For a subsample we need only bound the moments of the population mean,
not establish its limit law, so there is no Feller-type condition on the
influence of a single hub beyond a moment condition on the degrees, no
identification of the limiting variance, and no growth of the average
degree.

To state the first result, let $Y_1,\dots,Y_N$ be the outcomes, let
$\sigma^2:=\Var(Y_1)$ and $\kappa:=(N-1)\Cov(Y_1,Y_2)$, and let $T_n$ be
the ordinary $t$-statistic for $\E Y_1$ computed from any $n$ of the $N$
outcomes, with $\tau:=n/N$. Under a mild stability condition and moment
conditions, for sampling fractions bounded away from one,
\begin{equation}\label{eq:intro-be}
\sup_x\Big|\Pb(T_n\le x)-\Phi\Big(\frac{x}{\sqrt{1+\tau\kappa/\sigma^2}}\Big)\Big|
\le C\Big(\frac1{\sqrt n}+\tau^{3/2}\Big),
\end{equation}
where $\Phi$ is the standard normal distribution function. The first term
on the right is the classical one. The network appears on the left only
through $\tau\kappa/\sigma^2$, and what it does there is explicit: the
$t$-statistic is normal with the wrong variance, by a factor that is
linear in the sampling fraction.

The distance from $T_n$ to the standard normal law is therefore
$\phi(1)\,\tau|\kappa|/(2\sigma^2)$ to first order, so that the error of
the usual normal approximation is exactly linear in $\tau$ when
$\kappa\ne0$, and the coverage of the nominal $95\%$ interval is
$0.95-0.115\,\tau\kappa/\sigma^2$ to first order: too low when outcomes
are positively correlated and too high when they are negatively
correlated. The sparsity of the graph enters neither the form of the
correction nor the constant $C$, which is uniform over average degrees
bounded below by one. This says how small a subsample must be for the
network to be ignored, and in which direction the usual interval errs
when it is not.

The stability condition is not tied to a model, but it has to be
verified. We do so for a broad class of models on sparse random graphs
with potentially heavy-tailed degrees, which includes both equilibria of contraction
mappings with feedback and systems observed out of equilibrium, after a
finite number of updates. The strength of the feedback and the number of
rounds enter our bounds through a single constant, which we call the
multiplier.

Within this class more is true when the outcomes carry additive noise. If
the noise has a bounded density, the empirical distribution function of
the subsample obeys a Dvoretzky--Kiefer--Wolfowitz inequality in which
the network contributes a shift of order $\sqrt\tau$, up to logarithms.
If the response and the noise density are smooth and the average degree
is at least a power of $\log N$, then for every set $S$ of $n$ units
\begin{equation}\label{eq:intro-tv}
\mathrm{TV}\big(\mathrm{law}(Y_S),\,\mu^{\otimes n}\big)\le C\,\frac nN,
\qquad\mu:=\mathrm{law}(Y_1),
\end{equation}
where $\mathrm{TV}$ is the total variation distance, and $\otimes$ 
denotes a product measure. So a subsample is
asymptotically independent as a whole, and not only through one
statistic, whenever $n/N\to0$.

It is instructive to compare \eqref{eq:intro-tv} with the finite de
Finetti theorem of \citet{diaconis1980finite}, which applies to any exchangeable vector and therefore
to the outcomes studied here: the first $n$ of $N$ coordinates are
within order $n^2/N$, in total variation, of a mixture of i.i.d.\ laws.
That theorem is a representation of an arbitrary exchangeable law, and
at that generality the mixture cannot be removed and the rate cannot be improved. The
mixture is not a technicality: if every outcome contains a common shock,
$Y_i=V+\varepsilon_i$, the outcomes are exchangeable for every $N$, but
a sample of any size carries a single draw of $V$, and the usual
interval for $\E Y_1$ fails at every sampling fraction. Exchangeability
alone therefore cannot justify standard inference from a subsample. Our
starting point is different. We do not begin with a general exchangeable
law but with the exchangeable laws that arise when outcomes are
generated by a broad class of interactions on a network, and for these the conclusion is
stronger in both respects: the subsample is close to independent draws
from one fixed law, the marginal law of an outcome, with no mixing, and
it is so whenever $n/N$ is small. The first is what makes a population
quantity such as $\E Y_1$ a meaningful target; the second is what allows
samples of practical size.

We view \eqref{eq:intro-tv} as the most
substantial technical result of this work. The outcomes solve a nonlinear
system and have no explicit joint density, and the interactions run
through a sparse random graph with possibly heavy-tailed degrees, so that the
methods available for related problems in probability
(see Section~\ref{sec:related} for a discussion of related work) do not apply. The proof rests on three ideas that may be of independent interest:
clamping the outcomes of a set of units, which yields their conditional
density in closed form even though the outcomes are defined only
implicitly; the stability of these densities under the replacement of a
single input; and a perturbation analysis of the clamped system to third
order, which is the main technical step.

These results have direct consequences for practice. In many
applications, the network is not fully observed, and tractable models
with identifiable peer influence parameters are highly likely to be
misspecified. In our view, this means that inferential procedures that
are network-free and assumption-lean are preferable, since they at
least offer valid inference at the cost of efficiency, which is not
attainable without strong, unverifiable assumptions in any case. If the
network is not used for inference, then the procedure must be valid
without knowledge of the strength of peer influence, which we show is
possible for appropriate subsamples. In particular, our results
quantify how quickly a subsample becomes effectively independent, for a
wide range of inference tasks.  An analyst who holds the whole population but not the
network, or does not trust a model for it, can subsample, and
\eqref{eq:intro-be} governs the trade-off between the size of the
subsample and the validity of the usual interval. The conclusion is not
restricted to means: by \eqref{eq:intro-tv}, quantiles, goodness-of-fit
tests, and any other procedure whose guarantee relies on independence
carry that guarantee over to a subsample, up to an error of order $n/N$.
Finally, the results place the concern of \citet{Lee03072021} on a scale:
network dependence does invalidate standard inference, in proportion to
the fraction of the population that is sampled, and when that fraction is
small it can be ignored.

\section{Related work}\label{sec:related}

\paragraph*{Limit theory under network dependence}
Most limit theory for network-dependent data conditions on the observed
network and requires dependence to weaken with network distance: through
covariances of transformed variables \citep{kojevnikov2021limit}, through
functional dependence measures \citep{xu2024functional,jiang2025limit},
or through approximate neighborhood interference in causal problems
\citep{leung2022causal,ogburn2024causal}. \citet{leung2026normal} is an
exception in that the network is random and the central limit theorem is
unconditional; it rests on stabilization, a form of locality suited to
graphs of bounded degree with latent geometry. A fuller account is given
in \citet{li2026central}.

\paragraph*{Subsamples of dependent data}
That a small subsample of weakly dependent data can be treated as
independent has been observed before. \citet{song2016ordering}
proposes randomized subsampling tests for locally dependent data whose
dependence ordering is unknown, and \citet{leung2022dependence} shows that a statistic formed from $R_n$ draws with replacement
from $n$ observations, studentized by the naive sample variance, is
asymptotically normal whenever the target can be estimated at the
$\sqrt n$ rate and $R_n/n\to0$.
What we add is of three kinds. First, we do not assume a rate for the
full-sample mean. The rate is a consequence of the stability condition,
and the substance of this paper is to
establish it where it is not available from existing limit theory: for
outcomes determined by feedback through the whole network, on sparse
random graphs with heavy-tailed degrees, across a wide range of sparsity
that here includes bounded average degree for the mean. Second, our
results are quantitative. In \citet{leung2022dependence} the dependence
appears as a bias of order $(R_n/n)^{1/2}$, balanced against power by the
rule of thumb $R_n=\sqrt n$; we show that the error in the law of the
$t$-statistic is linear in the sampling fraction, with an explicit
constant and sign, and we give rates in the Kolmogorov and total
variation metrics whose constants do not depend on the sparsity level
within the range each result allows. Third, the conclusions go beyond a
single mean, to the empirical distribution function and to the joint law
of the subsample.

\paragraph*{Finite exchangeability}
For each $N$ the outcomes we study are exchangeable, and the general
theory of finite exchangeable sequences applies to them.
\citet{diaconis1980finite} show that the law of the first $n$ coordinates
of an exchangeable vector of length $N$ is within order $n^2/N$ in total
variation of a mixture of product laws, and within order $cn/N$ if the
coordinates take at most $c$ values; the mixing measure is the law of the
empirical measure of the whole vector, and the bounds are those for
sampling with and without replacement from an urn \citep{stam1978distance}.
Neither rate can be improved at this generality.
For arrays, the corresponding comparison between finite and infinite
exchangeability is made by \citet{volfovsky2016sharp}; the outcomes
studied here are a sequence indexed by units, generated through an array,
and it is the sequence that is finitely but not infinitely exchangeable.
For particular families
more is true: when the vector is uniform on a level set of a sufficient
statistic of a smooth exponential family, the rate is $n/N$ without
restriction on the state space \citep{diaconis1987dozen,diaconis1988conditional},
and versions of these results in relative entropy have been given
recently \citep{gavalakis2021information,gavalakis2024finite}. Our total
variation bound is a statement of this kind, and it adds two things that
the general theory cannot supply. The first is the rate $n/N$ for the
reduction to a mixture, here for a family that is neither discrete nor an
exponential family: given the unsampled units, the sampled outcomes are
within $n/N$ of independent draws from a common conditional law, and
what makes this possible is the density of the noise, which rules out the
urn. The second is the removal of the mixture. A mixture of product laws
is close to a single product only if the mixing measure concentrates.
This is a property of the model and not of exchangeability, and our
result shows that this property holds in substantial generality for
network-linked data on sparse graphon models.

\paragraph*{Propagation of chaos}
The closest precedents for our total variation result are in probability
theory. For $N$
particles with mean-field interaction, propagation of chaos is the
statement that any fixed number of them become independent as
$N\to\infty$ \citep{sznitman1991topics}, and a recent line of work makes
this quantitative at the level of the joint law. \citet{lacker2023hierarchies}
shows for interacting diffusions that the relative entropy between the law
of $k$ particles and the product of the limiting law is of order
$(k/N)^2$, hence $k/N$ in total variation.

Our total variation bound has this form and this order.
Heterogeneous interactions have been treated more recently:
\citet{lacker2024nonexchangeable} obtain entropy bounds for diffusions
interacting through a general matrix, and \citet{arnese2026approximate},
for Gibbs measures with pairwise interaction on a $d$-regular graph on
$N$ vertices, bound the entropy of a typical $k$-marginal relative to the
product of its marginals by a multiple of $k^2/(dN)$; for diffusions on
random graphs with diverging degrees see
\citet{delattre2016note,bhamidi2019weakly,oliveira2019interacting}.

Our setting differs from these in several respects. The outcomes are not
a diffusion or a Gibbs measure with a given potential, but the solution
of a nonlinear system of equations, whose law is known only implicitly.
The graph is sparse, with heavy-tailed degrees, and it is averaged over
and not held fixed. Our methods also differ substantially: there is no
evolution equation for the marginal laws, and so no hierarchy of
differential inequalities for their entropies, which is the basis of most
of the results cited above. We rely instead on  clamping the outcomes of a set of units, which gives their
conditional density explicitly although the outcomes themselves are
defined implicitly, and stability of the outcomes and of these densities
when a single unit is replaced. Finally, our results for the mean and for
the distribution function hold under much weaker conditions and, to our
knowledge, have no counterpart in this literature.

\section{Setting}\label{sec:model}
In the following sections, we introduce both the random graph model and
the outcome model under consideration and notation that will be used
throughout.

\subsection{The graph}\label{sec:graph}
We consider a random graph generated by a sparse graphon model
\citep{bollobas2011sparse,Bickel-Chen-on-modularity,borgs-lp-part-one}.
Sparse graphons generalize graphons, which are natural mathematical
objects that arise both as graph limits and in representations for
jointly exchangeable arrays; see, for example,
\citet{Lovacz-Graph-Limits} and
\citet{diaconis-janson-exchangeable-graph} for overviews of this theory.
Graphons subsume many commonly studied network models including
stochastic block models \citep{holland-sbm} and (generalized) random dot
product graphs \citep{young-schneiderman-rdpg,10.1111/rssb.12509}, and
thus serve as a broad, nonparametric class of network models.  Moreover, random graphs sampled from a graphon, with or without a sparsity
parameter, are the model for the network in several literatures that
study network-linked outcomes, including causal inference
under interference \citep{li2022random}, spatial autoregressions and
peer effects \citep{li2026central,jiang2025limit}, and games on
networks \citep{parise2023graphon}; our results  apply in each of
these settings. We define
the sparse graphon below.

Suppose that $N\ge2$ and the types $(\xi_i)_{1 \leq i \leq N}$ and edge variables
$(U_{ij})_{1 \leq i < j \leq N}$ are collections of i.i.d.\ random
variables that are mutually independent. Suppose that
$A^{(N)} \in \{0,1\}^{N \times N}$ is an adjacency matrix corresponding
to an undirected graph without self-loops, where for $i<j$
\[
A_{ij}^{(N)} = A_{ji}^{(N)} = \one\{U_{ij}\le\rho_N\,w_N(\xi_i,\xi_j)\},
\]
$A_{ii}^{(N)}=0$, $w_N\ge0$ is symmetric with $\E\,w_N(\xi_1,\xi_2)=1$,
and $\rho_N\in(0,1]$ is the sparsity level. The model is a triangular
array, but we will often suppress this dependence in the notation; for
example, $A$ will denote $A^{(N)}$ and $w$ will denote $w_N$. Note that
$w$ will not be assumed to be uniformly bounded in the triangular array,
which allows the model to exhibit heavy-tailed degree distributions
observed in real-world networks; see \citet{borgs-lp-part-one} for
further discussion.

We state our results for fixed $N$, with constants that depend on a short
list of parameters. Parameters related to the graph that affect constants
are introduced in Assumption~\ref{ass:graph}.

We write $d_i:=\sum_jA_{ij}$ for the degree of
$i$, $\lambda:=(N-1)\rho$ for the scale of the average degree, and
\[
g(x):=\E\,w(x,\xi_1)
\]
for the degree function, so that a unit of type $x$ has expected degree
$\lambda g(x)$. Neighborhood averages of various kinds will play a central
role in this work. For a vector $v \in \R^N$, let
$(Pv)_i:=d_i^{-1}\sum_{j \neq i} A_{ij}v_j$, with $(Pv)_i:=0$ if $i$ has
no neighbors.

\subsection{The outcome model}\label{sec:outcome}
We now describe two model classes that are of substantial interest in their
own right and then introduce a class that contains both.

\subsubsection{Equilibrium of a contraction}\label{sec:equilibrium}
Models in which each unit's outcome responds to the outcomes of the units
it is tied to, and the observed outcomes are a mutually consistent
solution, are standard across the social and natural sciences. In
economics, they describe peer effects and social interactions
\citep{manski1993identification,brock2001discrete,bramoulle2009identification},
games played on networks \citep{ballester2006who,jackson2015games}, and
the propagation of shocks through input--output and financial linkages
\citep{acemoglu2012network,elliott2014financial}. In spatial statistics
and econometrics, they are the simultaneous autoregressions of
\citet{whittle1954stationary} and \citet{cliff1973spatial}; in sociology,
models of social influence \citep{friedkin1990social}; and in machine
learning, implicit or equilibrium networks, whose output is defined as a
fixed point \citep{bai2019deep,gu2020implicit}. Among such models, those
in which the response is a contraction form a fundamental and widely used
class, since it is a natural condition that guarantees the existence of a unique
equilibrium, which follows from the Banach fixed point theorem. 

We now introduce notation related to this submodel. Besides its type, each unit $i$ carries inputs $X_i$ and a disturbance
$\varepsilon_i$. The triples $(\xi_i,X_i,\varepsilon_i)$ are i.i.d.\
across units and independent of the edge variables $(U_{ij})$; within a
unit their dependence is unrestricted for now, so that the inputs may
depend on the type, and hence on the degree. In the first model the
outcomes $Y_1,\dots,Y_N$ solve
\begin{equation}\label{eq:equil}
Y_i=\varphi\big(X_i,\,(Ph(Y))_i\big)+\varepsilon_i,\qquad i=1,\dots,N,
\end{equation}
where $h(Y):=(h(Y_j))_j$: each unit responds to the average, over its
neighbors, of a transformation of their outcomes. We assume that the
response is a contraction in this average,
\begin{equation}\label{eq:contr}
|\varphi(x,a)-\varphi(x,a')|\le\bar\gamma\,|a-a'|\quad\text{for all }x,
\qquad\bar\gamma<1,
\end{equation}
and that $h$ is $1$-Lipschitz with $h(0)=0$. Since the rows of $P$ sum to
at most one, the right side of \eqref{eq:equil} is then a
$\bar\gamma$-contraction of $\R^N$ in the supremum norm, for every
graph, so the outcomes exist, are unique, and are a measurable function
of the types, inputs, disturbances and edges. No closed form is
available, and none is used in our proofs.

\begin{example}[Peer effects with heterogeneous and nonlinear response]
\label{ex:peer}
With $\varphi(x,a)=z(x)+\gamma(x)\,a$, $h(y)=y$ and
$|\gamma|\le\bar\gamma$, \eqref{eq:equil} is the heterogeneous spatial
autoregression of \citet{li2026central}: the linear-in-means model
\citep{manski1993identification,bramoulle2009identification} with a
coefficient that varies across units and may be correlated with their
position in the network, and the equilibrium of the opinion dynamics of
\citet{friedkin1990social}. The model \eqref{eq:equil} also covers
nonlinear versions of this specification. The effect of peers may level off as the neighborhood average
grows, as in $\varphi(x,a)=z(x)+\gamma(x)\tanh a$; its sign and
strength may depend on the unit's inputs in any way; and a unit may
respond to a capped version $h$ of its neighbors' outcomes.
\end{example}

\begin{example}[Games on networks]\label{ex:games}
Let unit $i$ choose an action $y_i$ to maximize a payoff
$u(y_i;X_i,\varepsilon_i,a_i)$ that depends on the others through the
average action $a_i=(Py)_i$ of its neighbors. If the best response
$y_i=\varphi(X_i,a_i)+\varepsilon_i$ has slope at most $\bar\gamma<1$ in
$a_i$, of either sign, the Nash equilibrium is unique and is the solution
of \eqref{eq:equil}. Linear-quadratic payoffs give the linear case
\citep{ballester2006who}; strategic complements and substitutes
correspond to the two signs.
\end{example}

\begin{example}[Treatments with equilibrium spillovers]\label{ex:treat-eq}
Let $T_i\in\{0,1\}$ be a treatment assigned independently across units,
and let outcomes be determined by
$Y_i=\varphi(X_i,T_i,(Ph(Y))_i)+\varepsilon_i$, so that the treatment of
one unit affects every unit in its component through the equilibrium.
This is \eqref{eq:equil} with $T_i$ among the inputs. Interference of
this kind is not confined to any neighborhood of a unit
\citep{manski2013identification,leung2022causal}; our results apply to
the mean outcome of a sample of units under the given assignment
mechanism.
\end{example}

\begin{example}[Implicit graph neural networks]\label{ex:ignn}
An implicit, or equilibrium, graph neural network defines the
representation of each node as the fixed point of a single
message-passing layer, here with a scalar state,
$Y_i=\sigma\big(\beta\,(PY)_i+b(X_i)\big)$, with node features $X_i$ and
a nonexpansive activation $\sigma$ \citep{gu2020implicit}. With mean
aggregation and $|\beta|\le\bar\gamma<1$ this is \eqref{eq:equil}. Given
weights that were fixed independently of the graph at hand, for instance
by training on other data, the average of a node-level output or loss
over a sample of nodes is a mean of such outcomes. 
\end{example}

\subsubsection{Outcomes after finitely many rounds}\label{sec:rounds}
An equilibrium is not always a plausible description of what is observed.
Behavior may still be adjusting when it is measured, and a system that
has been disturbed takes time to settle. In our second model class,  there is no
equilibrium at all. Each unit starts from a baseline $Y^{[0]}_i$, which
is one of its own variables, and the outcomes are updated $\dd$ times,
each unit responding to the average of what its neighbors did in the
previous round and to its own previous state:
\begin{equation}\label{eq:rounds}
Y^{[r]}_i=\varphi_r\big(X_i,\,(Ph^-_r(Y^{[r-1]}))_i,\,Y^{[r-1]}_i\big)
+\one\{r=\dd\}\,\varepsilon_i,\qquad r=1,\dots,\dd,
\end{equation}
and we observe $Y:=Y^{[\dd]}$. The states of the rounds before the last
may be vectors; the last is real. Here
\begin{equation}\label{eq:gain}
|\varphi_r(x,b,c)-\varphi_r(x,b',c')|\le\bar L_1\,|b-b'|+\bar L_2\,|c-c'|
\quad\text{for all }r,x,\qquad\bar L:=\bar L_1+\bar L_2,
\end{equation}
and each $h^-_r$ is $1$-Lipschitz with $h^-_r(0)=0$. Neither $\bar L$ nor
$\dd$ is restricted separately. What matters is how far a change in one
input can be amplified, which is measured by
\[
\mult=1+\bar L+\bar L^2+\dots+\bar L^{\dd}.
\]
This is a case of the \emph{multiplier} defined in
Section~\ref{sec:multiplier} for the general model, and the outcome model
will enter our bounds through it alone. 

The response and the transformation may change
from round to round, and so may the inputs, since $X_i$ may contain a
component for each round; in particular a shock that reaches unit $i$ in
round $r<\dd$ is part of $X_i$. Only the shock of the last round is
written separately, because the stronger results of
Section~\ref{sec:results} place conditions on it. The graph is the same
in every round; see Remark \ref{rem:time-dependence} for a discussion of a relaxation of this assumption. 

\begin{example}[Exposure to treated neighbors]\label{ex:exposure}
Take $\dd=1$ and let the baseline be a treatment indicator,
$Y^{[0]}_i=T_i$. Then \eqref{eq:rounds} reads
$Y_i=\varphi_1\big(X_i,(PT)_i,T_i\big)+\varepsilon_i$: the outcome
depends on the unit's own treatment and on the share of its neighbors
who are treated. This is a potential-outcomes model with an exposure
mapping \citep{aronow2017estimating}, on a random graph as in
\citet{li2022random}. With $\dd>1$ the effect of a treatment travels
$\dd$ steps: neighbors of treated units respond, then their neighbors,
and so on.
\end{example}

\begin{example}[Learning, opinion dynamics and network autoregression]
\label{ex:dynamics}
With $\varphi_r(x,b,c)=b$ and $h^-_r(y)=y$, \eqref{eq:rounds} is repeated
averaging over neighbors, as in the learning model of
\citet{degroot1974reaching}; with
$\varphi_r(x,b,c)=\gamma(x)\,b+(1-\gamma(x))\,z(x)$ it is the dynamics of
\citet{friedkin1990social}, observed before they have converged. With a
new shock in each round,
$\varphi_r(x,b,c)=\beta_1\,b+\beta_2\,c+e_r(x)$, the outcomes are a
cross-section at one date of the network vector autoregression of
\citet{zhu2017network}, with $\bar L=|\beta_1|+|\beta_2|$; if $\bar L<1$
the multiplier is bounded, $\dd$ may be large, and the cross-section
approximates a draw from the stationary law. For repeated averaging
$\bar L=1$ and the multiplier grows linearly in $\dd$: our results apply
to opinions observed after any fixed number of rounds, but not uniformly
in $\dd$. This is unavoidable, since the opinions approach a consensus
that is common to all units; see the discussion following
\eqref{eq:mult}.
\end{example}

\begin{example}[Message-passing neural networks]\label{ex:gnn}
A graph neural network with mean aggregation computes, from node features
$X_i$, the vector states
\[
Y^{[r]}_i=\sigma_r\big(W_r\,(PY^{[r-1]})_i+V_r\,Y^{[r-1]}_i+b_r(X_i)\big),
\qquad r<\dd,
\]
and a real-valued output or loss from the last of them in round $\dd$
\citep{hamilton2017inductive}. With $1$-Lipschitz activations and weights fixed
independently of the graph at hand, this is \eqref{eq:rounds}, with $\bar L_1$ and $\bar L_2$ the
largest operator norms of the matrices $W_r$ and $V_r$; the term
$b_r(X_i)$ is a skip connection from the input. The output at a node
depends on all nodes within $\dd$ steps, which at diverging degree is a
large part of the graph. Common activation functions, including ReLU, tanh and the sigmoid, are
Lipschitz and so are within our scope. A typical statistic is the average loss or
prediction over a sample of test nodes, for which our result for the mean gives
confidence intervals that do not use the graph; as there is no additive
noise, the results that require a noise density do not apply.
\end{example}

\subsubsection{The general model}\label{sec:general}
The two models are the extreme cases of one system, in which each round
is itself an equilibrium, given the round before. Each unit carries a
type, inputs, a disturbance and a baseline; the vectors
$(\xi_i,X_i,\varepsilon_i,Y^{[0]}_i)$ are i.i.d.\ across units and
independent of the edge variables. For $r=0,\dots,\dd$ the state
$Y^{[r]}_i$ of unit $i$ in round $r$ takes values in $\R^{p_r}$, with
$p_{\dd}=1$, and for $r=1,\dots,\dd$ the states of round $r$ solve
\begin{equation}\label{eq:model}
Y^{[r]}_i=\varphi_r\big(X_i,\ (Ph_r(Y^{[r]}))_i,\ (Ph^-_r(Y^{[r-1]}))_i,\
Y^{[r-1]}_i\big)+\one\{r=\dd\}\,\varepsilon_i,\qquad i=1,\dots,N.
\end{equation}
The observed outcomes are those of the last round, $Y:=Y^{[\dd]}$,
which are real-valued. The arguments of $\varphi_r$ after the inputs are
the average over a unit's neighbors in the same round, the average over
its neighbors in the previous round, and the unit's own previous state.
Each $\R^{p_r}$ carries the maximum norm $|\cdot|$, and $P$ acts on
vector-valued states coordinate by coordinate. This is a normalization:
for another norm the gains below change by factors that depend on the
dimensions $p_r$. The transformations $h_r$ and $h^-_r$ take values in
Euclidean spaces, which also carry the maximum norm; their dimensions,
like the $p_r$, enter no constant. We assume throughout:
\begin{itemize}
\item[(L1)] for all $r$ and $x$,
$|\varphi_r(x,a,b,c)-\varphi_r(x,a',b',c')|\le\bar\gamma\,|a-a'|
+\bar L_1\,|b-b'|+\bar L_2\,|c-c'|$, with $\bar\gamma<1$; we write
$\bar L:=\bar L_1+\bar L_2$ for the total gain from the previous round;
\item[(L2)] each $h_r$ and $h^-_r$ is $1$-Lipschitz and vanishes at $0$.
\end{itemize}
Given round $r-1$, the right side of \eqref{eq:model} is a
$\bar\gamma$-contraction in the supremum norm, so every round is well
defined on every graph. The equilibrium model \eqref{eq:equil} is the
case $\dd=1$ in which $\varphi_1$ depends on neither of its last two
arguments, and the model \eqref{eq:rounds} is the case in which no
$\varphi_r$ depends on its second, so that $\bar\gamma=0$. In between are
systems with both contemporaneous and lagged peer effects, observed at
one date; a system at rest that is disturbed and observed a few rounds
later, which is a first round of the equilibrium kind followed by rounds
of the other; and, with $\dd=1$ and $Y^{[0]}_i$ an exogenous
characteristic, an equilibrium with contextual effects in the sense of
\citet{manski1993identification}, in which a unit responds to its
neighbors' characteristics as well as to their outcomes.  Note that the requirement that the transformations $h_r$ and $h^-_r$ be
$1$-Lipschitz is a normalization: since $P$ is linear, a Lipschitz
constant of either transformation can be absorbed into the dependence
of $\varphi_r$ on the corresponding aggregate, so the conditions
involve only the products of the constants.

\begin{remark}[Extensions]\label{rem:extensions}
We work with \eqref{eq:model} because it is economical and contains the
two classes above. Some apparent generalizations are already included:
since the states are vector-valued, a round may carry earlier rounds
forward as additional coordinates, so that dependence on any fixed
number of lags, of a unit's own state or of its neighbors' states, is a
special case. Others require only changes of notation. We expect the
arguments to extend to responses that depend on neighborhood averages of
covariates, and to averages weighted by symmetric edge weights that are
bounded above and below, since the weighted walk remains reversible,
which is the property of $P$ that the proofs use. We do not pursue these
here.
\end{remark}

\begin{remark}[Time Dependence]\label{rem:time-dependence}
For simplicity, we consider a single graph across the $\dd$ rounds, but we expect that all of our results will generalize to time-dependent processes in which the latent types and edge variables remain independent, but individually evolve over time.
\end{remark}

Two objects built from the model are used in every statement. The
\emph{isolated outcomes} of unit $i$ are the states it would pass through
with no neighbors,
\[
\check Y^{[0]}_i:=Y^{[0]}_i,\qquad
\check Y^{[r]}_i:=\varphi_r\big(X_i,0,0,\check Y^{[r-1]}_i\big)
+\one\{r=\dd\}\,\varepsilon_i,\qquad
\check Y^*_i:=\max_{0\le r\le\dd}\big|\check Y^{[r]}_i\big| ;
\]
they are functions of the unit's own variables, and all our moment
conditions are placed on them and on the degree function. The
\emph{block} of unit $i$ is
$\mathcal B_i:=(\xi_i,X_i,\varepsilon_i,Y^{[0]}_i,(U_{ij})_{j>i})$: its
own variables and the variables that decide its edges to later units.
The blocks are independent, and the outcomes are a function of them.

\subsubsection{The multiplier}\label{sec:multiplier}
Define $\mult_0:=1$ and $\mult_r:=(1+\bar L\,\mult_{r-1})/(1-\bar\gamma)$
for $r\ge1$, and let
\begin{equation}\label{eq:mult}
\mult:=\mult_{\dd}
=\frac{1+\bar L_\gamma+\dots+\bar L_\gamma^{\,\dd-1}}{1-\bar\gamma}
+\bar L_\gamma^{\,\dd},\qquad
\bar L_\gamma:=\frac{\bar L}{1-\bar\gamma}.
\end{equation}
We call $\mult$ the \emph{multiplier}. It is the factor by which the
network can amplify the isolated outcomes: on every graph, and for every
unit and round,
\[
\big|Y^{[r]}_i\big|\le\mult\,\max_j\check Y^*_j .
\]
In the equilibrium model $\mult=1/(1-\bar\gamma)$, the social multiplier
of the linear-in-means model, and in the model \eqref{eq:rounds} it is
$1+\bar L+\dots+\bar L^{\dd}$, as above. In general $\mult$ is finite for
every $\bar L$ and $\dd$, and
\begin{equation}\label{eq:mult-bound}
\bar\gamma+\bar L<1\quad\Longrightarrow\quad
\mult\le\frac1{1-\bar\gamma-\bar L}\quad\text{for every }\dd,
\end{equation}
because the right side is the fixed point of the recursion and
$\mult_0$ lies below it. The gains and the number of rounds enter
the constants of this paper only through $\mult$. In particular they are
not restricted separately, and when the total gain $\bar\gamma+\bar L$ is
below one our bounds hold uniformly in the number of rounds.

The requirement that the total gain $\bar\gamma+\bar L$ be less than one
for bounds that are uniform in the number of rounds cannot be weakened
in terms of the gains alone. The class contains the linear model with
coefficients $(\bar\gamma,\bar L_1,\bar L_2)$, a spatial dynamic panel
model with a contemporaneous spatial lag, a spatial time lag and an
individual time lag, and for that model it is the condition separating
the stable case from the unit-root and explosive cases
\citep{yu2008quasi,yu2012estimation,lee2011unified}. For a particular
nonlinear model it is sufficient but need not be necessary, as is
familiar from nonlinear autoregressions, where a Lipschitz constant
below one is the standard sufficient condition for a unique stationary
solution and sharp conditions are known only in special cases
\citep{petruccelli1984threshold,chan1985multiple}.

Beyond this threshold the difficulty is not only technical. In the
boundary case of pure averaging, as in DeGroot learning, the outcomes
converge to a consensus that depends on the initial state and is shared
by all units, and in the explosive case their scale grows with the
number of rounds; in neither case can one expect a stable marginal law, free
of a common component, about which a subsample could be informative
uniformly in the number of rounds. The condition should therefore not be
read as a limitation of the argument. It is a broad sufficient condition
for the asymptotic independence of subsamples, and beyond it the
phenomenon itself can fail. Whether it holds beyond our model class likely has to be studied case by case.

\section{Main results}\label{sec:results}

\subsection{The mean}\label{sec:mean}
We begin with the sample mean. It is the most basic statistic, and many
others are smooth functions of sample means, including moments, ratios
and regression coefficients; an assumption-lean treatment of regression
under network dependence is given in \citet{li2025assumptionlean}. We first
state a Berry--Esseen bound under an abstract stability condition, and
then verify the condition for the models of Section~\ref{sec:model}.
\subsubsection{A Berry--Esseen bound under stability}\label{sec:be-abstract}
We first state an abstract Berry--Esseen theorem that only requires a mild
form of stability of the responses. Suppose $Y=(Y_1,\dots,Y_N)$ is
exchangeable, and that $Y$ is a function of independent random
elements $\mathcal B_1,\dots,\mathcal B_N$, which we call blocks. In the
model of Section~\ref{sec:model}, $\mathcal B_k$ collects the variables
attached to node $k$: its type, its covariates and noise, and its edge
variables. For each $k$ let $Y^{(k)}$ denote $Y$ recomputed with
$\mathcal B_k$ replaced by an independent copy, and write
$\tilde Y_i:=Y_i-\mu$ with $\mu:=\E Y_1$. Define
\[
I_k:=\sum_{i=1}^N\big|Y_i-Y_i^{(k)}\big|,\qquad
J_k:=\sum_{i=1}^N\big|Y_i-Y_i^{(k)}\big|\,
\big(|\tilde Y_i|+|\tilde Y_i^{(k)}|\big).
\]
Thus $I_k$ is the total change in the outcomes of all units when the
inputs of node $k$ are redrawn, and $J_k$ is the corresponding change in
their squares.

\begin{assumption}[Stability]\label{ass:stability}
There are constants $\sigma_0>0$ and $K\ge1$ such that
\begin{itemize}[itemsep=1pt]
\item[\textup{(V)}] $\sigma^2:=\Var(Y_1)\ge\sigma_0^2$ and $\beta_3:=\E|\tilde Y_1|^3\le K$;
\item[\textup{(I3)}] $\max_k\E I_k^3\le K$ (hence $\max_k\E I_k^2\le K$, which we refer to as \textup{(I2)});
\item[\textup{(J2)}] $\max_k\E J_k^2\le K$.
\end{itemize}
\end{assumption}
A single node may change the outcomes of many units, and a hub will; what
is required by the above assumption is that the total change have bounded
moments. (Assuming $K\ge1$ is without loss of generality.) For simplicity,
suppose that the sample consists of the elements $[n]$; by exchangeability,
the bounds below hold for any $S\subseteq[N]$ with $|S|=n$. For
$1\le n\le N$, let $\bar Y_n:=\frac1n\sum_{i=1}^nY_i$ and
$Z_n:=\sqrt n\,(\bar Y_n-\mu)/\sigma$, and for $n\ge2$ (hence $N\ge2$)
define
\[
\hat s_n^2:=(n-1)^{-1}\sum_{i=1}^n(Y_i-\bar Y_n)^2, \quad T_n:=\frac{\sqrt n\,(\bar Y_n-\mu)}{\hat s_n},\quad
v:=N\Var(\bar Y_N),\quad\kappa:=v-\sigma^2,
\]
so that $T_n$ is the ordinary $t$-statistic, with no finite-population
correction and no reference to the network, $Z_N$ is the standardized
mean of the whole population, and $\kappa=(N-1)\Cov(Y_1,Y_2)$ (for
$N\ge2$). Let $\tau:=n/N$ and $\varsigma^2:=1+\tau\kappa/\sigma^2
=(1-\tau)+\tau v/\sigma^2\ge1-\tau$, and write $d_{\mathrm K}$ for the
Kolmogorov distance.

\begin{theorem}[Subsampled Berry--Esseen Theorem]\label{thm:be}
Under Assumption~\ref{ass:stability} there is a constant $C$ depending
only on $(K,\sigma_0)$ such that, for all $N\ge2$ and all $1\le n<N$,
\[
\sup_x\Big|\Pb(Z_n\le x)-\Phi\Big(\frac x\varsigma\Big)\Big|
\le C\bigg(\frac1{\sqrt{n(1-\tau)}}
+\min\Big\{\Big(\frac\tau{1-\tau}\Big)^{3/2},\;
d_{\mathrm K}\big( Z_N,\,N(0,v/\sigma^2)\big)\Big\}\bigg).
\]
If in addition
\begin{equation}\label{eq:M92}\tag{M}
\E|\tilde Y_1|^{9/2}\le K ,
\end{equation}
the same bound holds, for $2\le n<N$, with $Z_n$ replaced by $T_n$.
\end{theorem}

For sampling fractions bounded away from one, the bound is of order
$n^{-1/2}+\tau^{3/2}$. The comparison is with a normal law of variance
$1+\tau\kappa/\sigma^2$, and the next corollary makes explicit the
resulting first-order departure from the standard normal law. 
\begin{corollary}[First-order effect of the dependence]\label{cor:first-order}
Suppose that Assumption~\ref{ass:stability} holds and
$\tau\le\bar\tau<1$. Then, uniformly in $x$,
\begin{equation}\label{eq:first-order}
\Pb(Z_n\le x)=\Phi(x)-\frac{\tau\kappa}{2\sigma^2}\,x\,\phi(x)
+O\big(n^{-1/2}+\tau^{3/2}\big),
\end{equation}
with a constant depending only on $(K,\sigma_0,\bar\tau)$; in particular
\[
\sup_x\big|\Pb(Z_n\le x)-\Phi(x)\big|
=\frac{\phi(1)}2\cdot\frac{\tau|\kappa|}{\sigma^2}
+O\big(n^{-1/2}+\tau^{3/2}\big).
\]
If in addition $\E|\tilde Y_1|^{9/2}\le K$, the same holds for $T_n$ when $n \geq 2$, and
the interval $\bar Y_n\pm z\,\hat s_n/\sqrt n$ has coverage
$2\Phi(z)-1-(\tau\kappa/\sigma^2)\,z\,\phi(z)+O(n^{-1/2}+\tau^{3/2})$;
for the nominal $95\%$ interval this is $0.95-0.115\,\tau\kappa/\sigma^2$
to first order.
\end{corollary}

The reason that conditions of this kind suffice is that, for a subsample,
the two sources of randomness can be separated:
\begin{equation}\label{eq:decomp}
\sqrt n\,(\bar Y_n-\mu)=\sqrt n\,(\bar Y_n-\bar Y_N)
+\sigma\sqrt\tau\, Z_N .
\end{equation}
Given the population, the first term is the error of a simple random
sample from $N$ fixed numbers, and it is approximately normal by the
Berry--Esseen theorem for sampling without replacement
\citep{hoglund1978sampling}. This step uses nothing about the dependence among
the outcomes. Because the first term is approximately normal given the
population, the second enters the distribution function of the sum only
after being smoothed by a Gaussian: if $G$ is normal with variance $s^2$
and $W$ is the population term, then
$\Pb(G+W\le x)=\E\,\Phi((x-W)/s)$, and a Taylor expansion of $\Phi$ in
$W$ shows that this depends on the law of $W$ only through its mean,
which is zero, and its variance, which adds to that of $G$, up to an
error of order $\E|W|^3\asymp\tau^{3/2}\,\E|Z_N|^3$. So we do not
need the law of the population mean, only a bound on its third moment,
and its variance appears in the limit. Moments of a function of
independent blocks are in turn controlled by its sensitivity to each
block.

It is instructive to compare this with what a central limit theorem for
the population mean would need. Normal approximation for a function of
independent inputs through its sensitivity to each input entails
control of how the effects of two inputs interact, that is, of
second-order differences \citep{chatterjee2008new}; first-order
conditions such as Assumption \ref{ass:stability} bound moments but do not give
normality. For a subsample the normality is supplied by the sampling
design, and first-order stability is enough. This is the precise sense in
which inference from a subsample requires less of the network than
inference from the whole population.

The dependence on $\tau$ is sharp, as the next proposition demonstrates.
\begin{proposition}[Sharpness of the Rate]\label{prop:sharp-remainder}
There is a sequence of exchangeable outcomes satisfying
Assumption~\ref{ass:stability}, with constants not depending on $N$, and
absolute constants $c,\tau_0>0$, such that for all $N$ and all
$2\le n\le\tau_0N$,
\[
\sup_x\Big|\Pb(T_n\le x)-\Phi\Big(\frac x\varsigma\Big)\Big|
\ge c\,\tau^{3/2},
\]
and likewise for $Z_n$.
\end{proposition}

The example, given in Appendix~\ref{app:be-sharp}, is a single round of exposure to the
average of all units with a response that has a kink. Its population
mean is stable but not asymptotically normal, and this is the situation
in which the remainder is attained; where the population mean is
asymptotically normal, the second branch of the minimum in
Theorem~\ref{thm:be} gives a smaller remainder.

\subsubsection{Verification for network models}\label{sec:be-verify}
Assumption~\ref{ass:stability} is not tied to a model, but it has to be
verified, and for outcomes that depend on the whole graph, this is where
the work lies. Redrawing the inputs of a node changes its edges, and
through them the neighborhood averages and the outcomes of units at
every distance. We verify the assumption for the outcome model of
Section~\ref{sec:outcome}, under the following condition on the graph,
which is in force for the rest of the paper except where stated.

\begin{assumption}[Graph]\label{ass:graph}
There are constants $\bar\kappa$, $g_0>0$ and $K_g$, not depending on
$N$, such that
\[
w(x,v)\le\bar\kappa\,g(x)\,g(v),\qquad g\ge g_0,\qquad
\E\,g(\xi_1)^4\le K_g,\qquad \rho\,w\le1 .
\]
\end{assumption}

The first condition bounds the graphon by a product of degree functions.
It is equivalent to a degree-corrected form: $w(x,v)=\theta(x)\theta(v)
h(x,v)$ with a bounded affinity $h$ and weights $\theta$ whose averaged
affinity $\E[\theta(\xi_1)h(x,\xi_1)]$ is bounded below. So the
assumption allows arbitrary bounded community or latent-position
structure, together with degree heterogeneity limited only by a moment
condition; no upper bound on $w$ is imposed beyond $\rho w\le1$, which says only
that $\rho w$ is a probability. The full strength of the assumption is
not needed for every result: Theorem~\ref{thm:band} uses the first
condition only through $\E[w(x,\xi_1)^2]\le\kappa_2\,g(x)^2$, and a lower
bound on the average degree beyond $\lambda\ge1$ is needed only in
Section~\ref{sec:joint}.

\begin{proposition}[Stability of the outcome model]\label{prop:verify}
Suppose that Assumption~\ref{ass:graph} holds, that $\lambda\ge1$ and
$N\ge3$, and that the outcomes follow \eqref{eq:model} with multiplier
$\mult$. Suppose further that for some $q>4$ and $M<\infty$,
\begin{equation}\label{eq:moments}
\E\big[(1+g_1) \cdot \,(\check Y^*_1)^q\big]\le M,\quad
\E\big[g_1^3 \cdot (\check Y^*_1)^3\big]\le M,\quad
\E\big[g_1^2 \cdot (\check Y^*_1)^4\big]\le M,
\end{equation}
and that $\Var(Y_1)\ge\sigma_0^2>0$. Then Assumption~\ref{ass:stability}
holds with a constant $K$ that depends only on
$(\mult,\bar\kappa,g_0,K_g,q,M)$. In particular $K$ does not
depend on $N$, on the sparsity level $\lambda\ge1$, or on the number of
rounds except through $\mult$. If \eqref{eq:moments} holds with some
$q>\tfrac92$, then in addition $\E|\tilde Y_1|^{9/2}\le K$, so that
Theorem~\ref{thm:be} applies to the $t$-statistic.
\end{proposition}

The constants do not depend on the
sparsity level since a node with about $\lambda g$
neighbors receives weight about $1/\lambda$ in each of their averages,
so its total influence on the sum of the outcomes is of order $g$
whatever the value of $\lambda$. Arguments of this kind are usually made
rigorous through concentration of the degrees, which requires $\lambda$
to grow at least logarithmically in $N$. Here $\lambda$ may be bounded,
and a non-negligible fraction of units have degree far below
expectation. In the subsample regime, only upper bounds on moments are needed, and we can extend our proofs to a regime where degrees no longer concentrate.

\begin{remark}[Regression coefficients]\label{rem:regression}
For the least-squares coefficient of
$Y$ on $X$, whose target is the population projection coefficient $\beta$ \citep{li2025assumptionlean},  distributional approximations for terms of the form $\frac{1}{n}\sum_{i=1}^n Y_i X_i$ are desired.  The stability conditions in Theorem~\ref{thm:be} may still be verified for such terms under appropriate conditions.   If the covariates are
bounded, they are carried through as bounded weights and the proof of
Proposition~\ref{prop:verify} goes through with constants multiplied by
a power of the bound. For unbounded covariates the weights have to be
carried through the moment bounds of Appendix~\ref{app:verify}, which
requires joint moment conditions on the covariates, the degree function
and the isolated outcomes. We do not pursue this here.
\end{remark}

\subsection{The distribution function}\label{sec:dkw}
Many quantities of interest are not means. Quantiles, measures of
inequality, and goodness-of-fit
statistics are all functionals of the marginal distribution function
$\bar F$, and by the plug-in principle
\citep{vonmises1947asymptotic,efron1993introduction,wasserman2006all}
they are estimated by the same functional applied to the empirical distribution
function. Uniform control of the empirical distribution function is therefore the natural next step after the mean: it yields
guarantees for this whole class of estimators at once, including for
functionals that are not smooth in the outcomes and so are not covered
by the stability condition of Section~\ref{sec:mean}. In this section we
show that the empirical distribution function of a subsample obeys an
inequality of Dvoretzky--Kiefer--Wolfowitz type, in which the network
appears only as an additional shift, provided that the outcomes carry
noise with a bounded density.
In what follows, let
\[
F_n(t):=\frac1n\sum_{i=1}^n\one\{Y_i\le t\},\qquad
F_N(t):=\frac1N\sum_{i=1}^N\one\{Y_i\le t\},\qquad
\bar F(t):=\Pb(Y_1\le t)
\]
be the empirical distribution functions of the sample and of the
population, and the marginal distribution function.  To make the results clean to state, we make the following assumption:

\begin{assumption}[Noise]\label{ass:noise}
The $\varepsilon_i$ are i.i.d., independent of the types, the
covariates, the baselines $Y^{[0]}_i$ and the edge variables, and have a
density bounded by $p_{\max}$.
\end{assumption}
No moment of the noise or of the covariates is required.  The noise can be made dependent on types, so long as appropriate conditional densities are uniformly bounded, but we do not pursue this here.   We first state
the result when the functions $h_r$, $h_r^-$ through which outcomes are
transmitted are bounded.  We have the following result:

\begin{theorem}[Uniform band]\label{thm:band}
Suppose that Assumptions~\ref{ass:graph} and~\ref{ass:noise} hold, that
the outcomes follow \eqref{eq:model} with multiplier $\mult$, and that
$|h_r|,|h_r^-|\le B$ for all $r$. There exist a universal constant $C_1$
and a constant $C_2$ depending only on
$(\mult,B,p_{\max},\bar\kappa,g_0,K_g)$ such that, for $N\ge64$, all
$1\le n\le N$ and all $t,s>0$,
\[
\Pb\Big(\sqrt n\,\sup_u\big|F_n(u)-\bar F(u)\big|>t+\sqrt\tau\,s\Big)
\le C_1e^{-2t^2}+\frac{C_2\,(\log N)^3}{s^2}.
\]
Moreover,
$\E\,\sqrt n\,\sup_u|F_n(u)-\bar F(u)|\le C_1+C_2\sqrt\tau\,(\log N)^{3/2}$.
\end{theorem}

Thus, the subsample from a network obeys a Dvoretzky--Kiefer--Wolfowitz inequality of the
form valid for independent observations, and the network contributes an
additive shift of order $\sqrt\tau$, up to logarithms. The shift is
negligible whenever $n=o(N/(\log N)^3)$. 

The proof separates the same two sources of randomness as for the mean:
\[
\sqrt n\,\sup_u|F_n-\bar F|\le\sqrt n\,\sup_u|F_n-F_N|
+\sqrt\tau\cdot\sqrt N\,\sup_u|F_N-\bar F| .
\]
Given the population, the first term is the error of a sample drawn
without replacement from $N$ fixed numbers. By a comparison of Hoeffding
it is dominated, for convex functions, by the corresponding quantity for
sampling with replacement, to which the inequality of
\citet{massart1990tight} applies; this gives $C_1e^{-2t^2}$, for every
population. The second term is where the model enters. In place of
$I_k$, the relevant measure of stability is the \emph{crossing count}:
the number of units whose outcome moves across a given level when the
block of one node is redrawn. An outcome that moves by $\delta$ crosses
a fixed level with probability at most $p_{\max}\delta$ multiplied by a
constant, because of the noise, so crossing counts are controlled by the
same total-change quantities as before, here with only two moments of
the degree function. To pass from a single level to the supremum we
treat the deviations at $\sqrt N$ levels as one martingale with values
in $\ell_p$, with $p$ of order $\log N$; this costs logarithmic factors
but only second moments, where a union bound over levels would require
moments of high order.

When the transmission functions are not bounded, the theorem applies
after truncation.  The following corollary places a sub-Weibull assumption on $ \check Y^*_1$. 

\begin{corollary}[Unbounded transmission]\label{cor:unbounded}
Suppose that Assumptions~\ref{ass:graph} and~\ref{ass:noise} hold and
that the outcomes follow \eqref{eq:model} with multiplier $\mult$, where
the functions $h_r$, $h_r^-$ satisfy (L2) but need not be bounded.
Suppose further that the isolated outcomes are sub-Weibull: for some
$\beta>0$, $\theta>0$ and $M_0<\infty$,
\[
\E\exp\big(\theta\,(\check Y^*_1)^\beta\big)\le M_0 .
\]
Then there exist a universal constant $C_1$ and a constant $C_2$
depending only on $\mult$, $p_{\max}$, $\bar\kappa$, $g_0$, $K_g$,
$\beta$, $\theta$ and $M_0$ such that, for
$N\ge64$, all $1\le n\le N$ and all $t,s>0$,
\[
\Pb\Big(\sqrt n\,\sup_u\big|F_n(u)-\bar F(u)\big|
>t+\sqrt\tau\,s+N^{-1/2}\Big)
\le C_1e^{-2t^2}+\frac{C_2\,(\log N)^{3+2/\beta}}{s^2}+\frac1N .
\]
In particular the network term is negligible whenever
$n=o\big(N/(\log N)^{3+2/\beta}\big)$.
\end{corollary}

The order $\sqrt\tau$ of the network term cannot be improved when the
noise density is assumed only to be bounded. The proof of
Theorem~\ref{thm:band} uses the outcome model only through bounds on the
crossing counts, and the next result exhibits outcomes that satisfy such
bounds, with a noise density bounded uniformly in $N$, for which the
shift is attained.

\begin{proposition}[Sharpness of $\sqrt\tau$ term]\label{prop:dkw-sharp}
For each $N$ there are exchangeable outcomes of the form
$Y_i=m_N(\mathcal B_1,\dots,\mathcal B_N)+\varepsilon_i$, where the
$\varepsilon_i$ are i.i.d., independent of the common term $m_N$, with a
density bounded by $2$, such that the crossing counts have moments of
every order bounded uniformly in $N$, and such that the following holds.
There are constants $c,A,\tau_0>0$ and $0<t_1<t_2$ for which, whenever
$A\sqrt N\log N\le n\le\tau_0N$ and $t\in[t_1,t_2]$,
\[
\Pb\Big(\sqrt n\,\sup_u\big|F_n(u)-\bar F(u)\big|>t\Big)
\ge\Pb\Big(\sqrt n\,\sup_u\big|F^{\mathrm{ind}}_n(u)-\bar F(u)\big|>t\Big)
+c\,\sqrt\tau ,
\]
where $F_n^{\mathrm{ind}}$ is the empirical distribution function of $n$
independent draws from $\bar F$.
\end{proposition}

Proposition~\ref{prop:dkw-sharp} is partially a statement about the
assumption on the noise. The density in the example changes with $N$,
which a bound on its supremum permits. For a fixed density, or one of
bounded variation uniformly in $N$, we expect the network term to be of
order $\tau$, and under the conditions of Section~\ref{sec:joint} this
follows from the total variation bound. Between these, the
distribution-function result trades a weaker conclusion for assumptions
that involve no smoothness of the response or of the noise.

\begin{corollary}[Functions of bounded variation and quantiles]
\label{cor:bv}
Suppose that the conditions of Theorem~\ref{thm:band} hold, and let
$C_1$, $C_2$ be the constants of that theorem. For $V>0$ let
$\mathcal V_V$ be the class of bounded right-continuous functions
$\psi:\R\to\R$ of total variation at most $V$. Then, for every
realization,
\[
\sup_{\psi\in\mathcal V_V}\Big|\frac1n\sum_{i=1}^n\psi(Y_i)
-\E\,\psi(Y_1)\Big|\le V\,\sup_u\big|F_n(u)-\bar F(u)\big| ,
\]
and consequently, for all $t,s>0$,
\[
\Pb\bigg(\sqrt n\sup_{\psi\in\mathcal V_V}\Big|\frac1n\sum_{i=1}^n
\psi(Y_i)-\E\,\psi(Y_1)\Big|>V\big(t+\sqrt\tau\,s\big)\bigg)
\le C_1e^{-2t^2}+\frac{C_2\,(\log N)^3}{s^2}.
\]
Moreover, let $\theta_p$ be the $p$-quantile of $\bar F$, suppose that
$\bar F$ has a density bounded below by $c_0>0$ on
$[\theta_p-\eta,\theta_p+\eta]$, and let
$\hat\theta_p:=\inf\{u:F_n(u)\ge p\}$ be the sample $p$-quantile.
Then
\[
\big|\hat\theta_p-\theta_p\big|\le\frac1{c_0}\Big(\sup_u\big|F_n(u)
-\bar F(u)\big|+\frac1n\Big)
\]
whenever the right side is less than $\eta$, almost surely.
\end{corollary}

The corollary extends the results for the mean in two directions. The
functions $\psi$ need not be Lipschitz: indicators of intervals,
censored or binned outcomes, and any monotone bounded transformation are
included, whereas stability of $\psi(Y_i)$ in the sense of
Assumption~\ref{ass:stability} would require $\psi$ to be Lipschitz. And
the bound is uniform over the class, so that a threshold or a
transformation may be chosen after the data are seen without affecting
its validity.

\subsection{The joint law}\label{sec:joint}
The results so far concern particular statistics. In this section we
show that, under smoothness conditions on the last round and on the
noise, the joint law of the subsample is close in total variation to
that of an independent sample. Thus the asymptotic independence of
subsamples runs deeper than the asymptotic normality or the
second-moment behavior of a particular statistic: it reflects the
structure of the model, in which each outcome is a function of
independent inputs that depends on any single other unit only weakly,
even when the dependence aggregated over the whole population is strong. Since the total variation metric is a strong notion of distance, the required assumptions will need to be further strengthened.

\begin{assumption}[Smooth response and noise]\label{ass:smooth}
\begin{enumerate}[label=(\roman*),itemsep=1pt]
\item The response of the last round, $\varphi_{\dd}(x,\cdot,\cdot,\cdot)$,
is three times continuously differentiable in its last three arguments
(the two aggregates and the unit's own previous state), and
$h_{\dd}\in C^3$ with $|h_{\dd}''|,|h_{\dd}'''|\le L$. Writing
$\partial_u$ for the derivative of $\varphi_{\dd}(x,\cdot)$ in the
direction $u$ of its last three arguments taken together,
\[
|\partial_{u_1}\partial_{u_2}\varphi_{\dd}|\le L,\qquad
|\partial_{u_1}\partial_{u_2}\partial_{u_3}\varphi_{\dd}|\le L
\]
for all $x$, at all points, and for all directions $u_1,u_2,u_3$ of maximum
norm at most one (that is, the second and third derivatives are bounded by $L$ in the norms induced by the maximum norm).
\item The noise has a density $p>0$ on $\R$ with $\log p\in C^2$ and
$|(\log p)''|\le\Lambda_2$, and $p(u)\le C_p\exp(-c_p|u|^\beta)$ for
some $\beta\in(0,1]$.
\item $\E\exp\big(\theta_0\,(\check Y^*_1)^\beta\big)\le K_0$ for some $\theta_0>0$ and $K_0<\infty$.
\item $\lambda\ge C_*(\log N)^{1/\beta}$.
\end{enumerate}
\end{assumption}

Condition (ii) admits Gaussian, logistic and smoothed Laplace noise, and
for $\beta<1$ tails heavier than exponential; it excludes tails lighter
than Gaussian, polynomial tails, and densities with compact support.
Some of the exclusions are technical, and are made to avoid further extending long arguments for limited additional insight. We expect the argument to extend, case by
case, to lighter tails and to compactly supported densities that vanish
smoothly enough at the boundary of the support; polynomial tails would
require replacing the exponential moments used throughout. Total variation is sensitive to the
fine structure of the noise in a way that weaker distances are not: for
noise with atoms, or with a density that has jumps, such as the uniform
density at the ends of its support, a small shift of location changes
the law by an amount that is not of second order in the shift, and the
rate in Theorem~\ref{thm:tv}, or even the convergence, can fail for
exchangeable outcomes that satisfy Assumption~\ref{ass:stability}. For
such noise, the appropriate conclusions are those of
Sections~\ref{sec:mean} and~\ref{sec:dkw}, which require only moments or
a bounded density, at the price of guarantees for particular statistics
instead of for every procedure.

Note that if the last round has no
same-round argument, as when outcomes are observed after finitely many
rounds, condition (i) is not needed. We have the following result:

\begin{theorem}[Total variation]\label{thm:tv}
Suppose that Assumptions~\ref{ass:graph}, \ref{ass:noise}
and~\ref{ass:smooth} hold and that the outcomes follow \eqref{eq:model}
with multiplier $\mult$. There are constants $C_*$ and $C$, depending
only on $(\mult,\bar\kappa,g_0,K_g,L)$ and the constants in
Assumption~\ref{ass:smooth}(ii)--(iii), such that for all $N \geq 2$ and all
$1 \leq n\le N$,
\[
\mathrm{TV}\big(\mathrm{law}(Y_1,\dots,Y_n),\,\mu^{\otimes n}\big)
\le C\,\frac nN,\qquad\mu:=\mathrm{law}(Y_1).
\]
\end{theorem}

Consequently, any procedure with a guarantee under
independence, exact or asymptotic, retains it for the subsample up to
this error; for example, the inequality of \citet{massart1990tight}
holds for $\sqrt n\sup_u|F_n(u)-\bar F(u)|$ with an additive error
$C\tau$, which improves on Theorem~\ref{thm:band} under the present
conditions. 

\subsubsection{Proof Overview}
The proof has three ingredients: an explicit formula for conditional
densities of outcomes that are defined only implicitly; a reduction of
total variation to the stability of these densities when a single input
is redrawn; and an analysis of how the noise of one sampled unit reaches
another through the graph, which is the main technical step.

\emph{Clamping.} Because the noise is additive, the conditional
densities of the outcomes have a closed form although the outcomes do
not. Fix a set $\mathcal C$ of units and values $v\in\R^{\mathcal C}$,
and solve the system for the remaining units with the outcomes on
$\mathcal C$ held at $v$; we say that $\mathcal C$ is \emph{clamped} at
$v$. Let $M_{\mathcal C}(v)$ be the resulting values of the response at
the clamped units. Then $\{Y_{\mathcal C}=v\}=\{\varepsilon_{\mathcal C}
=v-M_{\mathcal C}(v)\}$, the map $v\mapsto v-M_{\mathcal C}(v)$ is a
smooth bijection, and given everything except the noise on $\mathcal C$
the vector $Y_{\mathcal C}$ has density
\[
\prod_{i\in\mathcal C}p\big(v_i-M_i(v)\big)\cdot
\det\big(I-D_vM_{\mathcal C}(v)\big).
\]
The term is used in
the same sense for graphical models, where a variable is clamped by
fixing its value \citep{weller2014clamping}, and for networks whose
state is defined by an equilibrium, where some units are held at
prescribed values while the others settle
\citep{ackley1985learning,scellier2017equilibrium}.

\emph{Reduction to stability of densities.} Two sampled outcomes are
dependent only through inputs that they share, which act in two ways:
through the unsampled units, on which the conditional law of every
sampled outcome depends, and through the transmission of the noise of
one sampled unit to another. Correspondingly,
\[
\mathrm{TV}\big(\mathrm{law}(Y_{1:n}),\mu^{\otimes n}\big)\le
\E\,\mathrm{TV}\big(\mathrm{law}(Y_{1:n}\mid\mathcal P),
\mu_{\mathcal P}^{\otimes n}\big)
+\mathrm{TV}\big(\E\,\mu_{\mathcal P}^{\otimes n},\mu^{\otimes n}\big),
\]
where $\mathcal P$ denotes the inputs of the unsampled units and
$\mu_{\mathcal P}$ the conditional law of one outcome. The second term
is the distance from a mixture of product laws to a product law, and it
is small if the mixing measure concentrates. The first is bounded
through relative entropy and the chain rule, which reduce it to the
mutual information between one sampled outcome and those before it. In
both cases we pass from relative entropy to the $\chi^2$-divergence,
which is a squared distance between densities in a weighted $L^2$ space,
and apply the Efron--Stein inequality for functions with values in a
Hilbert space. It then suffices to show that redrawing a single input moves a
conditional density by order $1/N$ in root mean square; summing over the
unsampled units for the mixture term, and over pairs of sampled units
for the other, then gives the rate $n/N$.

\emph{The echo.} For the unsampled units the required stability follows
from bounds on how the solution of the clamped system responds to a
single node, of the kind used for the mean. The transmission of noise
between sampled units is more delicate. Fix a sampled unit $k$. The
quantity to control is the ratio of the joint density of $Y_k$ and the
earlier sampled outcomes to the density of the latter in the graph from
which $k$ has been removed, averaged over the edges of $k$, as a
function of the noise of one earlier unit. The ratio compares two
nonlinear systems, each defined implicitly, and it contains the
determinant of the Jacobian of the clamped system. We interpolate
between the two graphs and differentiate. The derivative of the
logarithm of the ratio in one noise variable involves derivatives of the
solution of order up to three: one in the interpolation parameter and
two in the clamped values, the second arising from the Jacobian; this is
the origin of the smoothness required in Assumption~\ref{ass:smooth}.
Each differentiation of the fixed-point equation propagates along walks
in the graph, and the product rule makes the walks branch, so that the
third-order terms are sums over configurations of several walks meeting
at common nodes.

These sums are tractable because of a structural property that all of
them share. Every term contains at least one factor measuring how
strongly some node is influenced by $k$, and this factor is linear in
the edge indicators of $k$, with coefficients determined by the graph
without $k$. Since the edges of $k$ are independent of that graph, the average over
them can be computed explicitly, and this is what produces the rate. Two difficulties
then remain. The bound on the derivative of the logarithm must be
exponentiated, which requires exponential moments of linear and bilinear
forms in the edges of $k$; and the score of the noise is unbounded, as
it is already for Gaussian noise, which we handle by a change of
variables in the noise. It is in these steps that the lower bound on the
average degree is used.

\subsubsection{Sharpness}
We now demonstrate that for the total variation result, the rate $n/N$ cannot be improved in general.

\begin{proposition}[Lower bounds]\label{prop:tv-lower}
Let $Y_1,\dots,Y_N$ be exchangeable with marginal law $\mu$, and write
$\mathrm{TV}_n:=\mathrm{TV}(\mathrm{law}(Y_1,\dots,Y_n),\mu^{\otimes n})$.
\begin{enumerate}[label=(\alph*),itemsep=2pt]
\item If $\psi$ is measurable with $|\psi-\E\psi(Y_1)|\le M$ and
$\kappa_\psi:=(N-1)\Cov(\psi(Y_1),\psi(Y_2))$, then for all $n\ge2$,
\[
\mathrm{TV}_n\ge\frac{|\kappa_\psi|}{2M^2(N-1)} .
\]
\item Suppose that Assumption~\ref{ass:stability} holds and
$|\kappa|/\sigma^2\ge\kappa_0>0$. Then there are constants $c,A,\tau_0>0$
depending only on $(K,\sigma_0,\kappa_0)$ such that
\[
\mathrm{TV}_n\ge c\,\frac nN\qquad\text{whenever }
A\,N^{2/3}\le n\le\tau_0N .
\]
\item The rate $n/N$ is attained for every sample size: for the
Gaussian autoregression $Y=(I-\gamma P)^{-1}\varepsilon$ on the complete
graph, with $0<\gamma<1$ and standard Gaussian noise, which satisfies
the conditions of Theorem~\ref{thm:tv}, there are $c>0$ and $\tau_0>0$
depending only on $\gamma$ such that
$\mathrm{TV}_n\ge c\,n/N$ for all $2\le n\le\tau_0N$.
\end{enumerate}
\end{proposition}

Part (a) is immediate: the product of the centered values of $\psi$ at
two units is a bounded function whose expectations under the two laws
differ by the covariance. Part (c) shows that the rate $n/N$ in
Theorem~\ref{thm:tv} cannot be improved for any sample size: in the
Gaussian autoregression on the complete graph the standardized sample
mean is exactly normal under both laws, with variances that differ by a
multiple of $n/N$. Part (b) is a stronger statement in a smaller range.
It shows that the rate is attained not only by a particular model but by
every model with $\kappa\ne0$, by comparing the laws of the standardized
sample mean through Theorem~\ref{thm:be} and the classical Berry--Esseen
theorem; this requires the error $n^{-1/2}$ of the normal approximation
to be small relative to $n/N$, which is the restriction to
$n\ge AN^{2/3}$.

Theorem~\ref{thm:tv} and Proposition~\ref{prop:tv-lower} should be
compared with the finite de Finetti theorem. For exchangeable sequences
in general the distance to the nearest \emph{mixture} of product laws is
of order $n^2/N$ and no better \citep{diaconis1980finite}. Here the
distance to a single product law is of order $n/N$, and exactly so.

\section{Implications for inference}\label{sec:implications}
We describe three implications of our results, none of which require
knowledge of the network.

\subsection{A sample from a large population}
The most common situation is also the simplest. A survey or an
experiment observes $n$ units of a population of size $N$, with $n/N$
small, and the units interact through a network that is not recorded. By
Theorem~\ref{thm:be} the sample variance is consistent for the marginal
variance and the usual $t$-interval for the mean has coverage
$1-\alpha-O(n^{-1/2}+\tau)$, with the term in $\tau$ given explicitly by
Corollary~\ref{cor:first-order}; by Theorem~\ref{thm:band} the same holds
for confidence bands, quantiles and averages of functions of bounded
variation; and under the conditions of Theorem~\ref{thm:tv} every
procedure that is valid for independent observations is valid up to an
error of order $n/N$. In this situation the analyst need do nothing
differently, and our results are a justification, with rates, of what is
standard practice.

\subsection{The whole population: conservative inference}
Suppose now that all $N$ outcomes are observed. The full-sample mean
$\bar Y_N$ has variance $(\sigma^2+\kappa)/N$, and $\kappa$ cannot be estimated from outcomes alone: the empirical covariance between distinct
units is determined by the sample variance, because the centered
outcomes sum to zero. An interval that does not use the network must
therefore take the strength of the dependence as an input. Let $\hat s_N^2$ be the sample variance of all $N$ outcomes ($N\ge2$).

\begin{proposition}[Full-sample centering]\label{prop:full}
Suppose that Assumption~\ref{ass:stability} holds. There is a constant
$C$ depending only on $(K,\sigma_0)$ such that for all $N\ge2$,
$1\le m\le N$, $z>0$ and $\delta\in(0,1)$,
\[
\Pb\Big(\big|\bar Y_N-\mu\big|>z\,\frac{\hat s_N}{\sqrt m}\Big)
\le\frac{1}{(1-\delta)\,z^2}\cdot\frac mN\Big(1+\frac\kappa{\sigma^2}
\Big)+\frac{C}{\delta^2N}.
\]
\end{proposition}

The interval $\bar Y_N\pm z\,\hat s_N/\sqrt m$ uses every observation
and has the width of an interval from $m$ independent observations. The
quantity $1+\kappa/\sigma^2$ is a design effect in the sense of survey
sampling, and the proposition says that $m$ is the level of protection:
the interval is valid, at a level determined by $z$, whenever the design
effect is at most a fixed multiple of $N/m$. Results can thus be
reported as a function of the assumed design effect, as in a
sensitivity analysis. In a linear model with peer-effect coefficient
$\gamma$ on a graph that is not too sparse the design effect is
approximately $(1-\gamma)^{-2}$, the square of the social multiplier,
which gives the scale a concrete meaning. As $m/N\to0$ the interval is
valid for every bounded design effect. Where the population mean is
asymptotically normal, as for the spatial autoregression of
\citet{li2026central}, the Chebyshev bound can be replaced by the normal
one, and the interval with the usual quantile $z_{\alpha/2}$ is valid
whenever the design effect is at most $N/m$.

The same idea gives inference for the distribution function, and
through it for quantiles and other functionals. Recall that $\bar F$ is
the distribution function of one outcome in the population at hand; it
depends on $N$ through the graph, and nothing is assumed about its
behavior as $N$ grows. Let $F_m^*$ be the empirical distribution
function of $m$ draws with replacement from the $N$ observed outcomes,
and for $\alpha\in(0,1)$ let $q^*_{1-\alpha}$ be the $(1-\alpha)$-quantile,
given the data, of $\sqrt m\,\sup_y|F_m^*(y)-F_N(y)|$.

\begin{proposition}[Band with resample size $m$]\label{prop:boot}
Suppose that the conditions of Theorem~\ref{thm:band} hold, and let
$\alpha\in(0,1)$ and $m\to\infty$ with $m=o(N/(\log N)^3)$. Then
\[
\liminf_{N\to\infty}\Pb\Big(\sup_y\big|F_N(y)-\bar F(y)\big|\le
\frac{q^*_{1-\alpha}}{\sqrt m}\Big)\ge1-\alpha .
\]
Moreover, for each $N$, $q^*_{1-\alpha}$ equals almost surely a
nonrandom constant $q_{m,N,1-\alpha}$ not depending on the data, and
$q_{m,N,1-\alpha}$ converges as $N\to\infty$ to the $(1-\alpha)$-quantile
of $\sup_{0\le u\le1}|B^\circ(u)|$, where $B^\circ$ is a Brownian bridge.
\end{proposition}

On the event of the proposition, with $\eta:=q^*_{1-\alpha}/\sqrt m$,
every functional of $\bar F$ is located by the band: $\phi(\bar F)$
lies in the set of values $\phi(G)$ over distribution functions $G$
with $\sup_y|G(y)-F_N(y)|\le\eta$. For the quantile
$F^{-1}(u):=\inf\{y:F(y)\ge u\}$ and $\eta<u<1-\eta$ this is the
interval
\[
F_N^{-1}(u-\eta)\ \le\ \bar F^{-1}(u)\ \le\ F_N^{-1}(u+\eta),
\]
which requires no condition on the density of the outcomes. Likewise,
for functionals that are monotone in the quantile function and depend
only on quantiles in $(\eta,1-\eta)$, the endpoints are finite and are obtained by
substituting $F_N^{-1}(u\mp\eta)$ for $\bar F^{-1}(u)$.

A sharper interval for a given functional $\phi$ would use the
bootstrap law of $\sqrt m\,(\phi(F_m^*)-\phi(F_N))$, and there are two
ways to justify it, neither of which is satisfactory here. If $\phi$ is
differentiable at a fixed limit of $\bar F$, the argument requires
$\bar F$ to approach that limit faster than $m^{-1/2}$, whereas the law
of an outcome changes with $N$ through the average degree, at a rate
that is not available in general. If the target is $\phi(\bar F)$ for
the population at hand, then even when $\bar F$ has a limit the delta
method must hold uniformly in the base point
\citep[Theorem~3.9.5]{vandervaart1996weak}, a stronger form of
differentiability that has to be verified functional by functional.
The band requires neither, at the price of intervals that are wider by
a constant factor.

\subsection{Sample splitting}
Inference after model selection is commonly made valid by splitting the
sample: a model is selected on one part and inference is carried out on
the other, which is legitimate when the two parts are independent. For
units linked by a network they are not, and there is no evident way to
divide one interconnected population into independent pieces.
Theorem~\ref{thm:tv} shows that for a sample from a large population no
such division is needed.

\begin{corollary}[Sample splitting]\label{cor:split}
Suppose that the conditions of Theorem~\ref{thm:tv} hold, and let $S_1$
and $S_2$ be disjoint sets of units of sizes $n_1$ and $n_2$ with
$n_1+n_2=n$, chosen independently of the outcomes and the graph. Then
\[
\mathrm{TV}\Big(\mathrm{law}\big(Y_{S_1},Y_{S_2}\big),\,
\mu^{\otimes n_1}\otimes\mu^{\otimes n_2}\Big)\le C\,\frac nN .
\]
Consequently, if a procedure that selects a model or target functional
from the first part and forms a confidence set from the second covers
its target with probability at least $1-\alpha$ when the $n$
observations are independent draws from $\mu$, then it does so with
probability at least $1-\alpha-Cn/N$ for the outcomes $Y_{S_1\cup S_2}$
(and the same holds when the split sizes are random with
$|S_1|+|S_2|=n$).
\end{corollary}

The selection rule is unrestricted: it may be any function of the first
part, including one that the analyst could not specify in advance. The
guarantee does not depend on the rate at which any estimator converges,
or on its having a limit law, since it is a statement about the joint
law of the sample. This is the sense in which the total variation bound
delivers more than the results for particular statistics.

\section{Simulation Study}\label{sec:simulations}

We examine the quantitative predictions of Section~\ref{sec:results} in
finite populations.  Our simulation study will aim to answer the following questions. First, does the coverage of the usual
$t$-interval from a subsample follow the normal law with variance
$1+\tau\kappa/\sigma^2$ of Theorem~\ref{thm:be}; in particular, do simulations agree with the
first-order formula of Corollary~\ref{cor:first-order}? Second, does the
network enter through $\tau\kappa/\sigma^2$ alone, whatever the average
degree? Finally, how does the empirical distribution function of a subsample
behave as the sampling fraction grows? We use nonlinear outcome models; for such models there are no closed-form expressions for the outcomes or their
covariances, so that the conclusions rest entirely on the stability
theory developed in this paper.

\paragraph{Graphs.} The population has $N=4000$ nodes. We consider a graphon of rank one, with probabilities
$\min\{1,\lambda\,g(\xi_i)g(\xi_j)/N\}$, where the degree function $g(\xi_i)$ follows a Pareto distribution with index $5$,
normalized to have mean one. This law has a finite fourth moment and no finite fifth moment, so the
degrees are heavy-tailed. We consider three average degrees: $\lambda=3$,
for which the graph is sparse in the strongest sense and a positive
fraction of the units is isolated, $\lambda=2N^{1/4}\approx16$, and
$\lambda=N^{1/2}\approx63$.

\paragraph{Outcome models.} The first model is an equilibrium with a
saturating response,
\[
Y_i=X_i+0.9\,\tanh\big((PY)_i\big)+\varepsilon_i,\qquad
X_i\sim N(0.3,1),\quad\varepsilon_i\sim N(0,1),
\]
which is of the form \eqref{eq:model} with one round, $\bar\gamma=0.9$
and multiplier $\mult=10$. The mean of the covariate is chosen so that
the neighborhood averages lie where the hyperbolic tangent is curved;
with centered covariates and large degrees they would concentrate near
zero, where the model is nearly linear. The second model has no
simultaneity and is not smooth. Starting from $Y^{[0]}_i=X_i\sim
N(0.5,1)$, three rounds of updates
\[
Y^{[r]}_i=\max\big\{0,\;0.8\,(PY^{[r-1]})_i+0.5\,Y^{[r-1]}_i\big\},
\qquad r=1,2,3,
\]
are followed by additive noise, $Y_i=Y^{[3]}_i+\varepsilon_i$ with
$\varepsilon_i\sim N(0,1)$. Here, $\bar\gamma=0$ and
$\bar L=\bar L_1+\bar L_2=1.3$, so the total gain exceeds one, and
$\mult_3\approx6.2$. In both models, the covariates and the noise are
independent of the types.
\paragraph{Design.} For each of the three average degrees we simulate
$5000$ independent populations. Within a population, the two models share
the graph, the covariates and the noise. From each population, we draw
subsamples without replacement at twelve sampling fractions between
$\tau=N^{-1/2}$ ($n=63$) and $\tau=1/2$ ($n=2000$). Twenty subsamples of each size are drawn for the mean
and for the distribution function. For the mean we record whether
the interval $\bar Y_n\pm t_{n-1,0.975}\,\hat s_n/\sqrt n$ covers
$\mu=\E Y_1$. For the distribution function, we determine whether
$\sqrt n\,\sup_t|F_n(t)-\bar F(t)|$ exceeds $1.358$, the $95\%$ point of
the Kolmogorov distribution.

The mean $\mu$, the variance
$\sigma^2$ and the distribution function $\bar F$ are not available in
closed form, and we estimate them from the $2\times10^7$ outcomes of all
populations of a realization of the process. The ratio $\kappa/\sigma^2$, which
governs the predictions, is estimated from the variance of the $5000$
population means through $\kappa=N\Var(\bar Y_N)-\sigma^2$; its relative
standard error is about $2.5\%$. Across the six configurations it
ranges from $1.9$ to $4.1$. For the Kolmogorov band, we also compute the
rejection rate for $n$ independent observations, which at these sample
sizes is slightly below $0.05$.

\paragraph{Results.} 
\begin{figure}[ht]
\centering
\includegraphics[width=\textwidth]{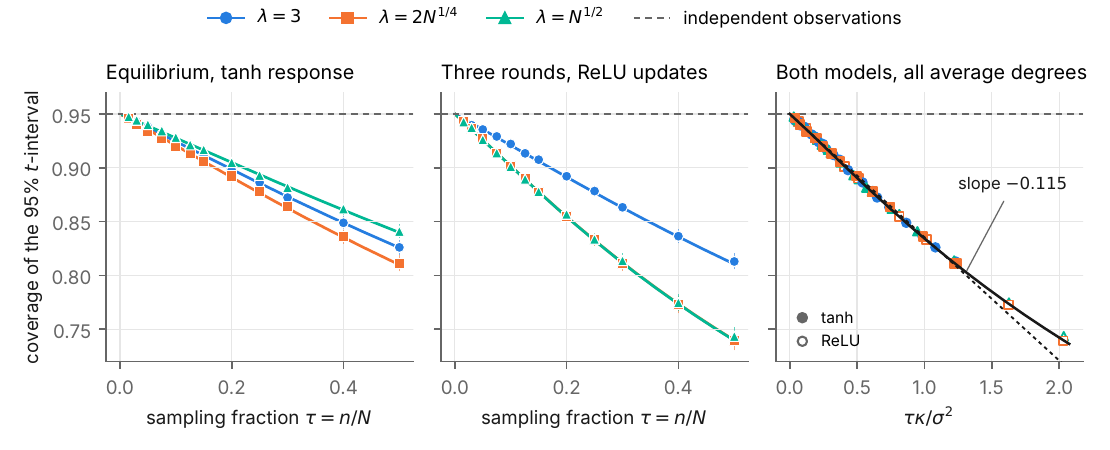}
\caption{Coverage of the nominal $95\%$ $t$-interval for $\E Y_1$ for a range of subsample sizes. Left and center: the two
models, for three choices of $\lambda$; curves are the coverage under a
normal law with variance $1+\tau\kappa/\sigma^2$. Right: all configurations against
$\tau\kappa/\sigma^2$; the solid curve is the same prediction and the
dashed line is its tangent at the origin, of slope $-0.115$.}
\label{fig:sim-mean}
\end{figure}
By Theorem~\ref{thm:be} the $t$-statistic is approximately normal with
variance $1+\tau\kappa/\sigma^2$, so the coverage of the interval should
be close to $2\Phi\big(1.96/\sqrt{1+\tau\kappa/\sigma^2}\big)-1$, which
decreases from the nominal level with slope $0.115\,\kappa/\sigma^2$ in
$\tau$. Figure~\ref{fig:sim-mean} compares this with the simulated
coverage. In the first two panels the curves differ across average
degrees. The reason is that the ratio $\kappa/\sigma^2$ depends on
$\lambda$: one expects it to approach a common limit whenever
$\lambda\to\infty$, and
a limit that depends on $c$ when $\lambda=c$ is fixed. For the ReLU
updates, this is what the second panel shows: $\kappa/\sigma^2$ is $2.5$
for $\lambda=3$ and $4.1$ for both larger degrees, whose curves
coincide. For the tanh equilibrium the three curves remain separate,
with $\kappa/\sigma^2$ equal to $2.2$, $2.5$ and $1.9$; the nonlinearity
combined with a strong peer effect makes the ratio sensitive to the
remaining variability of the neighborhood averages, so that the degrees
considered are not yet large enough for the separation between bounded
and growing degree to be visible.   

Once the value of $\kappa/\sigma^2$ is taken into account, the results
for the mean are as the theory predicts. Within each configuration, the
simulated coverage follows its curve over the whole range of sampling
fractions. The third panel removes the dependence on
$\kappa/\sigma^2$ by multiplying the sampling fraction by it. All
configurations then fall on a single curve, the coverage under a normal
law with variance $1+\tau\kappa/\sigma^2$, whose slope at the origin is
$-0.115$. So the average degree, from bounded to of order $N^{1/2}$, and
the form of the model affect the coverage only through this ratio, as
Theorem~\ref{thm:be} asserts.

\begin{figure}[ht]
\centering
\includegraphics[width=\textwidth]{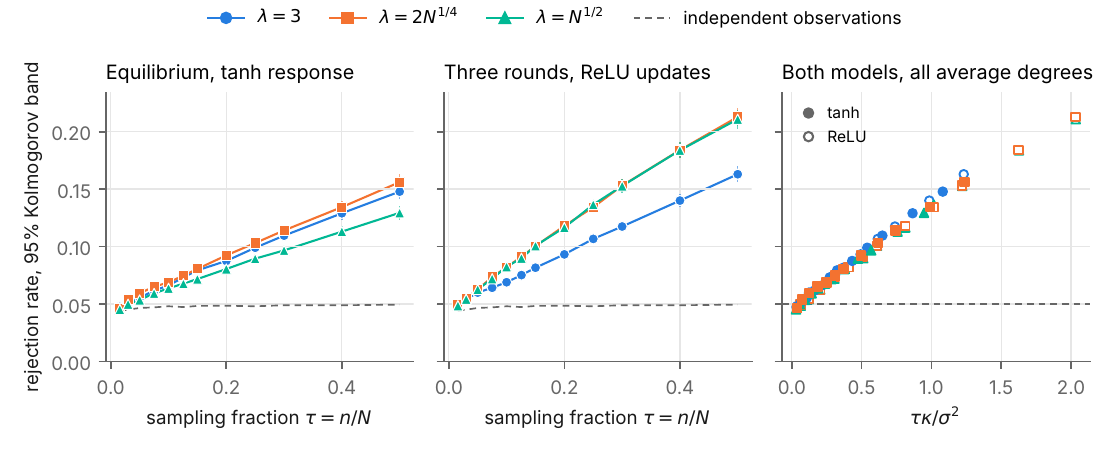}
\caption{Frequency with which the $95\%$ Kolmogorov band from a
subsample fails to contain $\bar F$, in the setting of
Figure~\ref{fig:sim-mean}. Left and center: the two models, against the
sampling fraction; the dashed line is the frequency for independent
observations. Right: all configurations against $\tau\kappa/\sigma^2$.}
\label{fig:sim-df}
\end{figure}

For the distribution function, Theorem~\ref{thm:band} bounds the effect
of the dependence on the Kolmogorov statistic uniformly over the class,
by a term of order $\sqrt\tau$ up to logarithmic factors. The bound is
attained within the class (Proposition~\ref{prop:dkw-sharp}), but a
particular model may be more favorable. Figure~\ref{fig:sim-df} shows
how often the $95\%$ band fails to contain $\bar F$. The band is
reliable for small sampling fractions and deteriorates gradually as the
fraction grows. For these two models, whose noise is smooth, the effect
is also more regular than the general bound suggests: plotted against
$\tau\kappa/\sigma^2$ in the third panel, the rejection rates of all
configurations lie close to one line. In summary, for both the mean and
the distribution function, standard procedures are accurate when the
sampling fraction is small and fail at a rate that grows with it.

\section{Discussion}\label{sec:discussion}
We have shown that, for a broad class of outcomes generated on sparse
random graphs, a subsample behaves like an independent sample, at rates
that we have determined at three levels: the mean, the distribution
function and the joint law. The common mechanism is stability under the
replacement of a single node, of the outcomes at the first two levels
and of their conditional densities at the third. The results also delimit what can be learned without the network. For a
sample that is a small fraction of the population, standard procedures
are valid with explicit error. For the full population, the dependence
acts at first order as a design effect that cannot be estimated from the
outcomes alone, but conservative inference is possible based on a sensitivity analysis.

Several interesting questions remain open. For instance, the present work does not address limit theory for
the full population at this level of generality. A central limit
theorem for the full-sample mean is available for the heterogeneous
spatial autoregression \citep{li2026central}; it would be interesting
to know what conditions are needed beyond that model, and in particular
which of the regularity conditions that a subsample makes unnecessary
must then be restored. While the model class of the present work is broad,
 it requires the response of a unit to its neighbors to be Lipschitz. Models with discontinuous
responses are not included: in threshold models of adoption and
contagion \citep{granovetter1978threshold,watts2002simple} a unit
changes its outcome abruptly when the share of its neighbors that have
done so crosses a threshold, and a change at a single unit can then
spread to a positive fraction of the population, so that the stability
on which our results rest can fail. While we expect some of our stability arguments to generalize to these settings, when subsamples of such
systems are asymptotically independent is likely to depend on the
particular process, and we expect that these models must be analyzed on a
case-by-case basis.

\subsection*{Funding}
Robert Lunde acknowledges support from NSF grant DMS-2515923.

\subsection*{AI disclosure}
The author used Claude Opus 5.5 and Claude Fable 5.2 (Anthropic) to assist with research throughout this project. The author formulated the
research questions and the main results, chose the models and
assumptions, and directed the work. The AI systems were used to conduct
additional literature review, to develop and draft proofs, to draft and
edit portions of the text, and to write and run the simulation code.
All output of the systems was reviewed, edited, and revised by the
author. Gemini Carbon and Neon (Google) were used to check
arguments and notation independently; the issues raised were
resolved by the author. The author takes full responsibility for the
content of the paper.

\bibliographystyle{plainnat}
\bibliography{references_draft}

\appendix

\numberwithin{equation}{section}
\section*{Appendix}
\section{Proofs for Section~\ref{sec:be-abstract}}\label{app:be}
For the reader's convenience, we collect some results from the literature that will be used in proofs of this section. 
\subsection{Preliminaries}\label{app:be-quoted}
\begin{lemma}[\citealp{hoglund1978sampling}]\label{lem:hog}
Let $x_1,\dots,x_N$ be real with $\sum_ix_i=0$, $s_x^2:=\frac1N\sum_{i=1}^Nx_i^2>0$, and let $\bar x$ be the mean of a simple random sample of size $n$ without replacement, $0<n<N$, $\tau:=n/N$. For an absolute constant $C > 0$,
\[
\sup_t\Big|\Pb\big(\sqrt n\,\bar x\le t\big)-\Phi\Big(\frac t{\bt\,s_x}\Big)\Big|\le\frac{C}{\sqrt{n(1-\tau)}}\cdot\frac{\frac1N\sum_{i=1}^N|x_i|^3}{s_x^3}.
\]
\end{lemma}

The normalizing variance $(1-\tau)s_x^2$ is the one in H\"oglund's statement; the exact variance of $\sqrt n\,\bar x$ is larger by the factor $N/(N-1)$, which is immaterial here.
\begin{lemma}[\citealp{hoeffding1963probability}, Theorem~4]\label{lem:hoef}
For a finite population and a convex continuous $\Psi$, the expectation of $\Psi$ of the sum of a sample drawn without replacement is at most that for a sample of the same size drawn with replacement.
\end{lemma}

\begin{lemma}[Efron--Stein inequality; \citealp{efron1981jackknife,steele1986efron}]\label{lem:ES}
Let $\mathcal B_1,\dots,\mathcal B_N$ be independent random elements,
not necessarily identically distributed, and let
$H=H(\mathcal B_1,\dots,\mathcal B_N)$ be a square-integrable random
variable; $H$ need not be symmetric in its arguments. For each $k$ let
$H^{(k)}$ be $H$ with $\mathcal B_k$ replaced by a copy $\mathcal B_k'$
that is independent of $(\mathcal B_1,\dots,\mathcal B_N)$. Then
\[
\Var(H)\le\frac12\sum_{k=1}^N\E\big(H-H^{(k)}\big)^2 .
\]
The same holds if $H$ takes values in a separable Hilbert space with
norm $\|\cdot\|$ and $\E\|H\|^2<\infty$:
$\E\|H-\E H\|^2\le\frac12\sum_k\E\|H-H^{(k)}\|^2$.
\end{lemma}
The resampling form is equivalent to the form with conditional
variances: if $\Var_k$ denotes the variance in $\mathcal B_k$ with the
other blocks fixed, then $\frac12\E(H-H^{(k)})^2=\E\Var_k(H)$. The
Hilbert-space statement follows from the real one applied to the
coordinates of $H$ in an orthonormal basis. 

\begin{lemma}[Burkholder's inequality \citep{burkholder1966martingale}]\label{lem:burk}
Let $1<p<\infty$, let $\mathcal F_0\subset\mathcal F_1\subset\dots\subset
\mathcal F_N$ be $\sigma$-fields, and let $\mathsf D_1,\dots,\mathsf D_N$
be martingale differences: $\mathsf D_k$ is $\mathcal F_k$-measurable,
$\E|\mathsf D_k|^p<\infty$ and $\E[\mathsf D_k\mid\mathcal F_{k-1}]=0$.
Then
\[
\Big\|\sum_{k=1}^N\mathsf D_k\Big\|_p\le C_p\,
\Big\|\Big(\sum_{k=1}^N\mathsf D_k^2\Big)^{1/2}\Big\|_p ,
\]
where $C_p$ depends only on $p$.
\end{lemma}

\begin{lemma}[Rosenthal's inequality; \citealp{rosenthal1970subspaces}]\label{lem:ros}
Let $r\ge2$ and let $\zeta_1,\dots,\zeta_n$ be independent with
$\E\zeta_j=0$ and $\E|\zeta_j|^r<\infty$. Then
\[
\E\Big|\sum_{j=1}^n\zeta_j\Big|^r\le C_r\bigg[\Big(\sum_{j=1}^n
\E\zeta_j^2\Big)^{r/2}+\sum_{j=1}^n\E|\zeta_j|^r\bigg],
\]
where $C_r$ depends only on $r$.
\end{lemma}

\subsection{Population inputs}\label{app:be-P}
We begin by introducing notation that will be used in the rest of the appendix.  Let:
\[
\Yr_i:=Y_i-\bar Y_N,\qquad\sh_N^2:=\frac1N\sum_{i=1}^N\Yr_i^2,\qquad \mathring{m}_r:=\frac1N\sum_{i=1}^N|\Yr_i|^r,\qquad\st_N^2:=\frac1N\sum_{i=1}^N\tilde Y_i^2 .
\]
The ring marks centering at the population mean $\bar Y_N$ and the tilde centering at the true mean $\mu$; the two differ by the random shift $\bar Y_N-\mu$. 

The five lemmas below are all that the proofs use about the dependence structure. Throughout, $Y=F(\mathcal B_1,\dots,\mathcal B_N)$ and $Y^{(k)}=F(\mathcal B_1,\dots,\mathcal B_k',\dots,\mathcal B_N)$ with $\mathcal B_k'$ an independent copy of $\mathcal B_k$; $Y^{(k)}$ has the same law as $Y$.

\begin{lemma}[The variance of the population mean]\label{lem:P1}
Under (I2), $v\le K/2$; hence $\E(\bar Y_N-\mu)^2=v/N\le K/(2N)$, $\E\ZN^2=v/\sigma^2\le K/(2\sigma^2)$, and $\varsigma^2\le1+K/(2\sigma_0^2)$.
\end{lemma}
\begin{proof}
$\bar Y_N-\bar Y_N^{(k)}=\frac1N\sum_i(Y_i-Y_i^{(k)})$, so $|\bar Y_N-\bar Y_N^{(k)}|\le I_k/N$. By Lemma~\ref{lem:ES} and (I2),
\[
\Var(\bar Y_N)\le\frac12\sum_{k=1}^N\frac{\E I_k^2}{N^2}\le\frac K{2N}.
\]
The rest follows from the definitions of $v$, $\ZN$ and $\varsigma$.
\end{proof}

\begin{lemma}[The second-moment average]\label{lem:P2}
Under (J2) and $\sigma^2<\infty$, $\E\st_N^2=\sigma^2$ and $\E(\st_N^2-\sigma^2)^2\le K/(2N)$.
\end{lemma}
\begin{proof}
$\E\st_N^2=\sigma^2$ by exchangeability. Since $\tilde Y_i-\tilde Y_i^{(k)}=Y_i-Y_i^{(k)}$,
\[
\big|\tilde Y_i^2-(\tilde Y_i^{(k)})^2\big|=|Y_i-Y_i^{(k)}|\,|\tilde Y_i+\tilde Y_i^{(k)}|\le|Y_i-Y_i^{(k)}|\big(|\tilde Y_i|+|\tilde Y_i^{(k)}|\big),
\]
so $|\st_N^2-(\st_N^2)^{(k)}|\le J_k/N$. If $\st_N^2$ is square integrable (it is under (M)), Lemma~\ref{lem:ES} and (J2) give $\Var(\st_N^2)\le K/(2N)$. In general, for $M>0$ let $a_M:=\min(\st_N^2,M)$; then $|a_M-a_M^{(k)}|\le J_k/N$, so $\Var(a_M)\le K/(2N)$ for every $M$. As $M\to\infty$, $a_M\uparrow\st_N^2$ and $\E a_M\to\sigma^2$, and by Fatou's lemma $\E(\st_N^2-\sigma^2)^2\le\liminf_M\Var(a_M)\le K/(2N)$.
\end{proof}

\begin{lemma}[The population variance]\label{lem:P3}
Under (I2) and (J2):
\begin{enumerate}\itemsep1pt
\item[(i)] $\sh_N^2=\st_N^2-(\bar Y_N-\mu)^2$;
\item[(ii)] $\E|\sh_N^2-\sigma^2|\le\sqrt{K/(2N)}+K/(2N)$;
\item[(iii)] with $\Ev:=\{\sh_N^2\ge\sigma^2/2\}$, $\ \Pb(\Ev^c)\le\dfrac{8K}{N\sigma^4}+\dfrac{2K}{N\sigma^2}$;
\item[(iv)] on $\Ev$, $\ |1/\sh_N-1/\sigma|\le|\sh_N^2-\sigma^2|/\sigma^3\le\big(|\st_N^2-\sigma^2|+(\bar Y_N-\mu)^2\big)/\sigma^3$.
\end{enumerate}
\end{lemma}
\begin{proof}
(i) $\Yr_i=\tilde Y_i-(\bar Y_N-\mu)$ and $\frac1N\sum_i\tilde Y_i=\bar Y_N-\mu$, so $\frac1N\sum_i\Yr_i^2=\st_N^2-2(\bar Y_N-\mu)^2+(\bar Y_N-\mu)^2$. (ii) By (i), $|\sh_N^2-\sigma^2|\le|\st_N^2-\sigma^2|+(\bar Y_N-\mu)^2$; take expectations and use Lemma~\ref{lem:P1}, Lemma~\ref{lem:P2}. (iii) If $\st_N^2\ge\frac34\sigma^2$ and $(\bar Y_N-\mu)^2\le\frac14\sigma^2$ then $\sh_N^2\ge\frac12\sigma^2$ by (i). So by Chebyshev and Markov,
\[
\Pb(\Ev^c)\le\Pb\big(|\st_N^2-\sigma^2|>\tfrac14\sigma^2\big)+\Pb\big((\bar Y_N-\mu)^2>\tfrac14\sigma^2\big)\le\frac{16}{\sigma^4}\cdot\frac K{2N}+\frac4{\sigma^2}\cdot\frac K{2N}.
\]
(iv) $|1/\sh_N-1/\sigma|=|\sigma^2-\sh_N^2|/(\sh_N\sigma(\sigma+\sh_N))$, and on $\Ev$, $\sh_N\ge\sigma/\sqrt2$ gives $\sh_N(\sigma+\sh_N)\ge\sigma^2(\frac1{\sqrt2}+\frac12)\ge\sigma^2$.
\end{proof}

\begin{lemma}[The third moment of the population mean]\label{lem:P4}
Under (I3) and $\E|Y_1|^3<\infty$, $\|\bar Y_N-\mu\|_3\le C_3K^{1/3}N^{-1/2}$; hence $\|\ZN\|_3\le C_3K^{1/3}/\sigma$ and $\E|\ZN|^3\le C_3^3K/\sigma^3$.
\end{lemma}
\begin{proof}
Let $\mathcal F_k:=\sigma(\mathcal B_1,\dots,\mathcal B_k)$ and $\mathsf D_k:=\E[\bar Y_N\mid\mathcal F_k]-\E[\bar Y_N\mid\mathcal F_{k-1}]$, so that $\bar Y_N-\mu=\sum_{k=1}^N\mathsf D_k$ is a sum of martingale differences. \emph{Identification:} $\bar Y_N^{(k)}$ is a function of $(\mathcal B_1,\dots,\mathcal B_{k-1})$ and of $(\mathcal B_k',\mathcal B_{k+1},\dots,\mathcal B_N)$, and the latter are independent of $\mathcal F_k$ with the same joint law as $(\mathcal B_k,\dots,\mathcal B_N)$. Hence $\E[\bar Y_N^{(k)}\mid\mathcal F_k]=\E[\bar Y_N\mid\mathcal F_{k-1}]$, and
\[
\mathsf D_k=\E\big[\bar Y_N-\bar Y_N^{(k)}\bigm|\mathcal F_k\big],\qquad|\mathsf D_k|\le\frac1N\E[I_k\mid\mathcal F_k],\qquad\|\mathsf D_k\|_3\le\frac{\|I_k\|_3}N\le\frac{K^{1/3}}N,
\]
by the conditional Jensen inequality and (I3). By Lemma~\ref{lem:burk},
\[
\Big\|\sum_k\mathsf D_k\Big\|_3\le C_3\Big(\sum_k\|\mathsf D_k\|_3^2\Big)^{1/2}\le C_3\Big(N\cdot\frac{K^{2/3}}{N^2}\Big)^{1/2}.
\]
So $\|\bar Y_N-\mu\|_3\le C_3K^{1/3}N^{-1/2}$. This step uses that $Y$ is a function of the $N$ blocks only.
\end{proof}

\begin{lemma}[Population moments]\label{lem:P5}
For $r\ge1$ with $\E|\tilde Y_1|^r<\infty$, $\E \mathring{m}_r\le2^r\E|\tilde Y_1|^r$; for $1\le r\le r'$, $\mathring{m}_r\le \mathring{m}_{r'}^{r/r'}\le1+\mathring{m}_{r'}$; and $\|\mathring{m}_3\|_{3/2}\le(\E \mathring{m}_{9/2})^{2/3}$.
\end{lemma}
\begin{proof}
By convexity $|\Yr_i|^r\le2^{r-1}(|\tilde Y_i|^r+|\bar Y_N-\mu|^r)$, and $|\bar Y_N-\mu|^r=|\frac1N\sum_j\tilde Y_j|^r\le\frac1N\sum_j|\tilde Y_j|^r$ by Jensen. Averaging over $i$, $\mathring{m}_r\le\frac{2^r}N\sum_i|\tilde Y_i|^r$; take expectations. The second claim is the power-mean inequality for the empirical measure, and $t^{r/r'}\le1+t$. For the third, $\mathring{m}_3^{3/2}\le \mathring{m}_{9/2}$ by the second claim.
\end{proof}

\subsection{The Gaussian comparison}\label{app:be-gauss}
One crucial observation in our proofs is that the subsample mean centered at the population may be viewed as a sample from a finite population plus a shift term.  In our proof, we use the following Gaussian comparison inequality to deal with the shift term. Let:

\[
\psi_x(u):=\Phi\Big(\frac{x-u}{\bt}\Big),\qquad\Gamma\sim N(0,v/\sigma^2).
\]
If $G\sim N(0,1)$ is independent of $\ZN$, then $\E\,\psi_x(\sqrt\tau\,\ZN)=\Pb(\bt\,G+\sqrt\tau\,\ZN\le x)$.
\begin{lemma}\label{lem:gauss}
Assume $0<\sigma^2<\infty$. For every $x$ and $0<\tau<1$,
\[
\big|\E\,\psi_x(\sqrt\tau\,\ZN)-\Phi(x/\varsigma)\big|\le\min\Big\{\frac12\Big(\frac\tau{1-\tau}\Big)^{3/2}\E|\ZN|^3,\ \dK(\ZN,\Gamma)\Big\}.
\]
\end{lemma}
\begin{proof}
$\E\,\psi_x(\sqrt\tau\,\Gamma)=\Pb(\bt\,G+\sqrt\tau\,\Gamma\le x)=\Phi(x/\varsigma)$, because the variance is $(1-\tau)+\tau v/\sigma^2=\varsigma^2$.

\emph{First branch.} $\psi_x'''(u)=-\phi''((x-u)/\bt)/(1-\tau)^{3/2}$ and $\|\phi''\|_\infty=\phi(0)<0.4$. Since $\E\ZN=\E\Gamma=0$ and $\E\ZN^2=\E\Gamma^2$, a second-order Taylor expansion of $u\mapsto\psi_x(\sqrt\tau u)$ at $0$ gives
\[
\big|\E\psi_x(\sqrt\tau\ZN)-\E\psi_x(\sqrt\tau\Gamma)\big|\le\frac{0.4\,\tau^{3/2}}{6(1-\tau)^{3/2}}\big(\E|\ZN|^3+\E|\Gamma|^3\big),
\]
and $\E|\Gamma|^3=2\sqrt{2/\pi}\,(\E\ZN^2)^{3/2}\le1.6\,\E|\ZN|^3$.

\emph{Second branch.} The function $f(u):=\psi_x(\sqrt\tau\,u)$ is
nonincreasing with values in $[0,1]$, so
$f(u)=\int_0^1\one\{f(u)>s\}\,ds$, and each set $\{u:f(u)>s\}$ is a
half-line $(-\infty,c_s)$ or $(-\infty,c_s]$. Hence
$\E f(U)=\int_0^1\Pb(f(U)>s)\,ds$ for any random variable $U$, and for
two random variables the difference of these expectations is at most
the supremum over half-lines of the difference of their probabilities,
which is the Kolmogorov distance. Note that open half-lines are increasing limits
of closed ones, so they do not enlarge the supremum.
\end{proof}

\subsection{Proof of Theorem~\ref{thm:be}: the standardized statistic}\label{app:be-Z}

\emph{Given the population.} Since $\sqrt n(\bar Y_n-\mu)=\sqrt n(\bar Y_n-\bar Y_N)+\sigma\sqrt\tau\,\ZN$, the event $\{Z_n\le x\}$ is $\{\sqrt n(\bar Y_n-\bar Y_N)\le\sigma(x-\sqrt\tau\,\ZN)\}$. The population $\Yr_1,\dots,\Yr_N$ has mean zero, variance $\sh_N^2$ and third absolute moment $\mathring{m}_3$, so by Lemma~\ref{lem:hog}, whenever $\sh_N>0$,
\[
\Big|\Pb(Z_n\le x\mid \Yr_1,\dots,\Yr_N)-\Phi\Big(\frac{\sigma(x-\sqrt\tau\,\ZN)}{\bt\,\sh_N}\Big)\Big|\le\frac{C\,\mathring{m}_3}{\sh_N^3\sqrt{n(1-\tau)}}.
\]
On $\Ev$, $\sh_N^{-3}\le2^{3/2}\sigma^{-3}$, and $\E \mathring{m}_3\le8\beta_3$ by Lemma~\ref{lem:P5}. So the expectation of the right side over $\Ev$ is at most $C\beta_3/(\sigma^3\sqrt{n(1-\tau)})$ for some universal $C>0$.

\emph{The scale.} The argument of $\Phi$ is $c\,t$ with $c:=\sigma/\sh_N$ and $t:=(x-\sqrt\tau\ZN)/\bt$. For all $c>0$ and real $t$, $|\Phi(ct)-\Phi(t)|\le2|c-1|$: if $c\ge\frac12$ the derivative in $c$ is $t\phi(c't)$ with $c'\ge\frac12$, at most $2\sup_u|u|\phi(u)<1$ in absolute value; if $c<\frac12$ then $2|c-1|>1$. On $\Ev$, $|c-1|=|\sigma^2-\sh_N^2|/(\sh_N(\sigma+\sh_N))\le|\sigma^2-\sh_N^2|/\sigma^2$, and by Lemma~\ref{lem:P3}(ii), $\E|\sh_N^2-\sigma^2|\le\sqrt{K/(2N)}+K/(2N)$.

\emph{Averaging.} Since $\Phi(t)=\psi_x(\sqrt\tau\ZN)$, and bounding the difference by one on $\Ev^c$,
\[
\sup_x\big|\Pb(Z_n\le x)-\E\,\psi_x(\sqrt\tau\ZN)\big|\le\frac{23\,C\,\beta_3}{\sigma^3\sqrt{n(1-\tau)}}+\frac2{\sigma^2}\Big(\sqrt{\frac K{2N}}+\frac K{2N}\Big)+\Pb(\Ev^c),
\]
and $\Pb(\Ev^c)\le(8K/\sigma^4+2K/\sigma^2)/N$ by Lemma~\ref{lem:P3}(iii). By Lemma~\ref{lem:gauss},
\[
\sup_x\big|\Pb(Z_n\le x)-\Phi(x/\varsigma)\big|\le
\frac{23\,C\,\beta_3}{\sigma^3\sqrt{n(1-\tau)}}+\frac{C}{\sqrt N}
+\min\Big\{\frac12\Big(\frac\tau{1-\tau}\Big)^{3/2}\E|\ZN|^3,\
\dK(\ZN,\Gamma)\Big\}.
\]
Finally $\beta_3\le K$, $\sigma\ge\sigma_0$, $N^{-1/2}\le(n(1-\tau))^{-1/2}$,
and $\E|\ZN|^3\le C_3^3K/\sigma_0^3$ by Lemma~\ref{lem:P4}, which uses (I3); since
$\min\{ac,b\}\le\max(c,1)\min\{a,b\}$ for $a,b,c\ge0$, this is the bound
of Theorem~\ref{thm:be} for $Z_n$. \qed

\subsection{Proof of Theorem~\ref{thm:be}: the $t$-statistic}\label{app:be-T}
The overall strategy is the same as the one for the standardized mean, but the event $\{T_n\le x\}$ is not linear in the sample, and addressing this costs a restriction to moderate $x$ (Step~1), a truncation and a linearization (Step~2). In what follows,  $C$ denotes constants depending on $(K,\sigma_0)$.

\paragraph{Step 1: reduction to $|x|\le\ell_n$.}
Let $\ell_n:=C_\ell\sqrt{\log n}$ with $C_\ell^2:=1+K/(2\sigma_0^2)\ge\varsigma^2$ by Lemma~\ref{lem:P1}, so $\Phi(-\ell_n/\varsigma)\le n^{-1/2}$. If the bound of the theorem, say $\varepsilon$, holds for $|x|\le\ell_n$, then for $x<-\ell_n$ both $\Pb(T_n\le x)\le\Pb(T_n\le-\ell_n)\le n^{-1/2}+\varepsilon$ and $\Phi(x/\varsigma)\le n^{-1/2}$, and symmetrically for $x>\ell_n$.  Since we will incur an error at the Berry--Esseen rate $n^{-1/2}$ either way, this additional error will not affect constants in the result. Thus, it suffices to treat $|x|\le\ell_n$. We use freely that $\ell_n^c\le C_cn^{1/16}$ for each fixed power $c$.

\paragraph{Step 2: the finite-population step.}
\begin{proposition}\label{prop:cond}
On $\Ev$, for $|x|\le\ell_n$, with
\[
\tilde x:=\frac{x-\sqrt\tau\,\ZN\,\sigma/\sh_N}{\bt},
\]
\[
\Big|\Pb(T_n\le x\mid \Yr_1,\dots,\Yr_N)-\Phi(\tilde x)\Big|\le\frac C{\sqrt{n(1-\tau)}}\Big(1+\mathring{m}_{9/2}+\sqrt\tau\,|\ZN|\,\mathring{m}_3\Big).
\]
\end{proposition}
\begin{proof}
Fix the population in $\Ev$; probabilities are over the sample. Let $c_0>0$ be a small constant depending on $(K,\sigma_0)$. If $\mathring{m}_3>c_0\sqrt n/\ell_n$ or $\mathring{m}_4>c_0n/\ell_n^2$, then by Lemma~\ref{lem:P5} $\mathring{m}_{9/2}\ge\sqrt n$ for $n\ge n_0$, and the claim is trivial. So assume
\begin{equation}\label{eq:wlog}
\mathring{m}_3\le c_0\sqrt n/\ell_n,\qquad \mathring{m}_4\le c_0n/\ell_n^2 .
\end{equation}

\emph{(a) Truncation.} Let $M_n:=\sigma\sqrt n$. The sample contains a unit with $|\Yr_i|>M_n$ with probability at most $\frac nN\sum_i\one\{|\Yr_i|>M_n\}\le n\mathring{m}_3/M_n^3\le C\mathring{m}_3/\sqrt n$. On the complement, $T_n$ equals the statistic computed from the population $\Yr_i^{\tr}:=\Yr_i\one\{|\Yr_i|\le M_n\}$. Its population mean $\mathring\mu_\tr:=\frac1N\sum_i\Yr_i^{\tr}=-\frac1N\sum_i\Yr_i\one\{|\Yr_i|>M_n\}$ satisfies $|\mathring\mu_\tr|\le \mathring{m}_3/M_n^2\le C\mathring{m}_3/n$ and $(\mathring\mu_\tr)^2\le\frac1N\sum_i\Yr_i^2\one\{|\Yr_i|>M_n\}\le \mathring{m}_3/M_n$; its variance $\sh_\tr^2$ satisfies $\sh_\tr^2\le\sh_N^2$ and $|\sh_\tr^2-\sh_N^2|\le2\mathring{m}_3/M_n\le C\mathring{m}_3/\sqrt n$. By \eqref{eq:wlog}, for $c_0$ small, $\sh_\tr^2\ge\sigma^2/4$. Put
\[
e_i:=\Yr_i^{\tr}-\mathring\mu_\tr,\qquad a_i:=e_i^2-\sh_\tr^2 ;
\]
both have population mean zero, $|e_i|\le2M_n$, and $\frac1N\sum_i|e_i|^r\le C\mathring{m}_r$. With sample means $\bar e,\bar a$,
\[
\{T_n\le x\}=\big\{\sqrt n\,\bar e+\sigma\sqrt\tau\,\ZN+\sqrt n\,\mathring\mu_\tr\le x\,\hat s_n\big\},\qquad\hat s_n^2=\tfrac n{n-1}\big(\sh_\tr^2+\bar a-\bar e^2\big).
\]
\emph{(b) Linearization.} Write $\sqrt{n/(n-1)}=:1+\nu_n$, $0\le\nu_n\le1/n$, $u:=(\bar a-\bar e^2)/\sh_\tr^2$, and $\sqrt{1+u}=:1+u/2+r(u)$ with $|r(u)|\le u^2$ for $|u|\le\frac12$. Then on $\{|\bar a|+\bar e^2\le\sh_\tr^2/2\}$ (where $\hat s_n>0$),
\[
\{T_n\le x\}=\big\{\sqrt n\,\bar b\le x\sh_\tr-\sigma\sqrt\tau\,\ZN+R\big\},\qquad b_i:=e_i-\frac{x}{2\sh_\tr\sqrt n}\,a_i,
\]
\[
R:=-\sqrt n\,\mathring\mu_\tr-\frac{x\bar e^2}{2\sh_\tr}+x\sh_\tr\big[r(u)+\nu_n(1+u/2+r(u))\big],\qquad|R|\le C\Big(|x|\bar e^2+|x|\bar a^2+\frac{|x|\,\sh_\tr}n+\frac{\mathring{m}_3}{\sqrt n}\Big).
\]
For the bound on $R$: $x\sh_\tr|r(u)|\le2|x|(\bar a^2+\bar e^4)/\sh_\tr^3$ and $\bar e^4\le\sh_\tr^2\bar e^2/2$ on the event, and only negative powers of $\sh_\tr\ge\sigma/2$ remain; the bracket multiplying $\nu_n$ is at most $2$. The term $|x|\sh_\tr/n$ is at most $C(1+\mathring{m}_3)/\sqrt n$, because $\sh_\tr\le\sh_N\le \mathring{m}_3^{1/3}$ and $|x|\le\ell_n$.

\emph{(c) The remainder.} By Lemma~\ref{lem:hoef}, moments of $\bar e$ and $\bar a$ are at most those under i.i.d.\ sampling from the same population. So $\E\bar e^4\le3\sh_\tr^4/n^2+\frac1{n^3N}\sum_ie_i^4\le C\mathring{m}_4/n^2$. By Rosenthal's inequality, and $\frac1N\sum_i|a_i|^{9/4}\le\frac CN\sum_i|e_i|^{9/2}\le C\mathring{m}_{9/2}$, $(\frac1N\sum_ia_i^2)^{9/8}\le\frac1N\sum_i|a_i|^{9/4}$,
\[
\E|\bar a|^{9/4}\le C\bigg[n^{-9/8}\Big(\frac1N\sum_i a_i^2\Big)^{9/8}+n^{-5/4}\,\frac1N\sum_i|a_i|^{9/4}\bigg]\le C\mathring{m}_{9/2}\,n^{-9/8}.
\]
By Markov's inequality, for $|x|\le\ell_n$,
\[
\Pb\big(|x|\bar e^2>n^{-1/2}\big)\le\frac{C\ell_n^2\mathring{m}_4}n,\qquad\Pb\big(|x|\bar a^2>n^{-1/2}\big)\le(\ell_n\sqrt n)^{9/8}\,\E|\bar a|^{9/4}\le C\ell_n^{9/8}\mathring{m}_{9/2}\,n^{-9/16},
\]
and $\Pb(|\bar a|+\bar e^2>\sh_\tr^2/2)\le C(\mathring{m}_{9/2}n^{-9/8}+\mathring{m}_4n^{-2})$. All are at most $C(1+\mathring{m}_{9/2})/\sqrt n$. Outside these events $|R|\le r_n:=C(1+\mathring{m}_3)/\sqrt n$.

\emph{(d) H\"oglund.} The population $b$ has mean zero. Since $\frac1N\sum_i e_ia_i=\frac1N\sum_i e_i^3$ and $\frac1N\sum_i a_i^2\le\frac1N\sum_i e_i^4$, its variance is $s_b^2=:\sh_\tr^2(1+\theta)$ with $|\theta|\le C(|x|\mathring{m}_3/\sqrt n+x^2\mathring{m}_4/n)\le\frac12$ by \eqref{eq:wlog}. Its third absolute moment is at most $\frac4N\sum_i|e_i|^3+4(\ell_n/(2\sh_\tr\sqrt n))^3\frac1N\sum_i|a_i|^3$, and
\[
\frac1N\sum_i|a_i|^3\le\frac8N\sum_i e_i^6\le\frac{8(2M_n)^{3/2}}N\sum_i|e_i|^{9/2}\le Cn^{3/4}\mathring{m}_{9/2},
\]
so $\frac1N\sum_i|b_i|^3\le C(\mathring{m}_3+\ell_n^3n^{-3/4}\mathring{m}_{9/2})\le C(1+\mathring{m}_{9/2})$. By Lemma~\ref{lem:hog},
$\sup_t|\Pb(\sqrt n\,\bar b\le t)-\Phi(t/(\bt s_b))|\le C(1+\mathring{m}_{9/2})/\sqrt{n(1-\tau)}$. With (a)--(c), and since $\Phi(\cdot/(\bt s_b))$ is $C/\bt$-Lipschitz (as $s_b^2\ge\sigma^2/8$),
\[
\Pb(T_n\le x\mid \Yr_1, \ldots, \Yr_N)=\Phi(\tilde x')+O\Big(\frac{1+\mathring{m}_{9/2}}{\sqrt{n(1-\tau)}}\Big),\qquad\tilde x':=\frac{x\sh_\tr-\sigma\sqrt\tau\,\ZN}{\bt\,s_b}.
\]
\emph{(e) Cleaning the argument.} The argument $\tilde x'$ differs from $\tilde x$ in two scales: $\sh_\tr$ in place of $\sh_N$, and $s_b$ in place of $\sh_N$. Write
\[
\tilde x'=(1+\theta_1)(\tilde x+\delta_x),\qquad1+\theta_1:=\frac{\sh_N}{s_b},\qquad\delta_x:=\frac{x(\sh_\tr/\sh_N-1)}{\bt}
\]

From (a) and (d),
\[
|\theta_1|\le C\Big(\frac{(1+|x|)\mathring{m}_3}{\sqrt n}+\frac{x^2\mathring{m}_4}n\Big)\le\frac12,\qquad|\delta_x|\le\frac{C|x|\mathring{m}_3}{\sqrt{n(1-\tau)}}\le\frac C{\bt},
\]
by \eqref{eq:wlog}. Also $|x|\le\bt|\tilde x|+\sqrt\tau|\ZN|\sigma/\sh_N\le|\tilde x|+C\sqrt\tau|\ZN|$.

\emph{The shift.} If $|\delta_x|\le|\tilde x|/2$, then
\[
|\Phi(\tilde x+\delta_x)-\Phi(\tilde x)|\le|\delta_x|\,\phi(\tilde x/2)\le\frac{C(|\tilde x|+\sqrt\tau|\ZN|)\mathring{m}_3}{\sqrt{n(1-\tau)}}\,\phi(\tilde x/2)\le\frac{C(1+\sqrt\tau|\ZN|)\mathring{m}_3}{\sqrt{n(1-\tau)}}.
\]
If $|\delta_x|>|\tilde x|/2$, then $|\delta_x|\le\frac{C\mathring{m}_3}{\sqrt{n(1-\tau)}}(2|\delta_x|+C\sqrt\tau|\ZN|)$; either $\frac{C\mathring{m}_3}{\sqrt{n(1-\tau)}}>\frac14$ and the proposition is trivial, or $|\delta_x|\le\frac{C\sqrt\tau|\ZN|\mathring{m}_3}{\sqrt{n(1-\tau)}}$, and the change in $\Phi$ is at most $|\delta_x|$.

\emph{The scale.} With $t:=\tilde x+\delta_x$ and $|\theta_1|\le\frac12$, $|\Phi((1+\theta_1)t)-\Phi(t)|\le|\theta_1|\,|t|\,\phi(t/2)$. For the part of $\theta_1$ linear in $|x|$ use $|x|\le|t|+|\delta_x|+C\sqrt\tau|\ZN|$ and the boundedness of $t^2\phi(t/2)$, $|t|\phi(t/2)$: cost $C(1+|\delta_x|+\sqrt\tau|\ZN|)\mathring{m}_3/\sqrt n\le C(1/\bt+\sqrt\tau|\ZN|)\mathring{m}_3/\sqrt n$. For the part $x^2\mathring{m}_4/n$ use $|x|\le\ell_n$: cost $C\ell_n^2\mathring{m}_4/n\le C\mathring{m}_4/\sqrt n$, with no factor $\ZN$.

Altogether $|\Phi(\tilde x')-\Phi(\tilde x)|\le C(1+\mathring{m}_4+\sqrt\tau|\ZN|\mathring{m}_3)/\sqrt{n(1-\tau)}$.
\end{proof}

\paragraph{Step 3: averaging over the population.}
By Lemma~\ref{lem:P5}, $\E \mathring{m}_{9/2}\le C$, and by H\"older with exponents $(3,\frac32)$ and Lemma~\ref{lem:P4},
$\E[|\ZN|\mathring{m}_3]\le\|\ZN\|_3\,\|\mathring{m}_3\|_{3/2}\le\|\ZN\|_3\,(\E \mathring{m}_{9/2})^{2/3}\le C$. With Lemma~\ref{lem:P3}(iii) and Proposition~\ref{prop:cond},
\[
\Pb(T_n\le x)=\E\big[\Phi(\tilde x)\one_\Ev\big]+O\Big(\frac1{\sqrt{n(1-\tau)}}\Big).
\]
Replacing $\sh_N$ by $\sigma$ in $\tilde x$ changes $\Phi$ by at most $\sigma\sqrt\tau|\ZN|\,|1/\sh_N-1/\sigma|/\bt$, and by Lemmas~\ref{lem:P1}--\ref{lem:P4},
\[
\E\big[\sigma\sqrt\tau|\ZN|\,|1/\sh_N-1/\sigma|\one_\Ev\big]\le\frac{\sqrt\tau}{\sigma^2}\Big(\|\ZN\|_2\|\st_N^2-\sigma^2\|_2+\frac{\sigma^2}N\E|\ZN|^3\Big)\le C\sqrt{\frac\tau N}\le\frac C{\sqrt n},
\]
using $(\bar Y_N-\mu)^2=\sigma^2\ZN^2/N$. After the replacement $\Phi(\tilde x)$ becomes $\psi_x(\sqrt\tau\ZN)$, so
\begin{equation}\label{eq:avg}
\sup_{|x|\le\ell_n}\Big|\Pb(T_n\le x)-\E\,\psi_x(\sqrt\tau\,\ZN)\Big|\le\frac C{\sqrt{n(1-\tau)}}.
\end{equation}

\paragraph{Step 4: conclusion.}
By Lemma~\ref{lem:gauss} and Lemma~\ref{lem:P4}, $|\E\psi_x(\sqrt\tau\ZN)-\Phi(x/\varsigma)|\le\min\{C(\tau/(1-\tau))^{3/2},\dK(\ZN,\Gamma)\}$. Combining with \eqref{eq:avg} and Step~1 proves the bound of Theorem~\ref{thm:be} for $T_n$. \qed

\subsection{Proof of Corollary~\ref{cor:first-order}}\label{app:be-first}
Fix $\bar\tau<1$ and let $\tau\le\bar\tau$; constants may now depend on
$\bar\tau$ as well. By Theorem~\ref{thm:be} with the first branch of the
minimum,
\[
\sup_x\big|\Pb(W_n\le x)-\Phi(x/\varsigma)\big|\le
C\big(n^{-1/2}+\tau^{3/2}\big)
\]
for $W_n=Z_n$, and for $W_n=T_n$ under (M). By Lemma~\ref{lem:P1},
$\varsigma^2=(1-\tau)+\tau v/\sigma^2\in[1-\bar\tau,\,C]$ and
$|\kappa|/\sigma^2\le\max\{1,v/\sigma^2\}\le C$. For fixed $x$ the
function $s\mapsto\Phi(x/s)$ has derivative $-(x/s^2)\phi(x/s)$, and its
second derivative is bounded uniformly in $x$ and in
$s\in[\sqrt{1-\bar\tau},C]$, because $|u|^j\phi(u)$ is bounded for
$j\le3$. Hence, uniformly in $x$,
\[
\Phi(x/\varsigma)-\Phi(x)=-x\phi(x)\,(\varsigma-1)+O\big((\varsigma-1)^2\big),
\qquad
\varsigma-1=\sqrt{1+\tau\kappa/\sigma^2}-1=\frac{\tau\kappa}{2\sigma^2}
+O(\tau^2),
\]
and $\tau^2\le\tau^{3/2}$. This gives \eqref{eq:first-order}. The second
display follows because $\sup_x|x|\phi(x)=\phi(1)$, and the statement on
coverage from $\Pb(|T_n|\le z)=\Pb(T_n\le z)-\Pb(T_n<-z)$, applying
\eqref{eq:first-order} at $z$ and at $-z$ (the bound holds for
$\Pb(T_n<x)$ as well, by continuity of the approximating function in
$x$). \qed

\subsection{Proof of Proposition~\ref{prop:sharp-remainder}}\label{app:be-sharp}
\paragraph{The example.} Let $\varepsilon_1,\dots,\varepsilon_N,
\eta_1,\dots,\eta_N$ be i.i.d.\ standard normal, let
$\mathcal B_k:=(\varepsilon_k,\eta_k)$, and put
\[
S:=N^{-1/2}\sum_{j=1}^N\eta_j,\qquad V:=|S|,\qquad
Y_i:=\varepsilon_i+N^{-1/2}\,V,\qquad i=1,\dots,N .
\]
Equivalently $Y_i=\varepsilon_i+|\bar\eta_N|$, where $\bar\eta_N$ is the
average of the $\eta_j$: each unit responds, through the absolute value,
to the average of a baseline variable over all units. The outcomes are
exchangeable and are a function of the independent blocks. For every $N$
the variable $S$ is standard normal, so the law of $V$ does not depend on
$N$; write
\[
m:=\E V=\sqrt{2/\pi},\qquad\mathring V:=V-m,\qquad
\gamma_3:=\E\mathring V^3 .
\]
Since $\E V^2=1$ and $\E V^3=2\sqrt{2/\pi}=2m$,
\begin{equation}\label{eq:gamma3}
\Var(V)=1-\frac2\pi,\qquad
\gamma_3=2m-3m+3m^3-m^3=m\,(2m^2-1)=\sqrt{\frac2\pi}\Big(\frac4\pi-1\Big)
>0.217 .
\end{equation}

\paragraph{Assumption~\ref{ass:stability} holds with absolute constants.}
We have $\mu=m/\sqrt N$ and, since $\varepsilon_1$ and $V$ are
independent, $\sigma^2=1+\Var(V)/N\in[1,2]$, so (V) holds with
$\sigma_0=1$. Also $\tilde Y_i=\varepsilon_i+N^{-1/2}\mathring V$, so
$\|\tilde Y_i\|_r\le\|\varepsilon_1\|_r+\|\mathring V\|_r$ for every
$r\ge1$, which is a constant depending on $r$ only; in particular (M)
and $\beta_3\le K$ hold.

Let $(\varepsilon_k',\eta_k')$ be the independent copy of
$\mathcal B_k$. Replacing $\mathcal B_k$ changes $S$ by
$N^{-1/2}(\eta_k'-\eta_k)$, hence $V$ by at most
$N^{-1/2}|\eta_k'-\eta_k|$, since $s\mapsto|s|$ is $1$-Lipschitz.
Therefore
\[
\big|Y_i-Y_i^{(k)}\big|\le\frac{|\eta_k'-\eta_k|}{N}\quad(i\ne k),\qquad
\big|Y_k-Y_k^{(k)}\big|\le|\varepsilon_k'-\varepsilon_k|
+\frac{|\eta_k'-\eta_k|}{N},
\]
and
\[
I_k\le|\varepsilon_k'-\varepsilon_k|+|\eta_k'-\eta_k| .
\]
The right side has a law that does not depend on $N$ or $k$ and has
moments of all orders, so (I3) holds. For $J_k$, write
$U_i:=|\tilde Y_i|+|\tilde Y_i^{(k)}|$ and
$\Delta_k:=|\varepsilon_k'-\varepsilon_k|+|\eta_k'-\eta_k|$. Then
\[
J_k\le\Delta_k\,U_k+|\eta_k'-\eta_k|\cdot\frac1N\sum_{i\ne k}U_i ,
\]
and by the Cauchy--Schwarz and Minkowski inequalities
\[
\E J_k^2\le2\,\|\Delta_k\|_4^2\,\|U_k\|_4^2
+2\,\|\eta_k'-\eta_k\|_4^2\,\max_{i}\|U_i\|_4^2 .
\]
Since $Y^{(k)}$ has the same law as $Y$,
$\|U_i\|_4\le2\|\tilde Y_1\|_4$, which is bounded by an absolute
constant. So (J2) holds, and Assumption~\ref{ass:stability} and (M) hold
with $\sigma_0=1$ and an absolute constant $K$.

\paragraph{An exact formula at $x=0$.} Take the sample to be the units
$1,\dots,n$. Then
\[
\sqrt n\,(\bar Y_n-\mu)=G+\sqrt\tau\,\mathring V,\qquad
G:=n^{-1/2}\sum_{i=1}^n\varepsilon_i ,
\]
where $G$ is standard normal and independent of $\mathring V$, which is a
function of the $\eta_j$ alone. Hence
\[
\Pb(Z_n\le0)=\Pb\big(G\le-\sqrt\tau\,\mathring V\big)
=\E\,\Phi\big(-\sqrt\tau\,\mathring V\big).
\]
The sample variance $\hat s_n^2$ of $Y_1,\dots,Y_n$ equals that of
$\varepsilon_1,\dots,\varepsilon_n$, because the term $N^{-1/2}V$ is
common to all units; for $n\ge2$ it is positive almost surely. So
$\{T_n\le0\}=\{\sqrt n(\bar Y_n-\mu)\le0\}$ up to a null set, and
$\Pb(T_n\le0)=\E\,\Phi(-\sqrt\tau\,\mathring V)$ as well. On the other
hand $\kappa=v-\sigma^2=\Var(V)(1-1/N)\ge0$, so $\varsigma>0$ and
$\Phi(0/\varsigma)=\frac12$. Consequently, for $W_n\in\{Z_n,T_n\}$,
\begin{equation}\label{eq:sharp-exact}
\sup_x\big|\Pb(W_n\le x)-\Phi(x/\varsigma)\big|\ge
\Big|\E\,\Phi\big(-\sqrt\tau\,\mathring V\big)-\frac12\Big| .
\end{equation}

\paragraph{Expansion.} For real $u$,
$\Phi(-u)-\frac12=-\phi(0)\int_0^ue^{-s^2/2}\,ds$. Since
$1-y\le e^{-y}\le1-y+y^2/2$ for $y\ge0$,
\[
\int_0^ue^{-s^2/2}\,ds=u-\frac{u^3}6+\rho(u),\qquad
|\rho(u)|\le\frac{|u|^5}{40}.
\]
We apply the expression above with $u=\sqrt\tau\,\mathring V$ and take expectations. The
linear term vanishes because $\E\mathring V=0$, and
\[
\E\,\Phi\big(-\sqrt\tau\,\mathring V\big)-\frac12
=\phi(0)\Big(\frac{\gamma_3}6\,\tau^{3/2}
-\E\rho\big(\sqrt\tau\,\mathring V\big)\Big),\qquad
\big|\E\rho\big(\sqrt\tau\,\mathring V\big)\big|\le
\frac{\E|\mathring V|^5}{40}\,\tau^{5/2}.
\]
Since $|\mathring V|\le|S|+m$ and $\E|S|^5=8\sqrt{2/\pi}$,
$\E|\mathring V|^5\le16\,(\E|S|^5+m^5)<108$. With \eqref{eq:gamma3},
for $\tau\le\tau_0:=1/150$,
\[
\E\,\Phi\big(-\sqrt\tau\,\mathring V\big)-\frac12\ge
\phi(0)\,\tau^{3/2}\Big(\frac{0.217}6-\frac{108}{40\cdot150}\Big)
\ge0.007\,\tau^{3/2}.
\]
Together with \eqref{eq:sharp-exact} this proves the proposition, with
$c=0.007$ and $\tau_0=1/150$, for all $N$ and all $n\le\tau_0N$
($n\ge2$ for $T_n$). \qed

\begin{remark}
In this example the standardized population mean is
$Z_N=(G_N+\mathring V)/\sigma$ with $G_N$ standard normal and independent
of $\mathring V$, so its law does not converge to a normal law and
$\dK(Z_N,N(0,v/\sigma^2))$ is bounded below. The minimum in
Theorem~\ref{thm:be} is then attained by its first branch for small
$\tau$, and the example shows that this branch cannot be improved. No
term of order $n^{-1/2}$ appears because the idiosyncratic part of the
outcomes is Gaussian.
\end{remark}

\section{Proof of Proposition~\ref{prop:verify}}\label{app:verify}

\subsection{Setting and statement}\label{app:V-set}
Throughout this appendix the graph is as in Section~\ref{sec:graph} and
satisfies Assumption~\ref{ass:graph}, $\lambda\ge1$ and $N\ge3$; the
outcomes follow \eqref{eq:model} under (L1)--(L2), with multiplier
$\mult$; and the unit variables
$(\xi_i,X_i,\varepsilon_i,Y^{[0]}_i)$ are i.i.d.\ across units and
independent of the edge variables, with arbitrary dependence within a
unit. The noise plays no special role here. We write $V:=\{1,\dots,N\}$,
$g_i:=g(\xi_i)$, and $\E g^m$ for $\E g_1^m$, and
\[
\gp:=\bar\gamma+\bar L\quad\text{(the total gain)},\qquad
\cg:=\frac1{1-\bar\gamma},\qquad\Lg:=\frac{\bar L}{1-\bar\gamma},
\qquad\sM_q:=\E\big[(1+g_1)\cdot(\Yc^*_1)^q\big].
\]
Note that $\cg\le\mult$, $\bar L\le\mult$ and $\gp\le1+\mult$.

\emph{Conventions.} Letters $p,q,s,a,b,m,t$ denote exponents in this
appendix, and the sampling fraction does not occur. Products, powers and
ratios of vectors indexed by units are entrywise. The states of the
rounds before the last may be vectors; for a family $v=(v_l)$ of states,
$|v|$ denotes the vector of norms $(|v_l|)$, and inequalities between
vectors indexed by units are entrywise. The walk matrix acts on families
of states coordinatewise, so that $|(Pv)_l|\le(P|v|)_l$. $C$ denotes
constants depending only on $(\mult,\bar\kappa,g_0,K_g)$ and on the
exponents involved.

\emph{Blocks and resampling.} The block of unit $k$ is $\mathcal B_k:=(\xi_k,X_k,\varepsilon_k,Y^{[0]}_k,(U_{kl})_{l>k})$; the blocks are independent and $Y$ is a function of them. Let $\Gk$ be the graph on $V\sm\{k\}$ and $\Hk$ the $\sigma$-field of the unit variables of the nodes other than $k$ together with $\Gk$. Given $\Hk$, the unit variables of $k$ are a fresh draw and, given also $\xi_k=x$, the indicators $A_{kl}$, $l\ne k$, are independent Bernoulli with means $p_l:=\rho\,w(x,\xi_l)$ and independent of $(X_k,\varepsilon_k,Y^{[0]}_k)$. The same holds for the configuration obtained by resampling $\mathcal B_k$: for $l<k$ the uniform $U_{lk}$ is kept, but it is independent of $\Hk$ and of the new type. Both configurations are ``$\Gk$ plus the node $k$ with some unit variables and some edges'', with the same $\Gk$. So it suffices to bound, for one configuration, the effect of attaching $k$ to $\Gk$ (Lemma~\ref{lem:IJ}).

Proposition~\ref{prop:verify} is a consequence of the following moment
bounds, whose proof occupies the rest of this appendix.
\begin{proposition}[Moment bounds]\label{prop:V}
Let $Y^*_1:=\max_{0\le r\le\dd}|Y^{[r]}_1|$. There are $C=C(\mult,\bar\kappa,g_0,K_g,p,q)$ and $c>0$ depending on $(\bar\kappa,\E g^2,p,q)$ such that, with $\eN:=C(1+\E(\Yc^*_1)^q)e^{-cN}$:
\begin{enumerate}\itemsep2pt
\item[(a)] for $p\ge1$, $q>p$: $\ \E|Y_1|^p\le\E(Y^*_1)^p\le C(1+\sM_q)+\eN$;
\item[(b)] for $p\in\{2,3\}$, $q>p$: $\ \E I_k^p\le C\big(1+\E[g_1^p\cdot(\Yc^*_1)^p]\big)(1+\sM_q)+\eN$;
\item[(c)] for $q>4$: $\ \E J_k^2\le C\big(1+\E[g_1^2\cdot(\Yc^*_1)^4]\big)(1+\sM_q)^2+\eN$;
\end{enumerate}
\end{proposition}

Once this proposition is proved,  Proposition~\ref{prop:verify} follows, as we demonstrate below. 
\begin{proof}[Proof of Proposition~\ref{prop:verify}, given Proposition~\ref{prop:V}]
Under \eqref{eq:moments}, $\sM_q\le M$ and
$\E(\Yc^*_1)^q\le\sM_q\le M$, so $\eN\le C(1+M)$. Part (b) with $p=3$
bounds $\max_k\E I_k^3$, part (c) bounds $\max_k\E J_k^2$, and part (a)
with $p=3$ gives $\E|\tilde Y_1|^3\le8\,\E|Y_1|^3\le C(1+M)$; these use
$q>4$. The lower bound on $\Var(Y_1)$ is assumed. So
Assumption~\ref{ass:stability} holds with $K$ depending only on
$(\mult,\bar\kappa,g_0,K_g,q,M)$. If $q>\frac92$, part (a) with
$p=\frac92$ gives
$\E|\tilde Y_1|^{9/2}\le2^{9/2}\E|Y_1|^{9/2}\le C(1+M)$.
\end{proof}

\paragraph{Plan.} Section~\ref{sec:att} is pathwise: attaching one node changes the other outcomes, in every round, by at most a walk kernel applied to the weights of $k$ in its neighbors' averages, and reversibility turns sums over the affected units into sums over the neighbors of $k$ of quantities defined on $\Gk$. Sections~\ref{sec:walk}--\ref{sec:node} bound moments of those quantities; the delicate point is that a neighbor of $k$ is selected with probability proportional to its degree function, which is handled by exchanging the degree function for the realized degree except at \emph{deficient} nodes (Lemma~\ref{lem:N}). This last step is what the regime of bounded average degree requires:
when $\lambda\ge C\log N$ the degrees concentrate, no node is deficient
with high probability, and stationarity of the walk for the realized
degrees suffices. Section~\ref{sec:Vproof} assembles the terms. Only Section~\ref{sec:att} involves the outcome model.

\paragraph{Notation.} The following table collects the notation of this
appendix, with the place where each symbol is introduced.
\begin{center}\small
\renewcommand{\arraystretch}{1.12}
\begin{tabular}{@{}lp{0.60\textwidth}l@{}}
\toprule
Symbol&Meaning&Introduced\\
\midrule
\multicolumn{3}{@{}l}{\emph{Constants of the outcome model}}\\
$\mult$, $\mult_r$&multiplier, and its value after $r$ rounds&Section~\ref{sec:general}\\
$\gp$&total gain $\bar\gamma+\bar L$&Section~\ref{app:V-set}\\
$\cg$, $\Lg$&$1/(1-\bar\gamma)$ and $\bar L/(1-\bar\gamma)$&Section~\ref{app:V-set}\\
$\sM_q$&$\E[(1+g_1)(\Yc^*_1)^q]$, the moment of the isolated outcomes&Section~\ref{app:V-set}\\
$\eN$&exponentially small remainder $C(1+\E(\Yc^*_1)^q)e^{-cN}$&Proposition~\ref{prop:V}\\[3pt]
\multicolumn{3}{@{}l}{\emph{Removing and resampling the node $k$}}\\
$\mathcal B_k$, $\mathcal B_k^{\rm unit}$&block of unit $k$; its unit variables $(\xi_k,X_k,\varepsilon_k,Y^{[0]}_k)$&Section~\ref{app:V-set}\\
$\Gk$, $\Hk$&graph on $V\sm\{k\}$; $\sigma$-field of $\Gk$ and the unit variables of the other nodes&Section~\ref{app:V-set}\\
subscripts $-k$, $l\sm k$&object, or entry $l$ of it, computed on $\Gk$&Section~\ref{sec:att}\\
$d_{l\sm k}$, $\dt_{l\sm k}$&degree of $l$ in $\Gk$, and $\max(d_{l\sm k},1)$; written $\dt_l$ from Section~\ref{sec:walk} on&Section~\ref{sec:att}\\
$\Pk$&walk matrix of $\Gk$&Section~\ref{sec:att}\\
$A_k$, $\Ak a$, $(Pa)_k$&row $k$ of the adjacency matrix; $\sum_{l\ne k}A_{kl}a_l$; $\Ak a/\max(d_k,1)$&Section~\ref{sec:att}\\
$\vartheta_l$&weight $A_{kl}/(d_{l\sm k}+1)$ of $k$ in the averages of $l$&Section~\ref{sec:att}\\[3pt]
\multicolumn{3}{@{}l}{\emph{Outcomes and perturbations}}\\
$\Yc^{[r]}_i$, $\Yc^*_i$&isolated states of unit $i$, and the largest of their norms&Section~\ref{sec:general}\\
$Y^{*}_i$, $Y^{*[r]}_k$&$\max_r|Y^{[r]}_i|$ over all rounds; over the rounds up to $r$&Section~\ref{sec:att}\\
$\Delta^{[r]}_i$, $\Delta_i$&change $|Y^{[r]}_i-Y^{[r]}_{i\sm k}|$ caused by attaching $k$; $\Delta=\Delta^{[\dd]}$&Section~\ref{sec:att}\\
$\chi^{[r]}_l$, $\chi$&source $\vartheta_l(Y^{*[r]}_k+(\PY)_l)$ of the perturbation at $l$&Section~\ref{sec:att}\\
$\Ys$&envelope $\sR^+\Yc^*_{-k}$ of the outcomes on $\Gk$; it is $\Hk$-measurable&Section~\ref{sec:att}\\
$\cY$&$\Yc^*_k+(P\Ys)_k$, which bounds the outcome of $k$&Lemma~\ref{lem:att}\\
$\sI$, $\sJ$&pathwise bounds for $I_k$ and $J_k$&Lemma~\ref{lem:IJ}\\[3pt]
\multicolumn{3}{@{}l}{\emph{Kernels (power series in $\Pk$ with nonnegative coefficients)}}\\
$\Rk$&$\sum_s\bar\gamma^s(\Pk)^s$, the resolvent of one round&Section~\ref{sec:att}\\
$\sLm$&$\bar L_1\Pk+\bar L_2I$, the passage from one round to the next&Section~\ref{sec:att}\\
$\sK_r$, $\sK$&kernel that propagates the perturbation; mass $\cK\le\mult$&Section~\ref{sec:att}\\
$\sR_r$, $\sR$&kernel that propagates the isolated outcomes; mass $\mult$, coefficients $c_s$&Section~\ref{sec:att}\\
$\mathsf H$, $\sR^+$&$\sum_j(\sum_{s>j}c_s)(\Pk)^j$ and $\sR+\mathsf H$; mass at most $3\mult^2$&Section~\ref{sec:att}\\
$\ub^\psi$, $\ub$, $\ub^Y$&$\sK(\psi/\dt_{-k})$, for general $\psi\ge0$, for $\psi=\one$ and for $\psi=\Ys$&Section~\ref{sec:att}\\[3pt]
\multicolumn{3}{@{}l}{\emph{Graph and moments}}\\
$p_l$&edge probability $\rho\,w(\xi_k,\xi_l)$ given the types&Section~\ref{app:V-set}\\
$\avg(a)$, $\bar g$, $\hat g(x)$&average $\frac1{N-1}\sum_{l\ne k}a_l$; that of $g_l$; that of $w(x,\xi_l)$&Section~\ref{sec:graphV}\\
$\Tk$&type event $\{\hat g(\xi_k)\ge g_k/2\}$&Lemma~\ref{lem:G}\\
$\Bd_l$&event $\{\dt_l\ge\lambda g_l/8\}$; the node $l$ is \emph{deficient} on its complement&Lemma~\ref{lem:G}\\
$\mc$, $D$, $Q$&monomial $\ub^{a_0}(\ub^Y)^{a_1}(\Ys)^{a_2}(\PY)^{a_3}$; its decay $a_0+a_1$ and degree $a_1+a_2+a_3$&Section~\ref{sec:node}\\
\bottomrule
\end{tabular}
\end{center}

\subsection{Attaching one node}\label{sec:att}
Fix $k$ and a configuration: $\Gk$, the unit variables of $k$, and edges $A_{kl}$, $l\ne k$.

\emph{Notation with $k$ removed.} A subscript $-k$ on an object means that it is computed on $\Gk$, that is, with the node $k$ and its edges deleted; on an entry, the subscript is $l\sm k$. So $d_{l\sm k}$ is the degree of $l$ in $\Gk$, $\dt_{l\sm k}:=\max(d_{l\sm k},1)$, $\Pk$ is the walk matrix of $\Gk$ (zero rows at isolated nodes), and $Y^{[r]}_{-k}$, with entries $Y^{[r]}_{i\sm k}$, are the states of the system \eqref{eq:model} on $\Gk$ with the same unit variables. All of these are $\Hk$-measurable. Let
\[
\Rk:=\sum_{s\ge0}\bar\gamma^s(\Pk)^s,\qquad Y^*_{-k}:=\max_{0\le r\le\dd}|Y^{[r]}_{-k}|\ \text{ (entrywise)},\qquad\Yc^*_{-k}:=(\Yc^*_l)_{l\ne k}.
\]

\emph{The node $k$.} $A_k:=(A_{kl})_{l\ne k}$ is row $k$ of the adjacency matrix with the $k$-th entry dropped, and $d_k=\Ak\one$. For a vector $a$ on $V\sm\{k\}$,
\[
\Ak a:=\sum_{l\ne k}A_{kl}a_l,\qquad(Pa)_k:=\frac{\Ak a}{\max(d_k,1)},
\]
the sum and the average of $a$ over the neighbors of $k$; the second is the $k$-th entry of $P$ applied to any extension of $a$, since $P_{kk}=0$. Let
\[
Y^{*[r]}_k:=\max_{0\le s\le r}|Y^{[s]}_k|,\qquad Y^*_k:=Y^{*[\dd]}_k,
\]
the running maximum of the outcomes of $k$ over the rounds, where $Y^{[r]}$ are the rounds in $G$, and
\[
\Delta^{[r]}_i:=|Y^{[r]}_i-Y^{[r]}_{i\sm k}|\quad(i\ne k),\qquad\Delta:=\Delta^{[\dd]},
\]
the change at the other nodes caused by attaching $k$. The weight of $k$ in the neighborhood average of $l$ is
\[
\vartheta_l:=\frac{A_{kl}}{d_{l\sm k}+1},\qquad\text{and}\qquad\chi^{[r]}_l:=\vartheta_l\big(Y^{*[r]}_k+(\PY)_l\big),\qquad\chi:=\chi^{[\dd]} .
\]

\emph{Kernels.} Let
\[
\sLm:=\bar L_1\,\Pk+\bar L_2\,I ,
\]
which carries a state of the previous round to the next: through the
neighborhood average with gain $\bar L_1$, and through the unit's own
previous state with gain $\bar L_2$. As a power series in $\Pk$ it has
nonnegative coefficients and mass $\bar L$. Define matrices on
$V\sm\{k\}$ recursively:
\[
\sK_0:=0,\quad\sK_r:=\Rk\big(I+\sLm\,\sK_{r-1}\big);\qquad\sR_0:=I,\quad\sR_r:=\Rk\big(I+\sLm\,\sR_{r-1}\big)\qquad(1\le r\le\dd),
\]
and $\sK:=\sK_\dd$, $\sR:=\sR_\dd$. The first propagates the perturbation caused by $k$, the second the isolated outcomes; they differ only in the starting value.
Each is a power series in $\Pk$ with nonnegative coefficients; both sequences are entrywise nondecreasing in $r$; and for $r\ge1$ the coefficient of the identity is at least one. The total masses of $\sK_r$ and $\sR_r$ satisfy the recursion of the multiplier, from the starting values $0$ and $1$; so the mass of $\sR_r$ is exactly $\mult_r$, and that of $\sK_r$, written $k_r$, is at most $\mult_r$. Write $\cK:=k_\dd\le\mult$. At depth one, $\sK=\Rk$ and $\cK=\cg$; if moreover $\bar L=0$, $\sR=\Rk$.

\emph{The envelope.} 
Write $\sR=\sum_{s\ge0}c_s(\Pk)^s$ as a power series in $\Pk$, and call
the sum of the coefficients of such a series its \emph{mass}; the mass
of $\sR$ is $\sum_sc_s=\mult$. Define
\[
\mathsf H:=\sum_{j\ge0}\Big(\sum_{s>j}c_s\Big)(\Pk)^j,\qquad
\sR^+:=\sR+\mathsf H,\qquad\Ys:=\sR^+\,\Yc^*_{-k}.
\]

\begin{lemma}[Mass of the envelope kernel]\label{lem:massH}
The coefficients $c_s$ are nonnegative and depend only on
$(\bar\gamma,\bar L_1,\bar L_2,\dd)$, the vector $\Ys$ is
$\Hk$-measurable, and
\begin{equation}\label{eq:massH}
\text{the mass of }\mathsf H\text{ is }\sum_ss\,c_s\le2\mult^2,\qquad
\text{so the mass of }\sR^+\text{ is at most }3\mult^2 .
\end{equation}
\end{lemma}

\begin{proof}
The matrix $\Pk$ and the vector $\Yc^*_{-k}$ are $\Hk$-measurable, hence
so is $\Ys$. The mass of $\mathsf H$ is
$\sum_{j\ge0}\sum_{s>j}c_s=\sum_ss\,c_s$, and $\mult\le\mult^2$ because
$\mult\ge1$; so it remains to bound $\sum_ss\,c_s$.

All the matrices involved are power series in $\Pk$ with nonnegative
coefficients, and they commute. Unrolling the recursion,
$\sR=\sum_{j<\dd}\sLm^{\,j}\Rk^{\,j+1}+(\sLm\Rk)^\dd$. As a power series
in $\Pk$, the $j$th term of the sum has mass $\cg\Lg^{\,j}$, and divided
by its mass it is the generating function of
$S_j:=B_1+\dots+B_j+N_1+\dots+N_{j+1}$, where the variables are
independent, $\Pb(B_i=1)=1-\Pb(B_i=0)=\bar L_1/\bar L$ (with $B_i \equiv 0$ if $\bar L = 0$), and
$\Pb(N_i=n)=(1-\bar\gamma)\bar\gamma^n$ with mean $\bar\gamma\cg$; so
$\E S_j\le j+(j+1)\bar\gamma\cg\le(j+1)\cg$, as $1+\bar\gamma\cg=\cg$.
The last term has mass $\Lg^{\,\dd}$ and mean length at most $\dd\,\cg$.
Let $\Sigma:=\sum_{j<\dd}\Lg^{\,j}$, so that $\mult=\cg\Sigma+\Lg^{\,\dd}$.
Counting pairs of nonnegative integers with sum $j$ gives
$\sum_{j<\dd}(j+1)\Lg^{\,j}\le\Sigma^2$; and
$\dd\,\Lg^{\,\dd}\le\Sigma\max(1,\Lg^{\,\dd})$ (if $\Lg\le1$ each of the
$\dd$ terms of $\Sigma$ is at least $\Lg^{\,\dd}$; if $\Lg>1$ then
$\Sigma\ge\dd$). Since $\cg\Sigma\ge1$,
\[
\sum_ss\,c_s\le\cg^2\Sigma^2+\cg\Sigma\big(1+\Lg^{\,\dd}\big)
\le2\cg^2\Sigma^2+\cg\Sigma\,\Lg^{\,\dd}\le2\mult^2 .\qedhere
\]
\end{proof}

\begin{remark}\label{rem:env}
The envelope $\Ys$ dominates the outcomes on $\Gk$ in every round
(Lemma~\ref{lem:att}(a)), and it is used in their place from here on,
because the outcome of $k$ itself is bounded in terms of it
(Lemma~\ref{lem:att}(c)).
\end{remark}

Finally, for $\psi\ge0$ on $V\sm\{k\}$,
\[
\ub^\psi:=\sK(\psi/\dt_{-k}),\qquad\ub:=\ub^{\one}=\sK(1/\dt_{-k}),\qquad\ub^{Y}:=\ub^\psi\ \text{ with }\psi=\Ys .
\]

The next lemma compares the system on $G$ with the system on $\Gk$,
that is, it describes what attaching the node $k$ does to the outcomes
of the other units. It is pathwise: no expectation is taken, and the
outcome model enters the rest of the appendix only through it. Parts
(a)--(c) bound the outcomes themselves, on $\Gk$ and at $k$, by the
envelope; part (b) bounds the change caused by the attachment by a walk
kernel applied to the weights of $k$ in its neighbors' averages; and
parts (d) and (e) use the reversibility of the walk to turn sums of
these changes over all units into sums over the neighbors of $k$ of
quantities that are $\Hk$-measurable, which is the form in which their
moments are bounded in Sections~\ref{sec:walk}--\ref{sec:node}.

\begin{lemma}[Attachment]\label{lem:att}
For every realization:
\begin{itemize}\itemsep3pt
\item[(a)] $Y^*_{-k}\le\sR\,\Yc^*_{-k}\le\Ys$ entrywise.
\item[(b)] $\Delta^{[r]}\le\gp\,\sK_r\,\chi^{[r]}\le\gp\,\sK\chi$ entrywise on $V\sm\{k\}$, for $0\le r\le\dd$.
\item[(c)] $Y^*_k\le\mult\,\cY$, where
\[
\cY:=\Yc^*_k+(P\Ys)_k .
\]
\item[(d)] $\displaystyle\sum_{i\ne k}\psi_i\Delta_i\le\gp\Big(Y^*_k\,\Ak\ub^\psi+\Ak\big(\ub^\psi\,\PY\big)\Big)$ for every $\psi\ge0$.
\item[(e)] $\displaystyle\sum_{i\ne k}\Delta_i^2\le2\gp^2\cK\Big((Y^*_k)^2\,\Ak\ub^2+\Ak\big(\ub^2(\PY)^2\big)\Big)$.
\end{itemize}
\end{lemma}
\begin{proof}
All matrices and vectors are on $V\sm\{k\}$.

\emph{(a).} The second inequality holds because $\sR\le\sR^+$ entrywise. For the first, work on $\Gk$ and omit the subscript $-k$ on the states. Let $\Yc^{[r]}$ be the isolated states of Section~\ref{sec:general} and $E^{[r]}:=|Y^{[r]}-\Yc^{[r]}|$, so that $E^{[0]}=0$ and $|Y^{[s]}|\le\Yc^*+E^{[s]}$ for every $s$. For $r\ge1$ the state $\Yc^{[r]}_l$ is the right side of \eqref{eq:model} with both averages replaced by zero and the own previous state $Y^{[r-1]}_l$ replaced by $\Yc^{[r-1]}_l$; the noise cancels in the difference. By (L1)--(L2),
\[
E^{[r]}\le\bar\gamma\,\Pk|Y^{[r]}|+\bar L_1\,\Pk|Y^{[r-1]}|+\bar L_2\,E^{[r-1]}
\le\bar\gamma\,\Pk E^{[r]}+(\bar\gamma+\bar L_1)\,\Pk\Yc^*+\sLm\,E^{[r-1]},
\]
and hence $E^{[r]}\le\Rk\big[(\bar\gamma+\bar L_1)\Pk\Yc^*+\sLm E^{[r-1]}\big]$. We claim that $\Yc^*+E^{[r]}\le\sR_r\Yc^*$ for $0\le r\le\dd$. This holds for $r=0$. If it holds for $r-1$, then, since $I+\bar\gamma\Rk\Pk=\Rk$,
\begin{align*}
\Yc^*+E^{[r]}&\le\Rk\Yc^*+\Rk\big[\bar L_1\Pk\Yc^*+\sLm E^{[r-1]}\big]
\le\Rk\big[\Yc^*+\sLm\big(\Yc^*+E^{[r-1]}\big)\big]\\
&\le\Rk\big(I+\sLm\sR_{r-1}\big)\Yc^*=\sR_r\Yc^* ,
\end{align*}
where the second inequality adds the nonnegative term $\bar L_2\Rk\Yc^*$. Therefore $|Y^{[r]}_{-k}|\le\sR_r\Yc^*_{-k}\le\sR\,\Yc^*_{-k}$. The same argument applies on any graph, in particular on $G$ itself; this is used in (c).

\emph{One round.} Let $\theta_l:=1-\vartheta_l\in[0,1]$ and $\Theta:=\mathrm{diag}(\theta_l)$. For $l\ne k$, $d_l=d_{l\sm k}+A_{kl}$, so each aggregate of $l$ in $G$ is a convex combination of its aggregate over the neighbors it has in $\Gk$, at the outcomes in $G$, and of the value transmitted by $k$:
\[
(Ph_r(Y^{[r]}))_l=\theta_l\,(\Pk h_r(Y^{[r]}))_l+\vartheta_l\,h_r(Y^{[r]}_k),
\]
where on the right $\Pk$ acts on the entries other than $k$ (and $\theta_l(\Pk\,\cdot)_l:=0$ if $d_{l\sm k}=0$); likewise for $h^-_r(Y^{[r-1]})$. Subtract the aggregate on $\Gk$, written as $\theta_l(\Pk h_r(Y^{[r]}_{-k}))_l+\vartheta_l(\Pk h_r(Y^{[r]}_{-k}))_l$. By (L2),
\[
\big|(Ph_r(Y^{[r]}))_l-(\Pk h_r(Y^{[r]}_{-k}))_l\big|\le\theta_l(\Pk\Delta^{[r]})_l+\vartheta_l\big(|Y^{[r]}_k|+(\PY)_l\big),
\]
and the same with $h^-_r$ and $r-1$. The own previous state of $l$ changes by $\Delta^{[r-1]}_l$, and the disturbance $\varepsilon_l$ cancels. So by (L1), with $\bar L_1\le\bar L$ in the terms that involve $k$, for $r\ge1$,
\begin{equation}\label{eq:round}
\Delta^{[r]}\le\bar\gamma\,\Theta\Pk\Delta^{[r]}+\bar L_1\,\Theta\Pk\Delta^{[r-1]}+\bar L_2\,\Delta^{[r-1]}+\vartheta\big(\bar\gamma|Y^{[r]}_k|+\bar L|Y^{[r-1]}_k|\big)+\gp\,\vartheta\,\PY ,
\end{equation}
and $\Delta^{[0]}=0$. The matrix $\bar\gamma\Theta\Pk$ is nonnegative with row sums at most $\bar\gamma$, so with $\bar R_\Theta:=(I-\bar\gamma\Theta\Pk)^{-1}=\sum_s(\bar\gamma\Theta\Pk)^s\le\Rk$ (entrywise),
\begin{equation}\label{eq:solve}
\Delta^{[r]}\le\bar R_\Theta\Big[\bar L_1\,\Theta\Pk\Delta^{[r-1]}+\bar L_2\,\Delta^{[r-1]}+\vartheta\big(\bar\gamma|Y^{[r]}_k|+\bar L|Y^{[r-1]}_k|\big)+\gp\,\vartheta\,\PY\Big].
\end{equation}

\emph{(b).} In \eqref{eq:solve} bound $|Y^{[r]}_k|$ and $|Y^{[r-1]}_k|$ by $Y^{*[r]}_k$, $\Theta$ by $I$ and $\bar R_\Theta$ by $\Rk$: $\Delta^{[r]}\le\Rk(\sLm\Delta^{[r-1]}+\gp\chi^{[r]})$. If $\Delta^{[r-1]}\le\gp\sK_{r-1}\chi^{[r-1]}$, then since $\chi^{[r-1]}\le\chi^{[r]}$,
\[
\Delta^{[r]}\le\gp\,\Rk\big(I+\sLm\sK_{r-1}\big)\chi^{[r]}=\gp\,\sK_r\chi^{[r]} .
\]
The case $r=0$ is $0\le0$. The second inequality of (b) holds because $\sK_r\le\sK$ and $\chi^{[r]}\le\chi$. When $\dd=1$ and $\bar L=0$, \eqref{eq:solve} is an identity up to signs in the linear case.

\emph{Reversibility.} For all $i,l\ne k$ and every $s\ge0$, $\dt_{i\sm k}((\Pk)^s)_{il}=\dt_{l\sm k}((\Pk)^s)_{li}$: for non-isolated nodes this is the reversibility of the walk on $\Gk$, and if either node is isolated both sides are $\one\{i=l,\ s=0\}$. The same therefore holds for every power series in $\Pk$, in particular for each $\sK_r$. Hence for $\psi\ge0$,
\begin{equation}\label{eq:rev}
(\sK^{\!\top}\psi)_l=\sum_i\psi_i\sK_{il}=\dt_{l\sm k}\big(\sK(\psi/\dt_{-k})\big)_l=\dt_{l\sm k}\,\ub^\psi_l,\qquad\text{and}\qquad\dt_{l\sm k}\,\vartheta_l\le A_{kl} .
\end{equation}

\emph{(d).} By (b) and \eqref{eq:rev}, $\sum_i\psi_i\Delta_i\le\gp\sum_l(\sK^{\!\top}\psi)_l\chi_l\le\gp\sum_lA_{kl}\ub^\psi_l(Y^*_k+(\PY)_l)$.

\emph{(e).} Rows of $\sK$ sum to at most $\cK$, so $(\sK\chi)_i^2\le\cK(\sK\chi^2)_i$, and by \eqref{eq:rev} with $\psi=\one$,
\begin{align*}
\sum_i\Delta_i^2\le\gp^2\cK\sum_l\dt_{l\sm k}\ub_l\,\chi_l^2&\le\gp^2\cK\sum_lA_{kl}\,\frac{\ub_l}{d_{l\sm k}+1}\,\big(Y^*_k+(\PY)_l\big)^2\\
&\le2\gp^2\cK\sum_lA_{kl}\ub_l^2\big((Y^*_k)^2+(\PY)_l^2\big),
\end{align*}
because $\ub_l\ge1/\dt_{l\sm k}\ge1/(d_{l\sm k}+1)$: the coefficient of the identity in $\sK$ is at least one.

\emph{(c).} The proof does not use the perturbations $\Delta^{[r]}$. By the remark at the end of (a), applied on the full graph $G$, $|Y^{[r]}|\le\sR^G\,\Yc^*$ entrywise on $V$ for every $r\le\dd$, where $\sR^G:=\sum_sc_sP^s$ is the kernel $\sR$ built from the walk matrix $P$ of $G$, with the same coefficients $c_s$. So
\begin{equation}\label{eq:own}
Y^*_k\le\sum_sc_s\,(P^s\Yc^*)_k .
\end{equation}
\emph{Last exit.} Let $f\ge0$ on $V$ and $s\ge0$. Split the walks of length $s$ from $k$ according to the last time $t\le s$ at which they are at $k$. If $t=s$ the contribution is $(P^s)_{kk}f_k\le f_k$. If $t<s$, the walk is at $k$ at time $t$ (weight at most one), steps to a neighbor of $k$ (this is the average $(P\,\cdot)_k$), and then makes $s-t-1$ steps without visiting $k$. A step from $l\ne k$ to $l'\ne k$ has weight $P_{ll'}=\theta_l(\Pk)_{ll'}\le(\Pk)_{ll'}$. Hence
\[
(P^sf)_k\le f_k+\sum_{j=0}^{s-1}\big(P\,(\Pk)^jf_{-k}\big)_k .
\]
Insert this in \eqref{eq:own} with $f=\Yc^*$: the coefficient of $(P(\Pk)^j\Yc^*_{-k})_k$ is $\sum_{s>j}c_s$, so
\[
Y^*_k\le\mult\,\Yc^*_k+\big(P\,\mathsf H\,\Yc^*_{-k}\big)_k\le\mult\,\Yc^*_k+(P\Ys)_k\le\mult\,\cY ,
\]
because $\mathsf H\le\sR^+$ entrywise and $\mult\ge1$.
\end{proof}

The right sides in Lemma~\ref{lem:att} involve the kernels, the neighborhood averages and the outcomes on $\Gk$ only; the block of $k$ enters through $\Yc^*_k$ and the indicators $A_{kl}$. Define the attachment versions of the two resampling quantities:
\[
\sI:=Y^*_k+\sum_{i\ne k}\Delta_i,\qquad\sJ:=2\sum_{i\ne k}Y^\sharp_{i\sm k}\Delta_i+2|\mu|\sum_{i\ne k}\Delta_i+2\sum_{i\ne k}\Delta_i^2+3(Y^*_k)^2+\mu^2 .
\]
\begin{lemma}[Resampling and attachment]\label{lem:IJ}
Let $Y'$ denote the outcomes when the block
$\mathcal B_k=(\xi_k,X_k,\varepsilon_k,Y^{[0]}_k,(U_{kl})_{l>k})$ is
replaced by an independent copy and all other blocks are kept, as in the
definition of $I_k$ and $J_k$. The two configurations have the same
graph $\Gk$ and the same unit variables at the nodes other than $k$;
they differ in the unit variables of $k$ and in the edges of $k$. Let
$\sI'$ and $\sJ'$ be the quantities $\sI$ and $\sJ$ computed from the
resampled configuration. Then
\[
I_k\le\sI+\sI',\qquad J_k\le\sJ+\sJ',
\]
and $(\sI',\sJ')$ has the same law as $(\sI,\sJ)$.
\end{lemma}
\begin{proof}
The edges of $k$ to units $l<k$ change with the type of $k$ although
their uniforms $U_{lk}$ are kept; these uniforms enter nothing else, so
they are independent of $\Hk$ and of the new type, and given $\Hk$ the
unit variables and edges of $k$ have the same conditional law in both
configurations. This gives the equality of laws.

Let $Y'$ be the outcomes of the resampled configuration; both configurations have the same $\Gk$ and the same unit variables at the nodes other than $k$, hence the same $Y_{-k}:=Y^{[\dd]}_{-k}$. For $i\ne k$, $|Y_i-Y_i'|\le\Delta_i+\Delta_i'$, and $|Y_k-Y_k'|\le Y^*_k+Y^{*\prime}_k$; this gives the first claim. For the second, for $i\ne k$, $|\tilde Y_i|\le Y^\sharp_{i\sm k}+\Delta_i+|\mu|$, so
\[
|Y_i-Y_i'|\big(|\tilde Y_i|+|\tilde Y_i'|\big)\le(\Delta_i+\Delta_i')\big(2Y^\sharp_{i\sm k}+2|\mu|+\Delta_i+\Delta_i'\big)\le2(Y^\sharp_{i\sm k}+|\mu|)(\Delta_i+\Delta_i')+2\Delta_i^2+2\Delta_i'^2 ,
\]
and for $i=k$, $(|Y_k|+|Y_k'|)(|Y_k|+|Y_k'|+2|\mu|)\le3(Y_k^2+Y_k'^2)+2\mu^2$.
\end{proof}

\subsection{Walk facts and power means}\label{sec:walk}
All statements here are pathwise, on $\Gk$; sums are over $l\ne k$ and $\dt_l$ abbreviates $\dt_{l\sm k}$ in this section and the next two. Let $\mathsf H:=\sum_{s\ge0}c_s(\Pk)^s$ with $c_s\ge0$ and mass $c_{\mathsf H}:=\sum_sc_s<\infty$; the kernels $\sK$ and $\sR^+$ are of this form. \begin{lemma}[Walk facts]\label{lem:F}
For a vector $\mathsf f\ge0$ on $V\sm\{k\}$ and a power $m\ge1$:
\begin{itemize}\itemsep1pt
\item[(F1)] $\sum_l\dt_l\,(\Pk\mathsf f)_l^m\le\sum_l\dt_l\mathsf f_l^m$ and $\sum_l\dt_l\,(\mathsf H\mathsf f)_l^m\le c_{\mathsf H}^m\sum_l\dt_l\mathsf f_l^m$.
\item[(F2)] $\sum_l\dt_l(Y^\sharp_{l\sm k})^m\le(3\mult^2)^m\sum_l\dt_l(\Yc^*_l)^m$ and $\sum_l\dt_l(\PY)_l^m\le\sum_l\dt_l(Y^\sharp_{l\sm k})^m$.
\item[(F3)] $\sum_l\dt_l\,\ub_l^m\le\cK^m\sum_l\dt_l^{1-m}$ and $\sum_l\dt_l\,(\ub^Y_l)^m\le\cK^m\sum_l\dt_l^{1-m}(Y^\sharp_{l\sm k})^m$.
\end{itemize}
\end{lemma}
\begin{proof}
(F1): at a non-isolated node, $((\Pk)^s\mathsf f)^m\le(\Pk)^s\mathsf f^m$ by Jensen, and $\sum_ld_{l\sm k}(\Pk\mathsf v)_l=\sum_l\sum_jA_{lj}\mathsf v_j=\sum_jd_{j\sm k}\mathsf v_j$ for $\mathsf v\ge0$, so by induction $\sum_l\dt_l((\Pk)^s\mathsf f)_l^m\le\sum_l\dt_l\mathsf f_l^m$ for every $s\ge0$ (isolated nodes contribute only at $s=0$). For $\mathsf H$, Jensen over $s$ with weights $c_s/c_{\mathsf H}$ gives $(\mathsf H\mathsf f)^m\le c_{\mathsf H}^{m-1}\sum_sc_s((\Pk)^s\mathsf f)^m$. (F2): the definition $\Ys=\sR^+\Yc^*_{-k}$, \eqref{eq:massH} and (F1) for $\sR^+$; then (F1) for $\Pk$. (F3): (F1) for $\sK$ with $\mathsf f=1/\dt$ and $\mathsf f=\Ys/\dt$.
\end{proof}
\noindent\emph{Power means.} For $a\ge0$ on $V\sm\{k\}$ and $p\ge1$: $(\Ak a)^p\le d_k^{p-1}\,\Ak a^p$ and $(Pa)_k^p\le(Pa^p)_k$.

\subsection{The graph: types, degrees, attachment sums}\label{sec:graphV}
This section does not involve the outcome model. Write $\mathcal B_k^{\rm unit}:=(\xi_k,X_k,\varepsilon_k,Y^{[0]}_k)$ for the unit variables of $k$. Let $\avg(a):=\frac1{N-1}\sum_{l\ne k}a_l$, $\bar g:=\avg_{l\ne k}g_l$ and $\hat g(x):=\avg_{l\ne k}w(x,\xi_l)$; the last two depend on the types of the other nodes only. Two elementary facts about a sum $\Xi$ of independent Bernoulli variables with mean $\mathsf p$ are used: $\E(c+\Xi)^s\le C_{s,c}(1+\mathsf p^s)$ for real $s\ge0$, and $\E[1/(1+\Xi)]=\int_0^1\E\,u^\Xi\,du\le\int_0^1e^{-\mathsf p(1-u)}du\le\min(1,1/\mathsf p)$.
\begin{lemma}[Graph facts]\label{lem:G}
\begin{itemize}\itemsep3pt
\item[(G0)] \emph{The type event.} Let $\Tk:=\{\hat g(\xi_k)\ge g_k/2\}$. Then $\Pb(\Tk^c\mid\xi_k)\le\exp(-(N-1)/(8\bar\kappa^2\E g^2))$.
\item[(G1)] \emph{Moments of $\bar g$.} $\E\bar g^{\,t}\le C_t$ for every $t\ge1$, with $C_t$ depending on $\E g^2$.
\item[(G2)] \emph{Degrees given the own type.} Given the unit variables of $l$, $d_{l\sm k}\sim\mathrm{Bin}(N-2,\rho g_l)$, with mean in $[\lambda g_l/2,\lambda g_l]$; in particular the degree depends on the unit variables of $l$ through $\xi_l$ only. Hence $\E[\dt_l^{-s}\mid\xi_l]\le C(\lambda g_l)^{-s}\le C\lambda^{-s}$ and $\E[\dt_l\mid\xi_l]\le1+\lambda g_l\le C\lambda g_l$. Let $\Bd_l:=\{\dt_l\ge\lambda g_l/8\}$; the node $l$ is called \emph{deficient} on the complement $\Bd_l^c$. Then
\[
g_l\le\frac{8\,\dt_l}\lambda+g_l\one_{\Bd_l^c},\qquad\Pb(\Bd_l^c\mid\xi_l)\le e^{-\lambda g_l/8},\qquad\E\big[g_l^{\,t}\one_{\Bd_l^c}\big]\le C_t\lambda^{-t}\quad(t>0).
\]
\item[(G3)] \emph{Attachment sums.} Given $\Hk$ and the unit variables of $k$, the $A_{kl}$ are independent Bernoulli$(p_l)$ with $p_l\le\rho\bar\kappa g_kg_l$. For $\Hk$-measurable $a\ge0$ and real $s\ge0$:
\begin{align*}
\text{(T1)}\quad&\E\big[d_k^s\,\Ak a\mid\Hk,\mathcal B_k^{\rm unit}\big]\le C(\lambda g_k)^{s+1}(1+\bar g^{\,s})\,\avg_l(g_la_l);\\
\text{(T3)}\quad&\E\big[(Pa)_k\mid\Hk,\mathcal B_k^{\rm unit}\big]\le4\bar\kappa\,\avg_l(g_la_l)\quad\text{on }\Tk ,
\end{align*}
where $\mathcal B_k^{\rm unit}:=(\xi_k,X_k,\varepsilon_k,Y^{[0]}_k)$.
\end{itemize}
\end{lemma}
\begin{proof}
(G0). For a variable $\zeta\ge0$ with mean $m_1$ and second moment $m_2$, $\E e^{-u\zeta}\le1-um_1+u^2m_2/2\le e^{-um_1+u^2m_2/2}$. For i.i.d.\ copies, $\Pb(\sum_{l\le n}\zeta_l\le nm_1/2)\le e^{n(-um_1/2+u^2m_2/2)}=e^{-nm_1^2/(8m_2)}$ at $u=m_1/(2m_2)$. Apply with $\zeta_l=w(x,\xi_l)$, $m_1=g(x)$, $m_2\le\bar\kappa^2g(x)^2\E g^2$.

(G1). Since $\rho w\le1$, $\rho g\le1$ and hence $g\le(N-1)/\lambda\le N$, so $\E g^j\le N^{j-2}\E g^2$ for $j\ge2$. Expand $\bar g^{\,t}$ for integer $t$ as an average over $t$-tuples; tuples whose index pattern has $s_1$ singletons and $r_2$ blocks of size at least two number at most $C_tN^{s_1+r_2}$ and contribute at most $N^{-t}\cdot N^{s_1+r_2}\cdot N^{t-s_1-2r_2}(\E g^2)^{r_2}=N^{-r_2}(\E g^2)^{r_2}$.

(G2). If $\lambda g_l\le8$ then $\Bd_l^c=\emptyset$ because $\dt_l\ge1$; otherwise Chernoff's lower-tail bound. The last claim is $\sup_xx^te^{-\lambda x/8}\le C_t\lambda^{-t}$.

(G3). (T1): $\E[d_k^sA_{kl}]=p_l\,\E(1+\sum_{l'\ne l}A_{kl'})^s\le p_lC(1+\mathsf p_k^s)$ with $\mathsf p_k:=\sum_lp_l\le\bar\kappa\lambda g_k\bar g$; and $\sum_lp_la_l\le\bar\kappa\lambda g_k\avg(g\,a)$; finally $1\le(\lambda g_k/g_0)^s$. (T3): $\E[A_{kl}/\max(d_k,1)]=p_l\,\E[1/(1+\sum_{l'\ne l}A_{kl'})]\le p_l\min(1,1/(\mathsf p_k-p_l))$, and $\mathsf p_k=\lambda\hat g(\xi_k)\ge\lambda g_k/2$ on $\Tk$. If $\lambda g_k\ge4$ this is at most $4p_l/(\lambda g_k)$ (since $p_l \le 1$); if $\lambda g_k<4$ it is at most $p_l\le4p_l/(\lambda g_k)$. Then $4p_l/(\lambda g_k)\le4\bar\kappa g_l/(N-1)$: the degree function of $k$ cancels.
\end{proof}

\subsection{Node moments, and the deficient-node argument}\label{sec:node}
Let $\mc$ denote a monomial in the four vectors $\ub$, $\ub^Y$, $\Ys$ and $\PY$ on $V\sm\{k\}$, that is, a vector of the form
\begin{align}
\label{eq-monomial-form}
\mc=\ub^{\,a_0}\,(\ub^Y)^{a_1}\,(\Ys)^{a_2}\,(\PY)^{a_3},\qquad a_0=0\text{ or }a_0\ge1,\qquad a_1,a_2,a_3\ge0 .
\end{align}
Call $D:=a_0+a_1$ its \emph{decay} and $Q:=a_1+a_2+a_3$ its \emph{degree}; the degree is assumed to be $0$ or at least $1$. Each factor $\ub$ or $\ub^Y$ is an average of inverse degrees along a walk and is worth $\lambda^{-1}$; outcome factors cost moments of the isolated outcomes.
\begin{lemma}[Node moments]\label{lem:N}
Let $\mc$ be a monomial of the form \eqref{eq-monomial-form} with decay $D$ and degree $Q<q$, and $l\ne k$. Then
\begin{align*}
\text{(unweighted)}\qquad&\E\,\mc_l\le C\lambda^{-D}(1+\sM_q);\\
\text{(weighted)}\qquad&\E\big[g_l^{1+\eta}\mc_l\big]\le C\lambda^{-D}(1+\sM_q)\qquad\text{for }0\le\eta\le\eta_0(Q,q),\ \eta_0>0 ,
\end{align*}
with $C$ depending on $(\mult,\bar\kappa,g_0,K_g)$ and on the exponents. By exchangeability each left side is the expectation of the average over $l\ne k$.
\end{lemma}
\begin{proof}
\emph{Unweighted.} Assume $Q\ge1$ (the case $Q=0$ is the same with only the first two factors below and $e_d=e_0=2$). Let $q_1:=\sqrt{Qq}\in(Q,q)$ and $\nu:=q/q_1>1$, $\nu':=\nu/(\nu-1)$. Put $e_j:=q_1/a_j$ for $j\in\{1,2,3\}$ with $a_j>0$, so $\sum_j1/e_j=Q/q_1=1/\nu$, and $e_d=e_0:=2\nu'$, so that $1/e_d+1/e_0+\sum_j1/e_j=1$. Write the integrand as
\[
\dt^{-(1-1/e_d)}\cdot\big[\dt^{1/e_0}\ub^{\,a_0}\big]\cdot\big[\dt^{1/e_1}(\ub^Y)^{a_1}\big]\cdot\big[\dt^{1/e_2}(\Ys)^{a_2}\big]\cdot\big[\dt^{1/e_3}(\PY)^{a_3}\big];
\]
the powers of $\dt$ cancel. By H\"older's inequality for the average over $l$ with exponents $(e_d,e_0,e_1,e_2,e_3)$, then (F1)--(F3),
\begin{multline*}
\avg(\cdots)\le\big(\avg\dt^{-(e_d-1)}\big)^{\frac1{e_d}}\big(C\avg\dt^{\,1-a_0e_0}\big)^{\frac1{e_0}}\\
\times\big(C\avg\dt^{\,1-q_1}(\Ys)^{q_1}\big)^{\frac1{e_1}}\big(C\avg\dt\,(\Yc^*)^{q_1}\big)^{\frac1{e_2}+\frac1{e_3}},
\end{multline*}
where $a_0e_0\ge1$ if $a_0\ge1$ (and for $a_0=0$ the second factor is $\avg\dt$). For the third factor, H\"older with $(\nu',\nu)$ and (F2):
\[
\avg\dt^{\,1-q_1}(\Ys)^{q_1}=\avg\big[\dt^{-(q_1-1+1/\nu)}\cdot\dt^{1/\nu}(\Ys)^{q_1}\big]\le\big(\avg\dt^{-s_1}\big)^{1/\nu'}\big(C\avg\dt\,(\Yc^*)^{q}\big)^{1/\nu},
\]
with $s_1:=(q_1-1+\tfrac1\nu)\nu'$.
All exponents on the averages now sum to one, so the expectation of the product is at most the product of the expectations raised to those exponents. By (G2), $\E\avg\dt^{-s}\le C\lambda^{-s}$, $\E\avg\dt\le C\lambda$, and $\E\avg\dt\,(\Yc^*)^{q'}=\E[\dt_l(\Yc^*_l)^{q'}]\le\lambda\,\E[(1+g_1)\cdot(\Yc^*_1)^{q'}]\le\lambda(2+\sM_q)$ for $q'\le q$: given $\xi_l$, the degree $d_{l\sm k}$ is independent of the other unit variables of $l$, and $\Yc^*_l$ is a function of the unit variables of $l$. The power of $\lambda$ is
\[
-\Big(1-\frac1{e_d}\Big)+\Big(\frac1{e_0}-a_0\Big)+\frac1{e_1}\Big(-\frac{s_1}{\nu'}+\frac1\nu\Big)+\frac1{e_2}+\frac1{e_3}=-1+\Big(\frac1{e_d}+\frac1{e_0}+\sum_j\frac1{e_j}\Big)-a_0-a_1 ,
\]
since $-s_1/\nu'+1/\nu=1-q_1$ and $q_1/e_1=a_1$. This equals $-(a_0+a_1)=-D$.

Since all the exponents on the averages are at most one and sum to one, and the factors involving $\Yc^*$ carry total exponent at most one, the constant multiplies $(1+\sM_q)$ at most to the first power.

\emph{Weighted, main part.} By (G2), $g_l^{1+\eta}\le8g_l^\eta\dt_l/\lambda+g_l^{1+\eta}\one_{\Bd_l^c}$. For the first term, with $q_1,\nu,\nu'$ and $e_j$ as in the unweighted case and $e_d=e_0=2\nu'$ (if $Q=0$: $e_d=e_0=2$), write
\[
g^\eta\dt\cdot\mc=\big[g^\eta\dt^{1/e_d}\big]\cdot\big[\dt^{1/e_0}\ub^{\,a_0}\big]\cdot\big[\dt^{1/e_1}(\ub^Y)^{a_1}\big]\cdot\big[\dt^{1/e_2}(\Ys)^{a_2}\big]\cdot\big[\dt^{1/e_3}(\PY)^{a_3}\big],
\]
the powers of $\dt$ summing to one. By H\"older for the average over $l$ and (F1)--(F3), exactly as in the unweighted case,
\begin{multline*}
\avg(g^\eta\dt\,\mc)\le\big(\avg\dt\,g^{\eta e_d}\big)^{\frac1{e_d}}\big(C\avg\dt^{\,1-a_0e_0}\big)^{\frac1{e_0}}\\
\times\Big[\big(\avg\dt^{-s_1}\big)^{\frac1{\nu'}}\big(C\avg\dt\,(\Yc^*)^q\big)^{\frac1\nu}\Big]^{\frac1{e_1}}\big(C\avg\dt\,(\Yc^*)^{q_1}\big)^{\frac1{e_2}+\frac1{e_3}}.
\end{multline*}
The exponents sum to one. By (G2), $\E\avg\dt\,g^{\eta e_d}\le C\lambda\,\E[(1+g_1)\cdot g_1^{2\eta\nu'}]\le C\lambda(1+K_g)$ provided $1+2\eta\nu'\le4$; this defines $\eta_0:=3/(2\nu')$ (and $\eta_0:=\frac34$ if $Q=0$). The power of $\lambda$ is $\frac1{e_d}+(\frac1{e_0}-a_0)+(\frac1{e_1}-a_1)+\frac1{e_2}+\frac1{e_3}=1-D$, and the prefactor $8/\lambda$ gives $\lambda^{-D}$.

\emph{Weighted, deficient part.} Take $t'>1$ with $Qt'<q$ and $t$ its conjugate. By H\"older, (G2) and the unweighted bound applied to the monomial $\mc^{\,t'}$,
\[
\E\big[g_l^{1+\eta}\one_{\Bd_l^c}\mc_l\big]\le\big(\E[g_l^{(1+\eta)t}\one_{\Bd_l^c}]\big)^{1/t}\big(\E\,\mc_l^{\,t'}\big)^{1/t'}\le C\lambda^{-(1+\eta)}\cdot\lambda^{-D}(1+\sM_q)^{1/t'} .
\]
\end{proof}

\begin{lemma}[One attachment sum]\label{lem:W}
Let $\mc$ be a monomial of the form \eqref{eq-monomial-form} with decay $D$ and degree $Q<q$, $s\ge0$ real, and $\psi_k\ge0$ a function of the unit variables of $k$. Then
\begin{align*}
&\E\big[\psi_k\,d_k^s\,\Ak\mc\big]\le C\,\E\big[\psi_1\,g_1^{s+1}\big]\,\lambda^{s+1-D}\,(1+\sM_q),\\
&\E\big[\psi_k\,(P\mc)_k\,\one_{\Tk}\big]\le C\,\E\psi_1\,\lambda^{-D}\,(1+\sM_q).
\end{align*}
\end{lemma}
\begin{proof}
By (T1), and since the unit variables of $k$ are independent of $\Hk$, the first left side is at most $C\lambda^{s+1}\E[\psi_1g_1^{s+1}]\cdot\E[(1+\bar g^{\,s})\avg_l(g_l\mc_l)]$. Choose $\delta>0$ with $Q(1+\delta)<q$ and $\delta\le\eta_0(Q(1+\delta),q)$. By H\"older, (G1), Jensen and exchangeability,
\[
\E\big[(1+\bar g^{\,s})\avg_l(g_l\mc_l)\big]\le\|1+\bar g^{\,s}\|_{(1+\delta)/\delta}\,\big(\E[g_l^{1+\delta}\mc_l^{1+\delta}]\big)^{\frac1{1+\delta}}\le C\lambda^{-D}(1+\sM_q),
\]
by Lemma~\ref{lem:N} for the monomial $\mc^{1+\delta}$ with $\eta=\delta$. The second claim is (T3) and Lemma~\ref{lem:N} with $\eta=0$.
\end{proof}

\subsection{Proof of Proposition~\ref{prop:V}}\label{sec:Vproof}
\begin{lemma}[Crude bound off the type event]\label{lem:crudeV}
For every realization, $\cY\le4\mult^2\sum_j\Yc^*_j$. Hence for $1\le p<q$, $\ \E[\cY^p\one_{\Tk^c}]\le C(1+\E(\Yc^*_1)^q)\,e^{-cN}=:\eN$.
\end{lemma}
\begin{proof}
Entries of $\sR^+$ are at most its mass, which is at most $3\mult^2$ by \eqref{eq:massH}, so every entry of $\Ys$ is at most $3\mult^2\sum_j\Yc^*_j$, and $\cY$ is $\Yc^*_k$ plus one average of such entries. Then $(\sum_j\Yc^*_j)^p\le N^p\avg_j(\Yc^*_j)^p$, and by H\"older with exponents $(q/p,(1-p/q)^{-1})$ and (G0), $\E[\avg_j(\Yc^*_j)^p\one_{\Tk^c}]\le(\E(\Yc^*_1)^q)^{p/q}\,\Pb(\Tk^c)^{1-p/q}$, with $\Pb(\Tk^c)\le e^{-(N-1)/(8\bar\kappa^2\E g^2)}$. The power $N^p$ is absorbed by the exponential.
\end{proof}
The pathwise inputs are Lemmas~\ref{lem:att} and \ref{lem:IJ} and the power means of Section~\ref{sec:walk}. In addition, for conjugate $a,b>1$, vectors $u,v\ge0$, exponents $p\ge1, p_2>0$ with $pa\ge1$, $p_2b\ge1$, and an integer $j\ge1$ (the scale $\lambda^{-j}$ of $u$), Young's inequality $xy\le x^a+y^b$ and the power mean give
\begin{align}
(\Ak u)^p\,(Pv)_k^{p_2}&=\Big(\frac{d_k}{\lambda^j}\Big)^p\big(\lambda^j(Pu)_k\big)^p(Pv)_k^{p_2}\le\Big(\frac{d_k}{\lambda^j}\Big)^p\Big[\lambda^{jpa}(Pu^{pa})_k+(Pv^{p_2b})_k\Big]\notag\\
&=\lambda^{jp(a-1)}\,d_k^{p-1}\,\Ak u^{pa}+\lambda^{-jp}\,d_k^{p-1}\,\Ak v^{p_2b}\label{eq:young}
\end{align}
(both sides vanish if $d_k=0$). Throughout, $b$ is taken so close to one that all degrees stay below $q$, and $\lesssim$ hides constants and factors $(1+\sM_q)$. Every term below is an instance of Lemma~\ref{lem:W}. The constants depend on the outcome model only through $\gp\le1+\mult$, $\cK\le\mult$, the mass of $\sR^+$, which is at most $3\mult^2$, and the constant $\mult$ of Lemma~\ref{lem:att}(c).

\medskip
\textit{Proof of Proposition~\ref{prop:V}.}
\paragraph{(a).} $\E(Y^*_1)^p=\E(Y^*_k)^p\le\mult^p\,\E\cY^p$ and $\cY^p\le2^{p-1}\big((\Yc^*_k)^p+(P(\Ys)^p)_k\big)$. On $\Tk$, Lemma~\ref{lem:W} with $\psi\equiv1$, $D=0$, $Q=p$. Off $\Tk$, by Lemma~\ref{lem:crudeV} the contribution is at most $\eN$. In (b) and (c) an average $(P\,\cdot)_k$ occurs alone only inside $\E\cY^p$, which is covered by (a); every other term is an attachment sum $\Ak(\cdot)$, for which the first bound of Lemma~\ref{lem:W} holds without the event $\Tk$.

\paragraph{(b).} By Lemma~\ref{lem:att}(c),(d) with $\psi=\one$, $\ \sI^p\le C\big(\cY^p+\cY^p(\Ak\ub)^p+(\Ak(\ub\,\PY))^p\big)$.
\begin{enumerate}\itemsep2pt
\item $\E\cY^p\lesssim1$ by (a).
\item $(\Ak(\ub\,\PY))^p\le d_k^{p-1}\Ak(\ub^p(\PY)^p)$: $s=p-1$, $D=p$, $Q=p$: at most $C\,\E g^p\,\lambda^{p-p}$.
\item $(\Yc^*_k)^p(\Ak\ub)^p\le(\Yc^*_k)^pd_k^{p-1}\Ak\ub^p$: $\psi_k=(\Yc^*_k)^p$, $s=p-1$, $D=p$, $Q=0$: at most $C\,\E[g_1^p\cdot(\Yc^*_1)^p]$.
\item $(P\Ys)_k^p(\Ak\ub)^p$: by \eqref{eq:young} with $u=\ub$, $v=\Ys$, $p_2=p$, $j=1$. First term: $\lambda^{p(a-1)}\cdot C\E g^p\lambda^{p-pa}$ ($s=p-1$, $D=pa$, $Q=0$). Second: $\lambda^{-p}\cdot C\E g^p\lambda^{p}$ ($D=0$, $Q=pb<q$). Total $\lesssim\E g^p$.
\end{enumerate}
\paragraph{(c).} By Lemma~\ref{lem:att}(d) with $\psi=\Ys$ and $\psi=\one$, (e) and (c),
\[
\sJ^2\le C\Big[\cY^2(\Ak\ub^Y)^2+\big(\Ak(\ub^Y\PY)\big)^2+\mu^2\sI^2+\cY^4(\Ak\ub^2)^2+\big(\Ak(\ub^2(\PY)^2)\big)^2+\cY^4+\mu^4\Big],
\]
and $\mu^4\le\E Y_1^4\lesssim1$ by (a). Here $s=1$ in every use of Lemma~\ref{lem:W}.
\begin{enumerate}\itemsep2pt
\item $\mu^2\E\sI^2$ and $\E\cY^4$: by (a), (b).
\item $(\Ak(\ub^Y\PY))^2\le d_k\Ak((\ub^Y)^2(\PY)^2)$: $D=2$, $Q=4$: at most $C\E g^2\lambda^{2-2}$.
\item $(\Ak(\ub^2(\PY)^2))^2\le d_k\Ak(\ub^4(\PY)^4)$: $D=4$, $Q=4$: at most $C\E g^2\lambda^{-2}$.
\item $(\Yc^*_k)^2(\Ak\ub^Y)^2\le(\Yc^*_k)^2d_k\Ak(\ub^Y)^2$: $\psi_k=(\Yc^*_k)^2$, $D=2$, $Q=2$: at most $C\E[g_1^2\cdot(\Yc^*_1)^2]$.
\item $(P\Ys)_k^2(\Ak\ub^Y)^2$: \eqref{eq:young} with $p=p_2=2$, $a=b=2$, $j=1$, $u=\ub^Y$, $v=\Ys$: $\lambda^{2}d_k\Ak(\ub^Y)^4+\lambda^{-2}d_k\Ak(\Ys)^4$, with $(D,Q)=(4,4)$ and $(0,4)$; the sizes are $\lambda^2\cdot C\E g^2\lambda^{-2}$ and $\lambda^{-2}\cdot C\E g^2\lambda^{2}$.
\item $(\Yc^*_k)^4(\Ak\ub^2)^2\le(\Yc^*_k)^4d_k\Ak\ub^4$: $\psi_k=(\Yc^*_k)^4$, $D=4$, $Q=0$: at most $C\E[g_1^2\cdot(\Yc^*_1)^4]\lambda^{-2}$.
\item $(P\Ys)_k^4(\Ak\ub^2)^2$: \eqref{eq:young} with $u=\ub^2$, $v=\Ys$, $p=2$, $p_2=4$, $j=2$: $\lambda^{4(a-1)}d_k\Ak\ub^{4a}+\lambda^{-4}d_k\Ak(\Ys)^{4b}$, with $(D,Q)=(4a,0)$ and $(0,4b)$; the sizes are $\lambda^{4a-4}\cdot C\E g^2\lambda^{2-4a}$ and $\lambda^{-4}\cdot C\E g^2\lambda^{2}$, each $C\E g^2\lambda^{-2}$.
\end{enumerate}
Collecting: (b) is at most $C(1+\E[g_1^p\cdot(\Yc^*_1)^p])(1+\sM_q)$ and (c) at most $C(1+\E[g_1^2\cdot(\Yc^*_1)^4])(1+\sM_q)^2$, plus $\eN$. This proves (a)--(c). \qed

\section{Proofs for Section~\ref{sec:dkw}}\label{app:dkw}

\subsection{Setting and conventions}\label{app:dkw-set}
The graph is as in Section~\ref{sec:graph}. This appendix uses the
conditions on the graph only through the following row-moment condition,
for $q=2$: for an integer $q\ge2$,
\[
(\mathrm W_q)\qquad\E\big[w(x,\xi_1)^s\big]\le\kappa_s\,g(x)^s\quad
\text{for all }x,\ s\in\{2,q\},\qquad\text{and}\qquad
\|g\|_q:=\big(\E g(\xi_1)^q\big)^{1/q}<\infty .
\]
Under Assumption~\ref{ass:graph}, $(\mathrm W_2)$ holds with
$\kappa_2=\bar\kappa^2\E g^2\le\bar\kappa^2K_g^{1/2}$ and
$\|g\|_2\le K_g^{1/4}$. The bounds $g\ge g_0$ and $\rho w\le1$ are used
only in Proposition~\ref{prop:D}(ii), and no lower bound on $\lambda$ is
used.

The outcomes follow \eqref{eq:model} under (L1), with multiplier
$\mult$, and Assumption~\ref{ass:noise} holds: the $\varepsilon_i$ are
i.i.d., independent of the edge variables and of the other unit
variables $(\xi_i,X_i,Y^{[0]}_i)$, with a density bounded by $p_{\max}$.
Until Section~\ref{app:dkw-unb} the transmission functions satisfy
\begin{itemize}
\item[(B)] every $h_r$ and $h^-_r$ is $1$-Lipschitz and bounded by $B$
in norm.
\end{itemize}
No moment of the inputs or of the noise is needed. The conventions for
vector-valued states are those of Appendix~\ref{app:verify}. $C$ denotes
constants depending only on $(\mult,B,p_{\max})$ and on the graph through
$(\kappa_2,\|g\|_2,g_0)$.

\emph{Sampling.} As in Appendix~\ref{app:be}, by exchangeability we may
and do take the sample to be a uniformly random subset $S$ of size $n$,
independent of everything else; $F_S$ denotes the empirical distribution
function of $(Y_i)_{i\in S}$, which has the law of $F_n$.

\emph{Blocks and resampling.} The blocks
$\mathcal B_k=(\xi_k,X_k,\varepsilon_k,Y^{[0]}_k,(U_{kl})_{l>k})$ are
independent and $Y$ is a function of them. $Y^{(k)}$ denotes the outcomes
when $\mathcal B_k$ is replaced by an independent copy; primes denote
quantities after resampling. For a level $t$, the \emph{crossing count}
is
\[
C_k(t):=\#\big\{i:\ \one\{Y_i\le t\}\ne\one\{Y_i^{(k)}\le t\}\big\}.
\]

\emph{The graph without $k$.} We use the notation of
Section~\ref{sec:att}: $G_{-k}$ is the graph on $V\sm\{k\}$, with
degrees $d_{l\sm k}$, $\tilde d_{l\sm k}:=\max(d_{l\sm k},1)$, walk
matrix $\Pk$, $\Rb=\sum_{t\ge0}\bar\gamma^t(\Pk)^t$,
$\sLm=\bar L_1\Pk+\bar L_2I$, and kernels $\sK_0:=0$,
$\sK_r:=\Rb(I+\sLm\sK_{r-1})$, $\sK:=\sK_{\dd}$. Each kernel is a power
series in $\Pk$ with nonnegative coefficients, and the rows of $\sK$ sum
to at most $c_{\mathsf K}\le\mult$. For $l\ne k$ let
$\vartheta_l:=A_{lk}/(d_{l\sm k}+1)$, the weight of $k$ in the average of
$l$, and $\vartheta_l'$ the same after resampling. The graph $G_{-k}$
involves no edge of $k$, so it is the same before and after resampling.

\subsection{A noise-free bound on each change}\label{sec:path}
\begin{lemma}[Pathwise bound]\label{lem:path}
For every $i\ne k$ and all values of the noises,
\[
|Y_i-Y_i^{(k)}|\le D_i:=2B(\bar\gamma+\bar L)\,\big[\sK(\vartheta+\vartheta')\big]_i .
\]
$D_i$ is a function of the types and the edge variables only.
\end{lemma}
\begin{proof}
Let $Y^{[r]}_{-k}$ be the rounds computed on $G_{-k}$ with the same inputs and noises, and $\Delta^{[r]}_l:=|Y^{[r]}_l-Y^{[r]}_{l\sm k}|$ for $l\ne k$; $\Delta^{[0]}=0$. For $l\ne k$, the same-round aggregate of $l$ in $G$ is $a_l=(1-\vartheta_l)(\Pk h_r(Y^{[r]}))_l+\vartheta_lh_r(Y^{[r]}_k)$ (if $A_{lk}=0$ this is $(\Pk h_r(Y^{[r]}))_l$; if $A_{lk}=1$ and $d_{l\sm k}=0$ then $\vartheta_l=1$ and $a_l=h_r(Y^{[r]}_k)$). By (B), $|a_l-(\Pk h_r(Y^{[r]}))_l|\le2B\vartheta_l$, and $|(\Pk h_r(Y^{[r]}))_l-a_{l\sm k}|\le(\Pk\Delta^{[r]})_l$. The lagged aggregate is treated in the same way, with $Y^{[r-1]}$ and gain $\bar L_1$, and the own previous state of $l$ changes by $\Delta^{[r-1]}_l$. So (L1) gives
\[
\Delta^{[r]}\le\bar\gamma\big(\Pk\Delta^{[r]}+2B\vartheta\big)+\bar L_1\big(\Pk\Delta^{[r-1]}+2B\vartheta\big)+\bar L_2\,\Delta^{[r-1]},
\]
and hence
\[
\Delta^{[r]}\le\Rb\big(\sLm\,\Delta^{[r-1]}+2B(\bar\gamma+\bar L)\vartheta\big),
\]
by iterating the first inequality in $\Delta^{[r]}$ (which is bounded, and $\bar\gamma^t(\Pk)^t\Delta^{[r]}\to0$). By induction $\Delta^{[r]}\le2B(\bar\gamma+\bar L)\sK_r\vartheta$. The same argument for the resampled configuration gives $|Y^{(k)}-Y^{[\dd]}_{-k}|\le2B(\bar\gamma+\bar L)\sK\vartheta'$, since the rounds on $G_{-k}$ are unchanged by resampling. Add. (What unit $k$ itself transmits, in any round and in either configuration, is bounded by $B$; nothing else about its own states is used.)
\end{proof}
\noindent Put $\Dk:=\sum_{i\ne k}D_i$, the noise-free total spillover of unit $k$.

\begin{lemma}[Graph form]\label{lem:graph}
Let $u_l:=[\sK(1/\tilde d_{-k})]_l$, a weighted average of the inverse degree along walks on $G_{-k}$ started at $l$ (in the equilibrium case, $u_l=\sum_{t\ge0}\bar\gamma^t\,\E_l[1/\tilde d_{-k}(X_t)]$). Then
\[
\Dk\le2B(\bar\gamma+\bar L)\sum_{l\ne k}(A_{lk}+A'_{lk})\,u_l\ \le\ C_B\cdot\frac{d_k+d_k'}{\min_{i\ne k}\tilde d_{i\sm k}}\ \le\ C_B\,(d_k+d_k'),
\]
where $C_B:=2B(\bar\gamma+\bar L)\,c_{\mathsf K}\le2B\,\mult(1+\mult)$.
\end{lemma}
\begin{proof}
$\Dk=2B(\bar\gamma+\bar L)\sum_lc_l(\vartheta_l+\vartheta_l')$ with $c_l=\sum_i\sK_{il}$. Since $\tilde d_{i\sm k}P_{ij\sm k}=A_{ij}$ is symmetric, $\tilde d_{i\sm k}((\Pk)^t)_{il}=\tilde d_{l\sm k}((\Pk)^t)_{li}$ for every $t$, hence $\tilde d_{i\sm k}\sK_{il}=\tilde d_{l\sm k}\sK_{li}$, so $c_l=\tilde d_{l\sm k}\sum_i\sK_{li}/\tilde d_{i\sm k}=\tilde d_{l\sm k}\,u_l$. And $\vartheta_l\le A_{lk}/\tilde d_{l\sm k}$. This gives the first inequality. The second: $u_l\le\max_i(1/\tilde d_{i\sm k})\sum_i\sK_{li}\le c_{\mathsf K}\max_i(1/\tilde d_{i\sm k})$. The third: $\tilde d_{-k}\ge1$.
\end{proof}
The first bound says: the spillover of $k$ is at most the sum, over its neighbors before and after, of the typical inverse degree seen from that neighbor. Only \emph{lower} bounds on degrees are needed to make it small; no upper bound on the graphon enters.

\subsection{Moments of the noise-free spillover}\label{app:dkw-mom}
Recall $C_B=2B(\bar\gamma+\bar L)c_{\mathsf K}$ from Lemma~\ref{lem:graph}; in the equilibrium case $C_B=2B\bar\gamma/(1-\bar\gamma)$. The statements below hold for every depth, with this constant, which is at most $2B\,\mult(1+\mult)$ because $\bar\gamma<1$, $\bar L\le\mult$ and $c_{\mathsf K}\le\mult$.
\begin{proposition}\label{prop:D}
Assume $(\mathrm W_q)$.
\begin{enumerate}\itemsep2pt
\item[(i)] For every $\lambda$: $\ \|\Dk\|_q\le2C_B\big(q+\lambda\,\kappa_q^{1/q}\|g\|_q\big)$.
\item[(ii)] If $g\ge g_0>0$, $\rho w\le1$, $\lambda\ge C_*\log N$ with $C_*g_0\ge15(q+1)$, and $N\ge N_0(\kappa_2,C_*)$:
\[
\|\Dk\|_q\le\frac{10\,C_B}{g_0}\Big(\frac q\lambda+\kappa_q^{1/q}\|g\|_q\Big)+4C_B .
\]
\end{enumerate}
Consequently $\|\Dk\|_q\le C\,(q+\|g\|_q)\,\omega_N$ with $C$ depending on $B,\mult,g_0,\kappa_q$, where $\omega_N=1$ in case (ii) and $\omega_N=\max(1,\lambda)\le C_*\log N$ otherwise.
\end{proposition}
\begin{proof}
\emph{Degree moments.} Given the types, $d_k$ is a sum of independent Bernoulli variables with total mean $\mu_k=\sum_{l\ne k}\min(1,\rho w(\xi_k,\xi_l))\le\rho\sum_{l\ne k}w(\xi_k,\xi_l)$ (with equality when $\rho w\le1$). A Bernoulli($p$) variable is dominated in the convex order by a Poisson($p$) variable, the convex order is preserved by independent sums, and $x\mapsto x^q$ is convex on $[0,\infty)$; so $\E[d_k^q\mid\text{types}]\le\E\,\mathrm{Pois}(\mu_k)^q\le(q+\mu_k)^q$, where the last inequality follows from the Stirling-number expansion of Poisson moments as in Step~3 of Lemma~\ref{lem:cross} below. By Minkowski's inequality and $(\mathrm W_q)$, $\|\mu_k\|_q\le\lambda\,\|w(\xi_1,\xi_2)\|_q\le\lambda\,\kappa_q^{1/q}\|g\|_q$. Hence
\begin{equation}\label{eq:deg}
\|d_k\|_q\le q+\lambda\,\kappa_q^{1/q}\|g\|_q,
\end{equation}
and $d_k'$ has the same law.

(i) By the last bound of Lemma~\ref{lem:graph} and \eqref{eq:deg}.

(ii) Let $\mathcal D_{-k}:=\{d_{i\sm k}\ge\lambda g_0/5\ \text{for all }i\ne k\}$, a degree event. On $\mathcal D_{-k}$, Lemma~\ref{lem:graph} gives $\Dk\le(5C_B/g_0)(d_k+d_k')/\lambda$; off $\mathcal D_{-k}$, $\Dk\le2C_BN$. For the probability of $\mathcal D_{-k}^c$, fix $i\ne k$. Because $\rho w\le1$, the conditional mean of $d_{i\sm k}$ given the types is $\mu_{i\sm k}=\rho\sum_{j\ne i,k}w(\xi_i,\xi_j)$. Given $\xi_i=x$, the variables $w(x,\xi_j)$, $j\ne i,k$, are i.i.d., nonnegative, with mean $g(x)$ and second moment at most $\kappa_2g(x)^2$. For independent nonnegative $\zeta_j$, $\Pb(\sum\zeta_j\le\sum\E\zeta_j-s)\le\exp(-s^2/(2\sum\E\zeta_j^2))$ \citep{maurer2003bound}. With $s=(N-2)g(x)/2$ this gives $\Pb(\mu_{i\sm k}<\rho(N-2)g_i/2)\le e^{-(N-2)/(8\kappa_2)}$. On the complement, $\mu_{i\sm k}\ge0.45\,\lambda g_0$ for $N\ge11$, and the Chernoff bound $\Pb(d_{i\sm k}\le(1-\delta)\mu_{i\sm k}\mid\text{types})\le e^{-\delta^2\mu_{i\sm k}/2}$ with $(1-\delta)0.45=0.2$ gives $\Pb(d_{i\sm k}<\lambda g_0/5\mid\text{types})\le e^{-\lambda g_0/15}$. So $\Pb(\mathcal D_{-k}^c)\le N(e^{-(N-2)/(8\kappa_2)}+e^{-\lambda g_0/15})\le2N^{1-C_*g_0/15}$ for $N\ge N_0$. Therefore
\[
\E\Dk^q\le\Big(\frac{5C_B}{g_0}\Big)^q\E\Big(\frac{d_k+d_k'}\lambda\Big)^q+(2C_BN)^q\cdot2N^{1-C_*g_0/15},
\]
and the last term is at most $2(2C_B)^q$ when $C_*g_0\ge15(q+1)$. Take $q$th roots and use \eqref{eq:deg}.
\end{proof}

\subsection{From the spillover to crossing counts}\label{sec:cross}
\begin{lemma}[Joint anti-concentration]\label{lem:vol}
Let $J$ be a set of nodes and $\mathcal H_J$ the $\sigma$-field of everything except $(\varepsilon_i)_{i\in J}$. For $t\in\mathbb R$ and $\mathcal H_J$-measurable widths $\varrho_i\ge0$,
\[
\Pb\big(|Y_i-t|\le\varrho_i\ \text{for all }i\in J\ \big|\ \mathcal H_J\big)\le\prod_{i\in J}4\,p_{\max}\,\varrho_i .
\]
\end{lemma}
\begin{proof}
The earlier rounds do not involve the noises $\varepsilon$, so the
lagged aggregates $b_i$ and the own previous states $c_i$ entering the
last round are $\mathcal H_J$-measurable. Fix a realization of
$\mathcal H_J$. For $y\in\R^J$ consider the last round with the
outcomes of the nodes in $J$ held at the values $y$: the system
\[
Y^y_l=\varphi_{\dd}\big(X_l,(Ph_{\dd}(Y^y))_l,b_l,c_l\big)+\varepsilon_l
\quad(l\notin J),\qquad Y^y_i:=y_i\quad(i\in J),
\]
in the unknowns $(Y^y_l)_{l\notin J}$. Its right side is a
$\bar\gamma$-contraction in the supremum norm, so it has a unique
solution, which is a function of $y$ and of $\mathcal H_J$. We say that
$J$ is \emph{clamped} at $y$; the same idea is used in Appendix~\ref{app:joint}. Let
\[
M_i(y):=\varphi_{\dd}\big(X_i,(Ph_{\dd}(Y^y))_i,b_i,c_i\big),\qquad i\in J,
\]
be the response of $i$ to the clamped system. Since the last round of
the original system has a unique solution, $Y_J=y$ if and only if
$y_i=M_i(y)+\varepsilon_i$ for all $i\in J$, that is, if and only if
$\varepsilon_J=\Psi(y):=y-M(y)$.

If the clamped values change from $y$ to $y'$, the solution on the other
nodes changes by $\delta$ with
$\|\delta\|_\infty\le\bar\gamma\max(\|\delta\|_\infty,\|y-y'\|_\infty)$,
hence $\|\delta\|_\infty\le\bar\gamma\|y-y'\|_\infty$, and then
$\|M(y)-M(y')\|_\infty\le\bar\gamma\|y-y'\|_\infty$. So $\Psi$ is
$(1+\bar\gamma)$-Lipschitz in $\ell^\infty$. For a cube $Q$ of side $s$,
$\{Y_J\in Q\}\subset\{\varepsilon_J\in\Psi(Q)\}$ and $\Psi(Q)$ lies in a
cube of side at most $2s$, of probability at most $(2p_{\max}s)^{|J|}$
by Assumption~\ref{ass:noise}. The box
$\prod_i[t-\varrho_i,t+\varrho_i]$ is covered by
$\prod_i(2\varrho_i/s+1)$ such cubes; let $s\to0$.
\end{proof}
No differentiability is used, and $|J|$ is arbitrary.

\begin{lemma}[Crossing counts]\label{lem:cross}
For every $t$, $k$ and every integer $q\ge1$,
\[
\|C_k(t)\|_q\le1+q+4\,p_{\max}\,\|\Dk\|_q .
\]
More precisely, $C_k(t)\le1+W_k(t)$ with $W_k(t)=\sum_{i\ne k}\one\{|Y_i-t|\le D_i\}$, and with $\mathcal H^{(k)}$ the $\sigma$-field generated by the types, the inputs, the baselines, the edge variables before and after resampling, and $\varepsilon_k,\varepsilon_k'$,
\begin{equation}\label{eq:condW}
\E\big[W_k(t)^q\mid\mathcal H^{(k)}\big]\le\big(q+4\,p_{\max}\Dk\big)^q .
\end{equation}
\end{lemma}
\begin{proof}
If $i\ne k$ crosses $t$ then $|Y_i-t|\le|Y_i-Y_i^{(k)}|\le D_i$ by
Lemma~\ref{lem:path}. So $C_k(t)\le1+W$ with
\[
W:=\sum_{i\ne k}\zeta_i,\qquad\zeta_i:=\one\{|Y_i-t|\le D_i\}.
\]
Let $\mathcal H^{(k)}$ be generated by the types, the inputs $X$, the
baselines, the edge variables before and after resampling, and
$\varepsilon_k,\varepsilon_k'$; the $D_i$ are
$\mathcal H^{(k)}$-measurable.

\emph{Step 1: joint probabilities.} Let $i_1,\dots,i_m\ne k$ be
distinct and $J:=\{i_1,\dots,i_m\}$. The $\sigma$-field generated by
$\mathcal H^{(k)}$ and the noises $\varepsilon_l$, $l\notin J$,
is the $\sigma$-field $\mathcal H_J$ of Lemma~\ref{lem:vol}, enlarged by
variables of the resampled configuration that are independent of
$(\varepsilon_i)_{i\in J}$; the widths $D_i$ are measurable with respect
to it. Lemma~\ref{lem:vol} and the tower property give
\[
\E\big[\zeta_{i_1}\cdots\zeta_{i_m}\mid\mathcal H^{(k)}\big]
\le\prod_{j=1}^m4\,p_{\max}D_{i_j}.
\]

\emph{Step 2: factorial moments.} For a sum of indicators, the falling
factorial $(W)_m:=W(W-1)\cdots(W-m+1)$ is the number of ordered
$m$-tuples of distinct indices at which all the indicators equal one:
\[
(W)_m=\sum_{(i_1,\dots,i_m)\ \mathrm{distinct}}
\zeta_{i_1}\cdots\zeta_{i_m}.
\]
(If exactly $v$ of the indicators equal one, both sides are
$v(v-1)\cdots(v-m+1)$.) By Step~1, and since removing the restriction to
distinct indices only adds nonnegative terms,
\[
\E\big[(W)_m\mid\mathcal H^{(k)}\big]\le\sum_{(i_1,\dots,i_m)}
\prod_{j=1}^m4\,p_{\max}D_{i_j}=\Big(4\,p_{\max}\sum_{i\ne k}D_i\Big)^m
=\mu^m,\qquad\mu:=4\,p_{\max}\,\Dk .
\]
These are the factorial moments of a Poisson variable with mean $\mu$.

\emph{Step 3: ordinary moments.} For integers $q\ge1$ and $x\ge0$,
\[
x^q=\sum_{m=1}^qS(q,m)\,(x)_m,
\]
where the Stirling number $S(q,m)\ge0$ is the number of partitions of a
set of $q$ elements into $m$ nonempty blocks. Hence
\[
\E\big[W^q\mid\mathcal H^{(k)}\big]\le\sum_{m=1}^qS(q,m)\,\mu^m .
\]
A partition into $m$ blocks is determined by the smallest elements of
its blocks, which form a set of $m$ elements, and by the block to which
each of the other $q-m$ elements belongs; so
$S(q,m)\le\binom qm m^{q-m}\le\binom qmq^{q-m}$, and by the binomial
theorem
\[
\sum_{m=1}^qS(q,m)\,\mu^m\le\sum_{m=0}^q\binom qmq^{q-m}\mu^m=(q+\mu)^q .
\]
This proves \eqref{eq:condW}. Taking expectations,
$\|W\|_q\le\|q+\mu\|_q\le q+4\,p_{\max}\|\Dk\|_q$ by Minkowski's
inequality, and $\|C_k(t)\|_q\le1+\|W\|_q$.
\end{proof}

\subsection{The population term, with two moments}\label{sec:pop}
Let $F_N(t)=N^{-1}\sum_i\one\{Y_i\le t\}$ and $\bar F(t)=\Pb(Y_1\le t)$. By Lemma~\ref{lem:vol} with $|J|=1$, $Y_1$ has a density bounded by $2p_{\max}$, so $\bar F$ is continuous. Let $\Delta_N:=\sqrt N\sup_t|F_N(t)-\bar F(t)|$.
The point of this section is how the $\sqrt N$ levels of a grid are
combined. A union bound in $L^q$ loses $N^{1/(2q)}$ when only $q$
moments are available. Instead the vector of deviations at the grid
points is treated as one martingale with values in $\ell_p$, with
$p$ the logarithm of the number of points, and the price of the supremum
is the smoothness constant $p-1$ of that space. This is a different use
of martingale structure from Burkholder's inequality
(Lemma~\ref{lem:burk}). There the martingale is real-valued and $p$ is
an exponent of integrability, so that $p$th moments of the increments
are needed. Here $p$ indexes the norm on $\R^m$, the moments are second
moments throughout, and the dependence on the number $m$ of coordinates
is logarithmic.

\begin{lemma}[Martingales in $\ell_p$]\label{lem:mart}
Let $p\ge2$ and let $f=\sum_k\mathsf D_k$ be a martingale with values in
$\R^m$, with differences $\mathsf D_k$ and
$\E\|\mathsf D_k\|_p^2<\infty$. Then
\[
\E\|f\|_p^2\le(p-1)\sum_k\E\|\mathsf D_k\|_p^2 .
\]
Consequently, if $m\ge8$ and $p=\log m$,
$\ \E\max_{j\le m}|f_j|^2\le e^2(\log m)\sum_k\E\|\mathsf D_k\|_\infty^2$.
\end{lemma}
\begin{proof}
For $x\in\R^m\setminus\{0\}$ let
$h(x):=2\|x\|_p^{2-p}(|x_j|^{p-2}x_j)_{j\le m}$, and $h(0):=0$. Then for
all $x,y\in\R^m$,
\begin{equation}\label{eq:nem}
\|x+y\|_p^2\le\|x\|_p^2+h(x)^\top y+(p-1)\|y\|_p^2
\end{equation}
\citep[Lemma~2.1]{dumbgen2010nemirovski}. Let $f_k$ be the partial sums
and apply \eqref{eq:nem} with $x=f_{k-1}$ and $y=\mathsf D_k$. Since
$\|h(x)\|_{p'}=2\|x\|_p$ for the conjugate exponent $p'$, the middle
term is at most $2\|f_{k-1}\|_p\|\mathsf D_k\|_p$ in absolute value,
hence integrable, and its conditional expectation given the past is
zero because $f_{k-1}$ is measurable with respect to the past and
$\mathsf D_k$ is a martingale difference. So
$\E\|f_k\|_p^2\le\E\|f_{k-1}\|_p^2+(p-1)\E\|\mathsf D_k\|_p^2$, and the
first claim follows by induction. For the second,
$\|x\|_\infty\le\|x\|_p\le m^{1/p}\|x\|_\infty=e\,\|x\|_\infty$ when
$p=\log m$, and $p\ge2$ because $m\ge8$.
\end{proof}
\noindent The inequality \eqref{eq:nem} expresses the $2$-uniform
smoothness of $\ell_p$ with constant $p-1$, which is sharp
\citep{ball1994sharp}. For independent summands the lemma is
Nemirovski's inequality in the form of \citet{dumbgen2010nemirovski};
for martingales in $2$-smooth Banach spaces, moment and exponential
bounds of this kind are due to \citet{pinelis1994optimum}.

\begin{proposition}[Population term]\label{prop:pop}
Under the conditions of Section~\ref{app:dkw-set}, for $N\ge64$, with $M=\lceil\sqrt N\rceil$,
\[
\|\Delta_N\|_2\le1+A_N,\qquad A_N:=e\sqrt{\log M}\,\Big(1+e(\log M+1)+4e\,p_{\max}\|\Dk\|_2\Big),
\]
and $A_N\le C\sqrt{\log N}\,\big(\log N+p_{\max}\|\Dk\|_2\big)$.
\end{proposition}
\begin{proof}
\emph{A grid.} Choose $t_1<\dots<t_{M-1}$ with $\bar F(t_j)=j/M$; put $t_0=-\infty$, $t_M=\infty$. For $t\in[t_{j-1},t_j]$, monotonicity gives $F_N(t)-\bar F(t)\le F_N(t_j)-\bar F(t_j)+1/M$ and $\ge F_N(t_{j-1})-\bar F(t_{j-1})-1/M$. With $\Delta_N(t):=\sqrt N(F_N(t)-\bar F(t))$, so that $\Delta_N=\sup_t|\Delta_N(t)|$, we get $\Delta_N\le\max_{1\le j<M}|\Delta_N(t_j)|+1$.

\emph{The martingale.} Let $f:=(\Delta_N(t_j))_{1\le j<M}$, $\mathcal F_k:=\sigma(\mathcal B_1,\dots,\mathcal B_k)$ and $\mathsf D_k:=\E[f\mid\mathcal F_k]-\E[f\mid\mathcal F_{k-1}]$. Since $\mathcal B_k'$ is independent of $\mathcal F_k$, $\E[f^{(k)}\mid\mathcal F_k]=\E[f\mid\mathcal F_{k-1}]$, so $\mathsf D_k=\E[f-f^{(k)}\mid\mathcal F_k]$. Coordinatewise $|\Delta_N(t)-\Delta_N(t)^{(k)}|\le C_k(t)/\sqrt N$, hence
\[
\|\mathsf D_k\|_\infty\le N^{-1/2}\,\E\big[\max_jC_k(t_j)\mid\mathcal F_k\big],\qquad\E\|\mathsf D_k\|_\infty^2\le N^{-1}\,\E\big[\max_jC_k(t_j)^2\big].
\]
\emph{The maximum of the crossing counts over the grid.} Let $p_*:=\lceil\log M\rceil\ge2$. The grid is deterministic, so by \eqref{eq:condW},
$\E[\max_jW_k(t_j)^{p_*}\mid\mathcal H^{(k)}]\le M(p_*+4p_{\max}\Dk)^{p_*}$, and therefore, with $M^{1/p_*}\le e$,
\[
\big(\E[\max_jC_k(t_j)^2\mid\mathcal H^{(k)}]\big)^{1/2}\le1+e\,(p_*+4p_{\max}\Dk),\qquad\big\|\max_jC_k(t_j)\big\|_2\le1+e\,p_*+4e\,p_{\max}\|\Dk\|_2 .
\]
\emph{Conclusion.} $N\ge64$ gives $M\ge8$, so $p:=\log M\ge2$. By the first statement of Lemma~\ref{lem:mart} in $\mathbb R^{M-1}$ with this $p$, and $\|x\|_\infty\le\|x\|_p\le(M-1)^{1/p}\|x\|_\infty\le e\|x\|_\infty$,
$\E\max_j|\Delta_N(t_j)|^2\le(p-1)e^2\sum_k\E\|\mathsf D_k\|_\infty^2\le e^2(\log M)\,N^{-1}\sum_k\|\max_jC_k(t_j)\|_2^2$. Finally $p_*\le\log M+1$.
\end{proof}
\noindent Two logarithms have different origins: $\sqrt{\log M}$ is the smoothness constant of $\ell_p$ at $p=\log M$, and $\log M$ is the size of the largest of $M$ Poisson-type counts. Heavy tails of the degrees enter only through $\|\Dk\|_2$.

\subsection{The design term}\label{app:dkw-design}
\begin{lemma}[Design term]\label{lem:design}
For every population $Y\in\R^N$, every $1\le n\le N$ and every $t>0$,
\[
\Pb\Big(\sqrt n\sup_u|F_S(u)-F_N(u)|>t\ \Big|\ Y\Big)\le
C_1\,e^{-2t^2},\qquad
\E\Big[\sqrt n\sup_u|F_S(u)-F_N(u)|\ \Big|\ Y\Big]\le0.89 ,
\]
with $C_1=6.5$.
\end{lemma}
\begin{proof}
Fix $Y$ and write $D:=\sqrt n\sup_u|F_S(u)-F_N(u)|$. We have
$F_S-F_N=n^{-1}\sum_{i\in S}v_i$ with
$v_i:=(\one\{Y_i\le u\}-F_N(u))_{u\in\R}$, a sample without replacement
from $N$ fixed elements of the space of bounded functions with the
supremum norm. Let $I_1,\dots,I_n$ be i.i.d.\ uniform on
$\{1,\dots,N\}$ and $D^{\rm wr}:=n^{-1/2}\|\sum_{r\le n}v_{I_r}\|_\infty$,
the same statistic for a sample of size $n$ drawn with replacement, that
is, for $n$ independent draws from the distribution function $F_N$. By
the comparison of \citet[Theorem~4]{hoeffding1963probability}, whose
proof applies to continuous convex functions on a normed space,
\begin{equation}\label{eq:hoef-conv}
\E\,\Psi(D)\le\E\,\Psi(D^{\rm wr})\qquad\text{for every convex
nondecreasing }\Psi:[0,\infty)\to\R,
\end{equation}
since $x\mapsto\Psi(n^{-1/2}\|x\|_\infty)$ is then convex. By the
inequality of \citet{massart1990tight}, which holds for every
distribution function, $\Pb(D^{\rm wr}>y)\le2e^{-2y^2}$ for $y\ge0$.

\emph{The mean.} With $\Psi(x)=x$,
$\E D\le\E D^{\rm wr}\le\int_0^\infty\min(1,2e^{-2y^2})\,dy
=y_1+\sqrt{\pi/2}\;\mathrm{erfc}(\sqrt2\,y_1)<0.89$, where
$y_1:=\sqrt{(\log2)/2}$.

\emph{The tail.} Let $0<a<t$ and $\Psi(x)=(x-a)_+$. Then
\[
\E(D-a)_+\le\E(D^{\rm wr}-a)_+=\int_a^\infty\Pb(D^{\rm wr}>y)\,dy
\le2\int_a^\infty\frac ya\,e^{-2y^2}\,dy=\frac{e^{-2a^2}}{2a},
\]
and by Markov's inequality
$\Pb(D\ge t)\le\E(D-a)_+/(t-a)\le e^{-2a^2}/(2a(t-a))$. For
$t>\frac12$ take $a:=t-1/(4t)$. Then $2a(t-a)=\frac12(1-1/(4t^2))$ and
$-2a^2=-2t^2+1-1/(8t^2)$, so
\[
\Pb(D\ge t)\le c(t)\,e^{-2t^2},\qquad
c(t):=\frac{2e\cdot e^{-1/(8t^2)}}{1-1/(4t^2)} .
\]
With $x=1/(4t^2)\in(0,1)$, $c=2e\,e^{-x/2}/(1-x)$ is increasing in $x$,
hence decreasing in $t$, with limit $2e$. Let
$t_*:=\sqrt{(\log6.5)/2}<0.9675$. For $t\le t_*$ the bound
$6.5\,e^{-2t^2}\ge1$ is trivial, and for $t>t_*$,
$c(t)\le c(t_*)<6.5$.
\end{proof}
\noindent The constant $2$ of the inequality for independent
observations, and the factor $1-\tau$ in the exponent that sampling
without replacement should provide, are not obtained by this argument;
both are conjectured by \citet{greene2016finite}.

\subsection{Proof of Theorem~\ref{thm:band}}\label{app:dkw-band}
By the triangle inequality,
\[
\sqrt n\,\sup_u|F_S-\bar F|\le\sqrt n\,\sup_u|F_S-F_N|+\sqrt\tau\,\Delta_N, \quad \text{where } \Delta_N:=\sqrt N\,\sup_t|F_N(t)-\bar F(t)|.
\]
Hence, by Lemma~\ref{lem:design} applied conditionally on $Y$,
Proposition~\ref{prop:pop} and Chebyshev's inequality,
\[
\Pb\Big(\sqrt n\,\sup_u|F_S-\bar F|>t+\sqrt\tau\,s\Big)\le
\Pb\Big(\sqrt n\,\sup_u|F_S-F_N|>t\Big)+\Pb(\Delta_N>s)
\le C_1e^{-2t^2}+\Big(\frac{1+A_N}s\Big)^2,
\]
and $\E\sqrt n\sup_u|F_S-\bar F|\le0.89+\sqrt\tau\,(1+A_N)$. It remains to
bound $A_N\le C\sqrt{\log N}\,(\log N+p_{\max}\|\Dk\|_2)$. By
Proposition~\ref{prop:D} with $q=2$, part (ii) when
$\lambda\ge C_*\log N$ (with $C_*:=45/g_0$, and for $N\ge N_0$; for
$N<N_0$ use the trivial bound $\Dk\le2C_BN_0$) and part (i) otherwise,
\[
\|\Dk\|_2\le C\,\omega_N,\qquad\omega_N:=\begin{cases}1,&\lambda\ge
C_*\log N,\\ \max(1,\lambda),&\text{otherwise,}\end{cases}\qquad
\omega_N\le C\log N .
\]
Therefore $A_N\le C(\log N)^{3/2}$ and, as $\log N\ge4$,
$(1+A_N)^2\le C_2(\log N)^3$, which gives both statements of the theorem.
The constant $C_2$ depends on the model only through
$C_B\le2B\mult(1+\mult)$ and $p_{\max}$, and on the graph through
$(\kappa_2,\|g\|_2,g_0)$. \qed

\begin{remark}\label{rem:dkw-omega}
The factor $\omega_N$ is one when the average degree is bounded and when
$\lambda\ge C_*\log N$; in these regimes $A_N\le C(\log N)^{3/2}$ still,
the power coming from the grid, but the dependence on $B$ in
Section~\ref{app:dkw-unb} improves. Only $(\mathrm W_2)$ was used, and
$g\ge g_0$, $\rho w\le1$ only to have $\omega_N=1$ for
$\lambda\ge C_*\log N$.
\end{remark}

\subsection{Unbounded transmission: proof of Corollary~\ref{cor:unbounded}}\label{app:dkw-unb}
Now the transmission functions satisfy (L2) and need not be bounded.
Let $\pi_B$ be the truncation at $\pm B$, applied coordinate by
coordinate to vectors. Since all norms are maximum norms, $\pi_B$ is
$1$-Lipschitz, vanishes at $0$, and is the identity on the closed ball
of radius $B$.

For $B>0$ let $h^B_r:=\pi_B\circ h_r$ and $h^{-,B}_r:=\pi_B\circ h^-_r$;
these satisfy (B). Let $Y^B$ be the outcomes of the system
\eqref{eq:model} with the truncated maps and the same graph, inputs,
baselines and noises, with empirical distribution functions $F^B_S$,
$F_N^B$ and marginal distribution function $\bar F^B$. Let
\[
\mathcal S_B:=\Big\{\mult\,\max_{j\le N}\Yc^*_j\le B\Big\},\qquad
\delta_B:=\Pb(\mathcal S_B^c)\le N\,\Pb\big(\Yc^*_1>B/\mult\big).
\]
By Lemma~\ref{lem:att}(a), applied on the graph $G$ itself,
$|Y^{[r]}_i|\le(\sR^G\Yc^*)_i\le\mult\max_j\Yc^*_j$ for all $i$ and
$r$, because the rows of $\sR^G$ sum to $\mult$. So on $\mathcal S_B$
every transmitted value $h_r(Y^{[r]}_i)$, $h^-_r(Y^{[r-1]}_i)$ has norm
at most $B$ and is not changed by $\pi_B$; the states of the original
system then solve the truncated system, and by uniqueness of each round
$Y=Y^B$ on $\mathcal S_B$. Consequently $F_S=F^B_S$ on $\mathcal S_B$
and $\sup_u|\bar F-\bar F^B|\le\Pb(Y_1\ne Y^B_1)\le\delta_B$, so that on
$\mathcal S_B$
\[
\sup_u|F_S-\bar F|\le\sup_u|F^B_S-\bar F^B|+\delta_B .
\]
Applying Theorem~\ref{thm:band}, in the form obtained in
Section~\ref{app:dkw-band}, to $Y^B$,
\begin{equation}\label{eq:unb}
\Pb\Big(\sqrt n\,\sup_u|F_S-\bar F|>t+\sqrt\tau\,s+\sqrt n\,\delta_B\Big)
\le C_1e^{-2t^2}+\Big(\frac{1+A_N(B)}s\Big)^2+\delta_B ,
\end{equation}
where $A_N(B)$ is the quantity of Proposition~\ref{prop:pop} for $Y^B$.
Since $\Dk$ is proportional to $B$,
$A_N(B)\le C\sqrt{\log N}\,(\log N+B\,\omega_N)$, with $C$ now not
depending on $B$.

Under the sub-Weibull condition of the corollary, Markov's inequality
gives
\[
\delta_B\le NM_0\exp\big(-\theta(B/\mult)^\beta\big),\qquad\text{and we take}\qquad
B_N:=\mult\Big(\frac{2\log N+\log M_0}\theta\Big)^{1/\beta}
\le C(\log N)^{1/\beta}.
\]
Then $\delta_{B_N}\le1/N$, $\sqrt n\,\delta_{B_N}\le N^{-1/2}$, and
$A_N(B_N)\le C(\log N)^{3/2+1/\beta}$ because $\omega_N\le C\log N$.
Inserting these in \eqref{eq:unb} gives the corollary. When
$\omega_N=1$ the power $3+2/\beta$ can be replaced by $1+2/\beta$ if
$\beta\le1$. \qed

\subsection{Proof of Corollary~\ref{cor:bv}}\label{app:dkw-bv}
Let $\psi$ be bounded, right-continuous and of total variation at most
$V$. Integrating by parts, the boundary terms vanishing because
$F_S-\bar F\to0$ at $\pm\infty$,
\[
\Big|\frac1n\sum_{i\in S}\psi(Y_i)-\E\psi(Y_1)\Big|
=\Big|\int\big(F_S-\bar F\big)(u-)\,d\psi(u)\Big|
\le V\,\sup_u|F_S(u)-\bar F(u)| ,
\]
for every realization, which is the first display; the second follows
from Theorem~\ref{thm:band}. For the quantile, the sample $p$-quantile
$\hat\theta_p:=\inf\{u:F_S(u)\ge p\}$ satisfies
$|F_S(\hat\theta_p)-p|\le1/n$ almost surely, the outcomes being distinct,
so $|\bar F(\hat\theta_p)-\bar F(\theta_p)|\le\sup_u|F_S-\bar F|+1/n=:\epsilon$.

Suppose that $\epsilon<c_0\eta$. If $\hat\theta_p>\theta_p+\epsilon/c_0$,
put $x:=\min(\hat\theta_p,\theta_p+\eta)$, so that
$\theta_p+\epsilon/c_0<x\le\theta_p+\eta$. Since $\bar F$ is
nondecreasing and has density at least $c_0$ on
$[\theta_p,\theta_p+\eta]$,
\[
\bar F(\hat\theta_p)\ge\bar F(x)\ge p+c_0\,(x-\theta_p)>p+\epsilon ,
\]
which contradicts $|\bar F(\hat\theta_p)-p|\le\epsilon$. The case
$\hat\theta_p<\theta_p-\epsilon/c_0$ is symmetric. Hence
$|\hat\theta_p-\theta_p|\le\epsilon/c_0$. \qed

\subsection{Proof of Proposition~\ref{prop:dkw-sharp}}\label{app:dkw-sharp}
Fix $0<t_1<t_2$. Constants $c$, $A$, $\tau_0$, $N_0$ below depend only
on $(t_1,t_2)$; $\mathsf a$ denotes an amplitude and is unrelated to the
adjacency matrix.

\paragraph{The example.} Let $m:=\lceil\sqrt N\rceil$ and let
$\varepsilon_1,\dots,\varepsilon_N$ be i.i.d.\ with density
\[
f_N(x):=1+\tfrac12\cos(2\pi mx),\qquad0\le x\le1,
\]
which is bounded by $\frac32$, with distribution function
$F_\varepsilon(x)=x+\frac1{4\pi m}\sin(2\pi mx)$ on $[0,1]$. Let
$\eta_1,\dots,\eta_N$ be i.i.d.\ standard normal, independent of the
$\varepsilon_i$, let $\mathcal B_k:=(\varepsilon_k,\eta_k)$, and put
\[
\zeta:=N^{-1/2}\sum_{j=1}^N\eta_j,\qquad Y_i:=\varepsilon_i+N^{-1/2}\zeta .
\]
The outcomes are exchangeable, of the form required, and $\zeta$ is
standard normal for every $N$. Each unit responds linearly to the
average $\bar\eta_N=N^{-1/2}\zeta$ of a baseline variable over all units.
We write
\begin{gather*}
\theta:=\frac{2\pi m}{\sqrt N}\in\Big[2\pi,\,2\pi\big(1+N^{-1/2}\big)\Big],
\qquad\varrho:=\E\cos(\theta\zeta)=e^{-\theta^2/2}<10^{-8},\\
\mathsf a:=\frac{\sqrt N}{4\pi m}\in\Big[\frac1{4\pi(1+N^{-1/2})},\,
\frac1{4\pi}\Big].
\end{gather*}

\paragraph{Step 1: crossing counts.} Replacing $\mathcal B_k$ by
$(\varepsilon_k',\eta_k')$ moves every outcome $Y_i$, $i\ne k$, by
exactly $D_i:=|\eta_k'-\eta_k|/N$, which does not involve the noises. Let
$\mathcal H^{(k)}$ be generated by all the $\eta_j$, $\eta_k'$,
$\varepsilon_k$ and $\varepsilon_k'$. Given $\mathcal H^{(k)}$ the
outcomes $Y_i$, $i\ne k$, are independent with a density bounded by
$\frac32$, so the number $W_k(t)$ of $i\ne k$ with $|Y_i-t|\le D_i$ is a
sum of independent indicators with total mean at most
$3\sum_{i\ne k}D_i\le3|\eta_k'-\eta_k|$. Hence $C_k(t)\le1+W_k(t)$ and
the factorial moments of $W_k(t)$ given $\mathcal H^{(k)}$ are at most
those of a Poisson variable with mean $3|\eta_k'-\eta_k|$. This is the
bound \eqref{eq:condW} of Lemma~\ref{lem:cross}, with
$\Dk=|\eta_k'-\eta_k|$, whose moments do not depend on $N$. In
particular the crossing counts have moments of every order bounded
uniformly in $N$, and Proposition~\ref{prop:pop} and the conclusion of
Theorem~\ref{thm:band} hold for these outcomes, since their proofs use
the outcome model only through \eqref{eq:condW} and $\|\Dk\|_2$.

\paragraph{Step 2: representation.} Take the sample to be the units
$1,\dots,n$. Given $\zeta$, the outcomes are i.i.d.\ with the continuous
distribution function $F_\zeta(y):=F_\varepsilon(y-N^{-1/2}\zeta)$, where
$F_\varepsilon$ is extended by $0$ and $1$ outside $[0,1]$. So
$U_i:=F_\zeta(Y_i)$, $i\le n$, are i.i.d.\ uniform given $\zeta$, hence
independent of $\zeta$. Let $\mathbb U_n$ be their uniform empirical
process. With $b_\zeta:=\sqrt N(F_\zeta-\bar F)$, for all $y$,
\begin{equation}\label{eq:sharp-rep}
\sqrt n\,\big(F_n(y)-\bar F(y)\big)=\mathbb U_n\big(F_\zeta(y)\big)
+\sqrt\tau\,b_\zeta(y),\qquad
D:=\sqrt n\,\sup_y|F_n(y)-\bar F(y)| .
\end{equation}
Since $\bar F$ is continuous,
$K_n:=\sqrt n\sup_u|F_n^{\mathrm{ind}}(u)-\bar F(u)|$ has the law of
$\sup_u|\mathbb U_n(u)|$.

\paragraph{Step 3: the population term.} Let $L:=2\sqrt{\log N}$ and
$\delta_N:=L/\sqrt N$. We claim that for $|\zeta|\le L$ and
$y\in[2\delta_N,1-2\delta_N]$,
\begin{equation}\label{eq:sharp-b}
b_\zeta(y)=-\zeta+\mathsf a\,R_\zeta\,\sin\big(2\pi my-\phi_\zeta\big)+e_\zeta(y),\qquad
R_\zeta\ge1-\varrho,\qquad|e_\zeta(y)|\le\frac6{\sqrt N},
\end{equation}
where $R_\zeta\,e^{-i\phi_\zeta}:=e^{-i\theta\zeta}-\varrho$. Indeed, let
$\Lambda(x):=x+\frac1{4\pi m}\sin(2\pi mx)$ for all real $x$, so that
$F_\varepsilon=\Lambda$ on $[0,1]$ and
$|F_\varepsilon(x)-\Lambda(x)|\le2+|x|$ everywhere. For such $\zeta$ and
$y$, $y-N^{-1/2}\zeta\in[0,1]$, so $F_\zeta(y)=\Lambda(y-N^{-1/2}\zeta)$. Let
$\zeta'$ be an independent copy of $\zeta$. Then
$\bar F(y)=\E\Lambda(y-N^{-1/2}\zeta')+r$ with
\[
|r|\le\E\big[(3+|\zeta'|)\,\one\{|\zeta'|>L\}\big]\le
\big(\E(3+|\zeta'|)^2\big)^{1/2}\,\Pb(|\zeta'|>L)^{1/2}\le\frac6N ,
\]
because $\E(3+|\zeta'|)^2=10+6\sqrt{2/\pi}<18$ and
$\Pb(|\zeta'|>L)\le2e^{-L^2/2}=2N^{-2}$. Since $\E\zeta'=0$ and
$\E\sin(\varphi-\theta\zeta')=\varrho\sin\varphi$,
$\E\Lambda(y-N^{-1/2}\zeta')=y+\frac{\varrho}{4\pi m}\sin(2\pi my)$, and
therefore
\[
b_\zeta(y)=-\zeta+\mathsf a\big[\sin(2\pi my-\theta\zeta)-\varrho\sin(2\pi my)\big]
-\sqrt N\,r .
\]
The bracket is the imaginary part of
$e^{2\pi imy}(e^{-i\theta\zeta}-\varrho)$, which gives \eqref{eq:sharp-b};
and $R_\zeta=|e^{-i\theta\zeta}-\varrho|\ge1-\varrho$.

\paragraph{Step 4: a pathwise lower bound.} Assume $N\ge5000$ and
$n\ge2$, so that $\delta_N=2\sqrt{(\log N)/N}\le\frac1{12}$ and
$h:=\frac3{2m}\le\frac3{2\sqrt N}<\min(\delta_N,\frac14)$ (the range of
$n$ in Step~6 will enforce both for $A$ large). By the theorem of
\citet{komlos1975approximation} we may assume that the probability
space carries a Brownian bridge $B$, with $(\mathbb U_n,B)$ independent
of $\zeta$, such that
\begin{equation}\label{eq:kmt}
r_n:=\sup_u|\mathbb U_n(u)-B(u)|\quad\text{satisfies}\quad
\Pb\big(r_n>\bar r_n\big)\le\frac{C_{\rm K}}{n^2},\qquad
\bar r_n:=\frac{C_{\rm K}\log n}{\sqrt n},
\end{equation}
for an absolute constant $C_{\rm K}$. Let
\[
I:=[6\delta_N,\,1-6\delta_N],\qquad
M^+:=\max_{u\in I}B(u),\qquad M^-:=\max_{u\in I}\big(-B(u)\big),
\]
and $\omega_B(h):=\sup_{|u-v|\le h}|B(u)-B(v)|$. Suppose $|\zeta|\le L$.
Then $|N^{-1/2}\zeta|\le\delta_N$, and since $\frac12\le f_N\le\frac32$
on $[0,1]$ (with $3\delta_N\le\frac14$),
$F_\zeta(2\delta_N)\le F_\varepsilon(3\delta_N)\le\frac92\delta_N<5\delta_N$
and $F_\zeta(1-2\delta_N)\ge F_\varepsilon(1-3\delta_N)\ge1-\frac92\delta_N>1-5\delta_N$.
Thus the map $F_\zeta$ carries $[2\delta_N,1-2\delta_N]$ onto an interval
containing $[5\delta_N,1-5\delta_N]$, and its inverse $y(\cdot)$
increases by at least $\frac23h=1/m$ over any subinterval of length $h$.
Let $u^+\in I$ with $B(u^+)=M^+$. Since $h\le\delta_N$, the interval
$[u^+,u^++h]$ lies in $[5\delta_N,1-5\delta_N]$, and $2\pi m\,y(u)$
increases by at least $2\pi$ over it, so it contains a point $u_1$ with
$\sin(2\pi m\,y(u_1)-\phi_\zeta)=1$. By \eqref{eq:sharp-rep} and
\eqref{eq:sharp-b},
\[
D\ge\mathbb U_n(u_1)+\sqrt\tau\,b_\zeta(y(u_1))\ge
M^+-\omega_B(h)-r_n+\sqrt\tau\Big(-\zeta+\mathsf a(1-\varrho)-\frac6{\sqrt N}\Big).
\]
In the same way, on $[u^-,u^-+h]\subset[5\delta_N,1-5\delta_N]$ for a
maximizer $u^-\in I$ of $-B$, there is a point at which the sine equals
$-1$, giving
\[
D\ge M^--\omega_B(h)-r_n+\sqrt\tau\Big(\zeta+\mathsf a(1-\varrho)-\frac6{\sqrt N}\Big).
\]
Hence, on $\{|\zeta|\le L\}$,
\begin{equation}\label{eq:sharp-path}
D\ge\max\big(M^+-\sqrt\tau\,\zeta,\ M^-+\sqrt\tau\,\zeta\big)
+\sqrt\tau\Big(\mathsf a(1-\varrho)-\frac6{\sqrt N}\Big)-\omega_B(h)-r_n .
\end{equation}

\paragraph{Step 5: the shift does not help.} For every real $c$ and
$x$,
\begin{equation}\label{eq:anderson}
\Pb\big(\max(M^+-c,\ M^-+c)\le x\big)\le\Pb\big(\max(M^+,M^-)\le x\big).
\end{equation}
The left side is $\Pb(|B(u)-c|\le x\text{ for all }u\in I)$. For a
finite set $u_1,\dots,u_J\in I$ the vector $(B(u_j))_{j\le J}$ is
centered Gaussian and $\{z:\max_j|z_j|\le x\}$ is convex and symmetric,
so by the inequality of \citet{anderson1955integral},
$\Pb(\max_j|B(u_j)-c|\le x)\le\Pb(\max_j|B(u_j)|\le x)$; let the finite
set increase to a countable dense subset of $I$ and use the continuity
of $B$.

\paragraph{Step 6: conclusion.} We use two standard facts about the
Brownian bridge.
\begin{lemma}[Two bounds for the Brownian bridge]\label{lem:bridge}
Let $B$ be a Brownian bridge on $[0,1]$ and
$\omega_B(h):=\sup_{|u-v|\le h}|B(u)-B(v)|$.
\begin{enumerate}\itemsep2pt
\item[(i)] For $0<h\le\frac14$,
$\ \Pb\big(\omega_B(h)>7\sqrt{h\log(1/h)}\big)\le5h$.
\item[(ii)] For $0<\delta\le\frac1{12}$ and $x>0$,
$\ \Pb\big(\sup_{u\notin[6\delta,1-6\delta]}|B(u)|>x\big)
\le6\exp\big(-x^2/(48\,\delta)\big)$.
\end{enumerate}
\end{lemma}
\begin{proof}
Write $B(u)=W(u)-uW(1)$ with a Brownian motion $W$. We use the
reflection principle, $\Pb(\sup_{s\le h}W(s)>x)=2\Pb(W(h)>x)$ for
$x>0$, which with $\Pb(W(h)>x)\le\frac12e^{-x^2/(2h)}$ and the symmetry
of $W$ gives
\begin{equation}\label{eq:refl}
\Pb\Big(\sup_{s\le h}|W(s)|>x\Big)\le2\,e^{-x^2/(2h)},\qquad
\Pb\big(|W(1)|>x\big)\le e^{-x^2/2}.
\end{equation}

(i) Divide $[0,1]$ into the $\lceil1/h\rceil\le5/(4h)$ blocks
$[jh,(j+1)h]$, and let $\mathsf M$ be the maximum over the blocks of
$\sup_s|W(s)-W(jh)|$, the supremum over $s$ in the block. Two points at
distance at most $h$ lie in the same block or in adjacent blocks, so
$|W(u)-W(v)|\le3\mathsf M$, and therefore
$\omega_B(h)\le3\mathsf M+h|W(1)|$. Let $x:=2\sqrt{h\log(1/h)}$. By the
Markov property, \eqref{eq:refl} applies to each block, and
$e^{-x^2/(2h)}=h^2$, so
$\Pb(\mathsf M>x)\le\frac5{4h}\cdot2h^2=\frac52h$. Also
$\Pb(h|W(1)|>x/2)=\Pb(|W(1)|>\sqrt{\log(1/h)/h})\le h^{1/(2h)}\le h^2$,
because $h\le\frac14$. On the complement of these two events,
$\omega_B(h)\le3x+x/2=7\sqrt{h\log(1/h)}$, and
$\frac52h+h^2\le5h$.

(ii) Since $(B(1-u))_u$ is again a Brownian bridge, it suffices to
bound $\Pb(\sup_{u\le6\delta}|B(u)|>x)$ by $3\exp(-x^2/(48\delta))$. For
$u\le6\delta$, $|B(u)|\le|W(u)|+6\delta|W(1)|$. By \eqref{eq:refl} with
$h=6\delta$,
$\Pb(\sup_{u\le6\delta}|W(u)|>x/2)\le2\exp(-x^2/(48\delta))$, and
$\Pb(6\delta|W(1)|>x/2)\le\exp(-x^2/(288\,\delta^2))
\le\exp(-x^2/(48\delta))$ because $6\delta\le1$.
\end{proof}

Besides Lemma~\ref{lem:bridge} we use
one fact about $K:=\sup_u|B(u)|$: it has the Kolmogorov distribution,
$\Pb(K\le x)=1-2\sum_{j\ge1}(-1)^{j-1}e^{-2j^2x^2}$, whose density $k$
is continuous, bounded, and positive on $(0,\infty)$. Let
\[
k_0:=\min_{[t_1/2,\,2t_2]}k>0,\qquad\bar k:=\max k<\infty .
\]
Let $N\ge5000$ and $n\ge2$ as in Step~4, so that $\delta_N\le\frac1{12}$
and $h\le\frac3{2\sqrt N}<\frac14<e^{-1}$, and let
\[
\bar\omega_N:=7\sqrt{h\log(1/h)}\le7N^{-1/4}\sqrt{\log N},\qquad
\Delta:=\sqrt\tau\Big(\mathsf a(1-\varrho)-\frac6{\sqrt N}\Big)
-\bar\omega_N-\bar r_n ;
\]
the bound on $\bar\omega_N$ holds because $x\mapsto x\log(1/x)$ is
increasing on $(0,e^{-1})$, giving
$h\log(1/h)\le\frac3{2\sqrt N}\log(\frac23\sqrt N)<\frac34N^{-1/2}\log N$.
Let $t\in[t_1,t_2]$ and suppose that $0\le\Delta\le t_1/2$.

\emph{Lower bound for $D$.} By \eqref{eq:sharp-path}, and then
\eqref{eq:anderson} applied conditionally on $\zeta$ with
$c=\sqrt\tau\zeta$, which is legitimate because $B$ is independent of
$\zeta$,
\begin{align*}
\Pb(D>t)&\ge\Pb\Big(\max\big(M^+-\sqrt\tau\zeta,M^-+\sqrt\tau\zeta\big)
>t-\Delta\Big)\\
&\qquad-\Pb(|\zeta|>L)-\Pb\big(\omega_B(h)>\bar\omega_N\big)
-\Pb(r_n>\bar r_n)\\
&\ge\Pb\Big(\max_{u\in I}|B(u)|>t-\Delta\Big)-\frac2{N^2}-5h
-\frac{C_{\rm K}}{n^2}.
\end{align*}
Here $\Pb(|\zeta|>L)\le2e^{-L^2/2}=2/N^2$, the third probability is at
most $5h$ by Lemma~\ref{lem:bridge}(i), and the fourth is bounded in
\eqref{eq:kmt}. Next, $t-\Delta\ge t_1/2$ and $\delta_N\le\frac1{12}$,
so by Lemma~\ref{lem:bridge}(ii) with $\delta=\delta_N$ and $x=t_1/2$,
\[
\Pb\Big(\max_{u\in I}|B(u)|>t-\Delta\Big)\ge\Pb(K>t-\Delta)
-\Pb\Big(\sup_{u\notin I}|B(u)|>\frac{t_1}2\Big)
\ge\Pb(K>t-\Delta)-6\exp\Big(-\frac{t_1^2}{192\,\delta_N}\Big),
\]
and $\Pb(K>t-\Delta)\ge\Pb(K>t)+k_0\Delta$, because
$[t-\Delta,t]\subset[t_1/2,2t_2]$.

\emph{Upper bound for the independent case.} By \eqref{eq:kmt},
\[
\Pb(K_n>t)\le\Pb(K>t-\bar r_n)+\Pb(r_n>\bar r_n)\le\Pb(K>t)
+\bar k\,\bar r_n+\frac{C_{\rm K}}{n^2}.
\]
Altogether, since $5h\le8/\sqrt N$,
\begin{equation}\label{eq:sharp-final}
\Pb(D>t)-\Pb(K_n>t)\ge k_0\Delta-\bar k\,\bar r_n-\frac2{N^2}
-\frac{8}{\sqrt N}-\frac{2C_{\rm K}}{n^2}
-6\exp\Big(-\frac{t_1^2}{192\,\delta_N}\Big).
\end{equation}

\emph{Comparison of the terms.} Let $A\sqrt N\log N\le n\le\tau_0N$, so
that $\sqrt\tau\ge\sqrt A\,N^{-1/4}\sqrt{\log N}$ and
$A\sqrt N\log n\le n$. Then
\[
\bar\omega_N\le\frac7{\sqrt A}\,\sqrt\tau,\qquad
\bar r_n=\frac{C_{\rm K}\log n}{\sqrt n}\le\frac{C_{\rm K}}{A}\,\sqrt\tau,
\qquad\frac8{\sqrt N}\le\frac{8}{\sqrt{A\,N^{1/2}\log N}}\,\sqrt\tau,
\qquad\frac{2C_{\rm K}}{n^2}\le\frac{2C_{\rm K}}{A^2}\,\sqrt\tau ,
\]
and $2/N^2\le2N^{-7/4}\sqrt\tau$. The exponential term is at most
$N^{-1}\le N^{-3/4}\sqrt\tau$ for $N\ge N_0(t_1)$, because
$\delta_N=2\sqrt{\log N/N}$. Since $N\ge64$,
$\mathsf a\ge\frac1{4\pi(1+1/8)}=\frac2{9\pi}>0.0707$ and
$\varrho<10^{-8}$, so $0.07\le\mathsf a(1-\varrho)\le0.08$, and
$6N^{-1/2}\le0.01$ for $N\ge N_0$. Hence, for $A\ge A_0(t_1,t_2)$ and
$N\ge N_0(t_1,t_2)\ge5000$,
\[
0.03\,\sqrt\tau\le\Delta\le0.08\,\sqrt\tau,
\]
and the five terms subtracted from $k_0\Delta$ in
\eqref{eq:sharp-final} are together at most $0.02\,k_0\sqrt\tau$. The
standing assumption $\Delta\le t_1/2$ holds if
$\tau\le\tau_0:=\min\{1,(t_1/0.16)^2\}$. Therefore
\[
\Pb(D>t)-\Pb(K_n>t)\ge0.01\,k_0\,\sqrt\tau .
\]
Finally, the range $A\sqrt N\log N\le n\le\tau_0N$ is empty unless
$\sqrt N\ge A\log N$, so after increasing $A$ if necessary it is empty
for $N<N_0$ and forces $n\ge2$. This proves the proposition with
$c:=0.01\,k_0$. \qed

\begin{remark}\label{rem:dkw-sharp-scope}
The example is a single round of exposure to the average of all units,
with a noise density that oscillates on the scale $N^{-1/2}$ of the
common shift. Given the shift, the sample is independent with a
distribution function that differs from the marginal one by an
oscillation of amplitude of order $N^{-1/2}$ at a common random phase,
and the supremum over levels selects its peaks. For a fixed noise
density the oscillation is absent, and the argument gives no lower bound
of order $\sqrt\tau$.
\end{remark}


\providecommand{\TV}{\operatorname{TV}}\providecommand{\KL}{\operatorname{KL}}
\providecommand{\G}{\mathsf G}\providecommand{\Hker}{\mathsf H}
\providecommand{\Kb}{\bar{\mathsf T}}\providecommand{\Wk}{\mathsf W}
\providecommand{\V}{\mathsf V}\providecommand{\Bt}{\mathsf B}\providecommand{\Qk}{\mathsf Q}
\providecommand{\Mk}{\mathsf M}\providecommand{\Nk}{\mathsf N}\providecommand{\Xk}{\mathsf X}
\providecommand{\tah}{\hat\tau}\providecommand{\esh}{\epsilon_{\mathrm{sh}}}
\providecommand{\Att}{\mathcal E}\providecommand{\Rest}{\mathcal O}\providecommand{\Pop}{\mathcal P}
\providecommand{\avgk}{\operatorname{avg}_k}
\providecommand{\rr}{\mathfrak r}\providecommand{\qq}{\mathfrak q}
\providecommand{\ssc}{\mathfrak s}
\providecommand{\Jc}{\mathcal J}\providecommand{\Yg}{\mathcal Y}
\providecommand{\sm}{\setminus}\providecommand{\cM}{\check M}
\providecommand{\col}{\mathrm{col}}\providecommand{\pk}{\mathrm{pk}}\providecommand{\row}{\mathrm{row}}
\providecommand{\sLm}{\mathsf L}\providecommand{\Yc}{\check Y}
\ifcsname definition\endcsname\else\newtheorem{definition}[theorem]{Definition}\fi
\section{Proof of Theorem~\ref{thm:tv}}\label{app:joint}
The main ideas of the proof are described in Section~\ref{sec:joint}.
This appendix gives the argument in full. It is organized as follows:
reductions (Section~\ref{jl:sec:red}); clamped systems and conditional
densities (Section~\ref{jl:sec:pin}); graph events, walk kernels and
marks (Section~\ref{jl:sec:graph}); the population term
(Section~\ref{jl:sec:pop}); the echo term (Section~\ref{jl:sec:echo});
the conclusion (Section~\ref{jl:sec:proof}); derivative and rare-event
auxiliaries (Sections~\ref{jl:app:w}--\ref{jl:app:rare}); and the lower
bounds of Proposition~\ref{prop:tv-lower} (Section~\ref{app:tv-lower}).

\subsection{Setting, conventions and plan}\label{jl:sec:set}
\paragraph{Standing assumptions.} Throughout Sections~\ref{jl:sec:set}--\ref{jl:app:rare}
the assumptions of Theorem~\ref{thm:tv} hold. We refer to them as follows.
\begin{itemize}\itemsep2pt
\item[(G)] Assumption~\ref{ass:graph}, together with the degree
condition $\lambda\ge C_*(\log N)^{1/\beta}$ of
Assumption~\ref{ass:smooth}(iv).
\item[(S1)] The Lipschitz conditions (L1) and (L2) of
Section~\ref{sec:general} on the responses $\varphi_r$ and the
transformations $h_r$, $h^-_r$. Here and below $a$, $b$ and $c$ denote
the same-round aggregate, the lagged aggregate and the unit's own
previous state, the second, third and fourth arguments of $\varphi_r$.
\item[(S2)] The smoothness of the last round,
Assumption~\ref{ass:smooth}(i), with derivative bound $L$: writing
$\varphi:=\varphi_{\dd}$, $h:=h_{\dd}$ and $h^-:=h^-_{\dd}$,
$|\partial_{u_1}\partial_{u_2}\varphi|\le L$ and
$|\partial_{u_1}\partial_{u_2}\partial_{u_3}\varphi|\le L$ for all $x$
and all directions $u_1,u_2,u_3$ in the space of the last three
arguments $(a,b,c)$ of maximum norm at most one, and $h\in C^3$ with
$|h''|,|h'''|\le L$. (Only derivatives of order at most one in $(b,c)$,
together with up to two further derivatives in $a$, are used.)
\item[(S3)] The conditions on the noise and the inputs:
Assumption~\ref{ass:noise} and Assumption~\ref{ass:smooth}(ii)--(iii),
with tail index $\beta\in(0,1]$ and constants
$\Lambda_2,C_p,c_p,\theta_0,K_0$. We write $\psi:=(\log p)'$ for the
score.
\end{itemize}
The constants $\bar\kappa$, $g_0$, $K_g$, $L$,
$\beta,\Lambda_2,C_p,c_p,\theta_0,K_0$ and the multiplier $\mult$ are
called \emph{the parameters}; the constants $C_*$ and $C$ of the theorem
are to depend only on them. Three normalizations are made. By
(S3)(ii), $\E\exp(\theta|\varepsilon|^\beta)<\infty$ for every
$\theta<c_p$; decreasing $\theta_0$ and increasing $K_0$ if necessary,
we assume $\theta_0\le c_p/2$ and
$\E\exp(\theta_0|\varepsilon|^\beta)\le K_0$. Since $\bar\gamma$ is only
an upper bound, we assume $\bar\gamma\ge\frac12$. Since a total
variation distance is at most one, it suffices to prove the theorem for
$n\le c_1N$ with a small constant $c_1$, which is assumed from now on;
the sample is $S:=\{1,\dots,n\}$ and $\mu:=\mathrm{law}(Y_1)$.

\paragraph{Vector-valued states.} For a family $v=(v_l)$ of states,
$|v|$ is the vector of their maximum norms, and $P$ acts coordinatewise,
so that $|(Pv)_l|\le(P|v|)_l$ and the dimensions of the states enter no
constant. To keep the notation of the scalar case, statements about a
vector-valued aggregate that are made coordinate by coordinate are
written as for a real one.

\paragraph{Types.} We write $\xi_i$ for the \emph{enlarged type}
$(\xi_i,X_i,Y^{[0]}_i)$ of unit $i$, and $w$, $g$ for the graphon and
the degree function regarded as functions of enlarged types. The
enlarged types are i.i.d., (G) holds for them, and the inputs $X_i$ and
baselines $Y^{[0]}_i$ are functions of the type. The noises are
independent of the types and of the edge variables $U_{ij}$, which we
also call the uniforms.

\paragraph{Isolated quantities.} Let $\Yc^{[r]}_i$ and $\Yc^*_i$ be the
isolated states and outcomes of Section~\ref{sec:general}. Only the
last round carries noise; removing it, put
\[
\cM_i:=\Yc^{[\dd]}_i-\varepsilon_i
=\varphi_{\dd}\big(X_i,0,0,\Yc^{[\dd-1]}_i\big),\qquad
\cM^*_i:=\max\Big(\max_{0\le r<\dd}\big|\Yc^{[r]}_i\big|,\ |\cM_i|\Big) .
\]
These are functions of the type. $\cM_i$ is the mean response of unit
$i$ in the last round when it has no neighbors in any round, and
$\cM_i+\varepsilon_i$ is its isolated outcome. We write
$W:=Y^{[\dd-1]}$ for the \emph{lagged state}; $W_i$ is the own previous
state of unit $i$ in the last round, and $b_i:=(Ph^-(W))_i$ its lagged
aggregate. Both are functions of the types and the uniforms and do not
involve the noises.

The proof uses the tail condition (S3)(iii) for $\cM^*$ and for the
noise separately. By construction $\cM^*_i\le\Yc^*_i+|\varepsilon_i|$.
As $(u+v)^\beta\le u^\beta+v^\beta$ for $u,v\ge0$, the Cauchy--Schwarz
inequality gives, for $\theta:=\min(\theta_0/2,c_p/4)$,
\[
\E\exp\big(\theta(\cM^*_1)^\beta\big)\le
\Big(\E\exp\big(2\theta(\Yc^*_1)^\beta\big)\Big)^{1/2}
\Big(\E\exp\big(2\theta|\varepsilon_1|^\beta\big)\Big)^{1/2}
\le K_0^{1/2}\Big(C_p\int e^{-c_p|u|^\beta/2}\,du\Big)^{1/2},
\]
by (S3)(iii) for the first factor and (S3)(ii) for the second. Hence,
after replacing $\theta_0$ by $\theta$ and $K_0$ by a constant depending
only on $(\beta,C_p,c_p,\theta_0,K_0)$, we may and do assume
\begin{equation}\label{jl:eq:theta0}
\theta_0\le\frac{c_p}2,\qquad
\E\exp\big(\theta_0(\cM^*_1)^\beta\big)\le K_0,\qquad
\E\exp\big(\theta_0|\varepsilon_1|^\beta\big)\le K_0 .
\end{equation}
This is the form in which (S3)(iii) is used below.

\paragraph{The multiplier.} The symbol $\mult$ denotes a common upper
bound for $1/(1-\bar\gamma)$, $\bar L$ and the multipliers $\mult_r$,
$r\le\dd$, of Section~\ref{sec:multiplier}. It is not the quantity
$m(y)$ of Section~\ref{jl:sec:calc}.

\paragraph{Roadmap and the role of bad events.}
After the reductions, the total variation distance splits as
\[
\TV\big(\mathrm{law}(Y_S),\mu^{\otimes n}\big)\le\underbrace{\E\,\TV\big(\mathrm{law}(Y_S\mid\Pop),\,\mu_\Pop^{\otimes n}\big)}_{\text{I: given the population}}+\underbrace{\TV\big(\E\,\mu_\Pop^{\otimes n},\,\mu^{\otimes n}\big)}_{\text{II: mixture over populations}},
\]
and the chain rule splits the relative entropy behind I into, for each $k$, a population part $I(Y_k;\Rest_k\mid\Pop)$ and an echo part $I(Y_k;Y_{<k}\mid\Rest_k)$.

\begin{center}
\begin{tabular}{lll}
\toprule
Piece&Mechanism&Where\\\midrule
Reductions&truncate tails and hubs; clip the aggregate&Section~\ref{jl:sec:red}\\
Conditional densities&clamping; sandwich by reference densities&Section~\ref{jl:sec:pin}\\
Population part of I&one-node stability of the feedback map&Section~\ref{jl:sec:pop}\\
Echo part of I&density ratio, marks, noise shift, edge averaging&Section~\ref{jl:sec:echo}\\
II&$\chi^2$ of a mixture of products&Section~\ref{jl:sec:proof}\\
\bottomrule
\end{tabular}
\end{center}

Every estimate is proved on high-probability graph events. On the complements a \emph{deliberately loose} bound suffices, because those events have probability $N^{-K}$ for a large fixed $K$: losing a factor $\log N$ there is harmless. These rare-event bounds are collected in Section~\ref{jl:sec:floor} and Section~\ref{jl:app:rare} and can be skipped on a first reading.

\paragraph{Conventions and notation.}\label{jl:sec:not}
$C,c$ denote positive constants depending only on the parameters and on the integer $K$ fixed in Section~\ref{jl:sec:red}; their values may change from line to line. They depend on $(\bar\gamma,\bar L_1,\bar L_2,\dd)$ only through $\mult$; wherever a bound is obtained by a recursion over the rounds, the constant is the same in every round and this is said. Constants that must be chosen in a definite order are named. All bounds are for $N\ge N_0$; smaller $N$ are covered by enlarging $C$. Inequalities between vectors or matrices are entrywise.

A subscript $-k$ marks an object computed in the graph with node $k$ removed ($G_{-k}$, $P_{-k}$, $Y_{-k}$), and on an entry the subscript is $l\sm k$ ($d_{l\sm k}$, $P_{ll'\sm k}$, $M_{i\sm k}$); with two nodes removed these are $-kl_0$ and $l\sm kl_0$. This is the convention of Appendices~\ref{app:verify} and~\ref{app:dkw}. A superscript $\flat$ marks a quantity that incorporates the earlier rounds when $\dd>1$. Events on which degrees are as their types predict are written $\mathcal D$ with sub- and superscripts ($\mathcal D^{(l_0)}$, $\mathcal D_k$); the two other good events, each local to one proof, are $\mathcal S_{\rm bnd}$ and $\mathcal S_\Pop$. The letters $a$ and $b$, with any decoration ($a_l$, $\bar a$, $\tilde a_l$, $b^s_l$, $\Delta b_l$, $\partial_a$, $C_a$, $C_b$), always refer to the same-round and the lagged aggregate, the second and third arguments of $\varphi_r$, and to nothing else; the fourth argument, the own previous state, is written $c$ only in (S1) and (M1), and elsewhere it is $W_i$ or $Y^{[r-1]}_i$. The sign $:=$ is used where a quantity is defined.

\begin{center}\footnotesize\setlength{\tabcolsep}{4pt}
\begin{tabular}{@{}lp{0.58\textwidth}@{}}
\toprule
\multicolumn{2}{l}{\emph{Model, sample and randomness}}\\\midrule
$\xi_i$; $\nu$, $\nu^\Gamma$&enlarged type $(\xi_i,X_i,Y^{[0]}_i)$; type law after (R1), and for sample nodes after (R2)\\
$\Yc^{[r]}_i$, $\Yc^*_i$; $\cM_i$, $\cM^*_i$&isolated states and outcomes (Section~\ref{sec:general}); the same with the noise removed\\
$W:=Y^{[\dd-1]}$, $b_i:=(Ph^-(W))_i$&lagged state ($W_i$: own previous state of $i$); lagged aggregate\\
$k\in S$, $T:=\{1,\dots,k-1\}$, $F$&node under study; earlier sample nodes; free nodes $[N]\sm(T\cup\{k\})$\\
$G_{-k}$, $d_{-k}$, $P_{-k}$&graph with $k$ removed, its degrees and transition matrix\\
$l_0$; $x^\circ$&a second node, whose variables are resampled (Section~\ref{jl:sec:pop}); $x$ after resampling\\
$\Att_k:=(\xi_k,(U_{kl})_{l\ne k})$; $\Att'$&attachment of $k$ (type and edge uniforms); an independent copy\\
$e:=(\varepsilon_i)_{i\in T}$, $\pi:=p^{\otimes T}$; $e^{(j)}$&noises of earlier sample nodes and their law; $e$ with $e_j$ resampled\\
$\Rest_k$, $\Pop$&all other randomness; the population (Section~\ref{jl:sec:pin})\\
$\beta$; $L_N$, $L_Y$, $\bar h$, $t_0$&tail index; truncation levels, all of order $(\log N)^{1/\beta}$\\
$\Gamma:=N^{2/5}$; $K$; $c_1$, $C_*$&hub threshold; rare-event exponent; $n\le c_1N$ and degree constant\\
$C_a$, $C_b$, $\Delta_0$&clip levels for the aggregates and uniform deviation bound (Section~\ref{jl:sec:red})\\
\midrule\multicolumn{2}{l}{\emph{Clamping, densities, kernels and echo}}\\\midrule
$M_{\mathcal C}(v)$, $M_k(y)$&mean responses of a clamped set; feedback map of $k$\\
$\mu$; $\mu_\Pop$, $\ell_\Pop$; $\bar\ell$&law of $Y_1$; its conditional law given the population, with density; density of $\mu$\\
$\psi:=(\log p)'$, $\varsigma_r(u):=|\psi(u)|+\Lambda_2r$&score; score envelope ($\varsigma:=\varsigma_3$, $\varsigma_\sharp:=\varsigma_{\Delta_0}$; Section~\ref{jl:sec:pin})\\
$p^\pm$, $\ell^\pm$, $\mathsf C_2(\omega)$, $\mathsf C_4$&density envelopes, reference densities, and envelope integrals (Lemma~\ref{jl:lem:ref})\\
$\bar R:=\sum_t\bar\gamma^t(P_{-k})^t$, $\Wk:=\bar R-I$&walk kernels on $G_{-k}$; $\Kb:=\sum_r(\Wk_{TT})^r$ bounds the Jacobian resolvent on $T$\\
$\sLm:=\bar L_1P_{-k}+\bar L_2I$, $\mathsf K_r$, $\bar R^\flat$&one lagged step; kernels over $r$ rounds; $\bar R$ with earlier rounds ($\bar R^\flat=\bar R$ if $\dd=1$)\\
$\G$, $\Hker$; $\esh$&generic walk kernels (length $\ge0$, resp.\ $\ge1$); max transition share into $T$\\
$\vartheta_l$, $\vartheta^\flat$, $\tah:=\bar R^\flat\vartheta$&weight of $k$ in the average of $l$; with earlier rounds; marks\\
$z$, $\delta_i$; $\rr$, $\ssc$, $\qq$&values on $T$ and response shift from $k$; density ratio, Schur complement, tilt \eqref{jl:eq:G}\\
$m(y)$, $m_{\max}(y)$&size of the interpolation source, for one and for two attachments (Section~\ref{jl:sec:calc})\\
$D^s$, $\mathsf T^s:=(I-D^s)^{-1}$&Jacobian of the mean responses of $T$ along the interpolation; its resolvent\\
$\V$, $\Bt$, $\Qk$&tree kernels: one mark and one leg; two legs; one mark and two legs (Section~\ref{jl:sec:calc})\\
$\kappa_j$, $\Jc_j$, $\Xi_j:=\tah_j+\bar\V_j+\Jc_j$&direct weight of $j$ in $k$'s aggregate; Jacobian terms; sensitivity weight of $e_j$\\
\bottomrule
\end{tabular}
\end{center}

\subsection{Reductions}\label{jl:sec:red}
The reductions replace the model by one in which (i) inputs are bounded by $C(\log N)^{1/\beta}$, (ii) sample nodes are not hubs, and (iii) the aggregate entering each response is clipped at a constant level. Each changes both sides of the theorem by at most $Cn/N$. The third is the important one: after it, every mean response is within a constant of $\cM_i$ \emph{surely}, and the $\varphi$-derivatives vanish wherever the aggregate is large. This removes every event on the noise from the rest of the argument.

Fix an integer $K\ge72$, the value required in Lemma~\ref{jl:lem:echo}. Let
\[
L_N:=(C_L\log N)^{1/\beta}\ \ \text{with}\ C_L:=11/\theta_0,\qquad L_Y:=\frac{2L_N}{1-\bar\gamma},\qquad\bar h:=L_Y+1,\qquad\Gamma:=N^{2/5},
\]
so that $\Pb(\cM^*>L_N)+\Pb(|\varepsilon|>L_N)\le2K_0N^{-11}$ by \eqref{jl:eq:theta0}. The hub threshold $\Gamma=N^{2/5}$ is chosen to balance the cost of excluding sample hubs ($n\Gamma^{-4}\ll n/N$ and $\Gamma^{29/11}\ge N$ in Lemma~\ref{jl:lem:trunc}) against the bilinear edge-averaging budget in Lemma~\ref{jl:lem:edge} ($\bar h^2\Gamma^2\max(n,\Gamma\log N)/N^2\to0$). The levels $L_N$, $L_Y$ and $\bar h$ are of order $(\log N)^{1/\beta}$, and by (G) the mean degree scale $\lambda$ exceeds them by the factor $C_*$.

\paragraph{(R1) Bounded inputs.} Condition every type on $\{\cM^*(\xi)\le L_N\}$. The types remain i.i.d.; $\mathrm{law}(Y_S)$ moves by at most $NK_0N^{-11}$ in total variation and $\mu^{\otimes n}$ by at most $n$ times that.

\paragraph{(R2) No sample hubs.} Let $\mathbb M^\Gamma$ be the model in which, in addition, the types of the sample nodes are conditioned on $\{g(\xi)\le\Gamma\}$. Write $\nu$ for the type law after (R1) and $\nu^\Gamma$ for the sample-type law. By (G), $\Pb(g(\xi_1)>\Gamma)\le K_g\Gamma^{-4}=K_gN^{-8/5}$ before (R1), and at most twice that under $\nu$. The cost of this step is Lemma~\ref{jl:lem:trunc}, proved in Section~\ref{jl:sec:pop}.

\emph{Effect on (G).} Let $x$ be a type and $\xi\sim\nu$ or $\nu^\Gamma$. The conditioning event $E_{\rm tr}$ has $\Pb(E_{\rm tr}^c)\le2K_gN^{-8/5}$, so $\E[w(x,\xi)\mid E_{\rm tr}]\le2g(x)$, and by (G) and Cauchy--Schwarz $\E[w(x,\xi)\one_{E_{\rm tr}^c}]\le\bar\kappa g(x)\E[g\one_{E_{\rm tr}^c}]\le\frac12g(x)$. Hence, in every model considered below,
\begin{equation}\label{jl:eq:deg}
\tfrac12\,\lambda\,g_i\le\E[d_i\mid\xi_i]\le2\,\lambda\,g_i,\qquad\Pb(A_{ij}=1\mid\xi_i,\xi_j)\le\rho\,\bar\kappa\,g_i\,g_j,
\end{equation}
and moments of $g$ and of $\cM$ at most double. \emph{From here on, (G) is used only through \eqref{jl:eq:deg}, $g\ge g_0$, $\E g^4\le2K_g$, and $g\le\Gamma$ on the sample.}

\paragraph{(R3) Clipping the aggregate.} The next lemma bounds every neighborhood average of $\cM^*+|\varepsilon|$ by a constant. The point of clipping the aggregate at this level is that whenever a derivative of $\varphi$ is nonzero, the aggregate is bounded by $C_a+1$, which eliminates all noise-truncation events in the derivative calculus of Section~\ref{jl:sec:calc} (see \eqref{jl:eq:key}).
\begin{lemma}[Aggregate bound]\label{jl:lem:agg}
There is $C_{\rm ag}$, depending only on the parameters and not on $K$, such that for $C_*$ large, in each of the models above, with probability at least $1-N^{-K}-CN^{-10}$: $\ (P(\cM^*+|\varepsilon|))_i\le(1-\bar\gamma)C_{\rm ag}$ for all $i$.
\end{lemma}
\begin{proof}
Let $V_l:=\cM^*_l+|\varepsilon_l|$ and $V_l^\wedge:=\min(V_l,2L_N)$. Outside an event of probability at most $2K_0N^{-10}$, $V_l=V_l^\wedge$ for all $l$, so it suffices to bound $\sum_lA_{il}V_l^\wedge$. Put
\[
\theta:=\theta_1\,(2L_N)^{\beta-1},\qquad\theta_1:=\theta_0/8 .
\]
For $0\le v\le2L_N$ we have $\theta v=\theta_1(v/2L_N)^{1-\beta}v^\beta\le\theta_1v^\beta$; this is where $\beta\le1$ is used. Also $V_l^\beta\le(\cM^*_l)^\beta+|\varepsilon_l|^\beta$. So, by $e^x-1\le xe^x$,
\[
e^{\theta V_l^\wedge}-1\le\theta\,V_l\,\exp\big(\theta_1((\cM^*_l)^\beta+|\varepsilon_l|^\beta)\big).
\]
Fix $i$ and condition on $\xi_i$. The triples $(\xi_l,U_{il},\varepsilon_l)$, $l\ne i$, are independent, and by \eqref{jl:eq:deg},
\[
\E\big[e^{\theta A_{il}V_l^\wedge}\mid\xi_i\big]\le1+\rho\,\bar\kappa\,g_i\,\theta\,\E\big[g(\xi_l)\,V_l\,e^{\theta_1((\cM^*_l)^\beta+|\varepsilon_l|^\beta)}\big]\le1+C_1\rho\,g_i\,\theta ,
\]
where $C_1$ is finite by Cauchy--Schwarz, $\E g^2<\infty$ and \eqref{jl:eq:theta0}: $V^2e^{2\theta_1((\cM^*)^\beta+|\varepsilon|^\beta)}\le Ce^{3\theta_1((\cM^*)^\beta+|\varepsilon|^\beta)}$ and $3\theta_1\le\theta_0/2$. So $\E[e^{\theta\sum_lA_{il}V_l^\wedge}\mid\xi_i]\le e^{C_1\lambda g_i\theta}$ and, with $C_2:=C_1+1$,
\[
\Pb\Big(\sum_lA_{il}V_l^\wedge\ge C_2\lambda g_i\Bigm|\xi_i\Big)\le e^{-\theta\lambda g_i}=\exp\big(-\theta_1(2L_N)^{\beta-1}\lambda g_i\big)\le N^{-K-2}
\]
once $C_*g_0\theta_1\ge(K+2)\,2^{1-\beta}C_L^{(1-\beta)/\beta}$, because $(2L_N)^{1-\beta}\log N=2^{1-\beta}C_L^{(1-\beta)/\beta}(\log N)^{1/\beta}$. By Lemma~\ref{jl:lem:ev}(E1), $d_i\ge\lambda g_i/4$ outside an event of the same size. Take $(1-\bar\gamma)C_{\rm ag}:=4C_2$ and a union bound.
\end{proof}

Define constants $C^{[r]}:=C_{\rm ag}\,\mult_r$ for $0\le r\le\dd$, and
put $C_a:=C^{[\dd]}$, $C_b:=C^{[\dd-1]}$. All of them are at most
$C_{\rm ag}\mult$. For a level $c>0$ let $\mathrm{cl}_c:\R\to\R$ be odd,
nondecreasing and $C^3$, with $\mathrm{cl}_c(u)=u$ for $|u|\le c$,
$\mathrm{cl}_c$ constant for $|u|\ge c+1$, $0\le\mathrm{cl}_c'\le1$ and
$|\mathrm{cl}_c''|,|\mathrm{cl}_c'''|\le C$ (bounds not depending on the
level); on vectors $\mathrm{cl}_c$ acts coordinatewise, and it is then
$1$-Lipschitz for the maximum norm. Define, for every round,
\[
\tilde\varphi_r(x,a,b,c):=\varphi_r\big(x,\mathrm{cl}_{C^{[r]}}(a),
\mathrm{cl}_{C^{[r-1]}}(b),c\big),\qquad\text{and for the last round}
\quad\tilde h:=\mathrm{cl}_{L_Y}\circ h .
\]
Only the two aggregates are clipped; the own previous state is not.
\begin{lemma}[Clipping]\label{jl:lem:clip}
On an event of probability at least $1-N^{-K}-CN^{-10}$, the states
$Y^{[1]},\dots,Y^{[\dd]}$ of the original system also solve the system
with $(\tilde\varphi_r)_r$ and $\tilde h$. Consequently replacing
$(\varphi_r)_r$, $h$ by $(\tilde\varphi_r)_r$, $\tilde h$ moves
$\mathrm{law}(Y_S)$ and $\mu^{\otimes n}$ by at most $CnN^{-9}$ in total
variation.
\end{lemma}
\begin{proof}
By Lemma~\ref{lem:att}(a), applied on the graph $G$ itself, for $0\le r\le\dd$
\[
|Y^{[r]}|\le\mathsf R_r\,V,\qquad V:=\cM^*+|\varepsilon| ,
\]
where $\mathsf R_r=\sum_{s\ge0}c^{(r)}_sP^s$ has nonnegative coefficients
of total mass $\mult_r$; indeed the isolated outcomes of
Section~\ref{sec:general} satisfy $\Yc^*\le\cM^*+|\varepsilon|$. Since
$P^{s+1}v\le\max_j(Pv)_j$ for $v\ge0$ and every $s\ge0$, on the event of
Lemma~\ref{jl:lem:agg}
\[
A_r:=\max_i\big(P|Y^{[r]}|\big)_i\le\mult_r\,\max_j(PV)_j
\le\mult_r\,(1-\bar\gamma)\,C_{\rm ag}\le C^{[r]} .
\]
Hence in round $r$ the same-round aggregate has norm at most $C^{[r]}$
and the lagged aggregate at most $C^{[r-1]}$, each coordinate being at
most the norm, and the clip maps act as the identity there. So the
original states solve the system with the clipped aggregates and the
original $h$, and the computation behind \eqref{jl:eq:always} below, which
uses only the clipping of the aggregates, gives
$|Y_i|\le|\cM_i|+|\varepsilon_i|+\Delta_0$. On
$\{\max_i|\varepsilon_i|\le L_N\}$, after (R1), this is at most
$2L_N+\Delta_0\le L_Y$ for $N$ large, so $|h(Y_i)|\le L_Y$ and
$\mathrm{cl}_{L_Y}$ acts as the identity as well.
Both systems have unique solutions.
\end{proof}
\textbf{From now on $\varphi_r$ and $h$ denote $\tilde\varphi_r$ and
$\tilde h$.} For a vector or real aggregate $a$ write $\bar a$ for its
coordinatewise projection onto $[-(C+1),C+1]$, with $C$ the clip level
of the argument in question. Let
\[
e_0:=0,\qquad e_r:=\bar\gamma\,(C^{[r]}+1)+\bar L_1\,(C^{[r-1]}+1)
+\bar L_2\,e_{r-1}\quad(1\le r\le\dd),\qquad\Delta_0:=e_{\dd} .
\]
Since $\sum_{j<r}\bar L_2^{\,j}\le\mult$ and
$\bar\gamma+\bar L_1\le1+\mult$, we have
$e_r\le(1+C_{\rm ag}\mult)(1+\mult)\mult$ for every $r$; so $\Delta_0$
is a constant that depends on the gains and the number of rounds only
through $\mult$. Under the coordinatewise map
$\Psi(a,b,c):=(\mathrm{cl}_{C_a}(a),\mathrm{cl}_{C_b}(b),c)$, directions
$u_1,u_2,u_3$ of maximum norm at most one satisfy
$|D\Psi[u_1]|\le1$, $|D^2\Psi[u_1,u_2]|\le C$ and
$|D^3\Psi[u_1,u_2,u_3]|\le C$ in the maximum norm; by the chain rule,
(S1) and (S2), the directional derivatives of $\tilde\varphi_{\dd}$ of
orders two and three along such directions are bounded by a multiple of
$L+\mult$ with no dependence on the state dimension $p_{\dd-1}$. With
$L$ enlarged by this constant factor the modified maps satisfy:
\begin{itemize}\itemsep1pt
\item[(M1)] \emph{Last round.} $|\partial_a\varphi|\le\bar\gamma$,
$|\partial_{u_b}\varphi|\le\bar L_1$, $|\partial_{u_c}\varphi|\le\bar L_2$
for unit directions $u_b,u_c$ in the $b$- and $c$-spaces, and all
second- and third-order directional derivatives of $\varphi$ along
directions of maximum norm at most one are bounded by $L$. Every
derivative involving $a$ vanishes for $|a|\ge C_a+1$, and every partial
derivative involving a coordinate of $b$ vanishes when that coordinate
exceeds $C_b+1$ in absolute value; and
$\varphi(x,a,b,c)=\varphi(x,\bar a,\bar b,c)$. Hence
$|\varphi(x,a,b,c)-\varphi(x,a',b',c')|\le\bar\gamma|\bar a-\bar a'|
+\bar L_1|\bar b-\bar b'|+\bar L_2|c-c'|$, and $\partial_a\varphi$ is
$L$-Lipschitz in $(\bar a,\bar b,c)$;
\item[(M2)] $h(0)=0$, $|h(y)|\le\min(|y|,\bar h)$, $|h'|\le1$,
$|h''|,|h'''|\le L$;
\item[(M3)] \emph{Earlier rounds.} Each $\varphi_r$ depends on $(a,b)$
through their projections onto the clip intervals, is
$\bar\gamma$-Lipschitz in $\bar a$, $\bar L_1$-Lipschitz in $\bar b$ and
$\bar L_2$-Lipschitz in $c$.
\end{itemize}
The noise is not truncated. In every system considered below (full, with
nodes removed, or with nodes clamped), surely,
\begin{equation}\label{jl:eq:always}
\begin{gathered}
\big|Y^{[r]}_i-\Yc^{[r]}_i\big|\le e_r\ \ (r<\dd),\qquad
\big|\varphi(X_i,a_i,b_i,W_i)-\cM_i\big|\le\Delta_0,\\
\text{so}\quad|Y_i|\le|\cM_i|+|\varepsilon_i|+C\quad\text{and}\quad
|Y^{[r]}_i|\le\cM^*_i+C\le L_N+C\ \ (r<\dd).
\end{gathered}
\end{equation}
Indeed, by (M1) and (M3) and the definition of the isolated states,
$|Y^{[r]}_i-\Yc^{[r]}_i|\le\bar\gamma|\bar a_i|+\bar L_1|\bar b_i|
+\bar L_2|Y^{[r-1]}_i-\Yc^{[r-1]}_i|$, and induction on $r$ gives the
first bound; the second is the same computation in the last round. In
particular the lagged state satisfies $|W_i|\le\cM^*_i+C$ surely, which
is why neither $h^-$ nor the own-state argument needs to be clipped.


\subsection{Clamped systems and conditional densities}\label{jl:sec:pin}

\begin{definition}[Clamping]\label{jl:def:pin}
Let $\mathcal C$ be a set of nodes and $v\in\R^{\mathcal C}$. The system \emph{clamped at $v$ on $\mathcal C$} is
\[
Y_i=\varphi\big(X_i,(Ph(Y))_i,b_i,W_i\big)+\varepsilon_i\quad(i\notin\mathcal C),\qquad Y_{\mathcal C}=v,
\]
that is, the outputs on $\mathcal C$ are held at the prescribed values and their equations are dropped. Its solution is written $Y^{\mathcal C\leftarrow v}$, and the \emph{mean responses} of the clamped nodes are $M_i(v):=\varphi(X_i,(Ph(Y^{\mathcal C\leftarrow v}))_i,b_i,W_i)$, $i\in\mathcal C$. Clamping concerns the last round only: the lagged aggregates $b_i:=(Ph^-(W))_i$ and the own previous states $W_i$ are computed from the earlier rounds, which involve neither the noises nor the clamped values, and they enter as fixed inputs (they are absent in the equilibrium case). The same definition applies in any graph, in particular in a graph with some nodes removed.
\end{definition}
\noindent Clamping is a purely deterministic operation, distinct from conditioning. Holding all types, uniforms, and free-node noises $(\varepsilon_i)_{i\notin\mathcal C}$ fixed, we drop the equations for $i\in\mathcal C$---so the noises $\varepsilon_{\mathcal C}$ do not enter at all---and solve for $Y_{[N]\setminus\mathcal C}$ with $Y_{\mathcal C}$ held at $v$. The term is used in the same sense for graphical models and for networks whose state is defined by an equilibrium \citep{weller2014clamping,ackley1985learning,scellier2017equilibrium}. Because each $i\in\mathcal C$ satisfies $Y_i=M_i+\varepsilon_i$ in the full system, the map $v\mapsto v-M_{\mathcal C}(v)$ recovers the exact values of $\varepsilon_{\mathcal C}$ that produce $Y_{\mathcal C}=v$. The proof uses two clampings: clamping $\{k\}$ at $y$ (Sections~\ref{jl:sec:pin} and~\ref{jl:sec:pop}) to obtain the conditional density of $Y_k$, and clamping $\{k\}\cup T$ at $(y,z)$ (Section~\ref{jl:sec:echo}) to obtain the joint density of $(Y_k,Y_T)$.

\begin{lemma}[Well-posedness]\label{jl:lem:wp}
The clamped system has a unique solution, which is $C^3$ in $(v,\varepsilon)$. The map $v\mapsto v-M_{\mathcal C}(v)$ is a $C^1$ bijection of $\R^{\mathcal C}$; the rows of $D_vM_{\mathcal C}$ sum in absolute value to at most $\bar\gamma$; and $\det(I-D_vM_{\mathcal C})>0$. This holds in any graph. With $\mathcal C=\emptyset$: $\varepsilon\mapsto Y$ is a $C^3$ bijection, and $|\partial Y_i/\partial\varepsilon_j|\le(\sum_t\bar\gamma^tP^t)_{ij}$.
\end{lemma}
\begin{proof}
The map $Y_{[N]\setminus\mathcal C}\mapsto(\varphi(X_i,(Ph(Y))_i,b_i,W_i)+\varepsilon_i)_{i\notin\mathcal C}$ is a $\bar\gamma$-contraction in the sup norm, because rows of $P$ sum to at most one and $|h'|\le1$; smoothness follows from the implicit function theorem. Given noises $(\varepsilon_i)_{i\in\mathcal C}$, the system in which the nodes of $\mathcal C$ are also free has a unique solution, which determines $v$; conversely $v$ determines those noises as $v-M_{\mathcal C}(v)$. So the map is a bijection, and it and its inverse are $C^1$. For the row sums: for $i_1,i_2\in\mathcal C$, $\partial_{v_{i_2}}M_{i_1}$ is $\partial_a\varphi$ times the derivative of the aggregate at the node $i_1$, which is a sum over walks from $i_1$ that stop on first hitting $\mathcal C$, with weight at most $\bar\gamma$ per step after the first; the total weight of walks from $i_1$ ending in $\mathcal C$ is at most one. For the determinant, replace $\varphi$ by $t\varphi$, $t\in[0,1]$: the determinant is continuous in $t$, nonzero by the row-sum bound, and equal to $1$ at $t=0$.
\end{proof}

\paragraph{The feedback map.} For a node $k$, clamping $\{k\}$ at $y$ gives the \emph{feedback map}
\[
M_k(y):=\varphi\big(X_k,\avgk(h(Y^{k\leftarrow y})),b_k,W_k\big),\qquad\avgk(v):=\frac1{\max(d_k,1)}\sum_{l\ne k}A_{kl}v_l
\]
(so $\avgk(v)=0$ if $d_k=0$). Given everything except $\varepsilon_k$, $Y_k$ is the unique solution of $y-M_k(y)=\varepsilon_k$. By \eqref{jl:eq:always}, $|M_k-\cM_k|\le\Delta_0$ surely, in every system.

\paragraph{Independence structure.} For a fixed sample node $k$, the randomness splits into four mutually independent blocks:
\begin{center}\small
\begin{tabular}{lll}
\toprule
Block & Variables & Role in the proof\\\midrule
$\Att_k$ (attachment) & $\xi_k$, $(U_{kl})_{l\ne k}$ & averaged over in Section~\ref{jl:sec:pop} and Lemma~\ref{jl:lem:edge}\\
$\varepsilon_k$ & noise of $k$ & produces the explicit density $p(y-M_k(y))$\\
$e$ & $(\varepsilon_i)_{i\in T}$, law $\pi:=p^{\otimes T}$ & Efron--Stein coordinates in the echo estimate\\
$\Rest_k$ (rest) & $(\xi_i)_{i\ne k}$, $(U_{ij})_{i,j\ne k}$, $(\varepsilon_i)_{i\in F}$ & held fixed throughout Section~\ref{jl:sec:echo}\\
\bottomrule
\end{tabular}
\end{center}
The \emph{population} $\Pop$ (types, noises, and mutual uniforms of non-sample nodes) is measurable with respect to $\Rest_k$.

\paragraph{The score.} Recall $\psi=(\log p)'$. Throughout the proof the
noise density is compared with shifted copies of itself, and the ratio
$p(u-\delta)/p(u)$ is governed by the score, so that exponential moments
of $\psi(\varepsilon)$ are needed repeatedly. The next lemma shows that
they come for free from the curvature bound $|(\log p)''|\le\Lambda_2$:
the score can be large only where the density is small, at a rate that
makes $e^{\theta|\psi|}$ integrable for every $\theta$. This is why (S3)
imposes no separate condition on the score.
\begin{lemma}[The score is controlled by the density]\label{jl:lem:score}
\begin{enumerate}\itemsep1pt
\item[(a)] $\psi(u)^2\le2\Lambda_2\log\big(\|p\|_\infty/p(u)\big)$ for all $u$.
\item[(b)] For all $\theta\ge0$ and $n_1\ge0$,
\[
\E\big[(1+|\varepsilon|)^{n_1}\,e^{\theta|\psi(\varepsilon)|}\big]\le e^{\theta^2\Lambda_2}\,C_p\int(1+|u|)^{n_1}\,e^{-c_p|u|^\beta/2}\,du<\infty .
\]
\end{enumerate}
\end{lemma}
\begin{proof}
(a) Let $f:=-\log p$, so that $|f''|\le\Lambda_2$ and $f\ge f_*:=-\log\|p\|_\infty$, which is finite by (S3)(ii). For all $u,v$, $f(v)\le f(u)+f'(u)(v-u)+\frac12\Lambda_2(v-u)^2$. With $v=u-f'(u)/\Lambda_2$ this gives $f_*\le f(u)-f'(u)^2/(2\Lambda_2)$.

(b) Let $\eta:=\log(\|p\|_\infty/p)\ge0$. By (a) and $\theta\sqrt{2\Lambda_2\eta}\le\frac12\eta+\theta^2\Lambda_2$, $\ p\,e^{\theta|\psi|}\le e^{\theta^2\Lambda_2}\,p\,e^{\eta/2}=e^{\theta^2\Lambda_2}\,\|p\|_\infty^{1/2}\,p^{1/2}$. By (S3)(ii), $\|p\|_\infty\le C_p$ and $p^{1/2}\le C_p^{1/2}e^{-c_p|u|^\beta/2}$.
\end{proof}

\paragraph{Score and density envelopes.} For $r\ge0$ let
\[
\varsigma_r(u):=|\psi(u)|+\Lambda_2r,\qquad\varsigma:=\varsigma_3,\qquad\varsigma_\sharp:=\varsigma_{\Delta_0},\qquad C_{\rm sc}:=\log\E\,e^{\varsigma(\varepsilon)}.
\]
Since $\psi$ is $\Lambda_2$-Lipschitz, $\varsigma_r(u)$ bounds the score within distance $r$ of $u$:
\begin{itemize}\itemsep1pt
\item[(F1)] $|\psi(v)|\le\varsigma_r(u)$ if $|v-u|\le r$; $\ \varsigma_r(u+t)\le\varsigma_{r+1}(u)$ if $|t|\le1$; and $|\log p(u-\delta)-\log p(u)|\le|\delta|\,\varsigma_r(u)$ if $|\delta|\le r$.
\item[(F2)] $\E e^{x\varsigma(\varepsilon)}\le e^{C_{\rm sc}x}$ for $0\le x\le1$. (Jensen.)
\item[(F3)] $\E[\varsigma(\varepsilon)^re^{x\varsigma(\varepsilon)}]\le C\,e^{C_{\rm sc}x}$ for $0\le x\le\frac12$ and $r\in\{0,1,2\}$. (Cauchy--Schwarz and (F2).)
\item[(F4)] $\E\big[(1+|\varepsilon|)^{n_1}\,\varsigma_r(\varepsilon)^{n_2}\,e^{\theta\varsigma_r(\varepsilon)}\big]<\infty$ for all $n_1,n_2,\theta,r\ge0$. (Lemma~\ref{jl:lem:score}(b).)
\end{itemize}
We call the constants in (F2)--(F4) \emph{score moments}. They depend only on $\Lambda_2,\beta,C_p,c_p$, on $\Delta_0$ where $\varsigma_\sharp$ is involved, and on the indicated exponents.

The \emph{density envelopes} and \emph{reference densities} are, with $\nu^\Gamma$ the law of a sample type,
\[
p^+(u):=\sup_{|\delta|\le\Delta_0}p(u-\delta),\qquad p^-(u):=\inf_{|\delta|\le\Delta_0}p(u-\delta),\qquad\ell^\pm(y):=\E_{\nu^\Gamma}\,p^\pm\big(y-\cM(\xi)\big),
\]
and for a measurable weight $\omega\ge0$ on $\R$ we put
\[
\mathsf C_2(\omega):=\int\frac{(p^+)^2}{p^-}\,\omega^2\,du,\qquad\mathsf C_4:=\int\frac{(p^+)^4}{(p^-)^3}\,du,\qquad\ell^{++}(y):=\E_{\nu^\Gamma}\Big[\frac{(p^+)^2}{p^-}\big(y-\cM(\xi)\big)\Big].
\]

After the reductions, the response of a sampled unit differs from its
isolated value $\cM$ by at most $\Delta_0$, whatever the graph. The
conditional density of an outcome is therefore squeezed between the two
envelopes, evaluated at the residual from the isolated value, and these
do not depend on the graph. The next lemma makes this precise. Part (a)
shows that the envelopes are within an explicit factor of $p$, controlled
by the score, so that the constants $\mathsf C_2(\omega)$ and $\mathsf C_4$
are finite; parts (b) and (c) give the squeeze for the density of one
outcome, conditionally and after averaging over the type; and part (d)
is the form in which it is used, to bound integrals of squared densities
against the reference density $\ell^-$ in the $\chi^2$ estimates of
Sections~\ref{jl:sec:pop} and~\ref{jl:sec:echo}.
\begin{lemma}[Sandwich]\label{jl:lem:ref}
\begin{enumerate}\itemsep1pt
\item[(a)] For all $u$,
\[
e^{-\frac12\Lambda_2\Delta_0^2-\Delta_0|\psi(u)|}\,p(u)\le p^-(u)\le p(u)\le p^+(u)\le e^{\frac12\Lambda_2\Delta_0^2+\Delta_0|\psi(u)|}\,p(u).
\]
Hence $\int p^-\in[e^{-\frac12\Lambda_2\Delta_0^2-\Delta_0\E|\psi(\varepsilon)|},1]$,
\[
\mathsf C_2(\omega)\le C\,\E\big[e^{3\Delta_0|\psi(\varepsilon)|}\,\omega(\varepsilon)^2\big],\qquad\mathsf C_4\le C\,\E\,e^{7\Delta_0|\psi(\varepsilon)|}<\infty,
\]
and $\mathsf C_2(\omega)<\infty$ whenever $\omega(u)\le C(1+|u|)^{n_1}\varsigma_\sharp(u)^{n_2}e^{\theta\varsigma_\sharp(u)}$, by (F4).
\item[(b)] $|M_k(y)-\cM_k|\le\Delta_0$ and $|M_k'(y)|\le\bar\gamma^2$, surely. Given everything except $\varepsilon_k$, $Y_k$ has density $f_k(y):=p(y-M_k(y))(1-M_k'(y))$, and
\[
(1-\bar\gamma^2)\,p^-(y-\cM_k)\le f_k(y)\le2\,p^+(y-\cM_k).
\]
\item[(c)] If $\mathcal W$ is a $\sigma$-field independent of $(\xi_k,\varepsilon_k)$, $k\in S$, the conditional density of $Y_k$ given $\mathcal W$ lies in $[(1-\bar\gamma^2)\ell^-,\,2\ell^+]$.
\item[(d)] \emph{Integrated comparison.} For measurable $f\ge0$ on the type space and $\omega\ge0$ on $\R$,
\[
\int\frac{\big(\E_{\nu^\Gamma}\big[p^+(y-\cM(\xi))\,\omega(y-\cM(\xi))\,f(\xi)\big]\big)^2}{\ell^-(y)}\,dy\ \le\ \mathsf C_2(\omega)\,\E_{\nu^\Gamma}f(\xi)^2 .
\]
In particular $\int(\ell^+)^2/\ell^-\le\mathsf C_2(1)$. Moreover $(\ell^+)^2\le\ell^-\,\ell^{++}$ and $\int(\ell^{++})^2/\ell^-\le\mathsf C_4$.
\end{enumerate}
\end{lemma}
\begin{proof}
(a) For $|\delta|\le\Delta_0$, $|\log p(u-\delta)-\log p(u)|=|\int_0^\delta\psi(u-t)\,dt|\le|\delta|\,|\psi(u)|+\frac12\Lambda_2\delta^2$. The lower bound on $\int p^-$ is Jensen's inequality for $\int p^-\ge\E e^{-\frac12\Lambda_2\Delta_0^2-\Delta_0|\psi(\varepsilon)|}$. For the last two, $(p^+)^2/p^-\le e^{\frac32\Lambda_2\Delta_0^2+3\Delta_0|\psi|}p$ and $(p^+)^4/(p^-)^3\le e^{\frac72\Lambda_2\Delta_0^2+7\Delta_0|\psi|}p$.

(b) The first bound is \eqref{jl:eq:always}. $M_k'=\partial_a\varphi\cdot\avgk(h'(Y)\dot Y)$ with $\dot Y=\partial_yY^{k\leftarrow y}$; from the differentiated system, $\|\dot Y\|_\infty\le\bar\gamma\max(1,\|\dot Y\|_\infty)$, so $\|\dot Y\|_\infty\le\bar\gamma$. The density is the change of variables $\varepsilon_k\mapsto y$, and the comparison is the definition of $p^\pm$.

(c) Take conditional expectations in (b); $\cM_k$ is independent of $\mathcal W$.

(d) Fix $y$ and write $u=y-\cM(\xi)$. By Cauchy--Schwarz with weight $p^-(u)$,
\[
\big(\E_{\nu^\Gamma}[p^+(u)\omega(u)f(\xi)]\big)^2\le\E_{\nu^\Gamma}\big[p^-(u)\big]\cdot\E_{\nu^\Gamma}\Big[\frac{(p^+)^2}{p^-}(u)\,\omega(u)^2f(\xi)^2\Big],
\]
and the first factor is $\ell^-(y)$. Divide by $\ell^-(y)$ and integrate in $y$: by Fubini and translation invariance, the integral of $\frac{(p^+)^2}{p^-}(y-\cM(\xi))\,\omega(y-\cM(\xi))^2$ over $y$ is $\mathsf C_2(\omega)$ for every $\xi$. The second claim is the case $\omega\equiv f\equiv1$. The last two are the same Cauchy--Schwarz inequality applied to $\ell^+=\E_{\nu^\Gamma}[p^+]$ and to $\ell^{++}=\E_{\nu^\Gamma}[(p^+)^2/p^-]$.
\end{proof}
The reference densities $\ell^+$ and $\ell^-$ are not comparable pointwise unless the score is bounded; part (d) replaces pointwise comparisons throughout by integrated comparisons that lose only constants.

\subsection{Graph preliminaries: events, walk kernels and marks}\label{jl:sec:graph}
Everything in the proof is eventually expressed through walks on the
graph without the node $k$. A perturbation at one node reaches another
along walks, damped by the gain $\bar\gamma$ at each step, and the
clamped nodes of the sample interrupt these walks. This section collects
what is needed about such walks, in three parts: events on which the
graph is regular enough (Lemma~\ref{jl:lem:ev}); a calculus of walk
kernels, with the few properties of them that are used
(Lemma~\ref{jl:lem:ker}); and the marks, which record how much each node
hears from $k$. None of it involves the outcome model beyond the gains.

Three properties of the graph are used, and each has a specific role.
Degrees must be comparable with their expectations (E1), so that a
node's weight in a neighbor's average is of order $1/\lambda$ and the
walk is reversible with respect to a measure comparable with the degree
function. No node may have too many neighbors in the sample (E2), so
that a walk rarely steps into the sample. And the sample must not
contain too much total degree (E3), which is where the exclusion of
hubs from the sample in (R2) is used. All three hold with overwhelming
probability once $\lambda$ exceeds a multiple of $\log N$, and the proof
works on their intersection.

\begin{lemma}[Graph events]\label{jl:lem:ev}
For $C_*$ large, each of the following holds with probability at least $1-N^{-K}$ in $\mathbb M^\Gamma$; (E1) and (E2) hold also when some or all sample types are drawn from $\nu$ instead of $\nu^\Gamma$.
\begin{itemize}\itemsep1pt
\item[(E1)] For every node $i$, in $G$ and in $G$ with any one or two nodes removed, the degree of $i$ lies in $[\lambda g_i/4,\,4\lambda g_i]$.
\item[(E2)] Every node $j$ has at most $C(g_j\lambda n/N+\log N)$ neighbors in $S$.
\item[(E3)] $\sum_{i\in S}(1+g_i)\le C(n+\Gamma\log N)$.
\end{itemize}
\end{lemma}
\begin{proof}
(E1) Given $\xi_i$, the indicators $A_{il}$, $l\ne i$, are independent with $\E[d_i\mid\xi_i]\in[\lambda g_i/2,2\lambda g_i]$ by \eqref{jl:eq:deg}; Chernoff gives failure probability $2e^{-c\lambda g_i}\le N^{-K-3}$, and removing two nodes changes a degree by at most $2$. (E2) Given $\xi_j$, the number of neighbors of $j$ in $S$ is a sum of at most $n$ independent indicators with mean at most $2n\rho g_j$; Chernoff. (E3) The $g_i$, $i\in S$, are i.i.d., bounded by $\Gamma$, with second moment at most $2K_g^{1/2}$; Bernstein's inequality with deviation $n+C\Gamma\log N$.
\end{proof}

\paragraph{Share of the earlier sample.}
The quantity that measures how often a walk meets the sample is the
largest probability, over starting points, of stepping into $T$. It is
small for two reasons: the sample is a small fraction of the population,
and the degrees are large. Its smallness is what makes the clamped nodes
a perturbation of the walk and not an obstacle to it, and several
constants below are fixed by requiring it to be small enough.

Let $\esh:=C_{\rm sh}\,(n/N+\log N/(\lambda g_0))$, with $C_{\rm sh}$ the constant from (E1)--(E2) such that
\begin{equation}\label{jl:eq:share}
\max_jP_{-k}(j,T)\le\esh .
\end{equation}
By the choice of $c_1$ and $C_*$, $\esh$ is below any prescribed constant. The constraints of this kind are: $\esh\le\frac1{4C}$ in (H5); $C\bar h/\lambda\le\frac14$ and $C\bar h^2/\lambda^2\le\frac12$ in Lemma~\ref{jl:lem:shift}; and $C\bar h/\lambda\le\frac18$, $Ct_0/\lambda\le1$ and $C\bar h\,t_0/\lambda^2\le\frac14$ in Lemmas~\ref{jl:lem:edge} and \ref{jl:lem:echo}. Since $\bar h$ and $t_0$ are of order $(\log N)^{1/\beta}$, all of them hold under (G) for $C_*$ large.

\paragraph{Walk kernels.}
The bounds in the proof involve many matrices of the same kind: power
series in the walk matrix with nonnegative coefficients. Keeping track
of each one would be unmanageable, and it is unnecessary, because the
estimates use only the total weight of a kernel and whether it allows
walks of length zero. We therefore work with two classes of kernels and,
as with constants, let the symbols stand for generic members.

A \emph{walk kernel of class $\mathscr G$} is a matrix $\sum_{t\ge0}\alpha_t(P_{-k})^t$ with $\alpha_t\ge0$, $\alpha_0\ge1$ and total mass $\sum_t\alpha_t\le C$; \emph{class $\mathscr H$} is the same with $\alpha_0=0$ (walks of length at least one). Only the mass of a kernel is used in what follows, never the rate at which its coefficients decay. The letter $\G$ denotes \emph{some} kernel of class $\mathscr G$ and $\Hker$ some kernel of class $\mathscr H$; as with $C$, different occurrences may be different kernels. Products of boundedly many kernels are again in the class, and in $\mathscr H$ if one factor is; $P_{-k}\G\le C\Hker$ and $\Hker\le\G$. Three kernels are fixed:
\[
\bar R:=\sum_{t\ge0}\bar\gamma^t(P_{-k})^t\in\mathscr G,\qquad\Wk:=\bar R-I\in\mathscr H,\qquad\Kb:=\sum_{r\ge0}(\Wk_{TT})^r\quad(T\times T).
\]
$\bar R$ bounds the sensitivity of outputs to perturbations (Lemma~\ref{jl:lem:wp}); $\Wk_{TT}$ bounds the Jacobian of the mean responses of $T$ with respect to the clamped values (Lemma~\ref{jl:lem:calc}); $\Kb$ bounds its resolvent.

\emph{Lagged channel.} For $\dd>1$ let
\[
\sLm:=\bar L_1\,P_{-k}+\bar L_2\,I ,
\]
which carries a state of the previous round to the next, through the
neighborhood average with gain $\bar L_1$ and through the unit's own
previous state with gain $\bar L_2$. Define kernels on $G_{-k}$ by
$\mathsf K_0:=0$ and $\mathsf K_r:=\bar R\,(I+\sLm\,\mathsf K_{r-1})$,
$r\ge1$, and let
\[
\bar R^\flat:=\bar R\,\big(I+(I+P_{-k})\,\mathsf K_{\dd-1}\big).
\]
Each of these is a power series in $P_{-k}$ with nonnegative coefficients
and constant coefficient at least one (for $r\ge1$), so they commute
with $P_{-k}$. As a power series $\sLm$ has mass $\bar L$, so the mass
$k_r$ of $\mathsf K_r$ satisfies $k_0=0$ and
$k_r=(1+\bar Lk_{r-1})/(1-\bar\gamma)$, the recursion of the multiplier
from a smaller start, and $k_r\le\mult_r\le\mult$; and the mass of
$\bar R^\flat$ is $(1+2k_{\dd-1})/(1-\bar\gamma)\le\mult(1+2\mult)$. So
they are kernels of class $\mathscr G$, with constants that depend on
$(\bar\gamma,\bar L_1,\bar L_2,\dd)$ through $\mult$ only. $\mathsf K_r$
bounds the effect on round $r$ of attaching $k$ (Lemma~\ref{jl:lem:att}).
In the equilibrium case $\bar R^\flat:=\bar R$.

The next lemma lists the properties of kernels that are used. They say,
in turn, that the total influence a node receives is bounded (H1); that
influence is nearly symmetric after weighting by degrees, which lets
sums over sources be exchanged for sums over targets (H2); that a single
entry of a kernel without the identity part is of order $1/\lambda$,
because the last step of a walk lands on a given node with that
probability (H3); that the sample receives only a small share of any
walk (H4); and that the walks which return to the sample repeatedly can
be summed, so that the Jacobian of the sample's responses with respect
to the clamped values is invertible with a controlled inverse (H5).

\begin{lemma}[Kernel facts]\label{jl:lem:ker}
On (E1)--(E2) for $G_{-k}$:
\begin{itemize}\itemsep1pt
\item[(H1)] $\sum_l\G_{il}\le C$.
\item[(H2)] $g_i\G_{il}\le Cg_l\G_{li}$; $\ \sum_ig_i\G_{il}\le Cg_l$; hence $\sum_i\G_{il}\le Cg_l$.
\item[(H3)] $\Hker_{il}\le\dfrac C\lambda\min\big(1,\dfrac{g_l}{g_i}\big)$.
\item[(H4)] $\sum_{i\in T}\Hker_{li}\le C\esh$, $\ \sum_{i\in T}g_i\Hker_{il}\le Cg_l\esh$; hence $\sum_{i\in T}\G_{li}\le C\one_T(l)+C\esh$, $\ \sum_{i\in T}\G_{il}\le C\one_T(l)+Cg_l\esh$, $\ \sum_{i\in T}g_i\G_{il}\le Cg_l$.
\item[(H5)] $\Kb$ is well defined; rows of $\Kb-I$ sum to at most $\frac12$; $g_i\Kb_{ii'}\le Cg_{i'}\Kb_{i'i}$; $\sum_{i}g_i(\Kb-I)_{ii'}\le C\esh g_{i'}$, so columns of $\Kb$ sum to at most $1+C\esh g_{i'}$; and $(\Kb-I)_{ii'}\le\dfrac C\lambda\min\big(1,\dfrac{g_{i'}}{g_i}\big)$.
\end{itemize}
\end{lemma}
\begin{proof}
(H1): $P_{-k}$ is sub-stochastic and $\sum_t\alpha_t<\infty$. (H2): reversibility, $d_{i\sm k}(P_{-k})^t_{il}=d_{l\sm k}(P_{-k})^t_{li}$, and (E1). (H3): for $t\ge1$, $(P_{-k})^t_{il}\le\max_jP_{jl\sm k}\le4/(\lambda g_0)$; the second bound follows from the first and (H2). (H4): for $t\ge1$, $(P_{-k})^t(l,T)\le\max_jP_{-k}(j,T)\le\esh$ by \eqref{jl:eq:share}; then (H2) and $g\ge g_0$. (H5): by (H4) rows of $\Wk_{TT}$ sum to at most $q:=C\esh\le\frac14$, so the series converges and rows of $\Kb-I$ sum to at most $q/(1-q)$. Each $\Wk_{TT}^r$ is reversible with respect to $d_{-k}$, which gives the second claim and $\sum_id_{i\sm k}(\Wk_{TT}^r)_{ii'}=d_{i'\sm k}\sum_i(\Wk^r_{TT})_{i'i}\le d_{i'\sm k}q^r$. Finally $(\Wk_{TT}^r)_{ii'}\le q^{r-1}\max_{i_1}\Wk_{i_1i'}\le q^{r-1}C/\lambda$, and reversibility gives the factor $g_{i'}/g_i$.
\end{proof}

\paragraph{Marks.}
All the dependence of the sample on the node $k$ enters through the
edges of $k$. The marks summarize it in a single vector, which is linear
in the edge indicators of $k$; this linearity is what later allows the
attachment of $k$ to be averaged out explicitly, with exponential
moments (Lemma~\ref{jl:lem:edge}). For $l\ne k$ let
\[
\vartheta_l:=\frac{A_{lk}}{d_{l\sm k}+1},\qquad\tah:=\bar R^\flat\,\vartheta .
\]
$\vartheta_l$ is the weight node $l$ would give to $k$ in its average if $k$ were added to the graph; $\tah_l$ sums these weights along walks from $l$, discounted by $\bar\gamma$ per step, so it measures how much $l$ hears from $k$. We call $\tah$ the \emph{marks}. For $\dd>1$ the kernel $\bar R^\flat$ also follows the influence of $k$ through the earlier rounds. On (E1), $\vartheta_l\le CA_{kl}/(\lambda g_l)\le\frac12$ and $\tah_l\le C/\lambda$. Note $\vartheta\le\tah$ and $P_{-k}\tah\le\bar\gamma^{-1}\tah$.

\subsection{The population term: one-node stability of the feedback map}\label{jl:sec:pop}
This section proves the one-input stability statement used for the population part of term I and for term II: replacing the inputs of one node $l_0\ne k$ changes the conditional density of $Y_k$ by $O(1/N)$ in $L^2(dy/\ell^-)$, in mean square.

The argument has three stages. Lemmas~\ref{jl:lem:kern}
and~\ref{jl:lem:kernlag} bound the effect of one node on the feedback
map of $k$ and on its derivative, first in the equilibrium case and then
for finitely many rounds; Lemma~\ref{jl:lem:thru} is the tool needed for
the second. Lemma~\ref{jl:lem:pop} transfers the bound to the
conditional density of $Y_k$. Lemma~\ref{jl:lem:trunc}, which is
independent of the others, bounds the cost of the reduction (R2).

Fix $k\in S$ and $l_0\ne k$. Let a second configuration be obtained from the first by replacing $(\xi_{l_0},\varepsilon_{l_0})$, and any subset of the uniforms $U_{l_0i}$, $i\ne k$, by other values; then only edges at $l_0$ change (possibly including the edge $kl_0$, through the type of $l_0$). Circles mark the second configuration, to keep primes for derivatives: $M_k'(y)=\partial_yM_k(y)$, and for the second configuration $M_k^\circ$, $M_k^{\circ\prime}$. Let $\mathcal D^{(l_0)}$ be the degree event that (E1) holds in both configurations and $d_k,d_k^\circ\ge\lambda g_k/4$. Put
\[
\mathcal M_{l_0}:=1+\cM^*_{l_0}+|\varepsilon_{l_0}|+\cM^{*\circ}_{l_0}+|\varepsilon^\circ_{l_0}| .
\]

Given everything except $\varepsilon_k$, the outcome $Y_k$ has density
$p(y-M_k(y))(1-M_k'(y))$ (Lemma~\ref{jl:lem:ref}(b)), so it depends on
the node $l_0$ only through the feedback map $M_k$ and its derivative.
The first lemma bounds the change of both when the inputs of $l_0$ are
replaced. The change is of order $1/N$ on average over the edges of $k$:
the node $l_0$ acts on $k$ only along walks that end at a neighbor of
$k$, and a given node is a neighbor of $k$ with probability of order
$1/N$ times its degree function. The factor $g_{l_0}+g^\circ_{l_0}$
accounts for the number of nodes that $l_0$ reaches, and
$\mathcal M_{l_0}$ for the size of its outcomes in the two
configurations.
\begin{lemma}[Influence of one node on the feedback map]\label{jl:lem:kern}
In the equilibrium case, for all $y$, with $\E_{U_k}$ the expectation over $(U_{kl})_{l\ne k}$ given $\xi_k$ and everything else in both configurations,
\[
\E_{U_k}\Big[\big(|M_k(y)-M_k^\circ(y)|+|M_k'(y)-M_k^{\circ\prime}(y)|\big)\one_{\mathcal D^{(l_0)}}\Big]\le\frac CN\,\big(g_{l_0}+g^\circ_{l_0}\big)\,\mathcal M_{l_0}.
\]
Without the indicator the left side is at most $C$.
\end{lemma}
\begin{proof}
Both systems have $k$ clamped at $y$. Let $G_{-kl_0}$ be the graph on $[N]\setminus\{k,l_0\}$, common to both configurations, with $d_{-kl_0},P_{-kl_0}$ and walk kernels $\G_{-kl_0}$; on (E1) Lemma~\ref{jl:lem:ker}(H1)--(H3) holds for it. For $l\notin\{k,l_0\}$ let $\eta_l:=(A_{ll_0}+A^\circ_{ll_0})/d_{l\sm kl_0}$ and $\varrho:=\G_{-kl_0}\eta$. By (E1) and (H2),
\begin{equation}\label{jl:eq:rho}
\sum_lg_l\eta_l\le\frac4\lambda(d_{l_0}+d^\circ_{l_0})\le C(g_{l_0}+g^\circ_{l_0}),\qquad\sum_lg_l\varrho_l\le C(g_{l_0}+g^\circ_{l_0}),\qquad\sum_l\varrho_l\le C(g_{l_0}+g^\circ_{l_0}),
\end{equation}
and $\eta,\varrho$ do not depend on $U_k$. The last claim of the lemma is \eqref{jl:eq:always} and $|M_k'|\le\bar\gamma^2$.

\emph{A projection inequality.} If $a=(1-\theta)\tilde a+\theta u$ with $\theta\in[0,\frac12]$, then $|\bar a-\bar{\tilde a}|\le2\theta(|u|+C_a+1)$. Indeed, if $|\tilde a|\le|u|+2(C_a+1)$ then $|a-\tilde a|=\theta|u-\tilde a|$ gives the claim; otherwise $a$ has the sign of $\tilde a$ and $|a|\ge\frac12|\tilde a|-\frac12|u|>C_a+1$, so $\bar a=\bar{\tilde a}$.

\emph{Step 1: the other nodes.} For $l\notin\{k,l_0\}$ let $\Delta_l:=|Y_l-Y_l^\circ|$. The neighbors of $l$ other than $l_0$ are the same in both configurations; let $\tilde a_l,\tilde a_l^\circ$ be the averages of $h(Y)$, $h(Y^\circ)$ over them. Then $a_l=(1-\theta_l)\tilde a_l+\theta_lh(Y_{l_0})$ with $\theta_l:=A_{ll_0}/d_l$, and similarly for $a_l^\circ$. By the projection inequality, $|Y_{l_0}|\le C\mathcal M_{l_0}$ from \eqref{jl:eq:always}, and (M1),
\[
\Delta_l\le\bar\gamma|\bar a_l-\bar a_l^\circ|\le\bar\gamma\big(|\tilde a_l-\tilde a_l^\circ|+C\mathcal M_{l_0}\eta_l\big)\le\bar\gamma(P_{-kl_0}\Delta)_l+C\mathcal M_{l_0}\eta_l ,
\]
because the value at $k$ is $y$ in both. Hence $\Delta\le C\mathcal M_{l_0}\varrho$, and $|\bar a_l-\bar a_l^\circ|\le C\mathcal M_{l_0}\varrho_l$.

\emph{Step 2: $M_k$.} In the same way, with $\theta_k:=A_{kl_0}/\max(d_k,1)$, $\theta_k^\circ:=A^\circ_{kl_0}/\max(d_k^\circ,1)$ and $d_{k\sm l_0}$ the number of neighbors of $k$ other than $l_0$,
\[
|M_k-M_k^\circ|\le\bar\gamma|\bar a_k-\bar a_k^\circ|\le\frac{\bar\gamma}{\max(d_{k\sm l_0},1)}\sum_{l\notin\{k,l_0\}}A_{kl}\Delta_l+C(\theta_k+\theta_k^\circ)\mathcal M_{l_0}.
\]
On $\mathcal D^{(l_0)}$, $d_{k\sm l_0}\ge\lambda g_k/4-1\ge\lambda g_k/8$ (for $C_*$ large), so $1/d_{k\sm l_0}\le8/(\lambda g_k)$. Bounding $\one_{\mathcal D^{(l_0)}}\le1$ on the resulting nonnegative terms and using $\E_{U_k}A_{kl}\le\rho\bar\kappa g_kg_l$ from \eqref{jl:eq:deg},
\[
\E_{U_k}\Big[\frac{\one_{\mathcal D^{(l_0)}}}{\max(d_{k\sm l_0},1)}\sum_{l\notin\{k,l_0\}}A_{kl}\Delta_l\Big]\le\frac{8\rho\bar\kappa}\lambda\sum_lg_l\,C\mathcal M_{l_0}\varrho_l\le\frac{C\mathcal M_{l_0}}N(g_{l_0}+g^\circ_{l_0}),
\]
and $\E_{U_k}[(\theta_k+\theta_k^\circ)\one_{\mathcal D^{(l_0)}}]\le\frac CN(g_{l_0}+g^\circ_{l_0})$, by \eqref{jl:eq:rho}. The degree function of $k$ cancels.

\emph{Step 3: the derivative.} $M_k'=\partial_a\varphi(X_k,a_k)\,\avgk(h'(Y)\dot Y)$, where $\dot Y=\partial_yY$ on $[N]\setminus\{k\}$ solves $\dot Y=\mathcal A\dot Y+\mathsf f$ with $\mathcal A_{lj}:=\partial_a\varphi(X_l,a_l)P_{lj}h'(Y_j)$ and $\mathsf f_l:=\partial_a\varphi(X_l,a_l)A_{lk}h'(y)/d_l$. On (E1), $|\mathsf f|\le C/\lambda$ and hence $\|\dot Y\|_\infty\le C/\lambda$. Let $\Delta\dot Y:=|\dot Y-\dot Y^\circ|$; then $\Delta\dot Y\le\bar R^\circ\big(|(\mathcal A-\mathcal A^\circ)\dot Y|+|\mathsf f-\mathsf f^\circ|\big)$, where $\bar R^\circ$ is the walk kernel of the second graph on $[N]\setminus\{k\}$, dominated entrywise by a kernel $\G^\circ$ of its version without $k$, which does not depend on $U_k$. For $l\notin\{k,l_0\}$, using (M1)--(M2), Step~1, and that rows $l$ of $P,P^\circ$ differ by at most $2\eta_l$ in total variation,
\[
|((\mathcal A-\mathcal A^\circ)\dot Y)_l|\le\frac C\lambda\big[L|\bar a_l-\bar a_l^\circ|+2\eta_l+L(P^\circ\Delta)_l+2\eta_l\big]\le\frac{C\mathcal M_{l_0}}\lambda\varrho_l,\qquad|\mathsf f_l-\mathsf f_l^\circ|\le\frac{C\mathcal M_{l_0}}{\lambda g_l}A_{kl}\,\varrho_l ;
\]
and at $l_0$: $|((\mathcal A-\mathcal A^\circ)\dot Y)_{l_0}|\le C/\lambda$, $|\mathsf f_{l_0}-\mathsf f^\circ_{l_0}|\le C(A_{kl_0}+A^\circ_{kl_0})/\lambda$. Write $x=x^{(1)}+x^{(2)}$ for the resulting bound on $|(\mathcal A-\mathcal A^\circ)\dot Y|+|\mathsf f-\mathsf f^\circ|$, where $x^{(1)}_l:=C\mathcal M_{l_0}\varrho_l/\lambda$ for $l\ne l_0$, $x^{(1)}_{l_0}:=C/\lambda$, and $x^{(2)}$ collects the terms containing an edge of $k$. Then on $\mathcal D^{(l_0)}$,
\[
|M_k'-M_k^{\circ\prime}|\le\frac C\lambda|\bar a_k-\bar a_k^\circ|+\frac{C(A_{kl_0}+A^\circ_{kl_0})}{\lambda\,d_{k\sm l_0}}+\frac1{d_{k\sm l_0}}\sum_{l\notin\{k,l_0\}}A_{kl}\Big[\frac{CL}\lambda\Delta_l+(\G^\circ x)_l\Big].
\]
The first three contributions are $1/\lambda$ times quantities already bounded in Step~2. For the last, on $\mathcal D^{(l_0)}$:
\begin{itemize}\itemsep1pt
\item $x^{(1)}$: by (H2) in the second graph and \eqref{jl:eq:rho},
\[
\E_{U_k}\Big[\frac{\one_{\mathcal D^{(l_0)}}}{d_{k\sm l_0}}\sum_lA_{kl}(\G^\circ x^{(1)})_l\Big]\le\frac{8\rho\bar\kappa}\lambda\sum_lg_l(\G^\circ x^{(1)})_l\le\frac CN\sum_{l'}g^\circ_{l'}x^{(1)}_{l'}\le\frac{C\mathcal M_{l_0}}{N\lambda}(g_{l_0}+g^\circ_{l_0}).
\]
\item $x^{(2)}$, terms with $l'\ne l_0$: the quantity is $\frac1{d_{k\sm l_0}}\sum_{l,l'}A_{kl}\G^\circ_{ll'}A_{kl'}\,C\mathcal M_{l_0}\varrho_{l'}/(\lambda g_{l'})$. For $l\ne l'$, $\E_{U_k}[A_{kl}A_{kl'}]\le(\rho\bar\kappa g_k)^2g_lg_{l'}$; with $\sum_lg_l\G^\circ_{ll'}\le Cg_{l'}$ these terms contribute at most
\[
\frac{C\mathcal M_{l_0}\rho^2g_k}{\lambda^2}\sum_{l'}g_{l'}\varrho_{l'}\le\frac{C\mathcal M_{l_0}}N\cdot\frac{g_k}N\,(g_{l_0}+g^\circ_{l_0}),
\]
and $g_k/N\le1/\lambda$ because $\rho g_k\le1$. For $l=l'$, $\E_{U_k}A_{kl}\le\rho\bar\kappa g_kg_l$ and $\G^\circ_{ll}\le C$ give at most $\frac{C\mathcal M_{l_0}\rho}{\lambda^2}\sum_l\varrho_l\le\frac{C\mathcal M_{l_0}}{N\lambda}(g_{l_0}+g^\circ_{l_0})$.
\item $x^{(2)}$, the term at $l_0$: $A_{kl}\G^\circ_{ll_0}(A_{kl_0}+A^\circ_{kl_0})/\lambda$ with $l\ne l_0$. Bounding $A_{kl_0}+A^\circ_{kl_0}\le2$ gives expectation at most
\[
\frac8{\lambda g_k}\cdot\frac2\lambda\,\rho\bar\kappa g_k\sum_lg_l\G^\circ_{ll_0}\le\frac C{N\lambda}\,g^\circ_{l_0}.\qedhere
\]
\end{itemize}
\end{proof}

\paragraph{Lagged channel.}
With several rounds, the influence of $k$ on a node is transmitted not
only within the last round but also from each round to the next, and the
kernels have to be composed accordingly.

For $\dd>1$ the feedback map of $k$ also depends on $l_0$ through the earlier rounds, in which $k$ is not clamped but is an ordinary node. A change at $l_0$ then travels along walks that may pass through $k$, and the kernels that describe it depend on the edges of $k$. Let $o:=[N]\setminus\{k,l_0\}$, and let $\tilde P$ be the transition matrix of the graph on $o\cup\{k\}$ (so $l_0$ is removed and $k$ is present; this graph is the same in both configurations). With $\tilde\vartheta_l:=A_{lk}/(d_{l\sm kl_0}+1)$ for $l\in o$: $\tilde P_{lk}=\tilde\vartheta_l$, $\tilde P_{ll'}=(1-\tilde\vartheta_l)P_{ll'\sm kl_0}$, and $(\tilde Px)_k=\avg_{k\sm l_0}(x):=\frac1{\max(d_{k\sm l_0},1)}\sum_{l\in o}A_{kl}x_l$ (zero if $d_{k\sm l_0}=0$). The next lemma bounds a kernel on the graph with $k$ by kernels on the graph without $k$, which do not depend on the edges of $k$, by cutting each walk at its visits to $k$.
\begin{lemma}[Walks through $k$]\label{jl:lem:thru}
\begin{enumerate}\itemsep2pt
\item[(a)] Let $\kappa_s\ge0$, $s\ge0$, with $k^{(0)}:=\sum_s\kappa_s$, $k^{(1)}:=\sum_ss\,\kappa_s$ and $k^{(2)}:=\sum_ss(s-1)\kappa_s$ finite, and let $D_j:=\sum_{s>j}\kappa_s$. Put
\[
\mathsf K^+:=\sum_s\kappa_s\tilde P^s,\qquad\mathsf K:=\sum_s\kappa_s(P_{-kl_0})^s,
\]
\[
\mathsf H_1:=\sum_{j\ge0}D_j\,(P_{-kl_0})^j,\qquad\mathsf H_2:=\sum_{j\ge0}\Big(\sum_{t\ge1}D_{t+j}\Big)(P_{-kl_0})^j ,
\]
of masses $k^{(0)}$, $k^{(0)}$, $k^{(1)}$ and $\frac12k^{(2)}$. For every vector $x\ge0$ on $o\cup\{k\}$,
\[
(\mathsf K^+x)_k\le k^{(0)}x_k+\avg_{k\sm l_0}(\mathsf H_1x_o),
\]
\[
(\mathsf K^+x)_l\le(\mathsf Kx_o)_l+\|\tilde\vartheta\|_\infty\Big(k^{(1)}x_k+\avg_{k\sm l_0}(\mathsf H_2x_o)\Big)\quad(l\in o).
\]
\item[(b)] The kernel $\mathsf K_r$, $1\le r\le\dd$, has coefficients $\kappa_s$ with $k^{(0)}\le\mult$, $k^{(1)}\le\mult^2$ and $k^{(2)}\le4\mult^3$; and the coefficients of $\mathsf K_r$ are nondecreasing in $r$.
\end{enumerate}
\end{lemma}
\begin{proof}
(a) Write $P:=P_{-kl_0}$. Entrywise $\tilde P_{oo}\le P$, and rows of $\tilde P$ sum to at most one.

\emph{Start at $k$ (last exit).} Let $u\ge0$. Split the walks of length $u$ from $k$ according to the last time $t\le u$ at which they are at $k$. If $t=u$ the contribution is $(\tilde P^u)_{kk}x_k\le x_k$. If $t<u$, the walk returns to $k$ at time $t$ (weight at most one), steps to a neighbor in $o$ (the average $\avg_{k\sm l_0}$), and makes $u-t-1$ steps inside $o$ (weight at most that of $P^{u-t-1}$). So
\begin{equation}\label{jl:eq:lastexit}
(\tilde P^ux)_k\le x_k+\sum_{j=0}^{u-1}\avg_{k\sm l_0}(P^jx_o).
\end{equation}
\emph{Start at $l\in o$ (first passage).} Split the walks of length $s$ from $l$ according to the first time $t$ at which they are at $k$. Walks that avoid $k$ contribute at most $(P^sx_o)_l$. Walks with first passage at time $t\in\{1,\dots,s\}$ make $t-1$ steps inside $o$, then step to $k$, then continue from $k$ for $s-t$ steps; their contribution is $((\tilde P_{oo})^{t-1}\tilde\vartheta)_l\,(\tilde P^{s-t}x)_k\le\|\tilde\vartheta\|_\infty(\tilde P^{s-t}x)_k$. With \eqref{jl:eq:lastexit},
\[
(\tilde P^sx)_l\le(P^sx_o)_l+\|\tilde\vartheta\|_\infty\sum_{t=1}^s\Big(x_k+\sum_{j<s-t}\avg_{k\sm l_0}(P^jx_o)\Big).
\]
\emph{Summation.} Multiply \eqref{jl:eq:lastexit} by $\kappa_u$ and sum: the coefficient of $\avg_{k\sm l_0}(P^jx_o)$ is $\sum_{u>j}\kappa_u=D_j$. Multiply the last display by $\kappa_s$ and sum: the coefficient of $x_k$ is $\sum_ss\kappa_s$, and that of $\avg_{k\sm l_0}(P^jx_o)$ is $\sum_{t\ge1}\sum_{s>t+j}\kappa_s=\sum_{t\ge1}D_{t+j}$. The masses: $\sum_jD_j=\sum_ss\kappa_s$, and $\sum_j\sum_{t\ge1}D_{t+j}=\sum_{n\ge1}nD_n=\sum_s\kappa_s\,s(s-1)/2$.

(b) Let $c_\gamma:=1/(1-\bar\gamma)$, so that $\bar L_\gamma=\bar Lc_\gamma$. All the matrices involved are power series in $P_{-k}$ and commute. Unrolling the recursion, $\mathsf K_r=\sum_{j=0}^{r-1}\sLm^{\,j}\bar R^{\,j+1}$, which gives the monotonicity in $r$. As a power series in $P_{-k}$, the $j$th term has mass $c_\gamma\bar L_\gamma^{\,j}$, and divided by its mass it is the generating function of $S_j:=B_1+\dots+B_j+N_1+\dots+N_{j+1}$, where the variables are independent, $\Pb(B_i=1)=1-\Pb(B_i=0)=\bar L_1/\bar L$ (with $B_i\equiv0$ if $\bar L=0$), and $\Pb(N_i=n)=(1-\bar\gamma)\bar\gamma^n$, of mean $\bar\gamma c_\gamma$ and variance $\bar\gamma c_\gamma^2$. Hence $\E S_j\le j+(j+1)\bar\gamma c_\gamma\le(j+1)c_\gamma$, since $1+\bar\gamma c_\gamma=c_\gamma$; and, the variance of $B_i$ being at most $\frac14\le(1-\bar\gamma)c_\gamma^2$, $\ \E S_j(S_j-1)\le\E S_j^2\le(j+1)c_\gamma^2+(j+1)^2c_\gamma^2\le2(j+1)^2c_\gamma^2$. Let $\Sigma_r:=\sum_{j<r}\bar L_\gamma^{\,j}$, so $k^{(0)}=c_\gamma\Sigma_r\le\mult_r$. Counting the pairs $(u,v)$ and the triples $(u,v,t)$ of nonnegative integers with sum $j$,
\[
\sum_{j<r}(j+1)\,\bar L_\gamma^{\,j}\le\Sigma_r^2,\qquad\sum_{j<r}(j+1)^2\bar L_\gamma^{\,j}\le2\sum_{j<r}\binom{j+2}2\bar L_\gamma^{\,j}\le2\Sigma_r^3 ,
\]
for every value of $\bar L_\gamma\ge0$. Therefore $k^{(1)}=\sum_jc_\gamma\bar L_\gamma^{\,j}\,\E S_j\le c_\gamma^2\Sigma_r^2\le\mult^2$ and $k^{(2)}\le2c_\gamma^3\sum_j(j+1)^2\bar L_\gamma^{\,j}\le4c_\gamma^3\Sigma_r^3\le4\mult^3$.
\end{proof}
\noindent No relation between $\bar\gamma$ and $\bar L$ is used, and no smallness of $\tilde\vartheta$: the bound in (a) is useful because $\|\tilde\vartheta\|_\infty\le C/\lambda$ on (E1).

With Lemma~\ref{jl:lem:thru} the proof of Lemma~\ref{jl:lem:kern}
extends to finitely many rounds. In the last round nothing changes:
$k$ is clamped. The new terms come from the earlier rounds, where $k$ is
an ordinary node, so that a change at $l_0$ can reach the neighbors of
$k$ through $k$ itself, and from the own previous states, which carry a
change from one round to the next without passing through the graph.
The steps of the proof are numbered as in Lemma~\ref{jl:lem:kern}, with
primes.

\begin{lemma}[Influence of one node, with a lagged channel]\label{jl:lem:kernlag}
The statement of Lemma~\ref{jl:lem:kern} holds for every depth $\dd$, with a constant that depends on $(\bar\gamma,\bar L_1,\bar L_2,\dd)$ through $\mult$ only.
\end{lemma}
\begin{proof}
Notation as in the proof of Lemma~\ref{jl:lem:kern}. Let $\eta_l:=(A_{ll_0}+A^\circ_{ll_0})/d_{l\sm kl_0}$ for $l\in o$ and $\eta_k:=\theta_k+\theta^\circ_k$. Let $\kappa_s$ be the coefficients of $\mathsf K_{\dd-1}$, let $\mathsf K,\mathsf H_1,\mathsf H_2$ be the kernels of Lemma~\ref{jl:lem:thru}(a) for them, and fix the kernel
\[
\G_{-kl_0}:=\bar R_{-kl_0}\,(I+P_{-kl_0})\,\G_0,\qquad\G_0:=I+\mathsf K+\mathsf H_1+\mathsf H_2,\qquad\bar R_{-kl_0}:=\sum_t\bar\gamma^t(P_{-kl_0})^t,
\]
on $G_{-kl_0}$. By Lemma~\ref{jl:lem:thru}(b) its mass is at most $2\mult(1+\mult+\mult^2+2\mult^3)$, so it is of class $\mathscr G$. Set
\[
\varrho:=\G_{-kl_0}\eta_o,\qquad s_k:=\eta_k+\avg_{k\sm l_0}(\varrho).
\]
Then $\varrho\ge\G_0\eta_o$, $\varrho$ does not depend on $U_k$, and it satisfies \eqref{jl:eq:rho}. By Step~2 of the proof of Lemma~\ref{jl:lem:kern}, $\E_{U_k}[s_k\one_{\mathcal D^{(l_0)}}]\le\frac CN(g_{l_0}+g^\circ_{l_0})$.

\emph{Step 0: the earlier rounds.} Let $\Delta^{[r]}:=|Y^{[r]}-Y^{[r]\circ}|$ on $o\cup\{k\}$. We claim that for $0\le r\le\dd-1$, on (E1),
\begin{equation}\label{jl:eq:lagclaim}
\Delta^{[r]}_l\le C\mathcal M_{l_0}\Big(\varrho_l+\frac{s_k}\lambda\Big)\quad(l\in o),\qquad\Delta^{[r]}_k\le C\mathcal M_{l_0}\,s_k .
\end{equation}
For $r=0$ the left sides vanish, because round $0$ of a node is a function of its own type. For $r\ge1$, node $l\in o\cup\{k\}$ averages over its neighbors other than $l_0$ with the matrix $\tilde P$, and over $l_0$ with weight $\theta_l$ or $\theta_l^\circ$; by the projection inequality, (M3) and \eqref{jl:eq:always},
\[
\Delta^{[r]}\le\bar\gamma\,\tilde P\Delta^{[r]}+\bar L_1\,\tilde P\Delta^{[r-1]}+\bar L_2\,\Delta^{[r-1]}+C\mathcal M_{l_0}\eta,\qquad\text{so}\qquad\Delta^{[r]}\le\bar R^+\big(\tilde{\sLm}\,\Delta^{[r-1]}+C\mathcal M_{l_0}\eta\big),
\]
where $\bar R^+:=(I-\bar\gamma\tilde P)^{-1}$ and $\tilde{\sLm}:=\bar L_1\tilde P+\bar L_2I$ (the third term is the change of the node's own previous state), with the same constant $C$ for every $r$ (it involves the clip levels, which are at most $C_{\rm ag}\mult$). Let $\mathsf K^+_0:=0$ and $\mathsf K^+_r:=\bar R^+(I+\tilde{\sLm}\,\mathsf K^+_{r-1})$; these are the kernels $\mathsf K_r$ with $\tilde P$ in place of $P_{-k}$, so $\mathsf K^+_r=\sum_s\kappa^{(r)}_s\tilde P^s$ with the coefficients of $\mathsf K_r$. By induction on $r$,
\[
\Delta^{[r]}\le C\mathcal M_{l_0}\,\mathsf K^+_r\eta\le C\mathcal M_{l_0}\,\mathsf K^+_{\dd-1}\eta\qquad(0\le r\le\dd-1),
\]
the second inequality by the monotonicity in Lemma~\ref{jl:lem:thru}(b). Now apply Lemma~\ref{jl:lem:thru}(a) with $x=\eta$ and the coefficients of $\mathsf K_{\dd-1}$, using $\|\tilde\vartheta\|_\infty\le C/\lambda$ on (E1):
\[
(\mathsf K^+_{\dd-1}\eta)_k\le\mult\,\eta_k+\avg_{k\sm l_0}(\mathsf H_1\eta_o)\le\mult\,s_k,
\]
\[
(\mathsf K^+_{\dd-1}\eta)_l\le(\mathsf K\eta_o)_l+\frac C\lambda\Big(\mult^2\eta_k+\avg_{k\sm l_0}(\mathsf H_2\eta_o)\Big)\le\varrho_l+\frac{C\mult^2}\lambda\,s_k\qquad(l\in o).
\]
This is \eqref{jl:eq:lagclaim}; more precisely it holds with $\G_0\eta_o$ in place of $\varrho$.

\emph{Step 1$'$: the last round away from $k$.} For $l\in o$ the lagged aggregates satisfy, by \eqref{jl:eq:lagclaim} in that sharper form and $\tilde\vartheta_l\le C/\lambda$,
\[
|\bar b_l-\bar b_l^\circ|\le(\tilde P\Delta^{[\dd-1]})_l+C\mathcal M_{l_0}\eta_l\le(P_{-kl_0}\Delta^{[\dd-1]}_o)_l+\tilde\vartheta_l\Delta^{[\dd-1]}_k+C\mathcal M_{l_0}\eta_l ,
\]
which is at most $C\mathcal M_{l_0}\big(((I+P_{-kl_0})\G_0\eta_o)_l+s_k/\lambda\big)$.
The own previous state of $l$ changes by $\Delta^{[\dd-1]}_l$, which obeys the same bound by \eqref{jl:eq:lagclaim}. Adding $\bar L_1|\bar b_l-\bar b^\circ_l|+\bar L_2\Delta^{[\dd-1]}_l$ to the right side of the inequality for $\Delta_l$ in Step~1 of Lemma~\ref{jl:lem:kern} and solving with $\bar R_{-kl_0}$, whose rows sum to at most $1/(1-\bar\gamma)$ and which satisfies $P_{-kl_0}\bar R_{-kl_0}\le\bar\gamma^{-1}\bar R_{-kl_0}$, gives
\[
\Delta_l+|\bar a_l-\bar a^\circ_l|+|\bar b_l-\bar b^\circ_l|+\Delta^{[\dd-1]}_l\le C\mathcal M_{l_0}\Big(\varrho_l+\frac{s_k}\lambda\Big)\qquad(l\in o).
\]
\emph{Step 2$'$: $M_k$.} Now $|M_k-M_k^\circ|\le\bar\gamma|\bar a_k-\bar a^\circ_k|+\bar L_1|\bar b_k-\bar b^\circ_k|+\bar L_2\Delta^{[\dd-1]}_k$. The first two differences are at most $\avg_{k\sm l_0}(\Delta+\Delta^{[\dd-1]})+C\eta_k\mathcal M_{l_0}$, and the last term, the change of the own previous state of $k$, is at most $C\mathcal M_{l_0}s_k$ by the second bound of \eqref{jl:eq:lagclaim}. By Step~1$'$ and \eqref{jl:eq:lagclaim} the sum is at most $C\mathcal M_{l_0}(\avg_{k\sm l_0}(\varrho)+s_k/\lambda+\eta_k)\le C\mathcal M_{l_0}s_k$, whose expectation was bounded above.

\emph{Step 3$'$: the derivative.} In Step~3 of Lemma~\ref{jl:lem:kern} the matrix $\mathcal A$ now has $\partial_a\varphi(X_l,a_l,b_l,W_l)$, which by (M1) changes by at most $L(|\bar a_l-\bar a_l^\circ|+|\bar b_l-\bar b_l^\circ|+\Delta^{[\dd-1]}_l)$. So the bounds of that step hold with $C\mathcal M_{l_0}(\varrho_l+s_k/\lambda)$ in place of $C\mathcal M_{l_0}\varrho_l$. The part with $\varrho_l$ is treated as there. The part with $s_k/\lambda$ adds to $x$ a vector $x^{(3)}$ with $x^{(3)}_l\le C\mathcal M_{l_0}s_k/\lambda^2$; since rows of $\G^\circ$ are bounded, its contribution to $|M_k'-M_k^{\circ\prime}|$ is at most $C\mathcal M_{l_0}s_k/\lambda^2$. The terms $\frac C\lambda|\bar a_k-\bar a_k^\circ|$ and the new $\frac C\lambda(|\bar b_k-\bar b_k^\circ|+\Delta^{[\dd-1]}_k)$ are at most $\frac C\lambda\mathcal M_{l_0}s_k$ by Step~2$'$. Taking $\E_{U_k}$ gives the claim.
\end{proof}

We now pass from the feedback map to the density. The next lemma is
stated for the conditional density of $Y_k$ given an arbitrary family
$\mathcal W$ of the basic variables that does not involve those of $k$,
because it is applied with several choices of $\mathcal W$. It says that
resampling the variables of one other node changes this density by
$O(1/N)$, in root mean square and in the norm of $L^2(dy/\ell^-)$. This
is the form required by the Efron--Stein inequality
(Lemma~\ref{lem:ES}), which converts it into a bound on the fluctuation
of the conditional density around its mean, summed over the nodes whose
variables belong to $\mathcal W$.

\begin{lemma}[Fluctuation of a conditional density]\label{jl:lem:pop}
Let $k\in S$, $l\ne k$. Let $\mathcal W$ be a family of the basic variables (types, noises, uniforms) containing neither $\xi_k$, $\varepsilon_k$ nor any $U_{ki}$, and let $\mathcal W^{(l)}$ be obtained by replacing by independent copies those variables of $\mathcal W$ among $\xi_l$, $\varepsilon_l$, $(U_{li})_{i\ne k}$ that belong to a prescribed subset. With $\ell_{\mathcal W}$ the conditional density of $Y_k$ given $\mathcal W$,
\[
\E\int\frac{(\ell_{\mathcal W}-\ell_{\mathcal W^{(l)}})^2}{\ell^-}\,dy\le\frac C{N^2}.
\]
\end{lemma}
\begin{proof}
$\ell_{\mathcal W}=\E[f_k\mid\mathcal W]$ with $f_k=p(y-M_k)(1-M_k')$ as in Lemma~\ref{jl:lem:ref}; the type $\xi_k$, hence $\cM_k$, is the same in both configurations. Since $|p(u)-p(u')|\le|u-u'|\sup|\psi|\,p$ over the segment, and the arguments $y-M_k$, $y-M_k^{(l)}$ are within $\Delta_0$ of $y-\cM_k$, (F1) gives
\[
|f_k-f_k^{(l)}|(y)\le2\,p^+(y-\cM_k)\,\big(1+\varsigma_\sharp(y-\cM_k)\big)\Big(|M_k-M_k^{(l)}|+|M_k'-M_k^{(l)\prime}|\Big)(y).
\]
Take the conditional expectation given $(\mathcal W,\mathcal W^{(l)})$, first over $U_k$ with Lemma~\ref{jl:lem:kernlag}, whose bound does not involve $\xi_k$. Since $\xi_k$ is independent of $(\mathcal W,\mathcal W^{(l)})$ and of $(g_l,g_l^\circ,\mathcal M_l)$, with $q(\xi_k):=\Pb((\mathcal D^{(l)})^c\mid\xi_k,\mathcal W,\mathcal W^{(l)})\in[0,1]$,
\[
|\ell_{\mathcal W}-\ell_{\mathcal W^{(l)}}|(y)\le C\,\E_{\xi_k}\Big[p^+(y-\cM_k)\big(1+\varsigma_\sharp(y-\cM_k)\big)\Big(\frac1N\,\E\big[(g_l+g_l^\circ)\mathcal M_l\mid\mathcal W,\mathcal W^{(l)}\big]+q(\xi_k)\Big)\Big].
\]
Applying Lemma~\ref{jl:lem:ref}(d) with $\omega=1+\varsigma_\sharp$ (for which $\mathsf C_2(\omega)<\infty$ by Lemma~\ref{jl:lem:ref}(a)) and taking expectations gives
\[
\E\int\frac{(\ell_{\mathcal W}-\ell_{\mathcal W^{(l)}})^2}{\ell^-}\,dy\le\frac C{N^2}\,\E\big[(g_l+g_l^\circ)^2\mathcal M_l^2\big]+C\,\Pb\big((\mathcal D^{(l)})^c\big)\le\frac C{N^2},
\]
by Cauchy--Schwarz with $\E g^4$ and $\E\mathcal M^4$, $q^2\le q$, and (E1).
\end{proof}

The last lemma concerns the reduction (R2), which replaced the model by
one in which the types of the sample avoid the hubs, and not the
feedback map; it is placed here because its proof uses the estimates of
this section. It shows that the replacement costs at most $Cn/N$ in
total variation, for the joint law of the sample and for the product of
the marginal laws.

\begin{lemma}[Cost of excluding sample hubs]\label{jl:lem:trunc}
In the model after (R1) and (R3), with $\mathrm{law}^\Gamma$ the law under $\mathbb M^\Gamma$ and $\mu^\Gamma=\mathrm{law}^\Gamma(Y_1)$:
\[
\TV\big(\mathrm{law}(Y_S),\mathrm{law}^\Gamma(Y_S)\big)\le n\,\nu(g>\Gamma),\qquad\TV\big(\mu^{\otimes n},(\mu^\Gamma)^{\otimes n}\big)\le n\,\nu(g>\Gamma)+Cn^2N^{-2-3/55}.
\]
Both are at most $Cn/N$.
\end{lemma}
\begin{proof}
Since $\nu(g>\Gamma)\le2K_g\Gamma^{-4}=2K_gN^{-8/5}$, the first bound is the probability that some sample type has $g>\Gamma$. For the second, $\TV(\mu^{\otimes n},(\mu^\Gamma)^{\otimes n})\le n\TV(\mu,\mu^\Gamma)$; conditioning $\xi_1$ on $\{g\le\Gamma\}$ costs $\nu(g>\Gamma)$; then truncate the types of nodes $l=2,\dots,n$ one at a time, replacing $\xi_l$ by an independent draw from $\nu^\Gamma$ when $g(\xi_l)>\Gamma$ and leaving it unchanged otherwise. By the pointwise bound on $|f_k-f_k^{(l)}|$ in the proof of Lemma~\ref{jl:lem:pop}, Lemma~\ref{jl:lem:kernlag}, and $\int p^+(u)(1+\varsigma_\sharp(u))du\le C$ (Lemma~\ref{jl:lem:ref}(a) and (F4)), the density of $Y_1$ changes in $L^1$ by at most
\[
C\,\E\Big[\one\{g_l>\Gamma\}\Big(\frac CN(g_l+g_l^\circ)\mathcal M_l+C\one_{(\mathcal D^{(l)})^c}\Big)\Big]\le\frac CN\,\E\big[g_l\mathcal M_l;g_l>\Gamma\big]+CN^{-K},
\]
as $g_l^\circ\le\Gamma<g_l$. By H\"older with exponents $(11,\frac{11}{10})$ and $\E[g^{11/10};g>\Gamma]\le2K_g\Gamma^{-29/10}$, $\E[g_l\mathcal M_l;g_l>\Gamma]\le C\Gamma^{-29/11}=CN^{-58/55}$. Summing over $l\le n$ and multiplying by $n$ gives the claim.
\end{proof}

\subsection{The echo term}\label{jl:sec:echo}
This section proves the main estimate, Lemma~\ref{jl:lem:echo}:
\[
\E\,I(Y_k;Y_T\mid\Rest_k)\le\frac{C\,k}{N^2}+N^{-8}.
\]
Once the rest $\Rest_k$ is fixed, the only randomness left is $k$'s attachment $\Att_k$ and the noises $\varepsilon_k$ and $e$, and $Y_k$ and $Y_T$ can be dependent only because the noises $e$ travel through the graph into $k$'s neighborhood.

\subsubsection{Variational upper bound and the density ratio}\label{jl:sec:echo-ratio}
\paragraph{Variational upper bound and choice of reference.}
Let $f$ be the conditional density of $(Y_k,Y_T)$ given $(\Rest_k,\mathcal D)$, where $\mathcal D$ is an event determined by $(\Att_k,\Rest_k)$ with $\Pb(\mathcal D\mid\Rest_k)>0$, and let $\ell_{\mathcal D}$ and $q_T$ be its marginals. For any positive probability densities $\alpha$ on $\R$ and $r$ on $\R^T$,
\begin{equation}\label{jl:eq:var}
I(Y_k;Y_T\mid\Rest_k,\mathcal D)
\le \KL(f\,\|\,\alpha\otimes r)
\le \chi^2(f\,\|\,\alpha\otimes r)
= \int\frac{dy}{\alpha(y)}\int\Big(\frac{f(y,z)}{r(z)}-\alpha(y)\Big)^2 r(z)\,dz,
\end{equation}
where the first inequality drops the nonnegative marginal divergences $\KL(\ell_{\mathcal D}\|\alpha)+\KL(q_T\|r)$. This freedom to choose $\alpha$ and $r$ is used twice:
\begin{itemize}\itemsep1pt
\item \emph{Choice of $r$:} The true marginal $q_T$ is an intractable mixture over $\Att_k$. Replacing it by $r_{-k}$ (the density of $Y_{T\sm k}$ in the graph without $k$) removes $\Att_k$ from the denominator and, in the residual coordinates $e=z-M_{-k}(z)$, pulls $r_{-k}(z)\,dz$ back to the exact product law $\pi=p^{\otimes T}$. This is what allows us to apply the Efron--Stein inequality in $e$.
\item \emph{Choice of $\alpha$:} Taking $\alpha=\ell_{\mathcal D}$ gives the variance integral of Lemma~\ref{jl:lem:chi}. When conditioning on $\mathcal D_k$ distorts $\ell_{\mathcal D_k}(y)$ at atypical $y$, we instead mix $\ell_{\mathcal D_k}$ with a normalized multiple of $\ell^-$ (Lemma~\ref{jl:lem:floor}), which enforces a hard floor everywhere at an explicit cost of $2\varpi$.
\end{itemize}

\paragraph{The density ratio.} Fix $\Rest_k$ and $\Att_k$. For $(y,z)\in\R\times\R^T$ clamp $k$ at $y$ and $T$ at $z$ in $G$, with mean responses $M_k(y,z)$ and $M_i(y,z)$, $i\in T$. In $G_{-k}$ clamp $T$ at $z$, with mean responses $M_{i\sm k}(z)$. By Lemma~\ref{jl:lem:wp}, given $(\Rest_k,\Att_k)$ the pair $(Y_k,Y_T)$ has density
\[
f_\Att(y,z):=p\big(y-M_k(y,z)\big)\prod_{i\in T}p\big(z_i-M_i(y,z)\big)\,\det\big(I-D_{(y,z)}M\big),
\]
and in $G_{-k}$, given $\Rest_k$, the vector $Y_{T\sm k}$ has density $r_{-k}(z):=\prod_{i\in T}p(z_i-M_{i\sm k}(z))\det(I-D_zM_{-k})$. Under $r_{-k}$ the residuals $e_i:=z_i-M_{i\sm k}(z)$ are i.i.d.\ with density $p$; write $z=z(e)$ for the inverse map, which does not depend on $\Att_k$. Put $\delta_i:=M_i(y,z)-M_{i\sm k}(z)$, the change in the mean response of $i\in T$ caused by adding $k$ clamped at $y$, and define the \emph{density ratio}
\begin{equation}\label{jl:eq:G}
\rr_\Att(e,y):=\frac{f_\Att(y,z(e))}{r_{-k}(z(e))}=p\big(y-M_k(y,z)\big)\cdot\ssc\cdot\underbrace{\prod_{i\in T}\frac{p(e_i-\delta_i)}{p(e_i)}\cdot\frac{\det(I-D^1)}{\det(I-D^0)}}_{\qq_\Att(e,y)},
\end{equation}
where $D^1:=D_zM_T(y,z)$, $D^0:=D_zM_{-k}(z)$, and $\ssc$ is the Schur complement defined in Section~\ref{jl:sec:jac}.

The next lemma is the bridge between information and analysis: it bounds
the conditional mutual information by a weighted $L^2$ distance between
the averaged density ratio and any reference that does not depend on
the outcome of $k$.

\begin{lemma}[Information and the ratio]\label{jl:lem:chi}
Let $\mathcal D$ be an event determined by $(\Att_k,\Rest_k)$, with $\Pb(\mathcal D\mid\Rest_k)>0$, and $\bar\rr(e,y):=\E[\rr_\Att(e,y)\mid\Rest_k,\mathcal D]$. Then $\ell_{\mathcal D}(y):=\E_{e\sim\pi}\bar\rr(e,y)$ is the density of $Y_k$ given $(\Rest_k,\mathcal D)$, and for any positive probability density $\alpha$ on $\R$,
\[
I(Y_k;Y_T\mid\Rest_k,\mathcal D)\le\int\frac{\mathrm{Var}_{e\sim\pi}\big(\bar\rr(e,y)\big)+(\ell_{\mathcal D}(y)-\alpha(y))^2}{\alpha(y)}\,dy .
\]
In particular, with $\alpha=\ell_{\mathcal D}$ and $e^{(j)}$ denoting $e$ with $e_j$ replaced by an independent copy $e_j'$,
\[
I(Y_k;Y_T\mid\Rest_k,\mathcal D)\le\int\frac{dy}{\ell_{\mathcal D}(y)}\sum_{j\in T}\E_{e,e_j'}\Big(\E\big[\rr_\Att(e,y)-\rr_\Att(e^{(j)},y)\mid\Rest_k,\mathcal D\big]\Big)^2 .
\]
\end{lemma}
\begin{proof}
Take $r=r_{-k}$ in \eqref{jl:eq:var}. In the coordinates $e$, $f/r_{-k}=\bar\rr$ and $\int\bar\rr\,d\pi=\ell_{\mathcal D}$, so $\int(\bar\rr-\alpha)^2\,d\pi=\mathrm{Var}_\pi(\bar\rr)+(\ell_{\mathcal D}-\alpha)^2$. The second claim sets $\alpha=\ell_{\mathcal D}$ and applies the Efron--Stein inequality (dropping the factor $\frac12$), since $\mathcal D$ and $\Att_k$ are independent of $e$.
\end{proof}

\subsubsection{Interpolation and derivative calculus}\label{jl:sec:calc}
\paragraph{Interpolation.} Fix $\Rest_k$, $\Att_k$, $y$. For $s\in[0,1]$ and $z\in\R^T$ let $Y=Y^s$ solve, on the free nodes $F$,
\[
Y_l=\varphi(X_l,a_l,b_l^s,c_l^s)+\varepsilon_l,\qquad a_l:=(1-s\vartheta_l)\,(P_{-k} h(Y))_l+s\,\vartheta_l\,h(y)\quad(l\in F\cup T),\qquad Y_T=z,
\]
and put $M_i^s:=\varphi(X_i,a_i,b_i^s,c_i^s)$, $i\in T$. The third and fourth arguments $b^s_l$ and $c^s_l$, the lagged aggregate and the own previous state, are absent in the equilibrium case; for $\dd>1$ they are defined in the paragraph \emph{Lagged channel} below, and they depend on $s$ only. Since $(Ph(Y))_l=(1-\vartheta_l)(P_{-k} h(Y))_l+\vartheta_lh(y)$ when $Y_k=y$, $s=1$ is the system in $G$ with $k$ clamped at $y$ and $T$ at $z$, and $s=0$ is the system in $G_{-k}$ with $T$ clamped at $z$. Thus $M^1_i=M_i(y,z)$, $M^0_i=M_{i\sm k}(z)$ and $\delta_i=\int_0^1\partial_sM_i^s\,ds$. Well-posedness and smoothness in $(s,z,y)$ are as in Lemma~\ref{jl:lem:wp}. Write $\varphi_l^{(r)}:=\partial_a^r\varphi(X_l,a_l,b_l^s,c_l^s)$ and
\[
m_\Att(y):=C_{\rm src}\big(1+|h(y)|+\cM^*_k\big)\le C\,\big(1+\min(|y|,\bar h)+\cM^*_k\big)\le C\bar h ,
\]
where the constant $C_{\rm src}\ge2(C_a+1)$ is fixed in \eqref{jl:eq:keyb} below (and $C_{\rm src}:=2(C_a+1)$ with $\cM^*_k$ omitted suffices in the equilibrium case). We write $m=m_\Att(y)$ when a single attachment is in view, and $m_{\max}(y):=\max(m_\Att(y),m_{\Att'}(y))$ when two attachments appear.

\emph{Key remark.} If $\varphi_l^{(r)}\ne0$ for some $r\ge1$ then $|a_l|\le C_a+1$ by (M1), and since $s\vartheta_l\le\frac12$ this forces $|(P_{-k} h(Y))_l|\le2(C_a+1)+|h(y)|$, so $|h(y)-(P_{-k}h(Y))_l|\le2|h(y)|+2(C_a+1)\le m(y)$. Hence
\begin{equation}\label{jl:eq:key}
\big|\varphi_l^{(r)}\big|\cdot\big|h(y)-(P_{-k} h(Y))_l\big|\le(\bar\gamma\vee L)\,m(y)\qquad(r=1,2,3),\quad\text{surely.}
\end{equation}

\paragraph{Lagged channel: attachment, interpolation, and a second key remark.} Let $\dd>1$, and let $Y^{[r]}_{-k}$ and $W_{-k}:=Y^{[\dd-1]}_{-k}$ be the rounds computed in $G_{-k}$. Recall $\sLm=\bar L_1P_{-k}+\bar L_2I$ and $\mathsf K_r=\bar R(I+\sLm\mathsf K_{r-1})$ from Section~\ref{jl:sec:graph}.

In the earlier rounds $k$ is an ordinary node, and attaching it changes
the states of the other nodes round by round. These states enter the
last round as lagged aggregates and as own previous states, so the
interpolation below needs to know by how much they move. The next lemma
gives the answer in the form used everywhere else: the change at a node
after $r$ rounds is at most a walk kernel applied to the weights
$\vartheta$. Within a round the change is created at the neighbors of
$k$ and spreads through $\bar R$; between rounds it is carried by
$\sLm$. The bound is pathwise and is the counterpart, for the graph
without $k$, of Lemma~\ref{lem:att} in Appendix~\ref{app:verify}.
\begin{lemma}[Attachment across rounds]\label{jl:lem:att}
On (E1), for all $l\ne k$ and $0\le r\le\dd-1$, surely,
\[
\big|Y^{[r]}_l-Y^{[r]}_{l\sm k}\big|\le C\,(1+\cM^*_k)\,(\mathsf K_r\vartheta)_l .
\]
\end{lemma}
\begin{proof}
For $r=0$ both sides vanish. Let $r\ge1$ and write $\Delta^{[r]}_l$ for the left side. In $G$ the same-round aggregate of $l$ is $a_l=(1-\vartheta_l)u+\vartheta_lv$ with $u=(P_{-k} h_r(Y^{[r]}))_l$ and $v=h_r(Y^{[r]}_k)$, and $\vartheta_l\le\frac12$ on (E1). By the projection inequality (proof of Lemma~\ref{jl:lem:kern}), applied coordinate by coordinate, $|\bar a_l-\bar u|\le2\vartheta_l(|v|+C)$, and $|\bar u-\bar a_{l\sm k}|\le(P_{-k}\Delta^{[r]})_l$. The lagged aggregate is treated in the same way, with $Y^{[r-1]}$, and the own previous state of $l$ changes by $\Delta^{[r-1]}_l$. By \eqref{jl:eq:always}, $|Y^{[r]}_k|$ and $|Y^{[r-1]}_k|$ are at most $\cM^*_k+C$. So by (M3),
\[
\Delta^{[r]}\le\bar\gamma\,P_{-k}\Delta^{[r]}+\bar L_1\,P_{-k}\Delta^{[r-1]}+\bar L_2\,\Delta^{[r-1]}+C(1+\cM^*_k)\,\vartheta,
\]
hence
\[
\Delta^{[r]}\le\bar R\big(\sLm\,\Delta^{[r-1]}+C(1+\cM^*_k)\,\vartheta\big),
\]
and the claim follows by induction from the definition of $\mathsf K_r$; the constant is the same in every round.
\end{proof}
In the interpolation, the lagged aggregate and the own previous state move linearly between their values without and with $k$:
\[
b^s_l:=b_{l\sm k}+s\,\Delta b_l,\qquad\Delta b_l:=b_l-b_{l\sm k},\qquad\qquad c^s_l:=W_{l\sm k}+s\,\Delta W_l,\qquad\Delta W_l:=W_l-W_{l\sm k},
\]
\[
b_l=(1-\vartheta_l)(P_{-k} h^-(W))_l+\vartheta_l\,h^-(W_k),\qquad b_{l\sm k}:=(P_{-k} h^-(W_{-k}))_l .
\]
At $s=1$ these are the lagged aggregate and the own previous state of $l$ in $G$, and at $s=0$ those in $G_{-k}$. The vectors $\Delta b_l$ and $\Delta W_l$ are determined by $(\Rest_k,\Att_k)$: they do not depend on $s$, $y$, $z$ or the noises. So every derivative of $b^s$ and of $c^s$ in $y$, $z$ or $e$ vanishes, and $\partial_sb_l^s=\Delta b_l$, $\partial_sc_l^s=\Delta W_l$. Since no expression below is differentiated twice in $s$, the last two arguments of $\varphi$ are differentiated at most once, and always in the direction $(\Delta b_l,\Delta W_l)$. Write
\[
\varphi_l^{(r,\flat)}:=\partial_a^r\big[\partial_b\varphi\cdot\Delta b_l+\partial_c\varphi\cdot\Delta W_l\big](X_l,a_l,b_l^s,c_l^s)\qquad(r=0,1,2),
\]
so that $\partial_s[\varphi(X_l,a_l,b^s_l,c^s_l)]=\varphi^{(1)}_l\partial_sa_l+\varphi^{(0,\flat)}_l$.

\emph{Second key remark.} Let $\mathsf e_l:=(P_{-k}(h^-(W)-h^-(W_{-k})))_l$, so that $b^s_l=(1-s\vartheta_l)b_{l\sm k}+s(1-\vartheta_l)\mathsf e_l+s\vartheta_lh^-(W_k)$. Consider the coordinates of $b^s_l$ that lie in $[-(C_b+1),C_b+1]$: by (M1) all partial derivatives in the remaining coordinates vanish, and on the active coordinates $s\vartheta_l\le\frac12$ forces $|b_{l\sm k}|\le2(C_b+1)+2|\mathsf e_l|+|h^-(W_k)|$ coordinatewise. As $\Delta b_l=-\vartheta_lb_{l\sm k}+(1-\vartheta_l)\mathsf e_l+\vartheta_lh^-(W_k)$, the projection $\Delta b^{\rm act}_l$ of $\Delta b_l$ onto the active coordinates has maximum norm at most $\vartheta_l\big(2(C_b+1)+2|h^-(W_k)|\big)+3|\mathsf e_l|$. By (M1), $|\partial_a^r\partial_b\varphi\cdot\Delta b_l|=|\partial_a^r\partial_b\varphi\cdot\Delta b^{\rm act}_l|\le(\bar L_1\vee L)|\Delta b^{\rm act}_l|$, and similarly $|\partial_a^r\partial_c\varphi\cdot\Delta W_l|\le(\bar L_2\vee L)|\Delta W_l|$, with no factor from the state dimension. By \eqref{jl:eq:always}, $|h^-(W_k)|\le|W_k|\le \cM^*_k+C$, and by Lemma~\ref{jl:lem:att}, $|\Delta W_l|\le C(1+\cM^*_k)(\mathsf K_{\dd-1}\vartheta)_l$ and $|\mathsf e_l|\le(P_{-k}|W-W_{-k}|)_l\le C(1+\cM^*_k)(P_{-k} \mathsf K_{\dd-1}\vartheta)_l$. Fixing $C_{\rm src}$ large enough, we obtain surely
\begin{equation}\label{jl:eq:keyb}
\big|\varphi_l^{(r,\flat)}\big|\le(\bar L\vee L)\,m(y)\,\vartheta^\flat_l\quad(r=0,1,2),\qquad\vartheta^\flat:=\big(I+(I+P_{-k})\mathsf K_{\dd-1}\big)\vartheta .
\end{equation}
Note $\vartheta\le\vartheta^\flat$ and $\tah=\bar R^\flat\vartheta=\bar R\,\vartheta^\flat$.

\begin{remark}[No simultaneity in the last round]\label{jl:rem:nosim}
If $\varphi$ does not depend on $a$, then $M_i=\varphi(X_i,b_i,W_i)$ does not depend on $(y,z)$: the Jacobian is the identity, $\ssc=1$, and $\delta_i=\varphi(X_i,b_i,W_i)-\varphi(X_i,b_{i\sm k},W_{i\sm k})$ does not depend on $e$, with $|\delta_i|\le\bar L_1|\bar b_i-\bar b_{i\sm k}|+\bar L_2|\Delta W_i|\le Cm\tah_i$ by the projection inequality and Lemma~\ref{jl:lem:att}. The density ratio is $\rr_\Att=p(y-M_k)\prod_{i\in T}p(e_i-\delta_i)/p(e_i)$, and no derivative of $\varphi$ or $h$ enters, so (S2) is not needed.
\end{remark}

\paragraph{Linearized equation and sources.}
Differentiating the free-node system $Y_l=\varphi(X_l,a_l,b_l^s,c_l^s)+\varepsilon_l$ ($l\in F$) with respect to any combination $\partial$ of $(s,z,y)$ always yields a linear system of the form
\[
(I-\mathcal A)\,\partial Y_F = \mathsf f,
\qquad\text{so that}\qquad
\partial Y_F = \mathsf R\,\mathsf f,
\]
where $\mathcal A_{ll'}:=\varphi_l^{(1)}(1-s\vartheta_l)P_{ll'\sm k}h'(Y_{l'})$ and $\mathsf R:=(I-\mathcal A)^{-1}$ (bounded entrywise by $\bar R$). We call the inhomogeneous vector $\mathsf f$---which collects all lower-order derivatives and direct differentiations of the parameters---the \emph{source} (or \emph{source term}) of $\partial Y_F$.

\paragraph{Why three derivatives, and how the tree kernels arise.}
Three derivatives in (S2) are what this argument uses for a nonlinear last round.  Tracing the derivative count:
\begin{enumerate}\itemsep1pt
\item \emph{First derivative ($\partial_z$):} forms the Jacobian $D^s=D_zM_T^s$ in the change of variables between $Y_T$ and the noises $e$.
\item \emph{Second derivative ($\partial_s\partial_z$):} arises from interpolating $\log\det(I-D^1)-\log\det(I-D^0)=-\int_0^1\operatorname{tr}[\mathsf T^s\partial_sD^s]\,ds$ as $k$'s edges are turned on.
\item \emph{Third derivative ($\partial_{e_j}\partial_s\partial_z$):} the variance of the density ratio over the noises of the sample is
bounded by the Efron--Stein inequality, which resamples one noise $e_j$
at a time. The change of the interpolated log-determinant under this
resampling is the integral of its derivative in $e_j$ between the old
and the new value, and since the clamped values $z$ are the outcomes of
the sample in $G_{-k}$, a derivative in $e_j$ acts as a derivative in
$z$ (see \eqref{jl:eq:noise}). This is the third derivative.
\end{enumerate}

\paragraph{A worked example: one mark and two legs.}
To see where the walk-and-tree kernels come from, consider the
equilibrium case with $h(y)=y$, and write the neighborhood averages out.
On the free nodes $l\in F$ the interpolated system is
\begin{align*}
Y_l&=\varphi(X_l,a_l)+\varepsilon_l,&
a_l&=(1-s\vartheta_l)\,\frac1{\tilde d_{l\sm k}}\sum_{l'\ne k}A_{ll'}Y_{l'}
\;+\;s\,\vartheta_l\,y ,
\end{align*}
with $Y_{l'}=z_{l'}$ for $l'\in T$. The first term of $a_l$ is the
average of $l$ over the neighbors it has without $k$, and the second is
what $k$ contributes once its edges are switched on. Abbreviate
$P_{ll'}:=P_{ll'\sm k}=A_{ll'}/\tilde d_{l\sm k}$,
$\ \partial_1:=\partial_{z_{i'}}$, $\ \partial_2:=\partial_{z_{i''}}$, and
$\varphi_l',\varphi_l'',\varphi_l'''$ for the derivatives of $\varphi$
in $a$ at $(X_l,a_l)$. The kernels $\V$, $\Bt$ and $\Qk$ that appear below are
defined formally in the next paragraph, and the bounds are proved in
general in Lemma~\ref{jl:lem:calc}; here the aim is only to show where
each kernel comes from.

\emph{First order.} Differentiating the two displays,
\begin{align*}
\partial_sa_l&=\vartheta_l\Big[y-\sum_{l'}P_{ll'}Y_{l'}\Big]
+(1-s\vartheta_l)\sum_{l'\in F}P_{ll'}\,\partial_sY_{l'},&
\partial_sY_l&=\varphi_l'\,\partial_sa_l,\\
\partial_1a_l&=(1-s\vartheta_l)\Big[P_{li'}
+\sum_{l'\in F}P_{ll'}\,\partial_1Y_{l'}\Big],&
\partial_1Y_l&=\varphi_l'\,\partial_1a_l .
\end{align*}
In both lines the unknown derivative appears on the right only inside an
average over neighbors, multiplied by
$\mathcal A_{ll'}=\varphi_l'(1-s\vartheta_l)P_{ll'}$. Solving with
$\mathsf R=(I-\mathcal A)^{-1}=\sum_{t\ge0}\mathcal A^t$, whose entries
are at most those of $\bar R=\sum_t\bar\gamma^t(P_{-k})^t$,
\begin{align*}
\partial_sY_l&=\sum_{u\in F}\mathsf R_{lu}\,\varphi_u'\,\vartheta_u
\Big[y-\sum_{l'}P_{ul'}Y_{l'}\Big],&
|\partial_sY_l|&\le\bar\gamma\,m\sum_u\bar R_{lu}\,\vartheta_u
=\bar\gamma\,m\,\tah_l,\\
\partial_1Y_l&=\sum_{u\in F}\mathsf R_{lu}\,\varphi_u'\,
(1-s\vartheta_u)\,P_{ui'},&
|\partial_1Y_l|&\le\bar\gamma\sum_u\bar R_{lu}\,P_{ui'}=:\Hker_{li'} .
\end{align*}
The first bound uses the key remark \eqref{jl:eq:key}. So a derivative
in $s$ places a weight $\vartheta_u$ at a neighbor $u$ of $k$ and
carries it to $l$ along a walk: this is the \emph{mark} $\tah_l$. A
derivative in $z_{i'}$ produces a walk of length at least one from $l$
to $i'$: this is a \emph{leg}.

\emph{Second order.} Differentiating the first-order identities once
more,
\begin{align*}
\partial_s\partial_1Y_l&=\varphi_l''\,\partial_sa_l\,\partial_1a_l
+\varphi_l'\,\partial_s\partial_1a_l,&
\partial_s\partial_1a_l&=-\vartheta_l\Big[P_{li'}
+\sum_{l'\in F}P_{ll'}\partial_1Y_{l'}\Big]
+(1-s\vartheta_l)\sum_{l'\in F}P_{ll'}\,\partial_s\partial_1Y_{l'},\\
\partial_1\partial_2Y_l&=\varphi_l''\,\partial_1a_l\,\partial_2a_l
+\varphi_l'\,\partial_1\partial_2a_l,&
\partial_1\partial_2a_l&=(1-s\vartheta_l)\sum_{l'\in F}P_{ll'}\,
\partial_1\partial_2Y_{l'} .
\end{align*}
Again the unknown enters through $\mathcal A$ only, and what remains is
the source. Hence
\begin{align*}
\partial_s\partial_1Y_l&=\sum_{u\in F}\mathsf R_{lu}\Big(
\varphi_u''\,\partial_sa_u\,\partial_1a_u
-\varphi_u'\,\vartheta_u\Big[P_{ui'}+\sum_{l'\in F}P_{ul'}
\partial_1Y_{l'}\Big]\Big),\\
\partial_1\partial_2Y_l&=\sum_{c\in F}\mathsf R_{lc}\,\varphi_c''\,
\partial_1a_c\,\partial_2a_c,
\end{align*}
and, with the first-order bounds for the factors,
\begin{align*}
|\partial_s\partial_1Y_l|&\le Cm\sum_u\G_{lu}\,\tah_u\,\Hker_{ui'}
=Cm\,\V_{li'},&
|\partial_1\partial_2Y_l|&\le C\sum_c\G_{lc}\,\Hker_{ci'}\,\Hker_{ci''}
\le C\,\Bt_{l;i'i''} .
\end{align*}
In the first line each term of the source at $u$ is a product of a mark
at $u$ (from $\varphi_u''\partial_sa_u$, bounded by \eqref{jl:eq:dsa},
or from $\vartheta_u\le\tah_u$) and a leg from $u$ to $i'$. In the
second it is a product of two legs from the same node $c$. So
$\V_{li'}$ is a walk from $l$ to a node that carries a mark and sends a
leg to $i'$, and $\Bt_{l;i'i''}$ is a walk from $l$ to a node from which
two legs leave.

\emph{Third order.} One more derivative gives
\begin{align*}
\partial_s\partial_1\partial_2Y_l
&=\varphi_l'''\,\partial_sa_l\,\partial_1a_l\,\partial_2a_l\\
&\quad+\varphi_l''\big[\partial_s\partial_1a_l\,\partial_2a_l
+\partial_s\partial_2a_l\,\partial_1a_l
+\partial_sa_l\,\partial_1\partial_2a_l\big]
+\varphi_l'\,\partial_s\partial_1\partial_2a_l,\\
\partial_s\partial_1\partial_2a_l
&=-\vartheta_l\sum_{l'\in F}P_{ll'}\,\partial_1\partial_2Y_{l'}
+(1-s\vartheta_l)\sum_{l'\in F}P_{ll'}\,
\partial_s\partial_1\partial_2Y_{l'} ,
\end{align*}
and therefore, with the bounds of the lower orders for the factors,
\begin{align*}
|\partial_s\partial_1\partial_2Y_l|
&\le Cm\sum_u\G_{lu}\Big(
\underbrace{\tah_u\,\Hker_{ui'}\,\Hker_{ui''}}_{\varphi'''}
+\underbrace{\V_{ui'}\Hker_{ui''}+\V_{ui''}\Hker_{ui'}
+\tah_u\,\Bt_{u;i'i''}}_{\varphi''}
+\underbrace{\tah_u\,\Bt_{u;i'i''}}_{\varphi'}\Big)\\
&\le Cm\sum_u\G_{lu}\,\mathsf p_u=Cm\,\Qk_{l;i'i''} ,
\end{align*}
where $\mathsf p_u$ denotes the sum in parentheses.
The third derivative of $\varphi$ enters once, at a node that carries
the mark and both legs. Every term is a rooted tree with one mark and
two legs. In these terms the three derivatives of the proof have
distinct roles: the interpolation in $s$ contributes the mark, the
Jacobian contributes the first leg, and the resampling of one noise in
the Efron--Stein inequality contributes the second leg, which ends at
the resampled node. In all the bounds $\G$ and $\Hker$ stand for kernels
of classes $\mathscr G$ and $\mathscr H$ that may differ from one
occurrence to the next, as in Section~\ref{jl:sec:graph}.

\paragraph{Trees.} Formally, for $l\ne k$ and $i',i''\in T$, define
\begin{align*}
\V_{li'}&:=\sum_u\G_{lu}\,\tah_u\,\Hker_{ui'},\qquad\Bt_{l;i'i''}:=\sum_c\Hker_{lc}\,\G_{ci'}\,\G_{ci''}+\Hker_{li'}\Hker_{li''},\\
\Qk_{l;i'i''}&:=\sum_u\G_{lu}\,\mathsf p_u,\qquad\mathsf p_u:=\V_{ui'}\Hker_{ui''}+\V_{ui''}\Hker_{ui'}+\tah_u\,\Bt_{u;i'i''} .
\end{align*}
\begin{lemma}[Derivative calculus]\label{jl:lem:calc}
On (E1) for $G_{-k}$, for all $s\in[0,1]$, $y\in\R$, $z\in\R^T$, all values of the noises, $l\in F$ and $i,i',i''\in T$, with $\partial_1:=\partial_{z_{i'}}$, $\partial_2:=\partial_{z_{i''}}$:
\begin{center}
\begin{tabular}{l|l|l}
&$Y_l$, $l\in F$&$M^s_i$, $i\in T$\\\hline
$\partial_s$&$Cm\,\tah_l$&$Cm\,\tah_i$\\
$\partial_1$&$C\Hker_{li'}$&$\Wk_{ii'}$\\
$\partial_s\partial_1$&$Cm\,\V_{li'}$&$Cm\,\V_{ii'}$\\
$\partial_1\partial_2$&$C\,\Bt_{l;i'i''}$&$C\,\Bt_{i;i'i''}$\\
$\partial_s\partial_1\partial_2$&$Cm\,\Qk_{l;i'i''}$&$Cm\,\Qk_{i;i'i''}$
\end{tabular}
\end{center}
For $l\in T$, $\partial_1Y_l=\one\{l=i'\}$ and all other listed derivatives of $Y_l$ vanish. At $s=1$ the rows with $\partial_s$ hold with $\partial_y$ in place of $\partial_s$ and $m$ replaced by $1$.
\end{lemma}
\begin{proof}[Proof (first order; higher orders in Section~\ref{jl:app:calc})]
Write $P_{-k}[v]_l:=\sum_{l'\in F\cup T}P_{ll'\sm k}v_{l'}$. Consider first the equilibrium case. Differentiating $Y_l=\varphi(X_l,a_l)+\varepsilon_l$ on $F$ in $s$ gives $\partial_sa_l=\vartheta_l[h(y)-(P_{-k} h(Y))_l]+(1-s\vartheta_l)P_{-k}[h'\partial_sY]_l$ and source $\mathsf f_{s,l}=\varphi^{(1)}_l\vartheta_l[h(y)-(P_{-k} h(Y))_l]$. By \eqref{jl:eq:key}, $|\mathsf f_s|\le\bar\gamma m\vartheta$, so $|\partial_sY|=|\mathsf R\mathsf f_s|\le\bar\gamma m\bar R\vartheta\le\bar\gamma m\tah$, and by \eqref{jl:eq:key} again
\begin{equation}\label{jl:eq:dsa}
\big|\varphi_l^{(r)}\,\partial_sa_l\big|\le Cm\,\tah_l\qquad(l\in F\cup T,\ r=1,2,3).
\end{equation}
For $\partial_1$: $\partial_1a_l=(1-s\vartheta_l)P_{-k}[h'\partial_1Y]_l$, with $\partial_1Y_{i'}=1$; the source is $\mathsf f_{1,l}=\varphi^{(1)}_l(1-s\vartheta_l)P_{li'\sm k}h'(z_{i'})$. Hence $|\partial_1Y_l|\le\bar\gamma(\bar RP_{-k})_{li'}$ on $F$, and $|\partial_1a_l|\le(P_{-k}\bar R)_{li'}$ for all $l$, which gives $|\partial_1M_i|\le\bar\gamma(P_{-k}\bar R)_{ii'}=\Wk_{ii'}$. The second- and third-order product-rule expansions, the $\partial_y$ rows, and the lagged-channel terms are verified in Section~\ref{jl:app:calc}.
\end{proof}

\paragraph{Derivatives in the noise.} $z(e)=Y_{T\sm k}(e)$, where $Y_{-k}$ solves the free system in $G_{-k}$; by Lemma~\ref{jl:lem:wp} with nothing clamped, $|\partial z_{i''}/\partial e_j|\le\bar R_{i''j}$. For a function $\Psi(y,z)$ write $\partial_{e_j}\Psi:=\sum_{i''\in T}\partial_{z_{i''}}\Psi\cdot\partial z_{i''}/\partial e_j$. Each bound in Lemma~\ref{jl:lem:calc} is linear in the kernel factor carrying the index $i''$, and $\sum_{i''}\Hker_{ui''}\bar R_{i''j}\le C\Hker_{uj}$, $\sum_{i''}\G_{ui''}\bar R_{i''j}\le C\G_{uj}$. Hence:
\begin{equation}\label{jl:eq:noise}
\text{$\partial_{e_j}$ of a quantity obeys the bound stated for $\partial_{z_j}$ of it.}
\end{equation}

\subsubsection{The Jacobian}\label{jl:sec:jac}
The density ratio contains the Jacobian determinant of the map from the
clamped values to the residuals. This subsection bounds the change of
its logarithm as the edges of $k$ are switched on, and the derivative of
that change in a clamped value, which is where the second and third
derivatives of the response enter.

For $s\in[0,1]$ let $D^s:=D_zM_T^s$ (a $T\times T$ matrix, $D^s_{ii'}=\partial_{z_{i'}}M_i^s$) and $\mathsf T^s:=(I-D^s)^{-1}$. At $s=1$ let $\mathbf r_{i'}:=\partial_{z_{i'}}M_k(y,z)$, $\mathbf c_i:=\partial_yM_i(y,z)$, and
\[
\ssc:=1-\partial_yM_k-\mathbf r\,\mathsf T^1\mathbf c ,\qquad\text{so that}\qquad\det\big(I-D_{(y,z)}M\big)=\ssc\,\det(I-D^1)
\]
by the Schur complement; this is the factorization used in \eqref{jl:eq:G}. Define for $j\in T$
\[
\kappa_j:=\avgk\big(\G^\sharp_{\cdot j}\big),\qquad\G^\sharp:=\G+\G_{\cdot T}\,\Kb\,\Hker_{T\cdot},
\]
\[
J_1:=\sum_{i,i'\in T}\Kb_{i'i}\,\Qk_{i;i'j},\qquad J_2:=\sum_{c,i,i',i_1\in T}\Kb_{ci}\,\Bt_{i;i'j}\,\Kb_{i'i_1}\,\V_{i_1c},
\]
\[
J_3:=\frac1\lambda\sum_l\tah_l\,(\one_T(l)+g_l\esh)\,\Hker_{lj},\qquad\Jc_j:=J_1+J_2+J_3 .
\]
Here $\kappa_j$ measures how directly $j$ feeds into $k$'s aggregate, and $\Jc_j$ collects the Jacobian contributions. Let $\mathcal D_k:=\{d_k\ge\lambda g_k/4\}$.
\begin{lemma}[Jacobian]\label{jl:lem:jac}
On (E1)--(E2) for $G_{-k}$, for all $y$, $z$ and noises, with $\mathcal D_k$ assumed in addition for the second bound of (c):
\begin{enumerate}\itemsep1pt
\item[(a)] $|D^s|\le\Wk_{TT}$, so $\mathsf T^s$ exists and $|\mathsf T^s|\le\Kb$, for all $s$.
\item[(b)] $\log\dfrac{\det(I-D^1)}{\det(I-D^0)}=-\displaystyle\int_0^1\operatorname{tr}\big[\mathsf T^s\,\partial_sD^s\big]ds$, and $\ \Big|\partial_{e_j}\log\dfrac{\det(I-D^1)}{\det(I-D^0)}\Big|\le Cm\,(J_1+J_2)$.
\item[(c)] $|\ssc-1|\le C/\lambda$ and $|\partial_{e_j}\log\ssc|\le C\big(\kappa_j/\lambda+J_3\big)$.
\end{enumerate}
\end{lemma}
\begin{proof}
(a) Lemma~\ref{jl:lem:calc} and (H5).

(b) $\frac d{ds}\log\det(I-D^s)=-\operatorname{tr}[\mathsf T^s\partial_sD^s]$. Differentiating in $e_j$ and using $\partial_{e_j}\mathsf T^s=\mathsf T^s(\partial_{e_j}D^s)\mathsf T^s$,
\[
\partial_{e_j}\operatorname{tr}[\mathsf T^s\partial_sD^s]=\operatorname{tr}\big[\mathsf T^s\,\partial_{e_j}\partial_sD^s\big]+\operatorname{tr}\big[\mathsf T^s(\partial_{e_j}D^s)\mathsf T^s\,\partial_sD^s\big].
\]
By Lemma~\ref{jl:lem:calc} and \eqref{jl:eq:noise}: $|\partial_sD^s_{i_1c}|\le Cm\V_{i_1c}$, $|\partial_{e_j}D^s_{ii'}|\le C\Bt_{i;i'j}$, $|\partial_{e_j}\partial_sD^s_{ii'}|\le Cm\Qk_{i;i'j}$. With (a), the first trace is at most $CmJ_1$ and the second at most $CmJ_2$.

(c) By Lemma~\ref{jl:lem:calc} with $\partial_y$: $|\partial_yY_l|\le C\tah_l\le C/\lambda$ on $F$ and $|\mathbf c_i|\le C\tah_i\le C/\lambda$. Since $M_k=\varphi(X_k,a_k,b_k,W_k)$ with $a_k=\avgk(h(Y))$, and $b_k$, $W_k$ do not depend on $(y,z)$:
\begin{align*}
|\partial_ya_k|&\le\avgk(C\tah)\le\tfrac C\lambda, & |\partial_{z_{i'}}a_k|&\le\avgk(\G_{\cdot i'}),\\
|\partial_y\partial_{z_{i'}}a_k|&\le C\avgk(\V_{\cdot i'}), & |\partial_{z_{i'}}\partial_{z_{i''}}a_k|&\le C\avgk\big(\G_{\cdot i'}\odot\G_{\cdot i''}+\Bt_{\cdot;i'i''}\big),
\end{align*}
where $\G_{li'}$ bounds $|\partial_{z_{i'}}Y_l|$ for all $l\ne k$. So $|\partial_yM_k|\le C/\lambda$; $|\mathbf r_{i'}|\le\avgk(\G_{\cdot i'})$ and $\sum_{i'\in T}|\mathbf r_{i'}|\le\avgk(C\one_T+C\esh)\le C$ by (H4); rows of $\Kb$ sum to at most $\frac32$. Hence $|\mathbf r\mathsf T^1\mathbf c|\le C/\lambda$ and $|\ssc-1|\le C/\lambda$; in particular $\ssc\ge\frac12$.

Now $\partial_{e_j}\ssc=-\partial_{e_j}\partial_yM_k-(\partial_{e_j}\mathbf r)\mathsf T^1\mathbf c-\mathbf r\mathsf T^1(\partial_{e_j}D^1)\mathsf T^1\mathbf c-\mathbf r\mathsf T^1\partial_{e_j}\mathbf c$, and by \eqref{jl:eq:noise}:
\begin{enumerate}\itemsep1pt
\item $|\partial_{e_j}\partial_yM_k|\le L\avgk(\G_{\cdot j})\cdot\frac C\lambda+C\avgk(\G_{\cdot j}\odot\tah+\V_{\cdot j})\le\frac C\lambda\avgk(\G_{\cdot j})$, since $\V_{lj}\le\frac C\lambda(\G\Hker)_{lj}$.
\item $|(\mathsf T^1\mathbf c)_{i'}|\le C/\lambda$, and $\sum_{i'\in T}|\partial_{e_j}\mathbf r_{i'}|\le C\sum_{i'}\big[\avgk(\G_{\cdot j})\avgk(\G_{\cdot i'})+\avgk(\G_{\cdot i'}\odot\G_{\cdot j}+\Bt_{\cdot;i'j})\big]\le C\avgk(\G_{\cdot j})$, using $\sum_{i'\in T}\G_{li'}\le C$ and $\sum_{i'\in T}\Bt_{l;i'j}\le C\Hker_{lj}$ from (H4).
\item $|(\mathbf r\mathsf T^1)_{i_1}|\le\avgk\big((\G_{\cdot T}\Kb)_{\cdot i_1}\big)$, $|\partial_{e_j}D^1_{i_1i_2}|\le C\Bt_{i_1;i_2j}$ and $\sum_{u\in T}\Bt_{i_1;uj}\le C\Hker_{i_1j}$; so the third term is at most $\frac C\lambda\avgk\big((\G_{\cdot T}\Kb\Hker_{T\cdot})_{\cdot j}\big)$.
\item $|\mathbf r_{i'}|\le\avgk(\G_{\cdot i'})\le C/\max(d_k,1)+C/\lambda$; on $\mathcal D_k$, $|\mathbf r_{i'}|\le C/\lambda$ and, by the column sums in (H5), $|(\mathbf r\mathsf T^1)_{i_1}|\le\frac C\lambda(1+\esh g_{i_1})$. Also $|\partial_{e_j}\mathbf c_{i_1}|\le C\V_{i_1j}$. So the fourth term is at most
\[
\frac C\lambda\sum_{i_1\in T}(1+\esh g_{i_1})\sum_l\G_{i_1l}\tah_l\Hker_{lj}\le\frac C\lambda\sum_l\tah_l\Hker_{lj}\big(\one_T(l)+g_l\esh\big)=CJ_3,
\]
by (H4).
\end{enumerate}
The first three terms sum to at most $(C/\lambda)\kappa_j$.
\end{proof}

\subsubsection{The marking principle and sensitivity weights}\label{jl:sec:w}
\paragraph{The marking principle.}
Every term in the derivative bounds of Sections~\ref{jl:sec:calc}--\ref{jl:sec:jac} is a mark-weighted sum $\sum_l\tah_l\Theta_{lj}$ whose weights $\Theta_{lj}\ge0$ depend only on $\Rest_k$ (the graph without $k$). Since $\tah=\bar R^\flat\vartheta$ is linear in the edge indicators $A_{kl'}$ of $k$, any such sum is a linear form $\sum_{l'}A_{kl'}v_{l'j}$ in $k$'s edges. To control both its expectation and the exponential moments that arise after squaring and exponentiating $\Delta\log\rr$ (Lemmas~\ref{jl:lem:exp} and~\ref{jl:lem:edge}), we track three norms of the array $\Theta$:
\[
\|\Theta\|_{\col,j}:=\sum_l\Theta_{lj},\qquad
\|\Theta\|_\pk:=\max_{l',j}\frac1{\lambda g_{l'}}\sum_l\bar R^\flat_{ll'}\Theta_{lj},\qquad
\|\Theta\|_\row:=\max_{l'}\frac1{\lambda g_{l'}}\sum_l\bar R^\flat_{ll'}\sum_{j\in T}\Theta_{lj}.
\]
Here $\|\Theta\|_{\col,j}$ governs the conditional mean $O(g_k\|\Theta\|_{\col,j}/N)$ (Lemma~\ref{jl:lem:mark}), while $\|\Theta\|_\pk$ and $\|\Theta\|_\row$ bound the individual edge coefficients $v_{l'j}$ and their row sums $\sum_{j\in T}v_{l'j}$, which keep the exponents in Lemma~\ref{jl:lem:exp} uniformly bounded by $2$.

\begin{lemma}[Marking principle]\label{jl:lem:mark}
On (E1), let $\Theta_l\ge0$ not depend on the edges of $k$. Then
\[
\sum_l\tah_l\Theta_l\le\sum_{l'}A_{kl'}\,v_{l'},\qquad v_{l'}:=\frac C{\lambda g_{l'}}\sum_l\bar R^\flat_{ll'}\Theta_l,
\]
and, conditionally on $\xi_k$ and on everything except the edges of $k$,
$\ \E\big[\sum_{l'}A_{kl'}v_{l'}\big]\le\dfrac{C\,g_k}N\sum_l\Theta_l$.
\end{lemma}
\begin{proof}
The first claim is $\tah_l=\sum_{l'}\bar R^\flat_{ll'}\vartheta_{l'}$. For the second, $\E A_{kl'}\le\rho\bar\kappa g_kg_{l'}$ by \eqref{jl:eq:deg}, and $\sum_{l'}\bar R^\flat_{ll'}\le C$.
\end{proof}

\paragraph{Sensitivity weights.} Write $\bar\V_j:=\sum_{i\in T}\V_{ij}$ (the total effect of $e_j$ on the residual shifts $\delta_i$, $i\in T$) and put
\[
\Xi_j:=\tah_j+\bar\V_j+\Jc_j .
\]
The Efron--Stein inequality will be applied to the density ratio as a
function of the noises of the sample, so what is needed is the
derivative of its logarithm in each coordinate $e_j$. The next lemma
assembles it from the derivative calculus and the Jacobian. The bound is
the weight $\Xi_j$, with three contributions: the mark of $j$ itself,
through the residual factor of $j$; the effect of $e_j$ on the residual
shifts of the other sampled units; and the effect on the Jacobian. Parts
(iii) and (iv) then put each contribution in the form required by the
marking principle, a linear form in the edges of $k$ with coefficients
controlled in the three norms.

\begin{lemma}[Sensitivity weights]\label{jl:lem:w}
On (E1)--(E2) for $G_{-k}$ and $\mathcal D_k$, for all $y\in\R$, $e\in\R^T$, $j\in T$:
\begin{enumerate}\itemsep2pt
\item[(i)] $|\delta_i|\le Cm\,\tah_i$, $i\in T$.
\item[(ii)] Assume $Cm(y)\tah_i\le1$ for $i\in T$ (true when $C\bar h/\lambda\le1$). Then
\begin{align*}
|\partial_{e_j}\log\qq_\Att|&\le Cm\,\Big(\tah_j+\Jc_j+\sum_{i\in T}\varsigma_1(e_i)\V_{ij}\Big),\\
|\partial_{e_j}\log\rr_\Att|&\le Cm\,\Big(\tah_j+\Jc_j+\sum_{i\in T}\varsigma_1(e_i)\V_{ij}\Big)+C\,\varsigma_\sharp(y-\cM_k)\,\kappa_j .
\end{align*}
Moreover, let $\rr^{\ne j}_\Att:=\rr_\Att\cdot p(e_j)/p(e_j-\delta_j)$ be the ratio without the residual factor of $j$ itself. Then
\[
\big|\partial_{e_j}\log\rr^{\ne j}_\Att\big|\le Cm\Big(\Jc_j+\sum_{i\in T\setminus\{j\}}\varsigma_1(e_i)\V_{ij}\Big)+C\,\varsigma_\sharp(y-\cM_k)\,\kappa_j,\qquad\Big|\log\frac{p(e_j-\delta_j)}{p(e_j)}\Big|\le Cm\,\tah_j\,\varsigma_1(e_j).
\]
\item[(iii)] $\tah_j=\sum_lA_{kl}\omega_{jl}$ with $\omega_{jl}:=\bar R^\flat_{jl}/(d_{l\sm k}+1)\le C\bar R^\flat_{jl}/(\lambda g_l)$, and $\kappa_j\le\sum_lA_{kl}\varkappa_{lj}$ with $\varkappa_{lj}:=4\G^\sharp_{lj}/(\lambda g_k)$. Both $\tah_j$ and $\kappa_j$ are at most $C/\lambda$, and
\[
\E\Big[\sum_lA_{kl}\omega_{jl}\Bigm|\xi_k,\Rest_k\Big]\le\frac{Cg_k}N,\qquad\E\Big[\sum_lA_{kl}\varkappa_{lj}\Bigm|\xi_k,\Rest_k\Big]\le\frac{Cg_j}N .
\]
\item[(iv)] $\bar\V_j+\Jc_j\le\sum_l\tah_l\Theta_{lj}$ for an array $\Theta\ge0$ determined by $\Rest_k$, with
\[
\|\Theta\|_{\col,j}\le C(1+g_j)\Big(\esh+\frac1\lambda\Big),\qquad\|\Theta\|_\pk\le\frac C{\lambda^2},\qquad\|\Theta\|_\row\le\frac C\lambda\Big(\esh+\frac1\lambda\Big).
\]
\end{enumerate}
Consequently, by Lemma~\ref{jl:lem:mark}, $\bar\V_j+\Jc_j\le E_j:=\sum_lA_{kl}v_{lj}$ with $v_{lj}\ge0$ determined by $\Rest_k$ and
\begin{equation}\label{jl:eq:v}
v_{lj}\le\frac C{\lambda^2},\qquad\sum_{j\in T}v_{lj}\le\frac C\lambda,\qquad\E\big[E_j\mid\xi_k,\Rest_k\big]\le\frac{Cg_k(1+g_j)}N .
\end{equation}
All the weights are dominated by one linear form in the edges of $k$:
\begin{equation}\label{jl:eq:Eplus}
\tah_j+\kappa_j+\bar\V_j+\Jc_j\le E^+_j:=\sum_lA_{kl}\big(\omega_{jl}+\varkappa_{lj}+v_{lj}\big),\qquad\E\big[E^+_j\mid\xi_k,\Rest_k\big]\le\frac{C(1+g_k)(1+g_j)}N .
\end{equation}
\end{lemma}
\begin{proof}
(i) $\delta_i=\int_0^1\partial_sM_i^s\,ds$ and Lemma~\ref{jl:lem:calc}.

(ii) From \eqref{jl:eq:G}, $\log\qq_\Att=\sum_{i\in T}[\log p(e_i-\delta_i)-\log p(e_i)]+\log\frac{\det(I-D^1)}{\det(I-D^0)}$. By (i), $|\delta_i|\le Cm\tah_i\le1$, so $|\psi(e_i-\delta_i)|\le\varsigma_1(e_i)$ by (F1). For $i\ne j$ the $e_j$-derivative of the $i$th term is $-\psi(e_i-\delta_i)\partial_{e_j}\delta_i$; for $i=j$ it is $[\psi(e_j-\delta_j)-\psi(e_j)]-\psi(e_j-\delta_j)\partial_{e_j}\delta_j$, at most $\Lambda_2|\delta_j|+\varsigma_1(e_j)|\partial_{e_j}\delta_j|$. By Lemma~\ref{jl:lem:calc} and \eqref{jl:eq:noise}, $|\partial_{e_j}\delta_i|\le Cm\V_{ij}$. With (i) and Lemma~\ref{jl:lem:jac}(b) this gives the first bound. For $\rr_\Att=p(y-M_k(y,z))\,\ssc\,\qq_\Att$: $|\partial_{e_j}\log p(y-M_k)|=|\psi(y-M_k)|\,|\partial_{e_j}M_k|\le\varsigma_\sharp(y-\cM_k)\,\bar\gamma\avgk(\G_{\cdot j})\le C\,\varsigma_\sharp(y-\cM_k)\,\kappa_j$, and Lemma~\ref{jl:lem:jac}(c) gives the rest. For $\rr^{\ne j}_\Att$ the term $i=j$ of the sum is absent; the last bound is (F1) with $|\delta_j|\le Cm\tah_j\le1$.

(iii) $\tah\le C/\lambda$ was noted in Section~\ref{jl:sec:graph}. Entries of $\G^\sharp$ are at most $C\one\{l=j\}+C/\lambda$, so $\kappa_j\le C/\max(d_k,1)+C/\lambda\le C/\lambda$ on $\mathcal D_k$, and $\kappa_j\le\sum_lA_{kl}\G^\sharp_{lj}\cdot4/(\lambda g_k)$ there. The first mean is Lemma~\ref{jl:lem:mark} with $\Theta_l=\one\{l=j\}$. For the second, by \eqref{jl:eq:deg}, $\E\sum_lA_{kl}\varkappa_{lj}\le\frac{4\rho\bar\kappa}{\lambda}\sum_lg_l\G^\sharp_{lj}\le\frac{Cg_j}N$ by (H2) and (H5).

(iv) is proved in Section~\ref{jl:app:w-proof}. The consequences \eqref{jl:eq:v} and \eqref{jl:eq:Eplus} follow from (iii), (iv) and Lemma~\ref{jl:lem:mark}.
\end{proof}

\subsubsection{Two tools: exponential moments and a shift of the noise}\label{jl:sec:tools}
Two obstacles remain before the attachment of $k$ can be averaged out.
The first is that the sensitivity weights are linear forms in the edges
of $k$ but enter the estimate through exponentials, and, because the
averaged ratio is squared, through products for two independent
attachments, which produces bilinear forms. Lemma~\ref{jl:lem:exp}
bounds exponential moments of such forms for independent Bernoulli
edges, provided the individual coefficients are bounded. The second is
that the expectations to be bounded are taken with respect to the
product of two tilted laws $\qq_\Att\,\qq_{\Att'}$ and not with respect
to $\pi$. Lemma~\ref{jl:lem:shift} removes the tilts by a change of
variables that moves each noise by its residual shift, which is bounded;
the price is an explicit exponential factor that is again a bilinear
form in the two sets of edges, so that the first tool applies to it.

\begin{lemma}[Exponential moments of linear plus bilinear forms]\label{jl:lem:exp}
Let $(A_l)$ and $(A'_{l'})$ be independent families of independent Bernoulli variables with means $p_l$, $p'_{l'}$. Let $u_l,u'_{l'},B_{ll'}\ge0$,
\[
Q:=\sum_lA_lu_l+\sum_{l'}A'_{l'}u'_{l'}+\sum_{l,l'}A_lA'_{l'}B_{ll'},\qquad c_l:=\sum_{l'}p'_{l'}B_{ll'},
\]
and let $\mathcal S_{\rm bnd}$ be the event (determined by $A$) that $u'_{l'}+\sum_lA_lB_{ll'}\le2$ for all $l'$. If $u_l+4c_l\le2$ for all $l$, then with $m_Q:=4\sum_lp_lu_l+4\sum_{l'}p'_{l'}u'_{l'}+16\sum_{l,l'}p_lp'_{l'}B_{ll'}$,
\[
\E\big[e^Q\one_{\mathcal S_{\rm bnd}}\big]\le e^{m_Q},\qquad\E\big[A_{l_0}A'_{l_0'}\,e^Q\one_{\mathcal S_{\rm bnd}}\big]\le e^{4}\,p_{l_0}\,p'_{l_0'}\,e^{m_Q}\quad\text{for all }l_0,l_0'.
\]
\end{lemma}
\begin{proof}
Use $e^v-1\le4v$ on $[0,2]$. Given $A\in\mathcal S_{\rm bnd}$, with $v_{l'}=u'_{l'}+\sum_lA_lB_{ll'}\le2$,
\[\E_{A'}e^{\sum A'_{l'}v_{l'}}=\prod_{l'}(1+p'_{l'}(e^{v_{l'}}-1))\le\exp\Big(4\sum_{l'}p'_{l'}v_{l'}\Big)=\exp\Big(4\sum p'u'+4\sum_lA_lc_l\Big).\]
Then $\E_Ae^{\sum_lA_l(u_l+4c_l)}\le\exp(4\sum_lp_l(u_l+4c_l))$ since $u_l+4c_l\le2$. With the two indicators: $\E_{A'}[A'_{l_0'}e^{\sum A'v}]=p'_{l_0'}e^{v_{l_0'}}\prod_{l'\ne l_0'}(\cdots)\le p'_{l_0'}e^2\exp(4\sum p'v)$, and likewise for $A$.
\end{proof}

\begin{lemma}[Shift of the noise]\label{jl:lem:shift}
Assume (E1)--(E2) for $G_{-k}$. Fix $y$ and two values $\Att,\Att'$ of the attachment of $k$ (quantities computed from $\Att'$ carry a prime), and write $m:=m_{\max}(y)$. Let
\[
\mathcal Z_{\Att\Att'}:=\sum_{i\in T}\tah_i\,\Xi_i',\qquad\mathcal Z^0_{\Att\Att'}:=\sum_{i\in T}\tah_i\big(\tah_i'+\Jc_i'\big),\qquad\upsilon_{i'}:=\sum_{i\in T}\tah_i\,\V'_{i'i}\quad(i'\in T),
\]
so that $\mathcal Z^0_{\Att\Att'}+\sum_{i'\in T}\upsilon_{i'}=\mathcal Z_{\Att\Att'}$.
\begin{enumerate}\itemsep1pt
\item[(a)] $\qq_\Att(\cdot,y)$ is a probability density with respect to $\pi$.
\item[(b)] There is a constant $c_Z$ such that for every measurable $\Upsilon:\R^T\to[0,\infty]$,
\[
\E_\pi\big[\qq_\Att\,\qq_{\Att'}\,\Upsilon\big]\le e^{c_Zm^2\mathcal Z^0_{\Att\Att'}}\ \E_{\tilde\varepsilon\sim\pi}\Big[\Upsilon\big(\tilde\varepsilon+\sigma(\tilde\varepsilon)\big)\exp\Big(c_Zm^2\sum_{i'\in T}\varsigma(\tilde\varepsilon_{i'})\,\upsilon_{i'}\Big)\Big],
\]
for some map $\sigma$ with $|\sigma_i|\le Cm(\tah_i+\tah_i')\le1$.
\item[(c)] $\upsilon_{i'}\le C/\lambda^2$, so $x_{i'}:=c_Zm^2\upsilon_{i'}\le C\bar h^2/\lambda^2\le\frac12$ for $C_*$ large. If $\Upsilon(e)=\Upsilon_j(e_j)$ depends on one coordinate and $\Upsilon^\uparrow(u)=\sup_{|t|\le1}\Upsilon_j(u+t)$, then with $C_Z:=c_Z\max(1,C_{\rm sc})$,
\[
\E_\pi\big[\qq_\Att\qq_{\Att'}\Upsilon\big]\le\big(\E\,\Upsilon^\uparrow(\varepsilon)^2\big)^{1/2}\exp\big(C_Zm^2\mathcal Z_{\Att\Att'}\big).
\]
In particular $\E_\pi[\qq_\Att\qq_{\Att'}]\le\exp(C_Zm^2\mathcal Z_{\Att\Att'})$.
\end{enumerate}
\end{lemma}
\begin{proof}
(a) For fixed $y$, the map $\Psi_\Att:e\mapsto\tilde e:=e-\delta_\Att(e)$ is the composition of $e\mapsto z(e)$, whose inverse is $z\mapsto z-M_{-k}(z)$, and $z\mapsto z-M_T(y,z)$. Both are $C^1$ bijections of $\R^T$ by Lemma~\ref{jl:lem:wp}, with Jacobians $(I-D^0)^{-1}$ and $I-D^1$ of positive determinant. If $\tilde e\sim\pi$, then $e=\Psi_\Att^{-1}(\tilde e)$ has density $\qq_\Att$ with respect to $\pi$. Call this law $\pi_\Att$.

(b) $\E_\pi[\qq_\Att\qq_{\Att'}\Upsilon]=\E_{\pi_\Att}[\qq_{\Att'}\Upsilon]=\E_{\tilde e\sim\pi}[(\qq_{\Att'}\Upsilon)(\tilde e+\tilde\delta)]$ with $\tilde\delta=\tilde\delta(\tilde e):=\delta_\Att(\Psi_\Att^{-1}\tilde e)$, and $|\tilde\delta_i|\le Cm\tah_i\le1$ by Lemma~\ref{jl:lem:w}(i). Apply Lemma~\ref{jl:lem:w}(ii) to $\Att'$ at the points $\tilde e+t\tilde\delta$, $t\in[0,1]$. By (F1), $\varsigma_1(\tilde e_{i'}+t\tilde\delta_{i'})\le\varsigma_2(\tilde e_{i'})$, so
\[
\big|\log\qq_{\Att'}(\tilde e+\tilde\delta)-\log\qq_{\Att'}(\tilde e)\big|\le\sum_{i\in T}|\tilde\delta_i|\,Cm\Big(\tah_i'+\Jc_i'+\sum_{i'\in T}\varsigma_2(\tilde e_{i'})\V'_{i'i}\Big)\le c_Zm^2\Big(\mathcal Z^0_{\Att\Att'}+\sum_{i'\in T}\varsigma_2(\tilde e_{i'})\upsilon_{i'}\Big).
\]
So the left side of (b) is at most $e^{c_Zm^2\mathcal Z^0}\,\E_{\tilde e\sim\pi}\big[\qq_{\Att'}(\tilde e)\,\Upsilon(\tilde e+\tilde\delta(\tilde e))\,e^{c_Zm^2\sum\varsigma_2(\tilde e_{i'})\upsilon_{i'}}\big]$. This is an expectation under $\pi_{\Att'}$, the law of $e=\Psi_{\Att'}^{-1}(\tilde\varepsilon)$ with $\tilde\varepsilon\sim\pi$, and there $|e_{i'}-\tilde\varepsilon_{i'}|=|\delta'_{i'}|\le1$, so $\varsigma_2(e_{i'})\le\varsigma_3(\tilde\varepsilon_{i'})$. Put $\sigma(\tilde\varepsilon):=\Psi_{\Att'}^{-1}(\tilde\varepsilon)-\tilde\varepsilon+\tilde\delta(\Psi_{\Att'}^{-1}(\tilde\varepsilon))$; then $|\sigma_i|\le Cm(\tah_i'+\tah_i)\le C\bar h/\lambda\le1$.

(c) $\upsilon_{i'}\le\max_i\tah_i\cdot\sum_{i\in T}\V'_{i'i}\le C/\lambda^2$ by (H1), (H4). Under $\pi$ the coordinates are independent and $\Upsilon(\tilde\varepsilon+\sigma)\le\Upsilon^\uparrow(\tilde\varepsilon_j)$, so the expectation in (b) is at most $\E[\Upsilon^\uparrow(\varepsilon)e^{x_j\varsigma(\varepsilon)}]\prod_{i'\ne j}\E e^{x_{i'}\varsigma(\varepsilon)}$. By Cauchy--Schwarz and (F2) with $2x_j\le1$ the first factor is at most $(\E(\Upsilon^\uparrow)^2)^{1/2}e^{C_{\rm sc}x_j}$, and the others are at most $e^{C_{\rm sc}x_{i'}}$. Finally $\sum_{i'}x_{i'}=c_Zm^2\sum_{i'}\upsilon_{i'}$, and $\mathcal Z^0+\sum\upsilon=\mathcal Z$.
\end{proof}

\subsubsection{Averaging over the edges of $k$}\label{jl:sec:edge}
Let $t_0:=1+2\big((K+3)\log N/\theta_0\big)^{1/\beta}$, so that $\Pb(|\varepsilon|+|\varepsilon'|>t_0-1)\le2K_0N^{-K-3}\le N^{-K-2}$ for independent copies $\varepsilon,\varepsilon'$ of the noise.

The next lemma carries out the average over the edges of $k$. It is
Lemma~\ref{jl:lem:exp} applied to the specific forms produced by
Lemmas~\ref{jl:lem:w} and~\ref{jl:lem:shift}. Their coefficients are
small because the marks are of order $1/\lambda$ while the truncation
levels are powers of $\log N$; this is where the lower bound (G) on the
average degree is used. There are two conclusions. The exponential
factor costs only a constant. And the product of the two edge forms
attached to a coordinate $j$, one for each attachment, has mean of order
$1/N^2$: each of the two independent attachments must reach $j$, and
each does so with probability of order $1/N$. This is the origin of the
factor $1/N^2$ per coordinate in the main estimate.
\begin{lemma}[Edge average]\label{jl:lem:edge}
Fix $\Rest_k$ such that (E1)--(E3) hold for $G_{-k}$, $j\in T$, $y\in\R$, and types $\xi_k,\xi_k'$ with $g_k,g_k'\le\Gamma$. Write $m:=m_{\max}(y)$. Let $(A_{kl})$ and $(A'_{kl'})$ be the edges of two independent attachments with these types, and for constants $C_{\rm ed},C_Z$ let
\[
Q:=\sum_lA_{kl}u_l+\sum_{l'}A'_{kl'}u'_{l'}+\sum_{l,l'}A_{kl}A'_{kl'}B_{ll'},
\]
\[
u_l:=C_{\rm ed}mt_0v_{lj},\qquad u'_{l'}:=C_{\rm ed}mt_0v_{l'j},\qquad B_{ll'}:=C_Zm^2\sum_{i\in T}\omega_{il}\,(\omega_{il'}+v_{l'i}),
\]
with $\omega$, $v$ as in Lemma~\ref{jl:lem:w}. For $C_*$ large (depending on $C_{\rm ed}$, $C_Z$ and $K$), with $\E_{\rm edges}$ the expectation over the two edge families given the types and $\Rest_k$:
\[
\E_{\rm edges}\big[e^Q\big]\le e,\qquad\E_{\rm edges}\big[E^+_jE^{+\prime}_j\,e^Q\big]\le\frac{C(1+g_k)(1+g_k')(1+g_j)^2}{N^2},
\]
and the same holds with $u=u'=0$. Moreover, on $\mathcal D_k\cap\mathcal D_k'$, $\ C_Zm^2\mathcal Z_{\Att\Att'}\le\sum_{l,l'}A_{kl}A'_{kl'}B_{ll'}$.
\end{lemma}
\begin{proof}
The last claim: by Lemma~\ref{jl:lem:w}(iii)--(iv), $\tah_i=\sum_lA_{kl}\omega_{il}$ and, on $\mathcal D_k'$, $\Xi_i'=\tah_i'+\bar\V_i'+\Jc_i'\le\sum_{l'}A'_{kl'}(\omega_{il'}+v_{l'i})$.
Given $\xi_k,\xi_k'$ (and $\Rest_k$), the two edge families are independent families of independent Bernoulli variables, and we check the hypotheses of Lemma~\ref{jl:lem:exp} using \eqref{jl:eq:v}, $\tah\le C/\lambda$ and $m\le C\bar h$:
\begin{itemize}\itemsep1pt
\item \emph{$\mathcal S_{\rm bnd}$ holds surely:} $u'_{l'}\le C\bar ht_0/\lambda^2$, and
\[
\sum_lA_{kl}B_{ll'}=C_Zm^2\sum_{i\in T}\tah_i(\omega_{il'}+v_{l'i})\le C\bar h^2\,\frac C\lambda\Big(\sum_{i\in T}\omega_{il'}+\sum_{i\in T}v_{l'i}\Big)\le\frac{C\bar h^2}{\lambda^2},
\]
using $\sum_{i\in T}\omega_{il'}\le\frac C{\lambda g_{l'}}(C\one_T(l')+Cg_{l'}\esh)\le C/\lambda$. Both are at most $1$ for $C_*$ large.
\item \emph{$u_l+4c_l\le2$:} $c_l=C_Zm^2\sum_{i\in T}\omega_{il}\,\E[\sum_{l'}A'_{kl'}(\omega_{il'}+v_{l'i})\mid\xi_k']\le C\bar h^2\sum_{i\in T}\frac{C\G_{il}}{\lambda g_l}\cdot\frac{Cg_k'(1+g_i)}N\le\frac{C\bar h^2\,\Gamma\,(1+g_l)}{N\lambda g_l}$, by $\sum_{i\in T}(1+g_i)\G_{il}\le C(1+g_l)$; this tends to zero.
\item \emph{$m_Q\le1$:} $\sum_lp_lu_l=C_{\rm ed}mt_0\,\E[E_j\mid\xi_k]\le C\bar h\,t_0\,\Gamma^2/N$, and by (E3)
\[
\sum_{l,l'}p_lp'_{l'}B_{ll'}\le C\bar h^2\sum_{i\in T}\frac{Cg_k}N\cdot\frac{Cg_k'(1+g_i)}N\le C\bar h^2\,\Gamma^2\,\frac{n+\Gamma\log N}{N^2}.
\]
With $\Gamma=N^{2/5}$ both are at most $CN^{-1/5}(\log N)^{2/\beta}$.
\end{itemize}
Since $E^+_jE^{+\prime}_j$ is a sum of products $A_{kl_0}A'_{kl_0'}$ with nonnegative coefficients, Lemma~\ref{jl:lem:exp} and \eqref{jl:eq:Eplus} give
\[
\E_{\rm edges}\big[E^+_jE^{+\prime}_j\,e^Q\big]\le C\,\E[E^+_j\mid\xi_k]\,\E[E^{+\prime}_j\mid\xi_k']\le\frac{C(1+g_k)(1+g_k')(1+g_j)^2}{N^2}.
\]
The case $u=u'=0$ is the same with a smaller $m_Q$; and $\E_{\rm edges}[e^Q]\le e^{m_Q}\le e$.
\end{proof}

The case without the linear terms gives a crude bound that is needed
once, in Lemma~\ref{jl:lem:floor}: the averaged ratio is square
integrable over the noises, with second moment at most a constant times
the square of the upper reference density. It carries no factor $1/N$
and is used only to control regions where a sharper bound is not
required.
\begin{lemma}[Second moment of the averaged ratio]\label{jl:lem:H}
Fix $\Rest_k$ such that (E1)--(E3) hold for $G_{-k}$ and $\Pb(\mathcal D_k\mid\Rest_k)\ge\frac12$, and let $\bar\rr(e,y)=\E[\rr_\Att(e,y)\mid\Rest_k,\mathcal D_k]$. For $C_*$ large and all $y$,
\[
\E_{e\sim\pi}\big[\bar\rr(e,y)^2\big]\le C\,\ell^+(y)^2 .
\]
\end{lemma}
\begin{proof}
With $\Att'$ an independent copy of the attachment, $\bar\rr^2\le4\,\E_{\Att,\Att'}[\rr_\Att\rr_{\Att'}\one_{\mathcal D_k}\one_{\mathcal D_k'}]$. Now $p(y-M_k(y,z))\le p^+(y-\cM_k)$ by \eqref{jl:eq:always}, and $\ssc\le2$ by Lemma~\ref{jl:lem:jac}(c). So $\rr_\Att\le2p^+(y-\cM_k)\qq_\Att$ and, by Lemma~\ref{jl:lem:shift}(c), $\E_\pi[\rr_\Att\rr_{\Att'}]\le4\,p^+(y-\cM_k)\,p^+(y-\cM_k')\,\exp(C_Zm_{\max}^2\mathcal Z_{\Att\Att'})$. By Lemma~\ref{jl:lem:edge} with $u=u'=0$, the average over the two edge families of $\exp(C_Zm_{\max}^2\mathcal Z_{\Att\Att'})\one_{\mathcal D_k}\one_{\mathcal D_k'}$ is at most $e$. Integrating over the types $\xi_k,\xi_k'\sim\nu^\Gamma$ gives the claim with constant $16e$.
\end{proof}

\subsubsection{A floor for the reference density}\label{jl:sec:floor}
The variational bound of Lemma~\ref{jl:lem:chi} divides by a reference
density, and the natural choice, the average of the ratio over the
noises, is not under control where it is very small. The next lemma
replaces it by a reference that is bounded below by a multiple
$\varpi$ of $\ell^-$. The price is the term $2\varpi$ and a term from
the rare event $\mathcal D_k^c$, and $\varpi$ is chosen as a negative
power of $N$ in the main estimate.
\begin{lemma}[Reference with a floor]\label{jl:lem:floor}
Fix $\Rest_k$ such that (E1)--(E3) hold for $G_{-k}$. Let $q(\xi):=\Pb(\mathcal D_k^c\mid\xi_k=\xi,\Rest_k)$, and suppose $\bar q:=\E_{\nu^\Gamma}q\le\frac12$. With $\bar\rr$ as in Lemma~\ref{jl:lem:H}, for every $\varpi\in(0,\frac12]$,
\[
I(Y_k;Y_T\mid\Rest_k,\mathcal D_k)\ \le\ \frac4{1-\bar\gamma^2}\int\frac{\mathrm{Var}_{e\sim\pi}\big(\bar\rr(e,y)\big)}{\ell^-(y)}\,dy\ +\ 2\varpi\ +\ \frac{C}{\varpi}\,\bar q^{\,1/2}.
\]
\end{lemma}
\begin{proof}
Let $\tilde\ell:=\ell^-/\int p^-$ (a probability density by Fubini and Lemma~\ref{jl:lem:ref}(a), with $\int p^-\le1$) and take $\alpha:=(1-\varpi)\ell_{\mathcal D_k}+\varpi\,\tilde\ell$ in Lemma~\ref{jl:lem:chi}. Then $\alpha\ge(1-\varpi)\ell_{\mathcal D_k}$, $\alpha\ge\varpi\,\tilde\ell\ge\varpi\,\ell^-$, and $\ell_{\mathcal D_k}-\alpha=\varpi(\ell_{\mathcal D_k}-\tilde\ell)$. Since $(x-x')^2\le x^2+x'^2$ for $x,x'\ge0$,
\[
\int\frac{(\ell_{\mathcal D_k}-\alpha)^2}{\alpha}\le\varpi^2\Big(\int\frac{\ell_{\mathcal D_k}^2}{(1-\varpi)\ell_{\mathcal D_k}}+\int\frac{\tilde\ell^{\,2}}{\varpi\,\tilde\ell}\Big)=\varpi^2\Big(\frac1{1-\varpi}+\frac1\varpi\Big)\le2\varpi .
\]
By Lemma~\ref{jl:lem:ref}(b) and $\Pb(\mathcal D_k\mid\Rest_k)\le1$, with $\ell_{\rm bad}(y):=\E_{\nu^\Gamma}[p^-(y-\cM(\xi))\,q(\xi)]$,
\[
\ell_{\mathcal D_k}(y)\ \ge\ \E\big[f_k(y)\one_{\mathcal D_k}\mid\Rest_k\big]\ \ge\ (1-\bar\gamma^2)\big(\ell^-(y)-\ell_{\rm bad}(y)\big).
\]
Let $\Yg:=\{y:\ \ell_{\rm bad}(y)\le\frac12\ell^-(y)\}$. On $\Yg$, $\ell_{\mathcal D_k}\ge\frac12(1-\bar\gamma^2)\ell^-$, so $1/\alpha\le4/((1-\bar\gamma^2)\ell^-)$, which gives the first term. On $\Yg^c$, $\ell^-<2\ell_{\rm bad}$, so
\begin{equation}\label{jl:eq:badmass}
\int_{\Yg^c}\ell^-(y)\,dy\le2\int\ell_{\rm bad}(y)\,dy=2\,\E_{\nu^\Gamma}\Big[q(\xi)\int p^-(y-\cM(\xi))\,dy\Big]\le2\,\bar q .
\end{equation}
There $1/\alpha\le1/(\varpi\,\ell^-)$, and $\mathrm{Var}_\pi(\bar\rr)\le\E_\pi\bar\rr^2\le C(\ell^+)^2$ by Lemma~\ref{jl:lem:H} (note $\Pb(\mathcal D_k\mid\Rest_k)=1-\bar q\ge\frac12$). By Lemma~\ref{jl:lem:ref}(d), $(\ell^+)^2/\ell^-\le\ell^{++}$; then by Cauchy--Schwarz, \eqref{jl:eq:badmass}, and Lemma~\ref{jl:lem:ref}(d) again,
\[
\int_{\Yg^c}\frac{\mathrm{Var}_\pi(\bar\rr)}{\alpha}\,dy\le\frac{C}{\varpi}\int_{\Yg^c}\ell^{++}\,dy\le\frac{C}{\varpi}\Big(\int_{\Yg^c}\ell^-\Big)^{1/2}\Big(\int\frac{(\ell^{++})^2}{\ell^-}\Big)^{1/2}\le\frac{C}{\varpi}\,(2\bar q)^{1/2}\,\mathsf C_4^{1/2}.\qedhere
\]
\end{proof}

\subsubsection{The main estimate}\label{jl:sec:echo-main}
We now assemble the pieces. By Lemma~\ref{jl:lem:floor} the conditional
mutual information is at most the variance, over the noises of the
sample, of the ratio averaged over attachments, integrated against the
reference density, up to terms from rare events. The variance is bounded
by the Efron--Stein inequality, one coordinate $e_j$ at a time. For each
$j$ the square of the averaged change is written as an average over two
independent attachments; the change of the ratio is bounded pathwise by
the sensitivity weights (Lemma~\ref{jl:lem:w}); the two tilted laws are
replaced by $\pi$ (Lemma~\ref{jl:lem:shift}); and the edges of $k$ are
averaged (Lemma~\ref{jl:lem:edge}). Each coordinate contributes
$C/N^2$, and there are fewer than $k$ of them.

\begin{lemma}[Echo]\label{jl:lem:echo}
For $K\ge72$, $C_*$ large, and every $k\in S$, in $\mathbb M^\Gamma$:
\[
\E\,I(Y_k;Y_T\mid\Rest_k)\le\frac{C\,k}{N^2}+N^{-8}.
\]
\end{lemma}
\begin{proof}
\emph{Step 0: rare events.} Let $q(\xi_k,\Rest_k):=\Pb(\mathcal D_k^c\mid\xi_k,\Rest_k)$, so $\E q\le N^{-K}$ by (E1). Let $\Rest^{\rm good}$ be the set of $\Rest_k$ for which (E1)--(E3) hold for $G_{-k}$ and $\E_{\xi_k}q(\xi_k,\Rest_k)\le N^{-K/2}$; then $\Pb(\Rest_k\notin\Rest^{\rm good})\le2N^{-K/2}$. Let $\mathbf u:=\one_{\mathcal D_k^c}$. By the chain rule for mutual information and $I(\mathbf u;Y_T\mid\Rest_k)\le H(\mathbf u\mid\Rest_k)$,
\begin{align*}
I(Y_k;Y_T\mid\Rest_k)&\le I(Y_k,\mathbf u;Y_T\mid\Rest_k)=I(\mathbf u;Y_T\mid\Rest_k)+I(Y_k;Y_T\mid\Rest_k,\mathbf u)\\
&\le H(\mathbf u\mid\Rest_k)+\Pb(\mathcal D_k^c\mid\Rest_k)\,I(Y_k;Y_T\mid\Rest_k,\mathcal D_k^c)+I(Y_k;Y_T\mid\Rest_k,\mathcal D_k),
\end{align*}
using $\Pb(\mathcal D_k\mid\Rest_k)\le1$ in the last term. Hence
\begin{align*}
\E\,I(Y_k;Y_T\mid\Rest_k)\le{}&\E\big[\one_{\Rest_k\notin\Rest^{\rm good}}I(Y_k;Y_T\mid\Rest_k)\big]+\E\big[\one_{\Rest_k\in\Rest^{\rm good}}H(\mathbf u\mid\Rest_k)\big]\\
&+\E\big[\one_{\Rest_k\in\Rest^{\rm good}}\Pb(\mathcal D_k^c\mid\Rest_k)\,I(Y_k;Y_T\mid\Rest_k,\mathcal D_k^c)\big]+\E\big[\one_{\Rest_k\in\Rest^{\rm good}}I(Y_k;Y_T\mid\Rest_k,\mathcal D_k)\big].
\end{align*}
The first and third terms are at most $CN^{-K/2}K\log N$ by Lemma~\ref{jl:lem:crude} (with $\mathsf v=\Rest_k$ for the first, and $\mathsf v=(\Rest_k,\mathbf u)$ and $B=\{\Rest_k\in\Rest^{\rm good},\mathbf u=1\}$ for the third); the second likewise, since on $\Rest^{\rm good}$ the variable $\mathbf u$ is Bernoulli with parameter at most $N^{-K/2}$. It remains to bound the last term. Fix $\Rest_k\in\Rest^{\rm good}$; then $\Pb(\mathcal D_k\mid\Rest_k)\ge\frac12$.

\emph{Step 1: the reference.} On $\Rest^{\rm good}$, $\bar q=\E_{\xi_k}q(\xi_k,\Rest_k)\le N^{-K/2}$. By Lemma~\ref{jl:lem:floor} with $\varpi:=N^{-9}$, and since $9-K/4\le-9$ for $K\ge72$,
\[
I(Y_k;Y_T\mid\Rest_k,\mathcal D_k)\le\frac4{1-\bar\gamma^2}\int\frac{\mathrm{Var}_\pi(\bar\rr(\cdot,y))}{\ell^-(y)}\,dy+CN^{-9},
\]
and by the Efron--Stein inequality ($\mathcal D_k$ and $\Att_k$ are independent of $e$),
\[
\mathrm{Var}_\pi\big(\bar\rr(\cdot,y)\big)\le\sum_{j\in T}\E_{e,e_j'}\Big(\E\big[\rr_\Att(e,y)-\rr_\Att(e^{(j)},y)\mid\Rest_k,\mathcal D_k\big]\Big)^2 .
\]

\emph{Step 2: pathwise sensitivity.} Let $\Att\in\mathcal D_k$, $\bar e_j:=|e_j|+|e_j'|$ and $\Delta:=\log\rr_\Att(e^{(j)},y)-\log\rr_\Att(e,y)$. Split $\Delta=\Delta^{\rm own}+\Delta^{\rm rest}$, where $\Delta^{\rm own}$ is the change of $\log[p(e_j-\delta_j)/p(e_j)]$, the residual factor of $j$ itself, and $\Delta^{\rm rest}$ is the change of $\log\rr^{\ne j}_\Att$. For the first, the last bound of Lemma~\ref{jl:lem:w}(ii), applied at the two endpoints, gives
\[
|\Delta^{\rm own}|\le c_2m_\Att\,\tah_j\,\big(\varsigma_1(e_j)+\varsigma_1(e_j')\big).
\]
For the second, the points of the segment from $e$ to $e^{(j)}$ have the same coordinates $e_i$, $i\ne j$, so by Lemma~\ref{jl:lem:w}(ii) and the mean value theorem in the $j$th coordinate,
\[
|\Delta^{\rm rest}|\le\bar e_j\Big[c_2m_\Att\big(\Jc_j+\mathsf w_j(e)\big)+c_2\varsigma_\sharp(y-\cM_k)\,\kappa_j\Big],\qquad\mathsf w_j(e):=\sum_{i\in T\setminus\{j\}}\varsigma_1(e_i)\V_{ij}.
\]
Put $\mathsf s_j:=1+\bar e_j+\varsigma_1(e_j)+\varsigma_1(e_j')$. Using \eqref{jl:eq:v}, \eqref{jl:eq:Eplus} and $m_\Att\ge1$:
\begin{itemize}\itemsep1pt
\item[(2a)] $|\Delta|\le c_2m_\Att\,\big(1+\varsigma_\sharp(y-\cM_k)\big)\,\mathsf s_j\,\big(E^+_j+\mathsf w_j(e)\big)$.
\item[(2b)] On $\{\bar e_j\le t_0\}$: since $\tah_j,\kappa_j\le C/\lambda$ and $m_\Att\le C\bar h$,
\[
|\Delta|\le c_3\big(\varsigma_1(e_j)+\varsigma_1(e_j')\big)+\iota_2\,\varsigma_\sharp(y-\cM_k)+c_2m_\Att t_0\,E_j+c_2m_\Att t_0\,\mathsf w_j(e),
\]
with $c_3:=C\bar h/\lambda\le\frac18$ and $\iota_2:=Ct_0/\lambda\le1$, for $C_*$ large.
\end{itemize}
Also $|\rr_\Att(e^{(j)})-\rr_\Att(e)|\le\rr_\Att(e)\,|\Delta|e^{|\Delta|}$, and $\rr_\Att=p(y-M_k)\ssc\qq_\Att\le2\,p^+(y-\cM_k)\,\qq_\Att$.

With an independent copy $\Att'$ of the attachment, and since $\Pb(\mathcal D_k\mid\Rest_k)\ge\frac12$,
\[
\Big(\E\big[\rr_\Att(e)-\rr_\Att(e^{(j)})\mid\Rest_k,\mathcal D_k\big]\Big)^2\le8\,\E_{\Att,\Att'}\big[\Delta^{\le}_\Att\Delta^{\le}_{\Att'}\big]+8\,\E_{\Att,\Att'}\big[\Delta^{>}_\Att\Delta^{>}_{\Att'}\big],
\]
where $\Delta_\Att^{\le}=|\rr_\Att(e)-\rr_\Att(e^{(j)})|\one_{\mathcal D_k}\one\{\bar e_j\le t_0\}$ and $\Delta_\Att^>$ is the same with $\bar e_j>t_0$.

\emph{Step 3: typical noise, $\bar e_j\le t_0$.} \emph{Order of integration.} For fixed $\Rest_k$, the expectations over the noises $e$, the edges of $k$, the types $\xi_k,\xi_k'$, and finally the integral in $y$ must be taken in that exact order:
\begin{enumerate}\itemsep0pt
\item \emph{Noises $(e,e_j')$ first} (Lemma~\ref{jl:lem:shift}): because the score $\psi(e_i)$ may be unbounded, the weights in $\mathsf w_j(e)$ are random and unbounded; integrating $e$ first replaces them by deterministic edge weights and a bilinear form $\mathcal Z_{\Att\Att'}$.
\item \emph{Edges of $k$ second, given $\xi_k,\xi_k'$} (Lemma~\ref{jl:lem:edge}): conditioned on the types, $(A_{kl})$ and $(A'_{kl'})$ are independent Bernoulli families, and averaging over them produces the factor $(1+g_k)(1+g_k')(1+g_j)^2/N^2$.
\item \emph{Types $\xi_k,\xi_k'$ third, and $y$ last} (Step~5, Lemma~\ref{jl:lem:ref}(d)): because $\ell^+(y)/\ell^-(y)$ is not pointwise bounded for unbounded scores, the expectation over $\xi_k$ must remain inside the square until the $y$-integral is evaluated by Cauchy--Schwarz against $\ell^-(y)$.
\end{enumerate}

Write $\omega_0(u):=(1+\varsigma_\sharp(u))\,e^{\iota_2\varsigma_\sharp(u)}$, $\mathsf P_k:=p^+(y-\cM_k)\,\omega_0(y-\cM_k)$, and $m:=m_{\max}(y)$. By (2a) and (2b),
\[
\Delta_\Att^{\le}\Delta_{\Att'}^{\le}\le C\,m_\Att m_{\Att'}\,\mathsf P_k\mathsf P_k'\ \qq_\Att\qq_{\Att'}\ \Upsilon(e)\,\exp\big(c_2m\,t_0(E_j+E_j')\big),
\]
\[
\Upsilon(e):=\mathsf s_j^{\,2}\,e^{2c_3(\varsigma_1(e_j)+\varsigma_1(e_j'))}\,\big(E^+_j+\mathsf w_j(e)\big)\big(E^{+\prime}_j+\mathsf w_j'(e)\big)\exp\Big(\sum_{i\in T\setminus\{j\}}\varsigma_1(e_i)\,x_i'\Big),
\]
with $x_i':=c_2mt_0(\V_{ij}+\V'_{ij})$.

Only $\qq_\Att\qq_{\Att'}$ and $\Upsilon$ depend on $e$. In Lemma~\ref{jl:lem:shift}(b), $|\sigma_i|\le1$, so by (F1), with $\tilde e_j:=|\tilde\varepsilon_j|+|e_j'|$ and $\tilde{\mathsf s}_j:=2+\tilde e_j+\varsigma_2(\tilde\varepsilon_j)+\varsigma_1(e_j')$,
\[
\Upsilon(\tilde\varepsilon+\sigma)\le\Upsilon^\uparrow(\tilde\varepsilon):=\tilde{\mathsf s}_j^{\,2}\,e^{2c_3(\varsigma_2(\tilde\varepsilon_j)+\varsigma_1(e_j'))}\big(E^+_j+\tilde{\mathsf w}_j\big)\big(E^{+\prime}_j+\tilde{\mathsf w}_j'\big)\exp\Big(\sum_{i\ne j}\varsigma(\tilde\varepsilon_i)x_i'\Big),
\]
where $\tilde{\mathsf w}_j:=\sum_{i\ne j}\varsigma(\tilde\varepsilon_i)\V_{ij}$ (and $\tilde{\mathsf w}_j'$ likewise with $\V'$). Hence, with $x_i=c_Zm^2\upsilon_i$,
\[
\E_\pi[\qq_\Att\qq_{\Att'}\Upsilon]\le e^{c_Zm^2\mathcal Z^0_{\Att\Att'}}\,\E_{\tilde\varepsilon\sim\pi}\Big[\Upsilon^\uparrow(\tilde\varepsilon)\exp\Big(\sum_{i\in T}\varsigma(\tilde\varepsilon_i)x_i\Big)\Big].
\]
Expand the product $(E^+_j+\tilde{\mathsf w}_j)(E^{+\prime}_j+\tilde{\mathsf w}_j')$. Each term is a coefficient not depending on the noise times a monomial of degree at most two in $\varsigma(\tilde\varepsilon_i)$, $i\ne j$, and the coordinates of $\tilde\varepsilon$ and $e_j'$ are independent. For $i\ne j$ the exponent is $x_i+x_i'\le C\bar h^2/\lambda^2+C\bar h\,t_0/\lambda^2\le\frac12$, so (F3) bounds the factor of coordinate $i$ by $C e^{C_{\rm sc}(x_i+x_i')}$ if it carries a power of $\varsigma$ and by $e^{C_{\rm sc}(x_i+x_i')}$ otherwise; at most two coordinates carry a power. The factor of coordinate $j$, which also involves $e_j'$, is $\E\big[\tilde{\mathsf s}_j^{\,2}\,e^{2c_3(\varsigma_2(\tilde\varepsilon_j)+\varsigma_1(e_j'))}\,e^{x_j\varsigma(\tilde\varepsilon_j)}\big]\le C$, by H\"older's inequality and (F4), since $2c_3\le\frac14$ and $x_j\le\frac12$. Summing the coefficients gives
\[
\E_{e,e_j'}\big[\qq_\Att\qq_{\Att'}\Upsilon\big]\le C\big(E^+_j+\bar\V_j\big)\big(E^{+\prime}_j+\bar\V_j'\big)\exp\Big(c_Zm^2\mathcal Z^0_{\Att\Att'}+C_{\rm sc}\sum_{i\in T}x_i+C_{\rm sc}\sum_{i\ne j}x_i'\Big).
\]
Now $\bar\V_j\le E_j\le E^+_j$; $\ \sum_{i\ne j}x_i'\le c_2mt_0(\bar\V_j+\bar\V_j')\le c_2mt_0(E_j+E_j')$; and $c_Zm^2\mathcal Z^0+C_{\rm sc}\sum_ix_i\le C_Zm^2\mathcal Z_{\Att\Att'}$ with $C_Z=c_Z\max(1,C_{\rm sc})$ as in Lemma~\ref{jl:lem:shift}(c). With $C_{\rm ed}:=c_2(1+C_{\rm sc})$ and $Q$ as in Lemma~\ref{jl:lem:edge}, on $\mathcal D_k\cap\mathcal D_k'$,
\begin{equation}\label{jl:eq:step3}
\E_{e,e_j'}\big[\Delta_\Att^{\le}\Delta_{\Att'}^{\le}\big]\le C\,m_\Att m_{\Att'}\,\mathsf P_k\mathsf P_k'\ E^+_jE^{+\prime}_j\,e^{Q}.
\end{equation}
By Lemma~\ref{jl:lem:edge}, and integrating over the types,
\[
\E_{\Att,\Att'}\E_{e,e_j'}\big[\Delta_\Att^{\le}\Delta_{\Att'}^{\le}\big]\le\frac{C(1+g_j)^2}{N^2}\,\Big(\E_{\xi_k}\big[m_\Att(y)\,p^+(y-\cM_k)\,\omega_0(y-\cM_k)\,(1+g_k)\big]\Big)^2 .
\]

\emph{Step 4: atypical noise, $\bar e_j>t_0$.} Here $\Delta_\Att^>\le(\rr_\Att(e)+\rr_\Att(e^{(j)}))\one_{\mathcal D_k}\one\{\bar e_j>t_0\}$, so
\[
(\E_\Att\Delta_\Att^>)^2\le2\big(\E_\Att[\rr_\Att(e)\one_{\mathcal D_k}]\big)^2\one\{\bar e_j>t_0\}+2\big(\E_\Att[\rr_\Att(e^{(j)})\one_{\mathcal D_k}]\big)^2\one\{\bar e_j>t_0\}.
\]
Since $(e_j,e_j')$ is exchangeable it suffices to bound, on $\mathcal D_k\cap\mathcal D_k'$,
\[
\E_{e,e_j'}\big[\rr_\Att(e)\rr_{\Att'}(e)\one\{\bar e_j>t_0\}\big]\le4\,p^+(y-\cM_k)p^+(y-\cM_k')\,\E_{e,e_j'}\big[\qq_\Att\qq_{\Att'}\one\{\bar e_j>t_0\}\big].
\]
Given $e_j'$, apply Lemma~\ref{jl:lem:shift}(c) with $\Upsilon_j(e_j)=\one\{|e_j|+|e_j'|>t_0\}$: the inner expectation is at most $\Pb(|\varepsilon|+|e_j'|>t_0-1\mid e_j')^{1/2}e^{C_Zm^2\mathcal Z_{\Att\Att'}}$, and by Jensen its average over $e_j'$ is at most $N^{-(K+2)/2}e^{C_Zm^2\mathcal Z_{\Att\Att'}}$. By Lemma~\ref{jl:lem:edge} with $u=u'=0$ the edge average of the exponential is at most $e$. So $\E_{\Att,\Att'}\E_{e,e_j'}[\Delta_\Att^>\Delta_{\Att'}^>]\le C\,\ell^+(y)^2N^{-K/2-1}$.

\emph{Step 5: integration in $y$.} By Steps 1--4,
\[
\mathrm{Var}_\pi\big(\bar\rr(\cdot,y)\big)\le\frac C{N^2}\sum_{j\in T}(1+g_j)^2\Big(\E_{\xi_k}\big[m_\Att(y)\,p^+(y-\cM_k)\omega_0(y-\cM_k)(1+g_k)\big]\Big)^2+C\,n\,N^{-K/2-1}\ell^+(y)^2 .
\]
Divide by $\ell^-$ and integrate, using Lemma~\ref{jl:lem:ref}(d) for both terms. For the first, $m_\Att(y)\le C(1+|y|+\cM^*_k)\le C(1+\cM^*_k)(1+|y-\cM_k|)$, so with $\omega(u):=(1+|u|)\omega_0(u)$ and $f(\xi):=(1+g(\xi))(1+\cM^*(\xi))$,
\[
\int\frac{\big(\E_{\xi_k}[m_\Att(y)\,p^+(y-\cM_k)\omega_0(y-\cM_k)(1+g_k)]\big)^2}{\ell^-(y)}\,dy\le C\,\mathsf C_2(\omega)\,\E\big[(1+g_k)^2(1+\cM^*_k)^2\big]\le C .
\]
Here $\mathsf C_2(\omega)<\infty$ by Lemma~\ref{jl:lem:ref}(a), since $\iota_2\le1$. For the second term, $\int(\ell^+)^2/\ell^-\le\mathsf C_2(1)$. Therefore
\[
I(Y_k;Y_T\mid\Rest_k,\mathcal D_k)\le\frac C{N^2}\sum_{j\in T}(1+g_j)^2+C\,n\,N^{-K/2-1}+CN^{-9}.
\]
Taking the expectation over $\Rest_k$, with $\E(1+g_j)^2\le C$, gives $Ck/N^2$ for the first term. Since $K\ge72$ and $n\le N$, collecting Step~0 yields a remainder at most $CN^{-K/2}K\log N+CN^{-9}\le N^{-8}$.
\end{proof}


\subsection{Conclusion of the proof of Theorem~\ref{thm:tv}}\label{jl:sec:proof}
By (R1), Lemma~\ref{jl:lem:clip} and Lemma~\ref{jl:lem:trunc}, it suffices to show $\TV(\mathrm{law}^\Gamma(Y_S),\mu^{\otimes n})\le Cn/N$ in $\mathbb M^\Gamma$ for the modified maps, with $\mu=\mu^\Gamma$. Let $\mu_\Pop$ be the conditional law of $Y_1$ given $\Pop$, with density $\ell_\Pop$, and $P_{S\mid\Pop}$ the conditional law of $Y_S$. Since $\mathrm{law}^\Gamma(Y_S)=\E P_{S\mid\Pop}$,
\[
\TV\big(\mathrm{law}^\Gamma(Y_S),\mu^{\otimes n}\big)\le\underbrace{\E\,\TV\big(P_{S\mid\Pop},\mu_\Pop^{\otimes n}\big)}_{\rm I}+\underbrace{\TV\big(\E\mu_\Pop^{\otimes n},\mu^{\otimes n}\big)}_{\rm II}.
\]
By Lemma~\ref{jl:lem:ref}(c), $\ell_\Pop$, $\bar\ell:=\E\ell_\Pop$ (the density of $\mu$) and every $\ell_{\Rest_k}$ are at least $(1-\bar\gamma^2)\ell^-$.

\paragraph{Step I: given the population.} Write $Y_{<k}:=(Y_1,\dots,Y_{k-1})=Y_T$. Given $\Pop$, the sample nodes are exchangeable, each with marginal $\mu_\Pop$, so the chain rule for relative entropy gives
\[
\KL\big(P_{S\mid\Pop}\,\|\,\mu_\Pop^{\otimes n}\big)=\sum_{k=2}^nI(Y_k;Y_{<k}\mid\Pop).
\]
Since $\Pop$ is measurable with respect to $\Rest_k$, the chain rule for mutual information yields
\[
I(Y_k;Y_{<k}\mid\Pop)\le I(Y_k;(Y_{<k},\Rest_k)\mid\Pop)=I(Y_k;\Rest_k\mid\Pop)+I(Y_k;Y_{<k}\mid\Rest_k).
\]
The second term is the echo part, whose expectation is at most $Ck/N^2+N^{-8}$ by Lemma~\ref{jl:lem:echo}. For the first (the population part), $\KL\le\chi^2$ and $\ell_\Pop\ge(1-\bar\gamma^2)\ell^-$ give
\[
\E\,I(Y_k;\Rest_k\mid\Pop)\le\E\int\frac{(\ell_{\Rest_k}-\ell_\Pop)^2}{\ell_\Pop}\,dy\le\frac1{1-\bar\gamma^2}\,\E\int\frac{(\ell_{\Rest_k}-\E[\ell_{\Rest_k}\mid\Pop])^2}{\ell^-}\,dy .
\]
Given $\Pop$, $\Rest_k$ is a function of $n-1$ independent components, one for each $l\in S\setminus\{k\}$: the type of $l$, its noise if $l>k$, and the uniforms $U_{li}$ with $i\notin S$ or $i\in S$, $i>l$, $i\ne k$. By the Efron--Stein inequality in the Hilbert space $L^2(dy/\ell^-)$ and Lemma~\ref{jl:lem:pop}, the right side is at most $C(n-1)/N^2$. Summing over $k=2,\dots,n$ gives $\E\KL(P_{S\mid\Pop}\|\mu_\Pop^{\otimes n})\le Cn^2/N^2$, and Pinsker's inequality plus Jensen gives ${\rm I}\le Cn/N$.

\paragraph{Step II: the mixture over populations.} Let $r_\Pop:=\ell_\Pop/\bar\ell$, $\chi_\Pop:=\|r_\Pop-1\|_{L^2(\bar\ell)}$, and for an independent copy $\Pop'$, $\zeta:=\langle r_\Pop-1,r_{\Pop'}-1\rangle_{L^2(\bar\ell)}$. $\Pop$ is a function of independent components, one for each $l\notin S$ (type, noise, uniforms $U_{ll'}$ with $l'\notin S$, $l'>l$), so by Efron--Stein and Lemma~\ref{jl:lem:pop},
\[
\E\chi_\Pop^2\le\frac1{1-\bar\gamma^2}\sum_{l\notin S}\E\int\frac{(\ell_\Pop-\ell_{\Pop^{(l)}})^2}{\ell^-}\,dy\le\frac{C_{\rm II}}N .
\]
Let $\mathcal S_\Pop:=\{\chi_\Pop\le n^{-1/2}\}$, so $\Pb(\mathcal S_\Pop^c)\le n\E\chi_\Pop^2\le C_{\rm II}n/N\le\frac12$, and let $\mu_{\mathcal S_\Pop}:=\E[\mu_\Pop^{\otimes n}\mid\mathcal S_\Pop]$. Then $\TV(\E\mu_\Pop^{\otimes n},\mu_{\mathcal S_\Pop})\le\Pb(\mathcal S_\Pop^c)$. Since $\int r_\Pop\,d\mu=1$, Fubini's theorem gives
\begin{align*}
1+\chi^2\big(\mu_{\mathcal S_\Pop}\,\|\,\mu^{\otimes n}\big)
&=\int\Big(\E\Big[\prod_{i=1}^nr_\Pop(y_i)\Bigm|\mathcal S_\Pop\Big]\Big)^2d\mu^{\otimes n}(y)
=\E\Big[\prod_{i=1}^n\int r_\Pop(y_i)r_{\Pop'}(y_i)\,d\mu(y_i)\Bigm|\mathcal S_\Pop\times\mathcal S_\Pop\Big]\\
&=\E\big[(1+\zeta)^n\mid\mathcal S_\Pop\times\mathcal S_\Pop\big].
\end{align*}
On $\mathcal S_\Pop\times\mathcal S_\Pop$, $n|\zeta|\le n\chi_\Pop\chi_{\Pop'}\le1$, so $(1+\zeta)^n\le e^{n\zeta}\le1+n\zeta+\frac e2n^2\zeta^2$. Now $\E[\zeta\mid\mathcal S_\Pop\times\mathcal S_\Pop]=\|\E[r_\Pop-1\mid\mathcal S_\Pop]\|^2$, and because $\E r_\Pop=1$, $\E[(r_\Pop-1)\one_{\mathcal S_\Pop}]=-\E[(r_\Pop-1)\one_{\mathcal S_\Pop^c}]$, whose norm is at most $(\E\chi_\Pop^2\,\Pb(\mathcal S_\Pop^c))^{1/2}$; so $n\,\E[\zeta\mid\mathcal S_\Pop\times\mathcal S_\Pop]\le4n\cdot\frac{C_{\rm II}}N\cdot\frac{C_{\rm II}n}N$. And $\E[\zeta^2\mid\mathcal S_\Pop\times\mathcal S_\Pop]\le\Pb(\mathcal S_\Pop)^{-2}\E\zeta^2\le4(\E\chi_\Pop^2)^2\le4C_{\rm II}^2/N^2$. Hence $\chi^2(\mu_{\mathcal S_\Pop}\|\mu^{\otimes n})\le Cn^2/N^2$ and ${\rm II}\le Cn/N$.

\paragraph{Conclusion.} ${\rm I}+{\rm II}\le Cn/N$, and the reductions cost $CN^{-8}+CnN^{-9}+2n\,\nu(g>\Gamma)+Cn^2N^{-2-3/55}\le Cn/N$. \qed


\subsection{Derivative bookkeeping and kernel reductions}\label{jl:app:w}

\subsubsection{Higher-order derivatives in Lemma~\ref{jl:lem:calc}}\label{jl:app:calc}
We complete the proof of Lemma~\ref{jl:lem:calc}, using repeatedly $P_{-k}\G\le C\Hker$, $P_{-k}\Hker\le C\Hker$, $\vartheta\le\tah$ and $P_{-k}\tah\le C\tah$.

\emph{Second order.} For parameters $\alpha,\alpha'\in\{s,1,2\}$,
\begin{align*}
\partial_{\alpha\alpha'}Y_l&=\varphi_l^{(2)}\partial_\alpha a_l\,\partial_{\alpha'} a_l+\varphi_l^{(1)}\partial_{\alpha\alpha'}a_l,\\
\partial_{\alpha\alpha'}a_l&=(1-s\vartheta_l)P_{-k}\big[h''\partial_\alpha Y\partial_{\alpha'} Y+h'\partial_{\alpha\alpha'}Y\big]_l\\&\quad-\one\{\alpha=s\}\vartheta_lP_{-k}[h'\partial_{\alpha'} Y]_l-\one\{\alpha'=s\}\vartheta_lP_{-k}[h'\partial_\alpha Y]_l .
\end{align*}
$(s,1)$: $\partial_sY$ vanishes on $T$, so the product $\partial_sY\partial_1Y$ lives on $F$ and is at most $Cm\,\tah\odot\Hker_{\cdot i'}$; with \eqref{jl:eq:dsa}, $|\mathsf f_{s1,l}|\le Cm(\tah_l\Hker_{li'}+P_{-k}[\tah\odot\Hker_{\cdot i'}]_l)$, and applying $\bar R$ gives $Cm\V_{li'}$. The same bound holds for $\varphi^{(1)}_l\partial_{s1}a_l$ and for $\varphi^{(2)}_l\partial_sa_l\partial_1a_l$ at every $l\in F\cup T$, hence for $\partial_{s1}M_i$. Note that $\partial_{s1}a_l$ contains no factor $h(y)-(P_{-k} h(Y))_l$, so $|\partial_{s1}a_l|\le Cm\V_{li'}$ without a prefactor.
$(1,2)$: $|\mathsf f_{12,l}|\le C(\Hker_{li'}\Hker_{li''}+P_{-k}[\G_{\cdot i'}\odot\G_{\cdot i''}]_l)$, where $\G$ appears because a neighbor may be $i'$ or $i''$ itself; applying $\bar R$ gives $C\Bt_{l;i'i''}$; and $|\partial_{12}a_l|\le C\Bt_{l;i'i''}$.

\emph{Third order.}
\begin{align*}
\partial_{s12}Y_l&=\varphi^{(3)}_l\partial_sa_l\partial_1a_l\partial_2a_l+\varphi^{(2)}_l\big[\partial_{s1}a_l\partial_2a_l+\partial_{s2}a_l\partial_1a_l+\partial_{12}a_l\partial_sa_l\big]+\varphi^{(1)}_l\partial_{s12}a_l,\\
\partial_{s12}a_l&=(1-s\vartheta_l)P_{-k}\big[h'''\partial_sY\partial_1Y\partial_2Y+h''(\partial_{s1}Y\partial_2Y+\partial_{s2}Y\partial_1Y+\partial_{12}Y\partial_sY)+h'\partial_{s12}Y\big]_l\\
&\quad-\vartheta_lP_{-k}\big[h''\partial_1Y\partial_2Y+h'\partial_{12}Y\big]_l .
\end{align*}
By \eqref{jl:eq:dsa} and the lower-order bounds: the $\varphi^{(3)}$ term is at most $Cm\tah_l\Hker_{li'}\Hker_{li''}\le Cm\tah_l\Bt_{l;i'i''}$; the $\varphi^{(2)}$ terms are at most $Cm[\V_{li'}\Hker_{li''}+\V_{li''}\Hker_{li'}+\tah_l\Bt_{l;i'i''}]$. In $\partial_{s12}a_l$, every product containing $\partial_sY$ or $\partial_{s\cdot}Y$ lives on $F$, where $\partial_1Y,\partial_2Y$ are bounded by $C\Hker$ and $\partial_{12}Y$ by $C\Bt$; so the first line without its last term is at most $Cm P_{-k}[\mathsf p]_l$, and the second line is at most $C\vartheta_l\Bt_{l;i'i''}\le C\tah_l\Bt_{l;i'i''}$. Hence $|\mathsf f_{s12,l}|\le Cm(\mathsf p_l+P_{-k}[\mathsf p]_l)$, $|\partial_{s12}Y_l|\le Cm\Qk_{l;i'i''}$, and for $i\in T$, $|\partial_{s12}M_i|\le Cm(\mathsf p_i+P_{-k}[\mathsf p]_i+P_{-k}[\Qk]_i)\le Cm\Qk_{i;i'i''}$.

\emph{The $\partial_y$ rows.} At $s=1$, $\partial_ya_l=\vartheta_lh'(y)+(1-\vartheta_l)P_{-k}[h'\partial_yY]_l$, with source $\varphi^{(1)}_l\vartheta_lh'(y)$ of size at most $\bar\gamma\vartheta_l$, and $\vartheta_lh(y)$ has no dependence on $z$; the computations above apply with $m$ replaced by $1$.

\emph{Lagged channel.} For $\dd>1$ the response is $\varphi(X_l,a_l,b_l^s,c_l^s)$, and $b^s$, $c^s$ depend on $s$ only, with $\partial_sb^s_l=\Delta b_l$ and $\partial_sc^s_l=\Delta W_l$. So the rows without $\partial_s$, the $\partial_y$ rows, and \eqref{jl:eq:noise} are unchanged, and each $s$-derivative acquires the terms in which $\partial_s$ falls on the third and fourth arguments; in the notation of Section~\ref{jl:sec:calc} these are:
\begin{center}\small
\begin{tabular}{lll}
\toprule
order&new term&bounded exactly as the term\\\midrule
$\partial_s$&$\varphi_l^{(0,\flat)}$ in the source $\mathsf f_{s,l}$&$\varphi_l^{(1)}\vartheta_l[h(y)-(P_{-k} h(Y))_l]$, with $\vartheta^\flat_l$ for $\vartheta_l$\\
$\partial_s\partial_1$&$\varphi_l^{(1,\flat)}\,\partial_1a_l$&$\varphi_l^{(2)}\,\partial_sa_l\,\partial_1a_l$\\
$\partial_s\partial_1\partial_2$&$\varphi_l^{(2,\flat)}\,\partial_1a_l\,\partial_2a_l$&$\varphi_l^{(3)}\,\partial_sa_l\,\partial_1a_l\,\partial_2a_l$\\
&$\varphi_l^{(1,\flat)}\,\partial_{12}a_l$&$\varphi_l^{(2)}\,\partial_sa_l\,\partial_{12}a_l$\\
\bottomrule
\end{tabular}
\end{center}
There are no further terms: $b^s$ and $c^s$ do not depend on $z$, and no expression is differentiated twice in $s$. By \eqref{jl:eq:keyb}, $|\varphi_l^{(r,\flat)}|\le Cm\vartheta^\flat_l\le Cm\tah_l$, which is the bound \eqref{jl:eq:dsa} for $|\varphi_l^{(r)}\partial_sa_l|$. At first order, $|\mathsf f_s|\le Cm\vartheta^\flat$, so $|\partial_sY|\le Cm\bar R\vartheta^\flat=Cm\tah$, and \eqref{jl:eq:dsa} holds as stated. The higher-order sources then have the same bounds as before, and the table of Lemma~\ref{jl:lem:calc} holds verbatim. \qed

\subsubsection{Proof of Lemma~\ref{jl:lem:w}(iv)}\label{jl:app:w-proof}
We write $\bar\V_j$ and $\Jc_j=J_1+J_2+J_3$ as mark-weighted sums $\sum_l\tah_l\Theta_{lj}$ and reduce them to three arrays. Define two auxiliary kernels: $\Mk:=\Kb\,\G_{T\cdot}$ ($T\times([N]\setminus k)$) and $\Nk:=\Hker_{\cdot T}\,\Kb$ ($([N]\setminus k)\times T$); and $\Xk_{lc}:=\sum_{i\in T}\Nk_{li}\Hker_{ic}$.
\begin{itemize}\itemsep1pt
\item[($\mathsf M$)] $\Mk_{i'u}\le C\one\{i'=u\}+\mathsf h_{i'u}$ with $\mathsf h_{i'u}\le\frac C\lambda$. \emph{Proof:} $\Mk_{i'u}=\G_{i'u}+(\Kb-I)_{i'u}\one_T(u)+\sum_c(\Kb-I)_{i'c}\Hker_{cu}$, and (H3), (H5).
\item[($\mathsf N$)] $\Nk_{li}\le\frac C\lambda$; $\sum_{i\in T}\Nk_{li}\le C\esh$; $\sum_{l\in T}\Nk_{li}\le C\esh g_i$. \emph{Proof:} rows of $\Kb$ and (H3), (H4) give the first two; for the third, $\sum_{l\in T}\Hker_{lc}\le Cg_c\esh$ and $\sum_cg_c\Kb_{ci}\le Cg_i$.
\item[($\mathsf X$)] $\Xk_{lc}\le C\esh/\lambda$; $\sum_c\Xk_{lc}\le C\esh$; $\sum_{j\in T}\Xk_{lj}\le C\esh^2$; $\sum_l\Xk_{lj}\le Cg_j\esh$. \emph{Proof:} ($\mathsf N$), (H1), (H4); for the last, $\sum_l\Nk_{li}\le\sum_c(\sum_l\Hker_{lc})\Kb_{ci}\le C\sum_cg_c\Kb_{ci}\le Cg_i$ and $\sum_{i\in T}g_i\Hker_{ij}\le Cg_j\esh$.
\end{itemize}

\paragraph{Three arrays.}
\[
\Theta^1_{lj}:=\big(\one_T(l)+g_l(\esh+\lambda^{-1})\big)\,\Hker_{lj},\qquad
\Theta^2_{lj}:=\lambda^{-1}\G_{lj},\qquad
\Theta^3_{lj}:=\lambda^{-1}\Xk_{lj}.
\]

\paragraph{Reduction.} \emph{$\bar\V_j$:} $\bar\V_j=\sum_l\tah_l(\sum_{i\in T}\G_{il})\Hker_{lj}\le C\sum_l\tah_l\Theta^1_{lj}$ by (H4). \emph{$J_3$:} at most $\lambda^{-1}\sum_l\tah_l\Theta^1_{lj}$.

\emph{$J_1$.} Since $\sum_{i}\Kb_{i'i}\G_{iu}=\Mk_{i'u}$, $J_1=\sum_u\sum_{i'\in T}\Mk_{i'u}\big[\V_{ui'}\Hker_{uj}+\V_{uj}\Hker_{ui'}+\tah_u\Bt_{u;i'j}\big]$.
\begin{itemize}\itemsep1pt
\item First term. $\sum_{i'}\Mk_{i'u}\V_{ui'}=\sum_l\G_{ul}\tah_l\sum_{i'}\Mk_{i'u}\Hker_{li'}$, and by ($\mathsf M$), (H4), $\sum_{i'\in T}\Mk_{i'u}\Hker_{li'}\le C\one_T(u)\Hker_{lu}+C\esh/\lambda$. So the term is at most $C\sum_l\tah_l\big[\sum_{u\in T}\G_{ul}\Hker_{uj}\Hker_{lu}+\frac{C\esh}\lambda\sum_u\G_{ul}\Hker_{uj}\big]$. By (H2), $\sum_u\G_{ul}\Hker_{uj}\le Cg_l\Hker_{lj}$. Separating $u=l$ and using $\Hker_{lu}\le C/\lambda$ and (H2) ($\Hker_{ul}\le Cg_l\Hker_{lu}$),
\[
\sum_{u\in T}\G_{ul}\Hker_{uj}\Hker_{lu}\le\frac C\lambda\Big[\one_T(l)\Hker_{lj}+\sum_{u\in T}\Hker_{ul}\Hker_{uj}\Big]\le\frac C\lambda\Big[\one_T(l)\Hker_{lj}+Cg_l\sum_{u\in T}\Hker_{lu}\Hker_{uj}\Big]\le C\Theta^1_{lj}.
\]
\item Second term. $\sum_{i'\in T}\Mk_{i'u}\Hker_{ui'}\le\frac C\lambda(\one_T(u)+\esh)$, and $\sum_u(\one_T(u)+\esh)\V_{uj}=\sum_l\tah_l\Hker_{lj}\sum_u(\one_T(u)+\esh)\G_{ul}\le C\sum_l\tah_l\Theta^1_{lj}$ by (H2), (H4).
\item Third term. We have $\sum_{i'}\Mk_{i'u}\Bt_{u;i'j}=\sum_{i'}\Mk_{i'u}\Hker_{ui'}\Hker_{uj}+\sum_c\Hker_{uc}\G_{cj}\sum_{i'}\Mk_{i'u}\G_{ci'}$. The first part is at most $\frac C\lambda\Hker_{uj}$. In the second, $\sum_{i'}\Mk_{i'u}\G_{ci'}\le C\one_T(u)\G_{cu}+C/\lambda$ by ($\mathsf M$), (H4); $\sum_c\Hker_{uc}\G_{cj}\le C\Hker_{uj}$; and $\sum_c\Hker_{uc}\G_{cu}\G_{cj}\le\frac C\lambda\G_{uj}$, separating $c=u$. Total: $C\sum_u\tah_u\Theta^2_{uj}$.
\end{itemize}

\emph{$J_2$.} $J_2=\sum_l\tah_l\sum_{i,i'\in T}\Bt_{i;i'j}\,\Mk_{i'l}\,\Nk_{li}$, because $\V_{i_1c}=\sum_l\G_{i_1l}\tah_l\Hker_{lc}$, $\sum_{i_1}\Kb_{i'i_1}\G_{i_1l}=\Mk_{i'l}$ and $\sum_c\Hker_{lc}\Kb_{ci}=\Nk_{li}$. By ($\mathsf M$), $\sum_{i'}\Mk_{i'l}\Bt_{i;i'j}\le C\one_T(l)\Bt_{i;lj}+\frac C\lambda\sum_{i'\in T}\Bt_{i;i'j}\le C\one_T(l)\Bt_{i;lj}+\frac C\lambda\Hker_{ij}$. The second part gives $\frac C\lambda\sum_i\Nk_{li}\Hker_{ij}=C\Theta^3_{lj}$. The first part is $\one_T(l)\sum_i\Nk_{li}[\Hker_{il}\Hker_{ij}+\sum_c\Hker_{ic}\G_{cl}\G_{cj}]$:
\begin{itemize}\itemsep1pt
\item For $\Hker_{il}\Hker_{ij}$: by (H3), $\Hker_{il}\le C/\lambda$, so $\one_T(l)\sum_{i\in T}\Nk_{li}\Hker_{il}\Hker_{ij}\le\frac C\lambda\Xk_{lj}=C\Theta^3_{lj}$.
\item For $\sum_c\Hker_{ic}\G_{cl}\G_{cj}$: the term $c=l$ contributes $\one_T(l)(\sum_i\Nk_{li}\Hker_{il})\G_{lj}\le C\esh\Theta^2_{lj}$. For $c\ne l$, $\G_{cl}=\Hker_{cl}\le C/\lambda$, and $\sum_c\Xk_{lc}\G_{cj}=\sum_{i\in T}\Nk_{li}(\Hker\G)_{ij}\le C\Xk_{lj}$, so this contributes at most $\frac C\lambda\Xk_{lj}=C\Theta^3_{lj}$.
\end{itemize}
So (iv) holds with $\Theta=C(\Theta^1+\Theta^2+\Theta^3)$.

\paragraph{The nine bounds.} Write $\Sigma_{l'}[\Theta]_j:=\sum_l\bar R^\flat_{ll'}\Theta_{lj}$, so that $\|\Theta\|_\pk=\max\Sigma_{l'}[\Theta]_j/(\lambda g_{l'})$; below, $\bar R^\flat$ is bounded as a kernel of class $\mathscr G$, with $\esh\le1$:
\begin{center}
\begin{tabular}{l|lll}
&$\|\cdot\|_{\col,j}$&$\|\cdot\|_\pk$&$\|\cdot\|_\row$\\\hline
$\Theta^1$&$Cg_j(\esh+\lambda^{-1})$&$C/\lambda^2$&$C\esh/\lambda$\\
$\Theta^2$&$Cg_j/\lambda$&$C/\lambda^2$&$C/\lambda^2$\\
$\Theta^3$&$Cg_j\esh/\lambda$&$C\esh/\lambda^3$&$C\esh^2/\lambda^2$
\end{tabular}
\end{center}
\begin{itemize}\itemsep2pt
\item[$\Theta^1$.] Col: $\sum_{l\in T}\Hker_{lj}\le Cg_j\esh$ and $\sum_lg_l\Hker_{lj}\le Cg_j$. Pk: $\Sigma_{l'}\le\frac C\lambda[\sum_{l\in T}\G_{ll'}+(\esh+\lambda^{-1})\sum_lg_l\G_{ll'}]\le\frac C\lambda(1+g_{l'}(\esh+\lambda^{-1}))\le\frac C\lambda g_{l'}$. Row: $\sum_{j\in T}\Hker_{lj}\le C\esh$, then as for Pk.
\item[$\Theta^2$.] Col: (H2). Pk: $\sum_l\G_{ll'}\G_{lj}\le C\G_{jl'}+\sum_l\G_{ll'}\Hker_{lj}\le C+\frac C\lambda g_{l'}$, and dividing by $\lambda^2g_{l'}$ gives $C/\lambda^2$. Row: $\lambda^{-1}\sum_{j\in T}\G_{lj}\le C\lambda^{-1}(\one_T(l)+\esh)$ and $\sum_l\G_{ll'}(\one_T(l)+\esh)\le C(1+g_{l'}\esh)$, so dividing by $\lambda^2g_{l'}$ gives $C/\lambda^2$.
\item[$\Theta^3$.] By ($\mathsf X$) and (H2): $\Sigma_{l'}\le\frac1\lambda\cdot\frac{C\esh}\lambda\cdot Cg_{l'}$ for Pk; col and row directly from ($\mathsf X$).
\end{itemize}
Summing the three rows gives the bounds in Lemma~\ref{jl:lem:w}(iv). \qed

\subsection{An entropy bound on rare events}\label{jl:app:rare}
On the good events the mutual information is bounded with the right
rate by the arguments of Section~\ref{jl:sec:echo}. On their
complements no such bound is available, and none is needed, because
these events have probability smaller than any fixed power of $N$: it
is enough to know that the mutual information there is at most of order
$\log N$, plus a term for the probability of the event itself. The next
lemma provides this crude bound. It rests on two elementary facts about
differential entropy: the entropy of $Y_k$ is bounded above through its
second moment, and the entropy of $Y_k$ given the sample is bounded
below because the conditional density of $Y_k$ has a controlled
logarithmic derivative and so cannot be too concentrated.
\begin{lemma}[Entropy bound on rare events]\label{jl:lem:crude}
Let $\mathsf v$ be a random element determined by $(\Rest_k,\Att_k)$ and $B$ an event determined by $\mathsf v$. Then
\[
\E\big[\one_B\,I(Y_k;Y_T\mid\mathsf v)\big]\le\Pb(B)\Big(C\log N+2\log\frac1{\Pb(B)}\Big).
\]
\end{lemma}
\begin{proof}
$I(Y_k;Y_T\mid\mathsf v=v)=\mathrm{Ent}(Y_k\mid\mathsf v=v)-\mathrm{Ent}(Y_k\mid Y_T,\mathsf v=v)$, with $\mathrm{Ent}$ the differential entropy. \emph{Upper bound for the first term:} $\mathrm{Ent}(Y_k\mid\mathsf v=v)\le\frac12\log\big(2\pi e\,(1+\E[Y_k^2\mid\mathsf v=v])\big)$.

\emph{Lower bound for the second:} conditioning reduces entropy, so it is at least the average of $\mathrm{Ent}(Y_k\mid Y_T=z,\Rest_k,\Att_k)$. Given $(\Rest_k,\Att_k)$ the pair has density $f_\Att$, so given also $Y_T=z$ the density of $Y_k$ is $f_z(y):=f_\Att(y,z)/\int f_\Att(y',z)dy'$, and $(\log f_z)'=\partial_y\log f_\Att$. This derivative consists of: $\psi(y-M_k)(1-\partial_yM_k)$; the terms $-\psi(z_i-M_i)\partial_yM_i$, $i\in T$; and $-\operatorname{tr}[(I-\mathsf D)^{-1}\partial_y\mathsf D]$ with $\mathsf D:=D_{(y,z)}M$. By \eqref{jl:eq:always}, $|M_k-\cM_k|\le\Delta_0$ and $|M_i-\cM_i|\le\Delta_0$, so by (F1) the scores are at most $\varsigma_\sharp(y-\cM_k)$ and $\varsigma_\sharp(z_i-\cM_i)$; the factors $1-\partial_yM_k$ and $\partial_yM_i$ are at most $2$ in absolute value by Lemma~\ref{jl:lem:wp}. By Lemma~\ref{jl:lem:wp} rows of $\mathsf D$ sum to at most $\bar\gamma$, so $(I-\mathsf D)^{-1}$ has row sums at most $1/(1-\bar\gamma)$. Rows of $\partial_y\mathsf D$ sum to at most $C$, so the trace is at most $C(|T|+1)\le CN$. Altogether, for all $y$,
\[
|(\log f_z)'(y)|\le\mathsf D_z(y):=\mathsf c(z)+2\,\varsigma_\sharp(y-\cM_k),\qquad\mathsf c(z):=CN+2\sum_{i\in T}\varsigma_\sharp(z_i-\cM_i)\ \ge1 .
\]
\emph{A pointwise bound.} If $f>0$ is a probability density on $\R$ with $|(\log f)'|\le\mathsf D$, where $\mathsf D\ge1$ and $\mathsf D(y+t)\le\mathsf D(y)+\iota_*$ for $|t|\le1$, then $f(y)\le(\mathsf D(y)+\iota_*)\int_{y-1}^{y+1}f\le\mathsf D(y)+\iota_*$: indeed $f(y+t)\ge f(y)e^{-(\mathsf D(y)+\iota_*)|t|}$ for $|t|\le1$, and integrating over $t\in[-1,1]$ gives $\int_{y-1}^{y+1}f\ge2f(y)(1-e^{-(\mathsf D(y)+\iota_*)})/(\mathsf D(y)+\iota_*)\ge f(y)/(\mathsf D(y)+\iota_*)$. Here $\iota_*=2\Lambda_2$, by (F1). Hence, by Jensen's inequality for the logarithm,
\[
\mathrm{Ent}(f_z)=-\int f_z\log f_z\ \ge\ -\log\Big(\mathsf c(z)+2\Lambda_2+2\,\E\big[\varsigma_\sharp(Y_k-\cM_k)\,\big|\,Y_T=z,\Rest_k,\Att_k\big]\Big).
\]
\emph{Conclusion.} With $\mathsf U:=\mathsf c(Y_T)+2\Lambda_2+2\,\varsigma_\sharp(Y_k-\cM_k)\ge1$, Jensen again gives
$I(Y_k;Y_T\mid\mathsf v=v)\le\frac12\log\big(2\pi e(1+\E[Y_k^2\mid\mathsf v=v])\big)+\log\E[\mathsf U\mid\mathsf v=v]$. For any variable $\mathsf U'\ge1$ and event $B$ determined by $\mathsf v$ with $\Pb(B)>0$, Jensen's inequality under $\Pb(\cdot\mid B)$ gives $\E[\one_B\log\E[\mathsf U'\mid\mathsf v]]\le\Pb(B)\log(\E\mathsf U'/\Pb(B))$. Finally $\E Y_k^2\le C$ by \eqref{jl:eq:always} and Section~\ref{jl:sec:red}; and $\E\mathsf U\le CN$, because by \eqref{jl:eq:always} $Y_i-\cM_i$ is within $\Delta_0$ of $\varepsilon_i$ for every $i$, so $\varsigma_\sharp(Y_i-\cM_i)\le|\psi(\varepsilon_i)|+2\Lambda_2\Delta_0$, which is integrable by Lemma~\ref{jl:lem:score}.
\end{proof}

\subsection{Lower bounds: proof of Proposition~\ref{prop:tv-lower}}\label{app:tv-lower}
Throughout, $Y_1,\dots,Y_N$ are exchangeable with marginal law $\mu$, mean $\mu_1$ and variance $\sigma^2$, and $\TV_n:=\TV(\mathrm{law}(Y_1,\dots,Y_n),\mu^{\otimes n})$. As in Section~\ref{sec:be-abstract}, $v:=N\Var(\bar Y_N)$, $\kappa:=v-\sigma^2$ and $\tau:=n/N$. Since $\Var(\sum_iY_i)=N\sigma^2+N(N-1)\Cov(Y_1,Y_2)$,
\begin{equation}\label{eq:lb-cov}
\Cov(Y_1,Y_2)=\frac{\kappa}{N-1}\qquad\text{exactly,}
\end{equation}
and the same holds for the transformed outcomes $\psi(Y_i)$ with $\kappa_\psi$ in place of $\kappa$. Also $\TV_n$ is nondecreasing in $n$, because the first $m$ coordinates of $(Y_1,\dots,Y_n)$ have the law of a sample of size $m$.

\begin{proof}[Proof of Proposition~\ref{prop:tv-lower}(a)]
Let $\tilde\psi:=\psi-\E\psi(Y_1)$ and $q(y_1,y_2):=\tilde\psi(y_1)\tilde\psi(y_2)/M^2$, so that $|q|\le1$ and $\int q\,d\mu^{\otimes2}=0$. Then
\[
\TV_2\ge\tfrac12\big|\E q(Y_1,Y_2)\big|=\frac{|\Cov(\psi(Y_1),\psi(Y_2))|}{2M^2}=\frac{|\kappa_\psi|}{2M^2(N-1)},
\]
and $\TV_n\ge\TV_2$ for $n\ge2$.
\end{proof}

For part (b) we compare the law of the standardized sample mean under the two measures. Let
\[
\Psi_0(u):=\Phi\big(u^{-1/2}\big)\quad(u>0),\qquad C_0:=\sup_{u>0,\,u\ne1}\frac{\big|\Psi_0(u)-\Psi_0(1)-\Psi_0'(1)(u-1)\big|}{(u-1)^2},
\]
where $\Psi_0'(1)=-\phi(1)/2$. The constant $C_0$ is finite and universal: $\Psi_0$ is smooth on $(0,\infty)$ and takes values in $[\frac12,1]$, so the ratio is bounded near $u=1$ by Taylor's theorem and elsewhere because the numerator is at most $1+|u-1|$.

\begin{proof}[Proof of Proposition~\ref{prop:tv-lower}(b)]
The statistic $Z_n=\sqrt n(\bar Y_n-\mu_1)/\sigma$ is a function of the sample and of two constants, so
\[
\TV_n\ge\sup_x\big|\Pb(Z_n\le x)-\Pb_\otimes(Z_n\le x)\big|\ge\big|\Pb(Z_n\le1)-\Pb_\otimes(Z_n\le1)\big|,
\]
where $\Pb_\otimes$ refers to an i.i.d.\ sample from $\mu$. Let $\tau\le\frac12$. By Theorem~\ref{thm:be}, with the first term of the minimum,
\[
\sup_x\big|\Pb(Z_n\le x)-\Phi(x/\varsigma)\big|\le C_1\big(n^{-1/2}+\tau^{3/2}\big),\qquad\varsigma^2=1+\theta,\quad\theta:=\frac{\tau\kappa}{\sigma^2},
\]
and by the classical Berry--Esseen theorem, $\sup_x|\Pb_\otimes(Z_n\le x)-\Phi(x)|\le C_{\rm BE}\,\E|Y_1-\mu_1|^3/(\sigma^3\sqrt n)\le C_{\rm BE}K\sigma_0^{-3}n^{-1/2}$. Here and below $C_1,C_2$ depend only on $(K,\sigma_0)$. Hence
\[
\TV_n\ge\big|\Psi_0(1+\theta)-\Psi_0(1)\big|-C_2\big(n^{-1/2}+\tau^{3/2}\big)\ge\frac{\phi(1)}2\,|\theta|-C_0\,\theta^2-C_2\big(n^{-1/2}+\tau^{3/2}\big).
\]
By Lemma~\ref{lem:P1}, $v\le K/2$, and $\kappa\ge-\sigma^2$, so $|\kappa|/\sigma^2\le\bar\kappa_0:=\max(1,K/(2\sigma_0^2))$; by assumption $|\kappa|/\sigma^2\ge\kappa_0$. So $\kappa_0\tau\le|\theta|\le\bar\kappa_0\tau$ and
\[
\TV_n\ge\tau\Big(\frac{\phi(1)\kappa_0}2-C_0\bar\kappa_0^2\,\tau-C_2\,\tau^{1/2}\Big)-C_2\,n^{-1/2}.
\]
Choose $\tau_0\le\frac12$ so small that $C_0\bar\kappa_0^2\tau_0+C_2\tau_0^{1/2}\le\phi(1)\kappa_0/8$, and $A:=(8C_2/(\phi(1)\kappa_0))^{2/3}$, so that $n\ge AN^{2/3}$ gives $C_2n^{-1/2}\le\phi(1)\kappa_0\tau/8$. Then $\TV_n\ge c\,\tau$ with $c:=\phi(1)\kappa_0/4$ whenever $AN^{2/3}\le n\le\tau_0N$.
\end{proof}

\begin{proof}[Proof of Proposition~\ref{prop:tv-lower}(c)]
On the complete graph $P=(J-I)/(N-1)$, where $J$ is the matrix of ones. This is the model of Section~\ref{sec:general} with one round, $w\equiv1$, $\rho=1$, response $\varphi(x,a)=\gamma a$ and $h(y)=y$; it satisfies Assumption~\ref{ass:graph} with $g\equiv1$, and the conditions of Theorem~\ref{thm:tv} with $\bar\gamma=\gamma$, a linear response and Gaussian noise, the average degree being $N-1$. The graph is not random, so $Y=(I-\gamma P)^{-1}\varepsilon$ is a centered Gaussian vector.

The matrix $P$ has eigenvalue $1$ on the constant vectors and $-1/(N-1)$ on their orthogonal complement. With $\Pi:=J/N$,
\[
(I-\gamma P)^{-1}=\mathsf a\,\Pi+\mathsf b\,(I-\Pi),\qquad\mathsf a:=\frac1{1-\gamma},\quad\mathsf b:=\frac{N-1}{N-1+\gamma},
\]
so the covariance matrix of $Y$ is $\mathsf a^2\Pi+\mathsf b^2(I-\Pi)$. Hence $v=N\Var(\bar Y_N)=\mathsf a^2$ and $\sigma^2=\mathsf a^2/N+\mathsf b^2(1-1/N)$, and
\[
\kappa=v-\sigma^2=\big(\mathsf a^2-\mathsf b^2\big)\Big(1-\frac1N\Big)>0 .
\]
Since $(1+\gamma)^{-1}\le\mathsf b\le1<\mathsf a$ and $(1-1/N)/(\mathsf a^2/N+\mathsf b^2(1-1/N))$ is nondecreasing in $N\ge2$ and nonincreasing in $\mathsf b^2\le1$, evaluating at $N=2$ and $\mathsf b=1$ gives $(\mathsf a^2-1)/(\mathsf a^2+1)\ge(1-(1-\gamma)^2)/2$ below, while $\kappa\le\mathsf a^2$ and $\sigma^2\ge\mathsf b^2$ above; thus for all $N\ge2$,
\[
\kappa_\gamma:=\frac{1-(1-\gamma)^2}2\le\frac{\kappa}{\sigma^2}\le\frac{(1+\gamma)^2}{(1-\gamma)^2}=:\bar\kappa_\gamma .
\]

Let $Z_n=\sqrt n\,\bar Y_n/\sigma$. By \eqref{eq:lb-cov}, under the joint law $Z_n$ is normal with mean zero and variance $1+\theta_n$, where
\[
\theta_n:=\frac{(n-1)\,\kappa}{(N-1)\,\sigma^2},\qquad\frac{\kappa_\gamma}2\cdot\frac nN\le\theta_n\le\bar\kappa_\gamma\,\frac nN\qquad(2\le n\le N).
\]
Under $\mu^{\otimes n}$ the coordinates are independent $N(0,\sigma^2)$ variables and $Z_n$ is standard normal. Both statements are exact. Therefore, by the definition of $C_0$,
\[
\TV_n\ge\big|\Pb(Z_n\le1)-\Pb_\otimes(Z_n\le1)\big|=\big|\Psi_0(1+\theta_n)-\Psi_0(1)\big|\ge\frac{\phi(1)}2\,\theta_n-C_0\,\theta_n^2 .
\]
Let $\tau_0:=\phi(1)/(4C_0\bar\kappa_\gamma)$. If $n\le\tau_0N$ then $C_0\theta_n\le\phi(1)/4$, and
\[
\TV_n\ge\frac{\phi(1)}4\,\theta_n\ge\frac{\phi(1)\,\kappa_\gamma}{8}\cdot\frac nN .
\]
The claim follows.
\end{proof}

\section{Proofs for Section~\ref{sec:implications}}\label{app:implications}

\subsection{Proof of Proposition~\ref{prop:full}}\label{app:full}
We use the notation of Appendix~\ref{app:be}: $\st_N^2$ is the average of the $(Y_i-\mu)^2$ and $\sh_N^2=\st_N^2-(\bar Y_N-\mu)^2$ is the average of the $(Y_i-\bar Y_N)^2$ (Lemma~\ref{lem:P3}(i)). Whether the sample variance $\hat s_N^2$ ($N\ge2$) is normalized by $N$ or by $N-1$, $\hat s_N^2\ge\sh_N^2$. Let $\mathcal A:=\{\sh_N^2\ge(1-\delta)\sigma^2\}$. On $\mathcal A$ the event in question implies $|\bar Y_N-\mu|>z\sigma\sqrt{(1-\delta)/m}$, so by Chebyshev's inequality and $\Var(\bar Y_N)=(\sigma^2+\kappa)/N$,
\[
\Pb\Big(\big|\bar Y_N-\mu\big|>z\,\frac{\hat s_N}{\sqrt m}\Big)\le\frac{m\,(\sigma^2+\kappa)}{(1-\delta)\,z^2\sigma^2N}+\Pb(\mathcal A^c).
\]
The first term is the first term of the claim. For the second, if $\st_N^2\ge(1-\frac\delta2)\sigma^2$ and $(\bar Y_N-\mu)^2\le\frac\delta2\sigma^2$ then $\mathcal A$ holds. Hence, by Chebyshev's and Markov's inequalities and Lemmas~\ref{lem:P2} and~\ref{lem:P1},
\[
\Pb(\mathcal A^c)\le\frac{4\,\E(\st_N^2-\sigma^2)^2}{\delta^2\sigma^4}+\frac{2\,\E(\bar Y_N-\mu)^2}{\delta\,\sigma^2}\le\frac{2K}{\delta^2\sigma^4N}+\frac{K}{\delta\,\sigma^2N}\le\frac{K}{\delta^2N}\Big(\frac{2}{\sigma_0^4}+\frac1{\sigma_0^2}\Big).
\]
Only $\sigma^2\ge\sigma_0^2$, $\max_k\E I_k^2\le K$ and $\max_k\E J_k^2\le K$ from Assumption~\ref{ass:stability} are used. \qed

\subsection{Proof of Proposition~\ref{prop:boot}}\label{app:boot}
Write $\|\cdot\|$ for the supremum norm of functions on $\R$ and $\Pb^*$
for the conditional probability given the data. The distribution
function $\bar F$ is that of one outcome in the population of size $N$;
no limit of it is used.

\paragraph{Step 1: the full-sample distribution function.} By Theorem~\ref{thm:band} with $n=N$,
\[
\E\,\sqrt N\,\|F_N-\bar F\|\le C(\log N)^{3/2},\qquad\text{so}\qquad\sqrt m\,\|F_N-\bar F\|\to0\ \text{ in probability,}
\]
because $m=o(N/(\log N)^3)$. This is the only place where the dependence among the outcomes enters.

\paragraph{Step 2: the outcomes are distinct.} Fix $i\ne j$, $R>0$ and
$\delta\in(0,1)$, and let $t_1,\dots,t_M$ be points of $[-R,R]$ at
spacing $\delta$, with $M\le2R/\delta+1$. If $|Y_i|\le R$ and
$|Y_i-Y_j|\le\delta$, then $|Y_i-t_k|\le\delta$ and
$|Y_j-t_k|\le2\delta$ for some $k$. By Lemma~\ref{lem:vol} with
$J=\{i,j\}$ and a union bound over $k$,
\[
\Pb\big(|Y_i|\le R,\ |Y_i-Y_j|\le\delta\big)\le
\Big(\frac{2R}\delta+1\Big)\,32\,p_{\max}^2\,\delta^2 .
\]
Letting $\delta\to0$ and then $R\to\infty$ gives $\Pb(Y_i=Y_j)=0$, so
the $N$ outcomes are almost surely distinct.

\paragraph{Step 3: the bootstrap law.} On the event that the outcomes
are distinct, let $Y_{(1)}<\dots<Y_{(N)}$ be their order statistics.
The conditional law of the resample is not changed if it is generated
as $Y_{(\lceil NV_1\rceil)},\dots,Y_{(\lceil NV_m\rceil)}$, with
$V_1,\dots,V_m$ independent uniform variables on $(0,1)$ that are
independent of the data. Let $\mathbb U_m$ be the empirical distribution
function of the $V_j$ and $\alpha_m(u):=\sqrt m\,(\mathbb U_m(u)-u)$.
Since $\lceil NV_j\rceil\le i$ if and only if $V_j\le i/N$,
\[
F_m^*(Y_{(i)})=\mathbb U_m(i/N),\qquad F_N(Y_{(i)})=\frac iN,\qquad
1\le i\le N,
\]
and both functions vanish below $Y_{(1)}$, equal $1$ from $Y_{(N)}$
onward, and are constant between consecutive order statistics. Therefore
\begin{equation}\label{eq:boot-grid}
\sqrt m\,\|F_m^*-F_N\|=\max_{1\le i\le N}\big|\alpha_m(i/N)\big|=:K_{m,N} .
\end{equation}
The law of $K_{m,N}$ depends on $m$ and $N$ only. Hence, almost
surely, $q^*_{1-\alpha}$ equals the $(1-\alpha)$-quantile
$q_{m,N,1-\alpha}$ of $K_{m,N}$, a number that does not depend on the
data.

Let $K_m:=\sup_{0\le u\le1}|\alpha_m(u)|$. Clearly $K_{m,N}\le K_m$.
For $u\in[(i-1)/N,i/N]$, monotonicity of $\mathbb U_m$ gives
\[
\mathbb U_m\Big(\frac{i-1}N\Big)-\frac{i-1}N-\frac1N\ \le\
\mathbb U_m(u)-u\ \le\ \mathbb U_m\Big(\frac iN\Big)-\frac iN+\frac1N ,
\]
so that, since $\alpha_m(0)=0$,
\[
K_{m,N}\le K_m\le K_{m,N}+\frac{\sqrt m}N .
\]
Here $\sqrt m/N\to0$ since $m=o(N/(\log N)^3)$, and as $m\to\infty$,
$K_m$ converges in distribution to $K:=\sup_{0\le u\le1}|B^\circ(u)|$,
where $B^\circ$ is a Brownian bridge
\citep[Chapter~19]{vandervaart1998asymptotic}. Hence $K_{m,N}\to K$ in
distribution. The distribution function of $K$ is continuous and
strictly increasing on $(0,\infty)$, so for $\alpha\in(0,1)$ the
quantiles converge \citep[Lemma~21.2]{vandervaart1998asymptotic}:
\[
q_{m,N,1-\alpha}\to k_{1-\alpha}>0 ,
\]
where $k_{1-\alpha}$ is the $(1-\alpha)$-quantile of $K$. This proves
the second claim of the proposition.

\paragraph{Step 4: conclusion.} By Steps~1 and~3, for $N$ large enough
that $q_{m,N,1-\alpha}\ge k_{1-\alpha}/2$,
\[
\Pb\Big(\|F_N-\bar F\|\le\frac{q^*_{1-\alpha}}{\sqrt m}\Big)\ge
\Pb\Big(\sqrt m\,\|F_N-\bar F\|\le\frac{k_{1-\alpha}}2,\
q^*_{1-\alpha}=q_{m,N,1-\alpha}\Big)\to1 ,
\]
which is more than was claimed. \qed

\paragraph{The quantile interval.} For the quantile interval displayed
after Proposition~\ref{prop:boot}, let $\eta\in(0,\frac12)$, suppose
that $\|F_N-\bar F\|\le\eta$, and let $\eta<u<1-\eta$. Since $\bar F$ is
right continuous and $u\in(0,1)$, $y:=\bar F^{-1}(u)$ is finite and
satisfies $\bar F(y)\ge u$, hence $F_N(y)\ge u-\eta$ and
$y\ge F_N^{-1}(u-\eta)$. In the other direction, since
$u+\eta\in(0,1)$, $y':=F_N^{-1}(u+\eta)$ is finite and satisfies
$F_N(y')\ge u+\eta$, hence $\bar F(y')\ge u$ and $\bar F^{-1}(u)\le y'$.

\subsection{Proof of Corollary~\ref{cor:split}}\label{app:split}
Assume first that $S_1$ and $S_2$ have fixed sizes $n_1:=|S_1|$ and
$n_2:=|S_2|$ with $n_1+n_2=n$ (if $(S_1,S_2)$ has random sizes with
$|S_1|+|S_2|=n$, apply the argument conditionally on $(S_1,S_2)$). The
outcomes are exchangeable, and $(S_1,S_2)$ is independent of them. So,
given $(S_1,S_2)$, the vector $(Y_{S_1},Y_{S_2})$, with the units of
each set in a fixed order, has the law of $(Y_1,\dots,Y_n)$, and the
same is true without conditioning. Since
$\mu^{\otimes n_1}\otimes\mu^{\otimes n_2}=\mu^{\otimes n}$, the first
claim is Theorem~\ref{thm:tv}.

For the second, let $\hat M=\hat M(y_{S_1})$ be the selected model, $\hat{\mathcal C}=\hat{\mathcal C}(\hat M,y_{S_2})$ the confidence set and $\theta(\hat M,\mu)$ the target, a functional of the selected model and of the marginal law. The set
\[
\mathcal A:=\big\{(y_{S_1},y_{S_2}):\ \theta\big(\hat M(y_{S_1}),\mu\big)\in\hat{\mathcal C}\big(\hat M(y_{S_1}),y_{S_2}\big)\big\}
\]
is a fixed measurable subset of $\R^n$; it depends on $\mu$, but not on the joint law of the observations. By assumption $\mu^{\otimes n}(\mathcal A)\ge1-\alpha$, and by the definition of the total variation distance and the first claim, $\Pb((Y_{S_1},Y_{S_2})\in\mathcal A)\ge\mu^{\otimes n}(\mathcal A)-Cn/N$. If the procedure uses auxiliary randomization that is independent of the data (or random split sizes with $|S_1|+|S_2|=n$), the same argument applies conditionally on it. \qed

\end{document}